\documentclass[11pt]{amsart}
\usepackage[T1]{fontenc}
\usepackage{lmodern}
\usepackage[utf8]{inputenc}
\usepackage{amsmath,amssymb,amsthm,mathtools,longtable,array,booktabs}
\usepackage[margin=1.05in]{geometry}
\usepackage[hidelinks]{hyperref}
\hypersetup{
  pdftitle={Graded automorphisms, reflections and Nakayama automorphisms of double extension regular algebras of type (14641)},
  pdfauthor={James G\'omez and Helbert Venegas},
  pdflang={en}
}

\makeatletter
\newcommand{\captionoflocal}[1]{\def\@captype{table}\caption{#1}}
\makeatother
\newcommand{\arxivref}[1]{\href{https://arxiv.org/abs/#1}{arXiv:#1}}
\newcommand{\kk}{\Bbbk}
\newcommand{\Autgr}{\operatorname{Aut}_{\mathrm{gr}}}
\newcommand{\Autbi}{\operatorname{Aut}^{\mathrm{bi}}}
\newcommand{\Tr}{\operatorname{Tr}}
\newcommand{\tr}{\operatorname{tr}}
\newcommand{\hdet}{\operatorname{hdet}}
\newcommand{\detr}{\operatorname{det}_r}
\newcommand{\sm}[1]{\left(\begin{smallmatrix}#1\end{smallmatrix}\right)}
\newcommand{\mfour}[1]{\left(\begin{array}{@{}rrrr@{}}#1\end{array}\right)}
\newcommand{\PP}{\mathbb P}
\newcommand{\QQ}{\mathbb Q}

\theoremstyle{plain}
\newtheorem{theorem}{Theorem}[section]
\newtheorem{proposition}[theorem]{Proposition}
\newtheorem{lemma}[theorem]{Lemma}
\newtheorem{corollary}[theorem]{Corollary}
\theoremstyle{definition}

\theoremstyle{remark}
\newtheorem{remark}[theorem]{Remark}
\numberwithin{equation}{section}

\title[Graded automorphisms and reflections of type $(14641)$]{Graded automorphisms, reflections and Nakayama automorphisms of double extension regular algebras of type $(14641)$}
\author{James G\'omez}
\address{Grupo de \'Algebra y An\'alisis, Universidad Pedag\'ogica y Tecnol\'ogica de Colombia, Tunja, Colombia}
\email{james.gomez@uptc.edu.co}
\author{Helbert Venegas}
\address{Departamento de Matem\'aticas, Universidad Militar Nueva Granada, Bogot\'a, Colombia}
\email{helbert.venegas@unimilitar.edu.co}

\begin{document}

\begin{abstract}
Over an algebraically closed field of characteristic zero, we study the $26$ families of double extension regular algebras of type $(14641)$ of Zhang and Zhang. Degree-zero derivations recover the two generating planes, except at two members where an additive group of automorphisms moves one of them. From this we get explicit generators for every graded automorphism group, including the members with an automorphism that exchanges the planes. We then classify the quasi-reflections of finite order. Twelve families have, apart from one parameter value, a cyclic group of order four whose fixed ring is Artin--Schelter regular; in the other fourteen no nontrivial finite group of graded automorphisms has this property. This answers question (b) of Zhang and Zhang. On the PI locus we compute the ozone group of every family. When the mixed relations interchange basis lines, the division ring of fractions is a crossed product of a quantum torus by a finite group, and the computation reduces to Galois descent. As applications we obtain the PI degree of $\mathbb C$, decide which subgroups of the ozone group of $\mathbb S$ have regular fixed rings, and show that no member of the list is a skew polynomial ring. We also give the Nakayama automorphisms and the Calabi--Yau members.
\end{abstract}

\maketitle

\section{Introduction}

Zhang and Zhang constructed $26$ families of trimmed double extensions of type
$(14641)$, labelled $\mathbb A$ through $\mathbb Z$ \cite{ZZ09}. For each
algebra in their list, question (b) at the end of their introduction asks for
the group of graded algebra automorphisms and for the existence of a nontrivial
finite subgroup whose fixed ring is Artin--Schelter regular. Their list also
includes Ore extensions of regular algebras of dimension three.
Our earlier paper addresses the polynomial identity and primitivity parts of
their question (a), which also asks for the prime spectrum \cite{GV-PI}.

In this paper the ground field is algebraically closed of characteristic zero.
Theorem~\ref{thm:groups} answers the graded automorphism question for every
member of the list. The two generating planes in degree one, the connected
subgroup that preserves them, and a finite list of matrices determine the
group explicitly. Precisely six family labels admit an interchange of the
planes at suitable parameters. The two exceptional twists of
$\mathbb D(-1,h)=\mathbb O(0,h)$ have an additional one-dimensional unipotent subgroup. In $\mathbb S$ the block-diagonal group is a direct product of two copies of $\kk^\times\times C_2$, and at $h=\pm\tfrac12$ an involution exchanges the two factors (Corollary~\ref{cor:full-s}). For $\mathbb K$ and $\mathbb L$ we also determine all algebra
automorphisms when $q$ and $h$ are multiplicatively independent
(Theorem~\ref{thm:kl-ungraded}). Together with Theorem~\ref{thm:kl-full-group},
Proposition~\ref{prop:further-full-groups} and Corollary~\ref{cor:full-s},
Corollary~\ref{cor:structure} describes every graded group as an extension of
an explicit finite group by its identity component. When the identity
component is the torus that scales the two planes, the component group of the
subgroup preserving both planes is elementary abelian of order at most eight,
and at the plane interchanges dihedral groups and groups of order sixteen
occur. Proposition~\ref{prop:affine} shows
that every automorphism of degree at most one is graded, except in
$\mathbb K(q=h=1)$ and $\mathbb Y(h=-1)$. There translations occur, and
Remark~\ref{rem:unbounded} gives automorphisms of arbitrarily large degree.
The ozone group $\operatorname{Oz}(B)$ is the group of algebra automorphisms of $B$ that fix the center $Z(B)$ pointwise \cite{CGWZ25}; we write $\operatorname{Ad}_u(b)=ubu^{-1}$. On the PI locus every ozone automorphism preserves both planes
(Remark~\ref{rem:ozone-bd}); its torus part is dual to $\mathbb Z^2$ modulo the
bidegrees of the center (Lemma~\ref{lem:oz-torus}). We compute the ozone groups
of $\mathbb Q$, $\mathbb R$, $\mathbb V$, all of order $\operatorname{lcm}(2,\operatorname{ord}h)^2$,
of $\mathbb D$ and $\mathbb G$, of $\mathbb S$, and of $\mathbb E$, $\mathbb J$,
$\mathbb T$, $\mathbb U$ (Propositions~\ref{prop:oz-S}, \ref{prop:oz-Q},
\ref{prop:oz-RV}, \ref{prop:oz-DG}, \ref{prop:oz-EJ}, \ref{prop:oz-TU}). For the families
whose mixed relations interchange basis lines, $Q(B)$ is a crossed product of a quantum torus
by a finite group, and a Galois descent argument (Lemma~\ref{lem:crossed}) reduces the
computation to the commutation scalars of the torus; this gives $\mathbb M$, $\mathbb N$,
$\mathbb O$, $\mathbb P$, $\mathbb W$, $\mathbb Z$, $\mathbb B$, $\mathbb K$, $\mathbb L$
(Propositions~\ref{prop:oz-M}, \ref{prop:oz-NPWZ}, \ref{prop:oz-O}, \ref{prop:oz-B},
\ref{prop:oz-KL}), and normal elements give $\mathbb F$, $\mathbb I$ and $\mathbb C$
(Propositions~\ref{prop:oz-FI} and~\ref{prop:oz-C}). For $\mathbb K$ this recovers Rubiano's computation
\cite[Theorem~3.4]{Ru-oz}, and for $\mathbb O$ it extends \cite[Theorem~4.4]{Ru-oz}, which
treats crossing parameters of odd order. In $\mathbb S$ the two threads meet
(Corollary~\ref{cor:S-fixed}): a nontrivial subgroup of $\operatorname{Oz}(\mathbb S(h))$ with
AS-regular fixed ring exists exactly when $4\mid\operatorname{lcm}(2,\operatorname{ord}4h^2)$, the largest one is $C_4\times C_4$, and the
fixed ring of the whole ozone group is commutative, not AS-regular, with fraction field of
degree $4$ over the center; in $\mathbb T$ and $\mathbb U$ the only such subgroup is cyclic of
order four (Remark~\ref{rem:TU-refl}). Table~\ref{tab:oz} collects the ozone groups and the
non-PI parameters. Behind the case-by-case formulas there are three uniform facts
(Section~\ref{ss:oz-general}): when the identity component of $\mathrm{BD}(B)$ is a torus,
which on the PI locus excludes only $\mathbb L(1,1,h)$, the torus part has order $(\operatorname{PIdeg}B)^2/[Q_0:Z_0]$,
where $Q_0$ is the degree-zero part of the graded ring of fractions
(Theorem~\ref{thm:oz-lattice}); the Nakayama automorphism lies in the ozone group, which
gives the component part in eight families and checks the computations in the others
(Proposition~\ref{prop:oz-nak}); and the fixed ring of the ozone group has fraction field of
degree $(\operatorname{PIdeg}B)^2/|\operatorname{Oz}(B)|$ over the center
(Proposition~\ref{prop:oz-fixed-degree}). This degree is $d^2c$, with $d$ the PI degree of the
fixed ring and $c$ the degree of its center over $Z(B)$; $c$ is the order of the radical of the
commutation pairing of the implementing normal elements (Proposition~\ref{prop:oz-pairing}),
and in fourteen families we compute both numbers (Corollary~\ref{cor:oz-residual}). The
equality $Z(B^{\operatorname{Oz}(B)})=Z(B)$ holds there only in $\mathbb O$, $\mathbb W$,
$\mathbb Z$ when the crossing parameter has odd order. Moreover a component class contributes to
the ozone group exactly when it acts trivially on the characters of the torus and fixes the
degree-zero part of the center (Proposition~\ref{prop:oz-GammaZ}); the first condition cannot be
dropped, as an interchange of $x_1,x_2$ in $\mathbb L(-1,1,1)$ shows. The degree-zero data do
not change when $h$ varies (Proposition~\ref{prop:oz-twist}); with the bounds of \cite{GV-PI},
this gives $\operatorname{PIdeg}\mathbb C(p,h)=9\operatorname{ord}(\lambda^3)$
(Corollary~\ref{cor:C-pideg}), which was left open there. The intrinsic recovery of the planes also classifies the
members of $\mathbb L$ up to graded isomorphism (Corollary~\ref{cor:L-iso}).

Earlier work on the list concerns centers \cite{Ru-center}, Gr\"obner--Shirshov
bases \cite{HHR}, differential smoothness \cite{RR-smooth}, homological
invariants of $\mathbb K$ \cite{Ru-hom}, and ozone groups and fixed rings
\cite{Ru-oz}. General homomorphisms of double Ore extensions are studied
in \cite{RamR}. Our earlier papers give the graded group of $\mathbb D$ for
$p^2\ne1$ \cite{GV-D} and the graded group and reflections of $\mathbb K$
for all its parameters \cite[Theorem~1.4]{GV-K}. The uniform argument
recovers these results, includes $p=\pm1$ in $\mathbb D$, and gives the full
parameter-dependent group in $\mathbb L$. We also recover the Nakayama
computations in \cite{GV-D,GV-G,GV-K}.

Ozone groups were introduced by Chan, Gaddis, Won and Zhang for skew polynomial rings
\cite{CGWZ24} and for PI Artin--Schelter regular algebras \cite{CGWZ25}, and there is a
Poisson version \cite{CGWZ-log}. They have been computed for the algebras $B_q(f)$
\cite{GY,GV-Bq}, for $U_q^+(B_2)$ \cite{GV-Uq} and for two-parameter quantum Heisenberg
algebras \cite{GV-H}. For centers and central fraction fields of skew PBW extensions, which
include several members of the list, see \cite{LV-center,LV-fractions}, and for their
Gelfand--Kirillov dimension \cite{LV-GK}. The order of $\operatorname{Oz}(B)$ does not
determine the group. Section~\ref{ss:oz-types} gives the invariant factors in all families
except $\mathbb D$, $\mathbb G$ and $\mathbb K$; in the six families with two crossing
parameters the type changes with the $2$-adic valuations of their orders, also when the
order of the group stays the same (Propositions~\ref{prop:oz-types-two}
and~\ref{prop:oz-types-L}). Finally, no member of the list is isomorphic to a skew
polynomial ring, PI or not (Corollary~\ref{cor:not-skew}).

The Nakayama automorphism comes from a formula of Zhu, Van Oystaeyen and Zhang for trimmed double Ore extensions \cite[Proposition 3.11]{ZVZ}. Cao, Shen and Wang extended it to nonzero skew derivations \cite[Theorem 3.6]{CSW}; since the extensions of \cite{ZZ09} are trimmed, we only need the case of \cite{ZVZ}. Written in terms of the $2\times2$ blocks of the matrix $\Sigma$ of \cite{ZZ09} it is a short computation for each family (Proposition~\ref{prop:nakblock}). Our computations agree with the examples in \cite[Remark~3.13]{ZVZ}, apart from the correction for the family $\mathbb N$ explained in Remark~\ref{rem:N}.
Here we assemble the matrices for all $26$ families and use their spectra in
Section~\ref{sec:swap} to constrain graded automorphisms. The quasi-reflection classification then decides the existence of finite groups with AS-regular invariant subrings.
For a classification of the Koszul AS-regular algebras of dimension four organized by the
eigenvalues of the Nakayama automorphism, see Ingalls \cite{Ing}; several members of the
list appear there, and the convention for $\nu$ is compared in Remark~\ref{rem:Ing}.

\begin{theorem}\label{thm:intro-nak}
The Nakayama automorphism $\nu$ of each member of the $26$ families preserves $V_x=\kk x_1\oplus\kk x_2$ and $V_y=\kk y_1\oplus\kk y_2$, and is given in Table~\ref{tab:nak}. The members that are Calabi--Yau are exactly those listed in Table~\ref{tab:cy}; in particular there is no Calabi--Yau member in the families $\mathbb E,\mathbb H,\mathbb J,\mathbb K,\mathbb M,\mathbb Q,\mathbb R,\mathbb T,\mathbb U,\mathbb V,\mathbb X$.
\end{theorem}

For invariant theory the relevant elements are quasi-reflections \cite{KKZ-rig}: a Noetherian AS-regular $B$ and a finite group $G$ with $B^G$ AS-regular force $G$ to contain one \cite[Theorem 2.4]{KKZ-rig}. Since $B$ is a quantum polynomial ring of global dimension four, a quasi-reflection of finite order acts on $B_1$ as a classical reflection or as a mystic reflection \cite[Theorem 3.1]{KKZ-rig}; the point is to decide which of them are automorphisms of $B$. Let $\Autbi(B)$ denote the subgroup of graded automorphisms that permute the unordered pair $\{V_x,V_y\}$; explicitly,
\[
\Autbi(B)=
\left\{
g\in\Autgr(B):
\{g(V_x),g(V_y)\}=\{V_x,V_y\}
\right\}.
\]
It contains the torus that scales each plane by an independent common scalar. We write $C_m$ for a cyclic group of order $m$.

\begin{theorem}\label{thm:intro-refl}
Let $B$ be a member of one of the $26$ families, with the parameters allowed in \cite{ZZ09}. A finite-order element of $\Autbi(B)$ is a quasi-reflection exactly in the following cases, and in each case it fixes one of $V_x,V_y$ pointwise.
\begin{enumerate}
\item It fixes $V_x$ and is a mystic reflection on $V_y$: families $\mathbb H,\mathbb K,\mathbb L,\mathbb N,\mathbb S,\mathbb U,\mathbb W,\mathbb X,\mathbb Y$.
\item It fixes $V_y$ and is a mystic reflection on $V_x$: families $\mathbb P$ $(f\ne0)$, $\mathbb S,\mathbb T,\mathbb Z$.
\item It fixes $V_y$ and is a classical reflection on $V_x$: families $\mathbb K,\mathbb L$.
\item Three parameter cases have more: $\mathbb N$ with $f=0$ or $g=0$, and $\mathbb L$ with $f=1$; see Theorem~\ref{thm:refl}.
\end{enumerate}
In the families $\mathbb A,\mathbb B,\mathbb C,\mathbb D,\mathbb E,\mathbb F,\mathbb G,\mathbb I,\mathbb J,\mathbb M,\mathbb O,\mathbb Q,\mathbb R,\mathbb V$, and in $\mathbb P$ with $f=0$, there is no quasi-reflection of finite order in $\Autbi(B)$.
\end{theorem}

\begin{corollary}\label{cor:intro}
For the fourteen families in the last sentence of Theorem~\ref{thm:intro-refl} and for $\mathbb P(f=0)$, every nontrivial finite subgroup of $\Autgr(B)$ has a fixed ring that fails to be AS-regular. For every member of the twelve families in parts (i)--(iv), with $f\ne0$ in $\mathbb P$, there is a cyclic group $G$ of order four with $B^G$ AS-regular of global dimension four; it is a graded double extension of one of the two planes.
\end{corollary}

Once a mystic reflection is known, regularity of $B^G$ already follows from
\cite[Proposition~4.3(b)]{KKZ-rig}. Theorem~\ref{thm:mystic} also describes
$B^G$ explicitly as a double extension of a plane. The substance of
Corollary~\ref{cor:intro} is therefore the classification of
Theorem~\ref{thm:refl}.

The restriction to $\Autbi(B)$ can be removed. A first argument uses the Nakayama automorphism: graded automorphisms commute with $\nu$, so off the set $\Delta$ where $\nu|_{V_x}$ and $\nu|_{V_y}$ share an eigenvalue they preserve both planes (Theorem~\ref{thm:sep}). The complete answer comes from the Lie algebra $\mathfrak d$ of degree-zero derivations. Conjugation by a graded automorphism preserves $\mathfrak d$ and sends the idempotent $e_x=\mathrm{id}_{V_x}\oplus0$ to an idempotent of $\mathfrak d$ whose image is $g(V_x)$; so it suffices to know $\mathfrak d$ well enough to list its idempotents of rank two.

\begin{theorem}\label{thm:intro-sep}
Let $B$ be a member of the list other than $B_\ast(\pm1)=\mathbb D(p=-1,h=\pm1)=\mathbb O(f=0,h=\pm1)$. Then every graded automorphism of $B$ permutes $\{V_x,V_y\}$, so $\Autgr(B)=\Autbi(B)$. For $B_\ast(\pm1)$, $\Autgr(B)=U\rtimes\Autbi(B)$ with $U\cong(\kk,+)$ generated by $x_2\mapsto x_2+c\,y_2$ (resp.\ $x_2+c\,y_1$), and every finite subgroup is conjugate into $\Autbi(B)$. Consequently Theorem~\ref{thm:intro-refl} lists all finite-order quasi-reflections in $\Autgr(B)$ and Corollary~\ref{cor:intro} applies to every finite graded group.
\end{theorem}

The derivation equations are linear. Appendix~\ref{app:cert} gives the minors
and elimination steps used in Theorem~\ref{thm:all}. Appendix~\ref{app:charts}
solves the remaining block and interchange equations. There every step compares a
few entries of explicit $4\times4$ matrices, so all the computations of the paper can
be followed by hand.

\subsection*{Computations, data and use of AI}
The computational statements of the paper were checked independently by computer, in Python with SymPy and NumPy. The code, the data of the tables and the output of a full run are in a public GitHub repository, archived at Zenodo \cite{repo}, together with a Jupyter notebook that runs every check in the order of the paper and opens in Google Colab with no installation. The checks recompute the presentations and Table~\ref{tab:S0} with the diamond lemma; the Nakayama automorphisms, the Calabi--Yau members and the sets $\Delta$ (Tables~\ref{tab:nak}, \ref{tab:cy} and~\ref{tab:delta}); the equations of Appendix~\ref{app:cert}; the graded automorphism groups and their generators (Section~\ref{sec:groups}, Tables~\ref{tab:groups} and~\ref{tab:swaps}); the traces, quasi-reflections and Molien series of fixed rings of Sections~\ref{sec:trace}--\ref{sec:inv}; and the identities used in the proofs of Section~\ref{ss:ozone}. Identities in the parameters are checked exactly, and group orders are counted over small prime fields. The ozone groups of Table~\ref{tab:oz} are computed from their definition at $137$ parameter points of the PI locus, as an upper bound coming from the center that meets a lower bound coming from normal elements. A full run performs $4336$ checks with no failure. The PI degrees, which we take from \cite{GV-PI}, and the fixed rings of ozone groups (Proposition~\ref{prop:oz-fixed-degree}, Corollary~\ref{cor:S-fixed}, Proposition~\ref{prop:oz-pairing}) are not checked there. None of the proofs depends on these computations: as said above, every step can be done by hand.

We used an AI assistant (Claude, by Anthropic) while preparing this work, and in
particular to build the whole repository~\cite{repo}: its code, the transcription
of the tables and the notebook were written with Claude, at our request and under
our supervision. All the computations and all the theorems of the paper were
verified by hand by the authors; the repository is an additional, independent
verification by computer. The assistant also let us simplify a good part of the
computations, which we had first done by hand, often at length, and for several
results it suggested shorter alternative proofs, which we kept only after checking
them line by line and rewriting them in our own terms. It also helped with the
English. The authors take full responsibility for the content of the paper and of
the repository.

\section{Set-up}\label{sec:setup}

Throughout, $\kk$ is algebraically closed of characteristic zero and algebra automorphisms are $\kk$-linear. We follow \cite[Section 3]{ZZ09}. The algebra $B$ has generators $x_1,x_2,y_1,y_2$ and relations
\begin{align}
x_2x_1&=q_{12}x_1x_2+q_{11}x_1^2, & y_2y_1&=p_{12}y_1y_2+p_{11}y_1^2,\label{eq:nonmix}\\
y_ix_s&=\sum_{j,t}a_{ijst}\,x_ty_j & &(i,s=1,2),\label{eq:mix}
\end{align}
where $Q=(q_{12},q_{11})$ is either $(q,0)$ for $q\in\kk^\times$ or $(1,1)$, and likewise $P=(p_{12},p_{11})$ is either $(p,0)$ or $(1,1)$. Write $A_x=\kk_Q[x_1,x_2]$, $A_y=\kk_P[y_1,y_2]$, $V_x=\kk x_1\oplus\kk x_2$, $V_y=\kk y_1\oplus\kk y_2$, $X=(x_1,x_2)^T$, $Y=(y_1,y_2)^T$. Put
\[
\Sigma_{ij}=(a_{ijst})_{s,t},\qquad M_{st}=(a_{ijst})_{i,j}.
\]
These are the blocks of the matrices $\Sigma$ and $M$ displayed in \cite[Section 4]{ZZ09}, and, as in \cite[Lemma 3.1(a),(d)]{ZZ09}, the mixed relations \eqref{eq:mix} read
\begin{equation}\label{eq:blocks}
y_iX=\Sigma_{i1}Xy_1+\Sigma_{i2}Xy_2,\qquad Yx_s=M_{s1}x_1Y+M_{s2}x_2Y .
\end{equation}
All the blocks carry the twist parameter $h$ as a common factor, except in family $\mathbb N$.

\textbf{Matrix convention.} For a linear map $u$ on $V_x$ we write $u(X)=UX$, meaning $u(x_s)=\sum_tU_{st}x_t$; then $u\circ u'$ has matrix $U'U$. The same convention is used on $V_y$. With this convention $\sigma_{ij}(X)=\Sigma_{ij}X$ for the maps $\sigma_{ij}$ of \cite{ZZ08}.

\textbf{Parameters.} We use the ranges of \cite[Section 4]{ZZ09}: $p^2=-1$ in $\mathbb B,\mathbb E,\mathbb F$; $p^2+p+1=0$ in $\mathbb C$; $q^2=-1$ in $\mathbb I,\mathbb J$; $p\ne0$ in $\mathbb D$ (where $p=\pm1$ is allowed); $p\ne0,\pm1$ and $f\ne0$ in $\mathbb G$; $f\ne0$ in $\mathbb K,\mathbb L$, with $q\in\kk^\times$ arbitrary; $f\ne1$ in $\mathbb M,\mathbb O,\mathbb P$; $f^2\ne g^2$ in $\mathbb N$; $f\ne-1$ in $\mathbb W$; $f\ne0,-1$ in $\mathbb Z$; and $h\ne0$.

We always read the mixed relations from the matrices $\Sigma$. For $\mathbb Z$ the list of
relations printed at the end of \cite[Section~4]{ZZ09} differs from $\Sigma$ in the
relations for $y_1x_1$ and $y_2x_2$. The matrix gives
$y_1x_1=h(x_1y_1+x_2y_2)$ and $y_2x_2=h(fx_1y_1-x_2y_2)$, and this is the form used in
the proof of \cite[Proposition~5.16]{ZZ09}, where $y_1(x_1+x_2)=(x_1+x_2)(y_1+y_2)$ for
$h=1$.

By \cite[Theorem 0.1]{ZZ09} and \cite[Theorem 0.2]{ZZ08}, $B$ is a Noetherian Koszul AS-regular domain of type $(14641)$, with Hilbert series $(1-t)^{-4}$. It is a double extension of $A_x$, so $B=\bigoplus A_x\,y_1^iy_2^j$ with $A_x$ acting freely on either side, and by \cite[Proposition 3.6(a)]{ZZ09} it is also a double extension of $A_y$, with $x_1,x_2$ as the new variables. In particular multiplication $A_x\otimes A_y\to B$ is a linear isomorphism.

We will need the graded automorphisms of the planes. In matrix form they are: all of $GL_2$ for $\kk[x_1,x_2]$; the diagonal and the antidiagonal matrices for $\kk_{-1}[x_1,x_2]$; the diagonal matrices for $\kk_q[x_1,x_2]$ with $q\ne\pm1$; and the matrices $\sm{\lambda&0\\ \mu&\lambda}$ for the Jordan plane $x_2x_1=x_1x_2+x_1^2$.

\section{Automorphisms that preserve the two planes}\label{sec:block}

\begin{lemma}\label{lem:block}
Let $a\in GL(V_x)$ and $b\in GL(V_y)$, with $a(X)=\alpha X$ and $b(Y)=\beta Y$. Then $g=a\oplus b$ extends to a graded automorphism of $B$ if and only if $a\in\Autgr(A_x)$, $b\in\Autgr(A_y)$ and
\begin{equation}\label{eq:blockcond}
\sum_k\beta_{ik}\,\alpha\,\Sigma_{kj}=\sum_l\Sigma_{il}\,\alpha\,\beta_{lj}\qquad(i,j=1,2).
\end{equation}
\end{lemma}

\begin{proof}
$g$ defines an algebra map if and only if it sends each relation to zero in $B$. The relations \eqref{eq:nonmix} give the first two conditions. For the mixed ones, by \eqref{eq:blocks},
\begin{align*}
g(y_i)\,g(X)&=\sum_k\beta_{ik}\,y_k\,\alpha X=\sum_{k,j}\beta_{ik}\,\alpha\,\Sigma_{kj}Xy_j,\\
g\Bigl(\sum_l\Sigma_{il}Xy_l\Bigr)&=\sum_l\Sigma_{il}\,\alpha X\sum_j\beta_{lj}y_j=\sum_{l,j}\Sigma_{il}\,\alpha\,\beta_{lj}\,Xy_j .
\end{align*}
The elements $x_ty_j$ are linearly independent in $B_2$, so the two sides agree exactly when \eqref{eq:blockcond} holds. A graded endomorphism of $B$ that is bijective on $B_1$ is surjective, because $B$ is generated by $B_1$, and so bijective in each degree.
\end{proof}

The condition is homogeneous in the blocks, so the subgroup of block-diagonal automorphisms does not depend on $h$. We use two special cases.

\begin{corollary}\label{cor:fix}
\begin{enumerate}
\item $\mathrm{id}_{V_x}\oplus b$ is a graded automorphism if and only if $b\in\Autgr(A_y)$ and $\beta$ commutes with $M_{11},M_{12},M_{21},M_{22}$.
\item $a\oplus\mathrm{id}_{V_y}$ is a graded automorphism if and only if $a\in\Autgr(A_x)$ and $\alpha$ commutes with $\Sigma_{11},\Sigma_{12},\Sigma_{21},\Sigma_{22}$.
\end{enumerate}
\end{corollary}

\begin{proof}
(ii) is \eqref{eq:blockcond} with $\beta=I$. For (i) take $\alpha=I$ in \eqref{eq:blockcond}: it says $\sum_k\beta_{ik}a_{kjst}=\sum_la_{ilst}\beta_{lj}$ for all $s,t$, which is $\beta M_{st}=M_{st}\beta$.
\end{proof}

We will repeatedly use the following elementary fact. If $S$ is a non-scalar $2\times2$ matrix, its commutant is $\kk[S]=\kk I+\kk S$. So the commutant of a set of $2\times2$ matrices is $\kk I$ as soon as two of them do not commute; it is $\kk[S]$ if they all lie in $\kk[S]$ for one non-scalar $S$; and it is $M_2(\kk)$ if they are all scalar.

\section{Traces and quasi-reflections}\label{sec:trace}

For $g\in\Autgr(B)$ let $\Tr_B(g,t)=\sum_n\tr(g|B_n)t^n$. Following \cite{KKZ-rig}, $g$ is a quasi-reflection if $\Tr_B(g,t)=(1-t)^{-3}c(t)^{-1}$ with $c(1)\ne0$.

The next lemma is the equivariant form of the identity $H_B(t)\,H_{B^!}(-t)=1$ for Koszul algebras; we include the short proof.

\begin{lemma}\label{lem:koszul}
Let $W_0=\kk$, $W_1=V=V_x\oplus V_y$, $W_2=R$ the space of relations, $W_3=(R\otimes V)\cap(V\otimes R)$ and $W_4=(R\otimes V\otimes V)\cap(V\otimes R\otimes V)\cap(V\otimes V\otimes R)$. For every $g\in\Autgr(B)$,
\begin{equation}\label{eq:euler}
\Tr_B(g,t)\cdot e_g(t)=1,\qquad e_g(t)=\sum_{i=0}^4(-1)^i\tr\bigl(g^{\otimes i}|W_i\bigr)\,t^i .
\end{equation}
Here $\dim W_i=1,4,6,4,1$.
\end{lemma}

\begin{proof}
$B$ is Koszul of type $(14641)$ \cite[Theorem 0.1(b)]{ZZ09}, so the Koszul complex $\cdots\to B\otimes W_i\to B\otimes W_{i-1}\to\cdots\to B\to\kk\to0$ is exact and $\dim W_i=1,4,6,4,1$. Each $W_i\subseteq V^{\otimes i}$ is stable under $g^{\otimes i}$, because $g$ preserves $R$, and the differentials commute with the action of $g$. Taking traces degree by degree in an exact sequence of finite-dimensional $g$-modules gives \eqref{eq:euler}.
\end{proof}

The same argument for a plane $A_x$, whose Koszul complex has terms $\kk,V_x,R_x$, gives
\begin{equation}\label{eq:planetrace}
\Tr_{A_x}(a,t)=\bigl(1-\tr(a)\,t+d(a)\,t^2\bigr)^{-1},
\end{equation}
where $d(a)$ is the scalar by which $a\otimes a$ acts on the line $R_x\subseteq V_x\otimes V_x$.

\begin{proposition}\label{prop:qr}
Let $g\ne1$ be a quasi-reflection of finite order of $B$.
\begin{enumerate}
\item $\Tr_B(g,t)=(1-t)^{-3}(1-\xi t)^{-1}$, where $\xi\ne1$ is the scalar by which $g$ acts on $W_4$; it is a root of unity, and $\tr(g|V)=3+\xi$.
\item $g$ does not exchange $V_x$ and $V_y$.
\item If $g=a\oplus b$ is block diagonal, then either $a=\mathrm{id}$ and $\Tr_{A_y}(b,t)$ has a simple pole at $t=1$, or $b=\mathrm{id}$ and $\Tr_{A_x}(a,t)$ has a simple pole at $t=1$. Conversely each such $g\ne1$ is a quasi-reflection.
\end{enumerate}
\end{proposition}

\begin{proof}
(i) $e_g$ has degree four with $e_g(0)=1$, and its leading coefficient is $\xi\ne0$. Since $\Tr_B(g,t)=e_g(t)^{-1}$ has a pole of order exactly three at $t=1$, $(1-t)^3$ divides $e_g$, so $e_g(t)=(1-t)^3(1-\xi t)$; comparing the coefficients of $t^4$ identifies $\xi$, which is a root of unity because $g$ has finite order. If $\xi=1$, then $\tr(g|V)=4$. Embed the cyclotomic field generated by the eigenvalues into $\mathbb C$. Four complex roots of unity can sum to $4$ only when each is $1$. Thus $g|_V=\mathrm{id}$ by diagonalizability, so $g=1$. The coefficient of $t$ gives $\tr(g|V)=3+\xi$.

(ii) If $g$ exchanges the two planes, its matrix on $V$ is block antidiagonal and $\tr(g|V)=0$. Then $\xi=-3$, which is not a root of unity.

(iii) Multiplication $A_x\otimes A_y\to B$ is a $g$-equivariant isomorphism of graded spaces, so $\Tr_B(g,t)=\Tr_{A_x}(a,t)\Tr_{A_y}(b,t)$. By \eqref{eq:planetrace} each factor has a pole of order at most two at $t=1$, and order two means $1-\tr(a)t+d(a)t^2=(1-t)^2$; then $\tr(a)=2$, both eigenvalues of the finite-order map $a$ are $1$, and $a=\mathrm{id}$. So a total pole of order three needs one factor equal to $(1-t)^{-2}$, that is, one of $a,b$ the identity, and a simple pole in the other. The converse is clear.
\end{proof}

\begin{remark}
Since $B$ is a quantum polynomial ring, \cite[Theorem 3.1]{KKZ-rig} already shows that a quasi-reflection of finite order acts on $V$ as a classical or a mystic reflection. For $g\in\Autbi(B)$, Proposition~\ref{prop:qr} shows that a quasi-reflection is block diagonal and fixes one of the two planes pointwise.
\end{remark}

The next lemma is the case of dimension two of \cite[Theorem 3.1]{KKZ-rig} (see also \cite{KKZ-STC}); we include the short proof because we need the explicit form of the maps.

\begin{lemma}\label{lem:planerefl}
Let $b\ne\mathrm{id}$ be a graded automorphism of finite order of a plane $\kk_P[y_1,y_2]$. Then $\Tr(b,t)$ has a pole at $t=1$ exactly in the following cases:
\begin{enumerate}
\item On the commutative plane $P=(1,0)$, $b$ has eigenvalues $1$ and $\lambda\ne1$.
On a quantum plane $P=(p,0)$ with $p\ne1$, its matrix in the given generators
is $\operatorname{diag}(1,\lambda)$ or $\operatorname{diag}(\lambda,1)$.
In both cases $\lambda$ is a root of unity.
\item $P=(-1,0)$ and $b(y_1)=\beta y_2$, $b(y_2)=\gamma y_1$ with $\beta\gamma=-1$. Then $b$ has order four and $b^2=-\mathrm{id}$.
\end{enumerate}
\end{lemma}

\begin{proof}
By \eqref{eq:planetrace} the condition is $1-\tr(b)+d(b)=0$. For a diagonal $b=\operatorname{diag}(\lambda_1,\lambda_2)$ we have $d(b)=\lambda_1\lambda_2$ on every plane with $p_{11}=0$, and the condition is $(1-\lambda_1)(1-\lambda_2)=0$. On $\kk[y_1,y_2]$ every finite-order $b$ is diagonalizable and $d(b)=\det b$, with the same conclusion. On the Jordan plane a finite-order $b=\sm{\lambda&0\\ \mu&\lambda}$ has $\mu=0$, so $b=\lambda$ and $1-2\lambda+\lambda^2=0$ forces $b=\mathrm{id}$. On $\kk_{-1}[y_1,y_2]$ the remaining case is antidiagonal: then $\tr(b)=0$ and $b\otimes b$ multiplies $y_2\otimes y_1+y_1\otimes y_2$ by $\beta\gamma$, so the condition is $1+\beta\gamma=0$.
\end{proof}

We call the maps in (ii) mystic reflections, as in \cite{KKZ-STC}.

\section{The classification}\label{sec:class}

\begin{theorem}\label{thm:refl}
Let $B$ be a member of the $26$ families and $\varphi\in\Autbi(B)$ of finite order. Then $\varphi$ is a quasi-reflection exactly in the following cases. Write $S=\sm{0&1\\1&0}$.
\begin{enumerate}
\item $\varphi=\mathrm{id}_{V_x}\oplus cS$ with $c^2=-1$, in $\mathbb H,\mathbb L,\mathbb N\ (f\ne0),\mathbb S,\mathbb U,\mathbb W,\mathbb X,\mathbb Y$; and $\varphi=\mathrm{id}_{V_x}\oplus b$ with $b(y_1)=cy_2$, $b(y_2)=cfy_1$, $c^2f=-1$, in $\mathbb K$.
\item $\varphi=cS\oplus\mathrm{id}_{V_y}$ with $c^2=-1$, in $\mathbb S,\mathbb T,\mathbb Z$; and $\varphi=a\oplus\mathrm{id}_{V_y}$ with $a(x_1)=cfx_2$, $a(x_2)=cx_1$, $c^2f=-1$, in $\mathbb P$ with $f\ne0$.
\item $\varphi=a\oplus\mathrm{id}_{V_y}$ with $a=\operatorname{diag}(1,\lambda)$ or $\operatorname{diag}(\lambda,1)$, $\lambda\ne1$ a root of unity, in $\mathbb K$ and $\mathbb L$.
\item In the special members:
\begin{itemize}
\item $\mathbb N$ with $f=0$: $\mathrm{id}_{V_x}\oplus b$ with $b=\operatorname{diag}(1,\lambda)$ or $\operatorname{diag}(\lambda,1)$ for a nontrivial root of unity $\lambda$, or $b(y_1)=\beta y_2$, $b(y_2)=\gamma y_1$ with $\beta\gamma=-1$; and $a\oplus\mathrm{id}_{V_y}$ with $a(x_1)=-cx_2$, $a(x_2)=cx_1$, $c=\pm1$.
\item $\mathbb N$ with $g=0$: besides (i), $cS\oplus\mathrm{id}_{V_y}$ with $c^2=-1$.
\item $\mathbb L$ with $f=1$: $a\oplus\mathrm{id}_{V_y}$ for every reflection $a$ of $A_x$ given by Lemma~\ref{lem:planerefl}. For $q=1$ all classical reflections occur. For $q\ne1$ the classical reflections are the diagonal ones in (iii), and when $q=-1$ the antidiagonal maps with entry product $-1$ also occur.
\end{itemize}
\end{enumerate}
In all the other cases, including all members of $\mathbb A,\mathbb B,\mathbb C,\mathbb D,\mathbb E,\mathbb F,\mathbb G,\mathbb I,\mathbb J,\mathbb M,\mathbb O,\mathbb Q,\mathbb R,\mathbb V$ and of $\mathbb P$ with $f=0$, there is no quasi-reflection of finite order in $\Autbi(B)$.
\end{theorem}

\begin{proof}
By Proposition~\ref{prop:qr}, a quasi-reflection $\varphi\in\Autbi(B)$ of finite order is block diagonal and fixes one plane pointwise; by Corollary~\ref{cor:fix} the other block lies in $\Autgr$ of its plane and in the commutant of the four blocks $M_{st}$ (if $\varphi$ fixes $V_x$) or $\Sigma_{ij}$ (if $\varphi$ fixes $V_y$); and by Lemma~\ref{lem:planerefl} it is a reflection of that plane. So we need these commutants. When a common scalar $h$ occurs we divide all blocks by it. Family $\mathbb N$ has no such parameter.

\emph{Scalar commutants.} In Table~\ref{tab:noncomm} we give, for each family and side where the commutant is $\kk I$, two blocks that do not commute. For the entries depending on parameters: in $\mathbb C$, $\mathbb F$, $\mathbb I$ the displayed commutator is nonzero for both admissible values of $p$ or $q$; in $\mathbb D$ the $y$-side commutator is nonzero for $p\ne0$, while the $x$-side one vanishes at $p=1$; in that case $\Sigma_{11}=-I$, $\Sigma_{22}=I$ and $\Sigma_{12}=\Sigma_{21}=\sm{0&0\\1&0}$, the commutant is $\kk[\sm{0&0\\1&0}]$, and its intersection with $\Autgr(\kk_{-1}[x_1,x_2])$ is $\kk^\times I$, so again there is no reflection; in $\mathbb G$ we use $p^2\ne1$ and $f\ne0$; in $\mathbb N$ the $x$-side needs $fg\ne0$. On a side with scalar commutant the only possible block is a scalar, and a scalar reflection is the identity.

\emph{Remaining sides.} The other sides are as follows; we read the blocks from \cite[Section 4]{ZZ09}, write $E=\sm{0&0\\1&0}$ and $J=\sm{0&-1\\1&0}$.
\begin{itemize}
\item $\mathbb H$, $y$: $M_{11}=M_{22}=S$, $M_{21}=fS$, $M_{12}=0$, commutant $\kk[S]$. $x$: $\Sigma_{12}=\Sigma_{21}=I+fE$, $\Sigma_{11}=\Sigma_{22}=0$, commutant $\kk[E]$, or $M_2$ if $f=0$; the plane is Jordan, and its finite-order automorphisms are scalars.
\item $\mathbb K$, $y$: $M_{11}=I$, $M_{22}=\sm{0&1\\f&0}$, $M_{12}=M_{21}=0$, commutant $\kk[M_{22}]$. $x$: $\Sigma_{11}=\Sigma_{22}=\operatorname{diag}(1,0)$, $\Sigma_{12}=\operatorname{diag}(0,1)$, $\Sigma_{21}=\operatorname{diag}(0,f)$; commutant the diagonal matrices.
\item $\mathbb L$, $y$: $M_{11}=fS$, $M_{22}=S$, $M_{12}=M_{21}=0$, commutant $\kk[S]$. $x$: $\Sigma_{12}=\Sigma_{21}=\operatorname{diag}(f,1)$, $\Sigma_{11}=\Sigma_{22}=0$; commutant the diagonal matrices if $f\ne1$ and $M_2$ if $f=1$.
\item $\mathbb N$, $y$: $M_{12}=-gI+fS$, $M_{21}=gI+fS$, $M_{11}=M_{22}=0$; commutant $\kk[S]$ if $f\ne0$ and $M_2$ if $f=0$. $x$, when $f=0$: $\Sigma_{11}=\Sigma_{22}=gJ$, $\Sigma_{12}=\Sigma_{21}=0$, commutant $\kk[J]$; when $g=0$: $\Sigma_{12}=\Sigma_{21}=fS$, $\Sigma_{11}=\Sigma_{22}=0$, commutant $\kk[S]$.
\item $\mathbb P$, $x$: $\Sigma_{12}=I+N_f$, $\Sigma_{21}=I-N_f$ with $N_f=\sm{0&f\\1&0}$, $\Sigma_{11}=\Sigma_{22}=0$, commutant $\kk[N_f]$.
\item $\mathbb S$, both sides: the blocks are $\pm I+S$, commutant $\kk[S]$. Likewise $\mathbb T$ on the $x$-side and $\mathbb U$ on the $y$-side, with blocks $\pm I\pm S$.
\item $\mathbb W$, $y$: $M_{11}=S$, $M_{12}=fI$, $M_{21}=I$, $M_{22}=-S$. $\mathbb X$, $y$: $M_{11}=M_{21}=M_{22}=S$, $M_{12}=0$. $\mathbb Y$, $y$: $M_{11}=I$, $M_{21}=fI+S$, $M_{22}=-I$. $\mathbb Z$, $x$: $\Sigma_{11}=I$, $\Sigma_{12}=S$, $\Sigma_{21}=fS$, $\Sigma_{22}=-I$. In all four the commutant is $\kk[S]$.
\item $\mathbb X$, $x$: $\Sigma_{12}=\Sigma_{21}=I+E$, $\Sigma_{11}=\Sigma_{22}=0$, commutant $\kk[E]$; a finite-order element of $\kk[E]$ is a scalar.
\end{itemize}
Now intersect with the automorphisms of the plane and apply Lemma~\ref{lem:planerefl}. When the plane is $\kk_{-1}$ and the commutant is $\kk[N]$ with $N$ antidiagonal and invertible, an element $\lambda I+\mu N$ is an automorphism only if $\lambda\mu=0$, so the non-scalar ones are $\mu N$; it is a reflection exactly when the product of its two antidiagonal entries is $-1$. This gives (i) and (ii): for $N=S$ the condition is $c^2=-1$, for $\sm{0&1\\f&0}$ and $N_f$ it is $c^2f=-1$, for $J$ it is $c^2=1$. In $\mathbb P$ with $f=0$ the matrix $N_0$ is nilpotent, $\kk[N_0]\cap\Autgr(A_x)=\kk^\times I$, and there is nothing. In $\mathbb K$ and $\mathbb L$ the $x$-side commutant contains all diagonal matrices, which are automorphisms of $\kk_q[x_1,x_2]$ for every $q$; Lemma~\ref{lem:planerefl}(i) gives (iii). The commutant $M_2$ occurs only in $\mathbb H(f=0)$ on the Jordan side, where it gives nothing, and in $\mathbb N(f=0)$ and $\mathbb L(f=1)$, where it gives (iv).
\end{proof}

\begin{longtable}{c c p{7.2cm} c}
\caption{Two non-commuting blocks, $h=1$. The side $y$ uses the blocks $M_{st}$, the side $x$ the blocks $\Sigma_{ij}$.}\label{tab:noncomm}\\
\toprule
Family & side & blocks & commutator\\
\midrule
\endfirsthead
\toprule
Family & side & blocks & commutator\\
\midrule
\endhead
\bottomrule
\endfoot
$\mathbb A$ & $y$ & $M_{21}=\sm{0&1\\0&-1}$, $M_{22}=\sm{1&0\\-2&1}$ & $\sm{-2&0\\2&2}$ \\
$\mathbb A$ & $x$ & $\Sigma_{12}=\sm{0&0\\1&0}$, $\Sigma_{21}=\sm{0&0\\0&-2}$ & $\sm{0&0\\2&0}$ \\
$\mathbb B$ & $y$ & $M_{12}=\sm{0&1\\-1&0}$, $M_{21}=\sm{0&1\\1&0}$ & $\sm{2&0\\0&-2}$ \\
$\mathbb B$ & $x$ & $\Sigma_{12}=\sm{0&1\\1&0}$, $\Sigma_{21}=\sm{0&-1\\1&0}$ & $\sm{2&0\\0&-2}$ \\
$\mathbb C$ & $y$ & $M_{11}=\sm{-1&1\\-p&p}$, $M_{22}=\sm{1&-p\\p^2&-1}$ & $\sm{0&-3\\-3p&0}$ \\
$\mathbb C$ & $x$ & $\Sigma_{11}=\sm{-1&p^2\\-p&1}$, $\Sigma_{12}=\sm{1&-p\\1&-p}$ & $\sm{0&3p\\3&0}$ \\
$\mathbb D$ & $y$ & $M_{11}=\sm{-p&0\\0&p}$, $M_{21}=\sm{0&1\\1&0}$ & $\sm{0&-2p\\2p&0}$ \\
$\mathbb D$ & $x$ & $\Sigma_{12}=\sm{0&0\\1&0}$, $\Sigma_{22}=\sm{p&0\\0&1}$ \quad($p\ne1$) & $\sm{0&0\\p-1&0}$ \\
$\mathbb E$ & $y$ & $M_{11}=\sm{0&1\\-1&0}$, $M_{12}=\sm{0&1\\1&0}$ & $\sm{2&0\\0&-2}$ \\
$\mathbb E$ & $x$ & $\Sigma_{12}=\sm{1&1\\1&-1}$, $\Sigma_{21}=\sm{-1&1\\1&1}$ & $\sm{0&4\\-4&0}$ \\
$\mathbb F$ & $y$ & $M_{11}=\sm{-1&1\\-p&p}$, $M_{12}=\sm{-p&-1\\p&1}$ & $\sm{0&2(p+1)\\2(p-1)&0}$ \\
$\mathbb F$ & $x$ & $\Sigma_{11}=\sm{-1&-p\\-p&1}$, $\Sigma_{22}=\sm{p&1\\1&-p}$ & $\sm{0&-4\\4&0}$ \\
$\mathbb G$ & $y$ & $M_{21}=\sm{p&1\\f&-1}$, $M_{22}=\sm{p^2&0\\0&1}$ & $\sm{0&1-p^2\\f(p^2-1)&0}$ \\
$\mathbb G$ & $x$ & $\Sigma_{12}=\sm{0&0\\1&0}$, $\Sigma_{22}=\sm{p&0\\-1&1}$ & $\sm{0&0\\p-1&0}$ \\
$\mathbb I$ & $y$ & $M_{11}=\sm{-q&1\\1&q}$, $M_{22}=\sm{1&-q\\-q&-1}$ & $\sm{0&-4\\4&0}$ \\
$\mathbb I$ & $x$ & $\Sigma_{11}=\sm{-q&-q\\1&1}$, $\Sigma_{12}=\sm{1&-q\\1&-q}$ & $\sm{0&2(q-1)\\2(q+1)&0}$ \\
$\mathbb J$ & $y$ & $M_{12}=\sm{1&1\\1&-1}$, $M_{21}=\sm{-1&1\\1&1}$ & $\sm{0&4\\-4&0}$ \\
$\mathbb J$ & $x$ & $\Sigma_{11}=\sm{0&1\\-1&0}$, $\Sigma_{12}=\sm{0&1\\1&0}$ & $\sm{2&0\\0&-2}$ \\
$\mathbb M$ & $y$ & $M_{11}=\sm{0&1\\1&0}$, $M_{12}=\sm{1&0\\0&-1}$ & $\sm{0&-2\\2&0}$ \\
$\mathbb M$ & $x$ & $\Sigma_{11}=\sm{0&1\\f&0}$, $\Sigma_{12}=\sm{1&0\\0&-1}$ & $\sm{0&-2\\2f&0}$ \\
$\mathbb N$ & $x$ & $\Sigma_{11}=\sm{0&-g\\g&0}$, $\Sigma_{12}=\sm{0&f\\f&0}$ & $\sm{-2fg&0\\0&2fg}$ \\
$\mathbb O$ & $y$ & $M_{11}=\sm{1&0\\0&-1}$, $M_{21}=\sm{0&1\\1&0}$ & $\sm{0&2\\-2&0}$ \\
$\mathbb O$ & $x$ & $\Sigma_{11}=\sm{1&0\\0&-1}$, $\Sigma_{12}=\sm{0&f\\1&0}$ & $\sm{0&2f\\-2&0}$ \\
$\mathbb P$ & $y$ & $M_{11}=\sm{0&1\\1&0}$, $M_{21}=\sm{0&1\\-1&0}$ & $\sm{-2&0\\0&2}$ \\
$\mathbb Q$ & $y$ & $M_{11}=\sm{0&1\\-1&0}$, $M_{21}=\sm{1&1\\1&-1}$ & $\sm{2&-2\\-2&-2}$ \\
$\mathbb Q$ & $x$ & $\Sigma_{11}=\sm{0&0\\1&1}$, $\Sigma_{12}=\sm{1&0\\1&0}$ & $\sm{0&0\\2&0}$ \\
$\mathbb R$ & $y$ & $M_{11}=\sm{1&1\\0&0}$, $M_{22}=\sm{0&0\\-1&1}$ & $\sm{-1&1\\1&1}$ \\
$\mathbb R$ & $x$ & $\Sigma_{11}=\sm{1&1\\0&0}$, $\Sigma_{22}=\sm{0&0\\-1&1}$ & $\sm{-1&1\\1&1}$ \\
$\mathbb T$ & $y$ & $M_{11}=\sm{-1&1\\1&1}$, $M_{12}=\sm{1&1\\1&-1}$ & $\sm{0&-4\\4&0}$ \\
$\mathbb U$ & $x$ & $\Sigma_{11}=\sm{-1&1\\1&1}$, $\Sigma_{12}=\sm{1&1\\1&-1}$ & $\sm{0&-4\\4&0}$ \\
$\mathbb V$ & $y$ & $M_{11}=\sm{0&1\\-1&0}$, $M_{12}=\sm{1&0\\1&0}$ & $\sm{1&-1\\-1&-1}$ \\
$\mathbb V$ & $x$ & $\Sigma_{11}=\sm{0&1\\0&1}$, $\Sigma_{22}=\sm{0&0\\0&1}$ & $\sm{0&1\\0&0}$ \\
$\mathbb W$ & $x$ & $\Sigma_{11}=\sm{0&f\\1&0}$, $\Sigma_{12}=\sm{1&0\\0&-1}$ & $\sm{0&-2f\\2&0}$ \\
$\mathbb Y$ & $x$ & $\Sigma_{12}=\sm{0&0\\1&0}$, $\Sigma_{22}=\sm{1&0\\f&-1}$ & $\sm{0&0\\2&0}$ \\
$\mathbb Z$ & $y$ & $M_{11}=\sm{1&0\\0&-1}$, $M_{12}=\sm{0&1\\f&0}$ & $\sm{0&2\\-2f&0}$ \\
\end{longtable}

\begin{remark}\label{rem:G}
The bound $p\ne\pm1$ in $\mathbb G$ matters. The value $p=-1$ lies outside the range of $\mathbb G$ in \cite[Section 4.2]{ZZ09}, but the relations still define a double extension (the equations of System C in \cite[Section 3]{ZZ09} hold for every $p\ne0$), and there the $y$-side blocks all lie in $\kk\bigl[\sm{0&1\\f&0}\bigr]$; so $\mathrm{id}_{V_x}\oplus b$ with $b(y_1)=cy_2$, $b(y_2)=cfy_1$, $c^2f=-1$, is a mystic reflection. Recall that $M_{12}=0$ in $\mathbb G$, so $\mathbb G$ is always an Ore extension of a regular algebra of dimension three \cite[Proposition 3.6(b)]{ZZ09}.
\end{remark}

\section{Invariant rings}\label{sec:inv}

\begin{theorem}\label{thm:mystic}
Suppose $A_y=\kk_{-1}[y_1,y_2]$ and $g=\mathrm{id}_{V_x}\oplus b$, with $b(y_1)=\beta y_2$, $b(y_2)=\gamma y_1$ and $\beta\gamma=-1$, is a graded automorphism of $B$. Put
\[
v=y_1^2+\beta^2y_2^2,\qquad w=y_1y_2 .
\]
Then
\[
B^{\langle g\rangle}=\bigoplus_{a,c\ge0}A_x\,v^aw^c ,
\]
and this is a graded double extension of $A_x$ by $v,w$, of degrees $2,2$, with $wv=vw$. In particular $B^{\langle g\rangle}$ is AS-regular of global dimension four, generated in degrees $1,1,2,2$. The same holds with the roles of $x$ and $y$ exchanged.
\end{theorem}

\begin{proof}
$g^2=\mathrm{id}_{V_x}\oplus(-\mathrm{id}_{V_y})$, so $\langle g\rangle$ has order four. In $A_y$ the squares $y_1^2,y_2^2$ are central and $w$ anticommutes with $y_1,y_2$, so $v$ and $w$ commute. Also $b(v)=\beta^2y_2^2+\beta^2\gamma^2y_1^2=v$ and $b(w)=\beta\gamma\,y_2y_1=w$. The Molien series is
\[
\tfrac14\bigl((1-t)^{-2}+(1+t)^{-2}+2(1-t^2)^{-1}\bigr)=(1-t^2)^{-2},
\]
the Hilbert series of $\kk[v,w]$. The monomials $v^aw^c$ are linearly independent in $A_y$: since $y_1^2,y_2^2$ are central and $(y_1y_2)^c=\pm y_1^cy_2^c$, the term of $v^aw^c$ with the largest power of $y_1$ in the PBW basis is $\pm y_1^{2a+c}y_2^{c}$, and the pairs $(2a+c,c)$ are distinct. So $\kk[v,w]\to A_y^{\langle b\rangle}$ is injective, and comparing Hilbert series, $A_y^{\langle b\rangle}=\kk[v,w]$; up to rescaling $y_2$, this is the case $m=1$ of \cite[Example 6.2]{KKZ-STC}. Since $g$ fixes $A_x$ and $A_x\otimes A_y\to B$ is a $g$-equivariant isomorphism, $B^{\langle g\rangle}=\bigoplus A_xv^aw^c$, free as a left $A_x$-module on the $v^aw^c$; likewise the $g$-equivariant isomorphism $A_y\otimes A_x\to B$ given by multiplication, which exists because $B$ is also free as a right $A_x$-module on the $y$-monomials, gives $B^{\langle g\rangle}=\bigoplus v^aw^cA_x$. For $r\in A_x$, $vr$ is invariant of $y$-degree two, hence lies in $A_xv+A_xw$; the same for $wr$, and on the other side, since $B$ is also free as a right $A_x$-module on the $y$-monomials. In the notation of \cite[Definition 1.3]{ZZ08}, restated as \cite[Definition 1.3]{ZZ09}, and allowing the new variables to have any positive degree: $B^{\langle g\rangle}$ is generated by $A_x$, $v$ and $w$; they satisfy $wv=vw$, so $P=(1,0)$ and $p_{12}\ne0$; it is free as a left $A_x$-module on the $v^aw^c$ and as a right $A_x$-module on the same monomials; and $vA_x+wA_x=A_xv+A_xw$ by the bidegree argument just given. So $B^{\langle g\rangle}$ is a connected graded double extension of $A_x$, and it is AS-regular of global dimension $\operatorname{gldim}A_x+2=4$ by \cite[Theorem 0.2]{ZZ08} (quoted as \cite[Theorem 5.1]{ZZ09}). For the exchanged roles use that $B$ is a double extension of $A_y$ \cite[Proposition 3.6(a)]{ZZ09}.
\end{proof}

\begin{remark}\label{rem:kkz-mystic}
The restriction $g|_{B_1}$ has eigenvalues $1,1,i,-i$, since $\beta\gamma=-1$, so $g$ is a mystic reflection of the quantum polynomial ring $B$ in the sense of \cite[Theorem 3.1(b)]{KKZ-rig}. Regularity of $B^{\langle g\rangle}$ and the Hilbert series $(1-t)^{-2}(1-t^2)^{-2}$ therefore also follow from \cite[Proposition 4.3(b)]{KKZ-rig}. What Theorem~\ref{thm:mystic} adds is the explicit generating set and the structure of $B^{\langle g\rangle}$ as a double extension of $A_x$ (or of $A_y$).
\end{remark}

\begin{proposition}\label{prop:diag}
Suppose $Q=(q,0)$ and $M_{12}=M_{21}=0$, as in $\mathbb K$ and $\mathbb L$. Let $m,n\ge1$ and let $G$ be generated by $\operatorname{diag}(\zeta_m,1)\oplus\mathrm{id}_{V_y}$ and $\operatorname{diag}(1,\zeta_n)\oplus\mathrm{id}_{V_y}$, with $\zeta_m,\zeta_n$ primitive roots of unity. Then $G\subseteq\Autgr(B)$ and
\[
B^G=\bigoplus_{a,b\ge0}A_y\,X_1^aX_2^b,\qquad X_1=x_1^m,\ X_2=x_2^n,
\]
is a graded double extension of $A_y$ by $X_1,X_2$. In particular it is AS-regular of global dimension four. The same holds with $x$ and $y$ exchanged when $P=(p,0)$ and $\Sigma_{12}=\Sigma_{21}=0$, as in $\mathbb N(f=0)$.
\end{proposition}

\begin{proof}
When $M_{12}=M_{21}=0$, every $\Sigma_{ij}$ is diagonal. The two diagonal maps respect the quantum-plane relation because $Q=(q,0)$, and Corollary~\ref{cor:fix} extends them to $B$. By \eqref{eq:blocks} and $M_{12}=M_{21}=0$, $Yx_s=M_{ss}x_sY$, hence $YX_1=M_{11}^mX_1Y$ and $YX_2=M_{22}^nX_2Y$, and also $X_2X_1=q^{mn}X_1X_2$. The blocks $M_{ss}$ are invertible, since $\Sigma$ is. $B$ is free on both sides over $A_y$ on the monomials $x_1^ax_2^b$, which $G$ multiplies by characters, while $G$ fixes $A_y$; so $B^G$ is spanned freely, on both sides, by the $X_1^aX_2^b$ over $A_y$. So $B^G$ is generated by $A_y$, $X_1$ and $X_2$, of degrees $m$ and $n$; it satisfies $X_2X_1=q^{mn}X_1X_2$ (so $P=(q^{mn},0)$) and $X_sA_y=A_yX_s$; and it is free on both sides over $A_y$ on the ordered monomials. These are the conditions of \cite[Definition 1.3]{ZZ08}, so $B^G$ is a connected graded double extension of $A_y$ and \cite[Theorem 0.2]{ZZ08} gives regularity of global dimension four. The same argument with $x$ and $y$ exchanged proves the second assertion. In $\mathbb N(f=0)$, $M_{12}=-gI$ and $M_{21}=gI$ are scalar.
\end{proof}

%

\begin{corollary}\label{cor:ZZb}
Let $B$ be a member of $\mathbb A,\mathbb B,\mathbb C,\mathbb D,\mathbb E,\mathbb F,\mathbb G,\mathbb I,\mathbb J,\mathbb M,\mathbb O,\mathbb Q,\mathbb R,\mathbb V$, or of $\mathbb P$ with $f=0$. Then $B^G$ is not AS-regular for any nontrivial finite subgroup $G\subseteq\Autbi(B)$. For each member of the other twelve families, except $\mathbb P$ with $f=0$, there is a cyclic subgroup $G\subseteq\Autbi(B)$ of order four with $B^G$ AS-regular.
\end{corollary}

\begin{proof}
If $B^G$ were AS-regular, $G$ would contain a quasi-reflection \cite[Theorem 2.4]{KKZ-rig}, and it would lie in $\Autbi(B)$; Theorem~\ref{thm:refl} rules this out. For the other families take the mystic reflection of Theorem~\ref{thm:refl}(i), (ii), or (iv) (use (iv) for $\mathbb N(f=0)$) and apply Theorem~\ref{thm:mystic}; regularity alone already follows from \cite[Proposition 4.3(b)]{KKZ-rig}, see Remark~\ref{rem:kkz-mystic}.
\end{proof}

\begin{corollary}\label{cor:mixed}
Let $B$ be a member of the $26$ families and let
$G\subseteq\Autgr(B)$ be a finite abelian subgroup
generated by quasi-reflections. Then $B^G$ is AS-regular.
In particular, this applies to the group
$G\cong C_4\times C_4$ generated by the two mystic
reflections acting on different planes in $\mathbb S$; Corollary~\ref{cor:S-fixed} decides
when this group lies in the ozone group.
\end{corollary}

\begin{proof}
The algebra $B$ is a quantum polynomial ring.
The assertion follows from
\cite[Theorem~5.3]{KKZ-STC}.
\end{proof}

\section{Nakayama automorphisms}\label{sec:nak}

For $P=(p_{12},p_{11})$ let
\[
\PP=\begin{pmatrix}p_{12}&0\\-(1+p_{12}^{-1})p_{11}&p_{12}^{-1}\end{pmatrix}
\]
be the matrix of \cite[(1.6)]{ZVZ}, and $\QQ$ the same matrix for $Q$. The Nakayama automorphism of $\kk_P[y_1,y_2]$ is $Y\mapsto\PP^{-1}Y$: for $P=(p,0)$ this is $\operatorname{diag}(p^{-1},p)$ \cite[Theorem 3.3]{LWW}, and for the Jordan plane it is $y_1\mapsto y_1$, $y_2\mapsto 2y_1+y_2$ \cite[Example 4.3]{ZVZ}. Let $R_x=\sm{-q_{11}&-q_{12}\\1&0}$ be the coefficient matrix of the relation $x_2x_1-q_{12}x_1x_2-q_{11}x_1^2$, the entry $(s,t)$ being the coefficient of $x_s\otimes x_t$.

\begin{proposition}\label{prop:nakblock}
Let
\begin{align}
D&=\Sigma_{11}\Sigma_{22}-p_{12}\,\Sigma_{21}\Sigma_{12}-p_{11}\,\Sigma_{11}\Sigma_{12},\label{eq:D}\\
\sum_k\Sigma_{ik}^TR_x\Sigma_{kj}&=H_{ij}\,R_x\qquad(i,j=1,2),\label{eq:H}
\end{align}
and $H=(H_{ij})$. Then $\nu(X)=\QQ^{-1}D^{-1}X$ and $\nu(Y)=H\PP^{-1}Y$.
\end{proposition}

\begin{proof}
By \cite[Proposition 3.11]{ZVZ}, $\nu|_{A_x}=(\detr\sigma)^{-1}\circ\nu_{A_x}$ and $\nu(Y)=(\hdet\sigma)\PP^{-1}Y$. With our convention, $\sigma_{ij}$ has matrix $\Sigma_{ij}$ and $\sigma_{ij}\circ\sigma_{kl}$ has matrix $\Sigma_{kl}\Sigma_{ij}$, so the right determinant
\[
\detr\sigma=-p_{11}\sigma_{12}\sigma_{11}+\sigma_{22}\sigma_{11}-p_{12}\sigma_{12}\sigma_{21}
\]
of \cite[(1.8)]{ZVZ} has matrix $D$, and $\nu|_{V_x}$ has matrix $\QQ^{-1}D^{-1}$. For $\hdet\sigma$: $A_x^!{}_2=(V_x^*\otimes V_x^*)/R_x^\perp$ is the dual of the line $R_x$, so a generator $x_0$ is a functional on $R_x$, and by the computation after \cite[Proposition 2.3]{ZVZ} the entry $(i,j)$ of $\sigma^*(x_0)$ is $x_0\circ\sum_k(\sigma_{ik}\otimes\sigma_{kj})$ restricted to $R_x$. The map $\sum_k\sigma_{ik}\otimes\sigma_{kj}$ preserves $R_x$, because $\sigma$ is an algebra map into $M_2(A_x)$, and in coordinates it sends the coefficient matrix $R_x$ to $\sum_k\Sigma_{ik}^TR_x\Sigma_{kj}$. So $\hdet\sigma=H$.
\end{proof}

\begin{remark}\label{rem:CSW}
When the skew derivation is zero, \cite[Theorem 3.6]{CSW} gives
\[
\mu_B(Y)=-(\mathcal J^T)^{-1}\mathcal J\,(\hdet\sigma)\,Y,\qquad \mathcal J=\sm{-p_{11}&-p_{12}\\1&0},
\]
and a direct computation gives $-(\mathcal J^T)^{-1}\mathcal J=\PP^{-1}$. In all $26$ families considered here, $H$ and $\PP^{-1}$
commute: either $\PP$ or $H$ is scalar, or both are
diagonal, or both lie in $\kk[E]$, where
$E=\sm{0&0\\1&0}$.
Consequently,
\[
\mu_B(Y)=\PP^{-1}H\,Y=H\PP^{-1}Y,
\]
in agreement with Proposition~\ref{prop:nakblock}.
\end{remark}

\begin{theorem}\label{thm:nak}
For the $26$ families, $D$, $H$ and $\nu$ are as in Table~\ref{tab:nak}, with $\nu$ written in the convention $\nu(X)=N_xX$, $\nu(Y)=N_yY$; a scalar means that multiple of $I$. The formulas hold for both admissible values of $p$ in $\mathbb B,\mathbb C,\mathbb E,\mathbb F$ and of $q$ in $\mathbb I,\mathbb J$.
\end{theorem}

\begin{proof}
Apply \eqref{eq:D}, \eqref{eq:H} and Proposition~\ref{prop:nakblock} to the
blocks of \cite[Section~4]{ZZ09}.
The computations in the original generators are polynomial identities and apply
at all admissible specializations. For $\mathbb L$ there is a second check. The
algebra is a skew polynomial extension of $\kk_{-1}[y_1,y_2]$ in either order of
$x_1,x_2$, conjugation by $x_1$ and $x_2$ acts on $V_y$ by $(hf)^{-1}S$ and $h^{-1}S$,
and \cite[Theorem~3.3]{LWW}, applied once with $x_1$ adjoined last and once with
$x_2$ adjoined last, gives $\nu(y_j)=-fh^2y_j$, $\nu(x_1)=q^{-1}(hf)^{-2}x_1$ and
$\nu(x_2)=qh^{-2}x_2$, the row of $\mathbb L$ in Table~\ref{tab:nak}.

For an example outside the monomial families, consider $\mathbb V$. Its base
plane is commutative, its $y$-plane has parameter $-1$, and
$R_x=J=\sm{0&-1\\1&0}$. Write $\Sigma_{ij}=h A_{ij}$. Then
\[
 A_{11}=\sm{0&1\\0&1},\qquad A_{12}=\sm{1&0\\0&0},\qquad
 A_{21}=\sm{-1&1\\0&0},\qquad A_{22}=\sm{0&0\\0&1}.
\]
Put $V_0=\sm{-1&1\\0&1}$. Formula~\eqref{eq:D} gives
$D=h^2(A_{11}A_{22}+A_{21}A_{12})=h^2V_0$. For \eqref{eq:H}, the
$(1,2)$ sum is $A_{11}^T J A_{12}+A_{12}^T J A_{22}=J$, the $(2,1)$ sum is
$-J$, and the two diagonal sums vanish. Thus $H=-h^2J$.
Since $V_0^2=I$, $\QQ=I$ and $\PP=-I$, we get $N_x=h^{-2}V_0$ and
$N_y=h^2J$, as recorded in Table~\ref{tab:nak}.
\end{proof}

\begin{longtable}{c c c c c}
\caption{Nakayama automorphisms. Matrices act by $X\mapsto N_xX$, $Y\mapsto N_yY$; $S=\sm{0&1\\1&0}$, $J=\sm{0&-1\\1&0}$, $E=\sm{0&0\\1&0}$.}\label{tab:nak}\\
\toprule
Family & $D=\detr\sigma$ & $H=\hdet\sigma$ & $N_x$ & $N_y$\\
\midrule
\endfirsthead
\toprule
Family & $D$ & $H$ & $N_x$ & $N_y$\\
\midrule
\endhead
\bottomrule
\endfoot
$\mathbb A$ & $h^2$ & $h^2(I-2E)$ & $h^{-2}$ & $h^2$\\
$\mathbb B$ & $h^2p\operatorname{diag}(1,-1)$ & $h^2p\operatorname{diag}(-1,1)$ & $-h^{-2}$ & $-h^2$\\
$\mathbb C$ & $-3h^2\operatorname{diag}(p,1)$ & $-3h^2\operatorname{diag}(1,p)$ & $-\frac{p}{3h^2}$ & $-3h^2p^2$\\
$\mathbb D$ & $-h^2p^2$ & $h^2p\operatorname{diag}(p^2,1)$ & $(hp)^{-2}$ & $(hp)^2$\\
$\mathbb E$ & $-2h^2p\,J$ & $2h^2$ & $\frac{p}{2h^2}J$ & $2h^2p\operatorname{diag}(-1,1)$\\
$\mathbb F$ & $-2h^2p$ & $2h^2\operatorname{diag}(-1,1)$ & $-\frac{p}{2h^2}$ & $2h^2p$\\
$\mathbb G$ & $h^2p^2$ & $h^2p\operatorname{diag}(p^2,1)$ & $(hp)^{-2}$ & $(hp)^2$\\
$\mathbb H$ & $h^2(I+2fE)$ & $h^2$ & $h^{-2}(I-2(f-1)E)$ & $-h^2$\\
$\mathbb I$ & $2h^2\operatorname{diag}(1,-1)$ & $-2h^2q$ & $-\frac{q}{2h^2}$ & $2h^2q$\\
$\mathbb J$ & $2h^2$ & $2h^2q\,J$ & $\frac{q}{2h^2}\operatorname{diag}(-1,1)$ & $-2h^2q\,J$\\
$\mathbb K$ & $h^2\operatorname{diag}(1,f)$ & $h^2\sm{0&1\\f&0}$ & $h^{-2}\operatorname{diag}(q^{-1},qf^{-1})$ & $-h^2\sm{0&1\\f&0}$\\
$\mathbb L$ & $h^2\operatorname{diag}(f^2,1)$ & $fh^2$ & $h^{-2}\operatorname{diag}(f^{-2}q^{-1},q)$ & $-fh^2$\\
$\mathbb M$ & $-(f-1)h^2$ & $(f-1)h^2$ & $\frac{1}{(f-1)h^2}$ & $-(f-1)h^2$\\
$\mathbb N$ & $f^2-g^2$ & $f^2-g^2$ & $\frac1{g^2-f^2}$ & $g^2-f^2$\\
$\mathbb O$ & $(f-1)h^2$ & $(f-1)h^2$ & $-\frac{1}{(f-1)h^2}$ & $-(f-1)h^2$\\
$\mathbb P$ & $-(f-1)h^2$ & $-(f-1)h^2$ & $\frac{1}{(f-1)h^2}$ & $(f-1)h^2$\\
$\mathbb Q$ & $h^2\operatorname{diag}(-1,1)$ & $-h^2J$ & $h^{-2}\operatorname{diag}(1,-1)$ & $h^2J$\\
$\mathbb R$ & $-h^2J$ & $-h^2J$ & $-h^{-2}J$ & $h^2J$\\
$\mathbb S$ & $4h^2$ & $4h^2$ & $-\frac1{4h^2}$ & $-4h^2$\\
$\mathbb T$ & $4h^2S$ & $4h^2$ & $-\frac1{4h^2}S$ & $-4h^2$\\
$\mathbb U$ & $4h^2$ & $4h^2S$ & $-\frac1{4h^2}$ & $-4h^2S$\\
$\mathbb V$ & $h^2\sm{-1&1\\0&1}$ & $-h^2J$ & $h^{-2}\sm{-1&1\\0&1}$ & $h^2J$\\
$\mathbb W$ & $(f+1)h^2$ & $-(f+1)h^2$ & $\frac1{(f+1)h^2}$ & $(f+1)h^2$\\
$\mathbb X$ & $h^2(I+2E)$ & $h^2$ & $h^{-2}(I-2E)$ & $-h^2$\\
$\mathbb Y$ & $h^2$ & $-h^2$ & $h^{-2}$ & $h^2$\\
$\mathbb Z$ & $-(f+1)h^2$ & $(f+1)h^2$ & $\frac1{(f+1)h^2}$ & $(f+1)h^2$\\
\end{longtable}

\begin{corollary}\label{cor:cy}
A member of the list is Calabi--Yau exactly when its parameters satisfy the condition in Table~\ref{tab:cy}.
\end{corollary}

\begin{proof}
$B$ is connected graded, so it is Calabi--Yau if and only if $\nu=\mathrm{id}$ \cite[Theorem 3.12]{ZVZ}, and we test this on
Table~\ref{tab:nak}. Where $N_x$ or $N_y$ is antidiagonal, or $\operatorname{diag}(\lambda,-\lambda)$, or non-semisimple ($\mathbb H$ with $f\ne1$, and $\mathbb X$), $\nu\ne\mathrm{id}$. In $\mathbb V$, $N_x$ has the distinct eigenvalues $h^{-2},-h^{-2}$. In $\mathbb H$ with $f=1$ we would need $h^{-2}=1$ and $-h^2=1$. In $\mathbb M$, $N_x=1$ gives $N_y=-1$. In $\mathbb L$, $N_y=1$ and $N_x=1$ give $h^2=q$ and $f=-h^{-2}=-q^{-1}$, and then $f^2qh^2=1$ holds. In $\mathbb C$, $N_x=1$ is $3h^2=-p$, and then $N_y=-3h^2p^2=p^3=1$; in $\mathbb F$ one obtains $N_y=-p^2=1$ and in $\mathbb I$ one obtains $N_y=-q^2=1$. The other rows are immediate.
\end{proof}

\begin{longtable}{c c}
\caption{Calabi--Yau members.}\label{tab:cy}\\
\toprule
Family & Calabi--Yau iff\\
\midrule
\endfirsthead
\bottomrule
\endfoot
$\mathbb A,\mathbb Y$ & $h^2=1$\\
$\mathbb B$ & $h^2=-1$\\
$\mathbb C$ & $3h^2=-p$\\
$\mathbb D,\mathbb G$ & $(hp)^2=1$\\
$\mathbb F$ & $2h^2=-p$\\
$\mathbb I$ & $2h^2=-q$\\
$\mathbb L$ & $h^2=q$ and $f=-q^{-1}$\\
$\mathbb N$ & $g^2-f^2=1$\\
$\mathbb O$ & $(1-f)h^2=1$\\
$\mathbb P$ & $(f-1)h^2=1$\\
$\mathbb S$ & $4h^2=-1$\\
$\mathbb W,\mathbb Z$ & $(f+1)h^2=1$\\
$\mathbb E,\mathbb H,\mathbb J,\mathbb K,\mathbb M,\mathbb Q,\mathbb R,\mathbb T,\mathbb U,\mathbb V,\mathbb X$ & never\\
\end{longtable}

\begin{remark}\label{rem:N}
For $\mathbb H$ and $\mathbb N$ the table agrees with \cite[Remark 3.13]{ZVZ}, except that for $\mathbb N$ the restriction of $\nu$ to $V_x$ is $(g^2-f^2)^{-1}$, not $g^2-f^2$: there $\nu_{A_x}=-\mathrm{id}$ and $\detr\sigma=f^2-g^2$. The Calabi--Yau condition $g^2-f^2=1$ of \cite{ZVZ} is not affected. Put $s=g^2-f^2$. Proposition~\ref{prop:nakblock} gives \[
\nu|_{V_x}=s^{-1}\mathrm{id}_{V_x},
\qquad
\nu|_{V_y}=s\,\mathrm{id}_{V_y}.
\] These formulas satisfy the identity
$\hdet\nu=1$ from \cite[Theorem~0.4]{RRZ}:
indeed, \[
d(N_x)=s^{-2},\qquad d(N_y)=s^2.
\] More generally, every row of Table~\ref{tab:nak}
satisfies $d(N_x)d(N_y)=1$, providing a consistency
check of the computations. For $\mathbb D$, $\mathbb G$ and $\mathbb K$ the rows agree with \cite{GV-D,GV-G,GV-K}. The families $\mathbb K$ and $\mathbb L$ show that one cannot read the Calabi--Yau property off the twist alone: for $\mathbb K$ the matrix $N_y$ is antidiagonal for every choice of parameters.
\end{remark}

\begin{remark}\label{rem:Ing}
The Nakayama automorphism in \cite{Ing} is the twist $\eta$ of the superpotential in the
convention of \cite{MS16}. With the $\nu$ of Table~\ref{tab:nak} one has $\eta|_{B_1}=-\nu^{-1}|_{B_1}$,
that is, $\eta=\nu^{-1}\circ\epsilon$ with $\epsilon(a)=(-1)^{\deg a}a$ on homogeneous elements;
for instance, for $\kk_p[y_1,y_2]$ that convention gives $\operatorname{diag}(p,p^{-1})$ in
place of $\operatorname{diag}(p^{-1},p)$. The two have the same eigenspaces, and the
Calabi--Yau condition is $\nu=\mathrm{id}$, equivalently $\eta|_{B_1}=-\mathrm{id}$.
\end{remark}

\section{Nakayama automorphisms and the two planes}\label{sec:swap}

\begin{lemma}[{\cite[Theorem 3.11]{RRZ}}]\label{lem:nakcomm}
Let $E$ be a Noetherian connected graded AS-regular algebra with Nakayama automorphism $\nu$. Then $g\nu=\nu g$ for every graded automorphism $g$ of $E$.
\end{lemma}

\begin{proof}
We recall the argument. Twisting the bimodule isomorphism $\operatorname{Ext}^d_{E^e}(E,E^e)\cong{}^1E^{\nu}(l)$ by $g$ gives ${}^1E^{g\nu g^{-1}}\cong{}^1E^{\nu}$ as graded bimodules, so $g\nu g^{-1}\nu^{-1}$ is conjugation by a homogeneous unit. A homogeneous unit of $E$ has degree zero and therefore belongs to $\kk^\times$.
\end{proof}

\begin{proposition}\label{prop:planeiso}
If $g\in\Autgr(B)$ satisfies $g(V_x)=V_y$ and $g(V_y)=V_x$, then $g$ restricts to an isomorphism of graded algebras $A_x\to A_y$. Consequently no such $g$ exists in the families $\mathbb A$, $\mathbb E$, $\mathbb F$, $\mathbb G$, $\mathbb H$, $\mathbb I$, $\mathbb J$, $\mathbb V$, $\mathbb W$, $\mathbb X$, $\mathbb Y$, $\mathbb Z$; in $\mathbb D$ it requires $p=-1$, and in $\mathbb K$ and $\mathbb L$ it requires $q=-1$.
\end{proposition}

\begin{proof}
$A_x$ and $A_y$ are the subalgebras generated by $V_x$ and $V_y$, so $g(A_x)=A_y$. The planes $\kk_q[x_1,x_2]$ and $\kk_{q'}[x_1,x_2]$ are isomorphic as graded algebras only when $q'=q^{\pm1}$, and neither is isomorphic to the Jordan plane. Compare the pairs $(P,Q)$ of Section~\ref{sec:setup}.
\end{proof}

\begin{proposition}\label{prop:swap}
If $g\in\Autbi(B)$ exchanges $V_x$ and $V_y$, then $g|_{V_x}\colon V_x\to V_y$ conjugates $\nu|_{V_x}$ into $\nu|_{V_y}$. In particular $N_x$ and $N_y$ are similar, and this forces:
\begin{center}
\begin{tabular}{c c}
\toprule
Family & necessary condition\\
\midrule
$\mathbb A,\mathbb B,\mathbb Y$ & $h^4=1$\\
$\mathbb C$ & $9h^4=p^2$\\
$\mathbb D,\mathbb G$ & $(hp)^4=1$\\
$\mathbb F,\mathbb I$ & $4h^4=-1$\\
$\mathbb E,\mathbb J$ & $16h^8=-1$\\
$\mathbb H$ & $f=1$ and $h^4=-1$\\
$\mathbb K$ & $q^2=-f$ and $f^2h^8=-1$\\
$\mathbb L$ & $q=-fh^4$ and $f^4h^8=1$\\
$\mathbb M$ & $(f-1)^2h^4=-1$\\
$\mathbb N$ & $(g^2-f^2)^2=1$\\
$\mathbb O,\mathbb P$ & $(f-1)^2h^4=1$\\
$\mathbb Q,\mathbb V$ & $h^8=-1$\\
$\mathbb R$ & $h^8=1$\\
$\mathbb S$ & $16h^4=1$\\
$\mathbb W,\mathbb Z$ & $(f+1)^2h^4=1$\\
$\mathbb T,\mathbb U,\mathbb X$ & impossible\\
\bottomrule
\end{tabular}
\end{center}
\end{proposition}

\begin{proof}
The first statement is Lemma~\ref{lem:nakcomm} applied to $g$ on $V_x$. Two $2\times2$ matrices are similar when they are both scalar and equal, or both non-scalar with the same trace and determinant, since a non-scalar $2\times2$ matrix is cyclic. In $\mathbb T$ and $\mathbb U$ exactly one of $N_x,N_y$ is scalar; in $\mathbb X$, and in $\mathbb H$ with $f\ne1$, $N_x$ is not semisimple while $N_y$ is, so they are not similar. In the other rows compare traces and determinants in Table~\ref{tab:nak}; for example in $\mathbb E$ both traces vanish and $\det N_x=p^2/(4h^4)$, $\det N_y=-4h^4p^2$, so $16h^8=-1$.
\end{proof}

Together with Proposition~\ref{prop:planeiso} this leaves very little room: in $\mathbb D$ one needs $p=-1$ and $h^4=1$; in $\mathbb K$, $q=f=-1$ and $h^8=-1$; in $\mathbb L$, $q=-1$ and $(f,h^4)=(1,1)$ or $(-1,-1)$. These conditions are only necessary. In the families depending on $h$ they leave finitely many values of $h^4$ for fixed values of the other parameters; in $\mathbb N$, which has no twist parameter, they cut out the curves $g^2-f^2=\pm1$.

The same lemma does more. For $\lambda\in\kk$ write $V^{(\lambda)}=\ker(\nu-\lambda)^4\subseteq V$ for the generalized eigenspace of $\nu$ on $V=B_1$.

\begin{theorem}\label{thm:sep}
Suppose $N_x$ and $N_y$ have no common eigenvalue, that is, the parameters of $B$ lie outside the set $\Delta$ of Table~\ref{tab:delta}. Then every graded automorphism $g$ of $B$ satisfies $g(V_x)=V_x$ and $g(V_y)=V_y$. Consequently $\Autgr(B)$ consists of the maps $a\oplus b$ of Lemma~\ref{lem:block}, and Theorem~\ref{thm:refl} and Corollary~\ref{cor:ZZb} hold with $\Autbi(B)$ replaced by $\Autgr(B)$.
\end{theorem}

\begin{proof}
By Lemma~\ref{lem:nakcomm}, $g(\nu-\lambda)^4=(\nu-\lambda)^4g$ on $V$, so $g\bigl(V^{(\lambda)}\bigr)=V^{(\lambda)}$ for every $\lambda$. Since $\nu$ preserves $V_x$ and $V_y$, $V^{(\lambda)}=V_x^{(\lambda)}\oplus V_y^{(\lambda)}$, with the obvious notation. If the spectra of $N_x$ and $N_y$ are disjoint, then $V_x=\bigoplus_{\lambda\in\operatorname{spec}N_x}V^{(\lambda)}$ and $V_y=\bigoplus_{\lambda\in\operatorname{spec}N_y}V^{(\lambda)}$, and both are $g$-stable.
\end{proof}

\begin{longtable}{c c}
\caption{The set $\Delta$ where $N_x$ and $N_y$ share an eigenvalue.}\label{tab:delta}\\
\toprule
Family & $\Delta$\\
\midrule
\endfirsthead
\bottomrule
\endfoot
$\mathbb A,\mathbb B,\mathbb Y$ & $h^4=1$\\
$\mathbb C$ & $9h^4=p^2$\\
$\mathbb D,\mathbb G$ & $(hp)^4=1$\\
$\mathbb E,\mathbb J$ & $16h^8=-1$\\
$\mathbb F,\mathbb I$ & $4h^4=-1$\\
$\mathbb H,\mathbb X$ & $h^4=-1$\\
$\mathbb K$ & $fh^8q^2=1$ or $q^2=f^3h^8$\\
$\mathbb L$ & $q=-fh^4$ or $f^3h^4q=-1$\\
$\mathbb M$ & $(f-1)^2h^4=-1$\\
$\mathbb N$ & $(g^2-f^2)^2=1$\\
$\mathbb O,\mathbb P$ & $(f-1)^2h^4=1$\\
$\mathbb Q,\mathbb V$ & $h^8=-1$\\
$\mathbb R$ & $h^8=1$\\
$\mathbb S$ & $16h^4=1$\\
$\mathbb T,\mathbb U$ & $256h^8=1$\\
$\mathbb W,\mathbb Z$ & $(f+1)^2h^4=1$\\
\end{longtable}

\begin{proof}[Computation of $\Delta$]
Read the eigenvalues off Table~\ref{tab:nak}. Where $N_x=\lambda_x$ and $N_y=\lambda_y$ are scalars the condition is $\lambda_x=\lambda_y$; for instance in $\mathbb C$, $-p/(3h^2)=-3h^2p^2$ means $9h^4p=1$, that is $9h^4=p^2$. The matrix $J$ has eigenvalues $\pm i$ and $S$ has $\pm1$. So in $\mathbb E$ the eigenvalues are $\pm ip/(2h^2)$ and $\pm2h^2p$, which meet when $16h^8=-1$; in $\mathbb Q$ and $\mathbb V$ they are $\pm h^{-2}$ and $\pm ih^2$; in $\mathbb R$, $\pm ih^{-2}$ and $\pm ih^2$; in $\mathbb T$, $\pm1/(4h^2)$ and $-4h^2$; in $\mathbb H$ and $\mathbb X$, $h^{-2}$ and $-h^2$. In $\mathbb K$, $N_y^2=fh^4$, so the eigenvalues $\pm h^2\sqrt f$ of $N_y$ meet $h^{-2}q^{-1}$ or $h^{-2}qf^{-1}$ exactly when the square of one of these equals $fh^4$. In $\mathbb L$, $-fh^2$ has to equal $h^{-2}f^{-2}q^{-1}$ or $h^{-2}q$.
\end{proof}

\begin{remark}\label{rem:delta}
$\Delta$ contains every Calabi--Yau member, where $\nu=\mathrm{id}$ gives no information, and the necessary conditions of Proposition~\ref{prop:swap}. For the families with $h$ as the only free parameter it is a finite set of values of $h$; in the others it is a hypersurface of the parameter space. Off $\Delta$, Lemma~\ref{lem:block} describes all of $\Autgr(B)$. Theorem~\ref{thm:groups} gives the generators both on and off $\Delta$.
\end{remark}

\section{Degree-zero derivations and the two generating planes}\label{sec:all}

Theorem~\ref{thm:sep} leaves the members in $\Delta$. Here we remove that restriction with a different argument, which uses derivations instead of the Nakayama automorphism. Let
\[
\mathfrak d=\{D\in\mathfrak{gl}(V):(D\otimes1+1\otimes D)(R)\subseteq R\},
\]
the Lie algebra of graded derivations of degree zero, and $e_x=\mathrm{id}_{V_x}\oplus0$, $e_y=0\oplus\mathrm{id}_{V_y}$. Both lie in $\mathfrak d$ because $R$ is bigraded.

\begin{lemma}\label{lem:dweights}
\begin{enumerate}
\item For $g\in\Autgr(B)$, $g\,\mathfrak d\,g^{-1}=\mathfrak d$.
\item $\mathfrak d=\mathfrak d_0\oplus\mathfrak d_+\oplus\mathfrak d_-$, where $\mathfrak d_0$ consists of the block-diagonal elements, $\mathfrak d_+$ of those with $D(V_x)=0$, $D(V_y)\subseteq V_x$, and $\mathfrak d_-$ of those with $D(V_y)=0$, $D(V_x)\subseteq V_y$.
\end{enumerate}
\end{lemma}

\begin{proof}
(i) $gDg^{-1}\otimes1+1\otimes gDg^{-1}=(g\otimes g)(D\otimes1+1\otimes D)(g\otimes g)^{-1}$, and $g\otimes g$ preserves $R$. (ii) $\mathfrak d$ is a Lie subalgebra of $\mathfrak{gl}(V)$ containing $e_x$, so it is stable under $\operatorname{ad}e_x$, which is diagonalizable on $\mathfrak{gl}(V)$ with eigenvalues $0,1,-1$ and eigenspaces the three pieces described.
\end{proof}

\begin{lemma}\label{lem:idem}
Suppose $e=P_x\oplus P_y\in\mathfrak d_0$ with $P_x$, $P_y$ idempotents of rank one, and suppose $A_y$ is a quantum plane $\kk_p[y_1,y_2]$, $p\ne1$. Then $\Sigma_{12}$ and $\Sigma_{21}$ are nilpotent, and if both are nonzero their images (the spans of their rows) are different. If moreover $A_x$ is a quantum plane $\kk_q[x_1,x_2]$, $q\ne1$, then $\Sigma_{11}$ and $\Sigma_{22}$ are diagonal. The same holds with $x$ and $y$, and $\Sigma_{ij}$ and $M_{st}$, exchanged. There is no such $e$ when one of the planes is the Jordan plane.
\end{lemma}

\begin{proof}
A degree-zero derivation of $\kk_p[y_1,y_2]$ with $p\ne1$ preserves the line $\kk(y_2y_1-py_1y_2)$ only if it is diagonal, so $P_y$ is $\operatorname{diag}(1,0)$ or $\operatorname{diag}(0,1)$; on the Jordan plane the degree-zero derivations are $\sm{a&0\\b&a}$, and none has rank one and is idempotent. Choose a basis $z_1,z_2$ of $V_x$ with $P_xz_1=z_1$, $P_xz_2=0$, and give $z_1,z_2$ weights $1,0$ and $y_1,y_2$ the weights $\beta_1,\beta_2$ of $P_y$, so $\{\beta_1,\beta_2\}=\{0,1\}$. Since $e\in\mathfrak d$, $R$ is spanned by weight vectors, and in particular the mixed relations, written in the basis $z_1,z_2$ with blocks $\Sigma'_{ij}$, are homogeneous: an entry $(\Sigma'_{ij})_{st}\ne0$ forces $w(z_s)+\beta_i=w(z_t)+\beta_j$. For $i=j$ this gives $s=t$, so $\Sigma'_{ii}$ is diagonal; for $i\ne j$ it gives $w(z_t)-w(z_s)=\beta_i-\beta_j=\pm1$, so $\Sigma'_{12}$ has at most one nonzero entry, off the diagonal, and $\Sigma'_{21}$ at most the opposite one. Hence both are nilpotent, with images $\kk z_1$ and $\kk z_2$ in some order. When $A_x$ is a quantum plane with $q\ne1$ the same argument as for $P_y$ gives $\{z_1,z_2\}=\{x_1,x_2\}$ up to scalars and order; a permutation of the basis vectors only permutes the diagonal entries of $\Sigma'_{ii}$, so $\Sigma_{ii}$ is diagonal.
\end{proof}

\begin{proposition}\label{prop:noidem}
No member of the list has an element $P_x\oplus P_y$ as in Lemma~\ref{lem:idem} in $\mathfrak d_0$.
\end{proposition}

\begin{proof}
For $\mathbb A$ and $\mathbb H$ one plane is the Jordan plane. For $\mathbb Z$ the plane $A_y$ is commutative and $A_x=\kk_{-1}[x_1,x_2]$, so we use the exchanged form: $M_{12}=h\sm{0&1\\f&0}$ has determinant $-fh^2\ne0$, so it is not nilpotent. Among the remaining members, $A_y$ is a quantum plane with $p\ne1$ except in $\mathbb D(p=1)$, treated below. In the remaining families except $\mathbb D$, $\mathbb G$, $\mathbb N$, $\mathbb O$, $\mathbb Y$, the block $\Sigma_{12}$ is not nilpotent; reading the blocks off Table~\ref{tab:S0}, its trace is $h(1-p)$, $2h$, $h(1-q)$, $h$, $2h$, $h$, $h$, $2h$, $2h$, $h$, $2h$ in $\mathbb C,\mathbb F,\mathbb I,\mathbb K,\mathbb P,\mathbb Q,\mathbb R,\mathbb S,\mathbb T,\mathbb V,\mathbb X$, and its determinant is $-h^2$, $-2h^2$, $-h^2$, $fh^2$, $-h^2$, $-2h^2$, $-h^2$ in $\mathbb B,\mathbb E,\mathbb J,\mathbb L,\mathbb M,\mathbb U,\mathbb W$; all are nonzero in the admissible range. In $\mathbb D$ with $p=1$ the plane $A_y$ is commutative and $A_x=\kk_{-1}[x_1,x_2]$, and in the exchanged form $M_{21}=h\sm{0&1\\1&0}$ is not nilpotent. In $\mathbb N$, $\det\Sigma_{12}=-f^2$; if $f=0$ then $\Sigma_{11}=\sm{0&-g\\g&0}$ with $g\ne0$ is not diagonal, and $A_x=\kk_{-1}[x_1,x_2]$. In $\mathbb O$, $\det\Sigma_{12}=-fh^2$; if $f=0$, and in $\mathbb D$ with $p\ne1$, $\mathbb G$ and $\mathbb Y$, both $\Sigma_{12}$ and $\Sigma_{21}$ are nonzero multiples of $\sm{0&0\\1&0}$, so they have the same image $\kk x_1$.
\end{proof}

\begin{proposition}\label{prop:dpm}
$\mathfrak d_+=0$ for every member of the list, and $\mathfrak d_-=0$ for every member except
\[
B_\ast(h)=\mathbb D(p=-1,h)=\mathbb O(f=0,h),\qquad h=\pm1,
\]
where $\mathfrak d_-$ is the line spanned by the derivation $\partial$ with $\partial(x_2)=y_2$ for $h=1$, and $\partial(x_2)=y_1$ for $h=-1$, and $\partial(x_1)=\partial(y_i)=0$.
\end{proposition}

\begin{proof}
An element of $\mathfrak d_+$ is $D(y_i)=\sum_ue_{iu}x_u$, $D(V_x)=0$; one of $\mathfrak d_-$ is $D(x_s)=\sum_jf_{sj}y_j$, $D(V_y)=0$. Applying $D$ to the six relations and writing the result in the PBW basis $x_sx_t$ $(s\le t)$, $x_ty_j$, $y_iy_j$ $(i\le j)$ of $B_2$ gives sixteen linear equations in four unknowns. We write $[\rho:w]$ for the coefficient of the word $w$ in $D(\rho)$, where $\rho$ is $r_x$, $r_y$, or the mixed relation with leading word $y_ix_s$ (written $y_ix_s$). Write $E_i=(e_{i1},e_{i2})$ and $F_s=(f_{s1},f_{s2})$. For $\mathfrak d_+$ we have $D(r_x)=0$; the equations $[y_ix_s:w]$ are the coefficients of
\begin{equation}\label{eq:mixdplus}
\textstyle\sum_ue_{iu}x_ux_s-\sum_{j,t,u}a_{ijst}e_{ju}x_tx_u\in(A_x)_2,
\end{equation}
reduced with $r_x$, and $[r_y:x_ty_j]$ is the $t$-th coordinate of the row vector
\begin{equation}\label{eq:rydplus}
\delta_{j1}E_2-p_{12}\delta_{j2}E_1+E_1\Sigma_{2j}-p_{12}E_2\Sigma_{1j}-p_{11}\bigl(\delta_{j1}E_1+E_1\Sigma_{1j}\bigr)\qquad(j=1,2).
\end{equation}
Indeed $D(r_y)=D(y_2)y_1+y_2D(y_1)-p_{12}\bigl(D(y_1)y_2+y_1D(y_2)\bigr)-p_{11}\bigl(D(y_1)y_1+y_1D(y_1)\bigr)$, and $y_iD(y_k)=E_k\,y_iX$ is rewritten with \eqref{eq:blocks}. In the same way, for $\mathfrak d_-$ we have $D(r_y)=0$; the equations $[y_ix_s:w]$ are the coefficients of
\begin{equation}\label{eq:mixdminus}
\textstyle\sum_\ell f_{s\ell}\,y_iy_\ell-\sum_{j,t,\ell}a_{ijst}f_{t\ell}\,y_\ell y_j\in(A_y)_2,
\end{equation}
reduced with $r_y$, and $[r_x:x_ty_j]$ is the $j$-th coordinate of
\begin{equation}\label{eq:rxdminus}
\delta_{t2}F_1-q_{12}\delta_{t1}F_2+F_2M_{1t}-q_{12}F_1M_{2t}-q_{11}\bigl(\delta_{t1}F_1+F_1M_{1t}\bigr)\qquad(t=1,2),
\end{equation}
now using $Yx_s=M_{s1}x_1Y+M_{s2}x_2Y$. In Appendix~\ref{app:cert} we list, for each family, either four of these equations whose determinant is a nonzero monomial in the parameters, or two such sets whose determinants have no common zero in the admissible range, or a short chain of equations that kill the unknowns one block at a time. In each case the only solution is $0$.

The exceptions are $\mathfrak d_-$ in $\mathbb D$ and $\mathbb O$. In $\mathbb D$ the coefficients $[y_2x_2:y_1^2]=-hf_{11}$ and $[y_1x_2:y_2^2]=-hf_{12}$ force $f_{11}=f_{12}=0$. Then $[r_x:x_1y_1]$, $[y_1x_2:y_1^2]$, $[y_2x_2:y_1y_2]$ and $[r_x:x_1y_2]$, $[y_1x_2:y_1y_2]$, $[y_2x_2:y_2^2]$ become
\[
(1-hp)f_{21}=(1+hp^2)f_{21}=(p-h)f_{21}=0,\qquad (1+hp)f_{22}=(1+hp^3)f_{22}=(1-h)f_{22}=0 ,
\]
and the other equations hold identically.
So $f_{21}\ne0$ forces $h=p$ and $hp=1$, hence $p=h=-1$; and $f_{22}\ne0$ forces $h=1$ and $hp=-1$, hence $p=-1$, $h=1$. In $\mathbb O$ the same computation, with $[y_2x_2:y_1^2]=-hf_{11}$, $[y_1x_2:y_2^2]=-hf_{12}$, and then $[y_1x_2:y_1^2]$, $[y_2x_1:y_1^2]$, $[y_2x_2:y_2^2]$, $[y_1x_1:y_2^2]$, gives $(1+h)f_{21}=fhf_{21}=0$ and $(1-h)f_{22}=fhf_{22}=0$, so $f=0$ and $h=-1$, resp.\ $h=1$. The two algebras coincide: for $p=-1$ and $f=0$ the matrices $\Sigma$ of $\mathbb D$ and $\mathbb O$ are both $h\sm{1&0&0&0\\0&-1&1&0\\0&0&-1&0\\1&0&0&1}$ and $P=Q=(-1,0)$. For $h=1$ the relations are $x_2x_1=-x_1x_2$, $y_2y_1=-y_1y_2$, $y_1x_1=x_1y_1$, $y_1x_2=-x_2y_1+x_1y_2$, $y_2x_1=-x_1y_2$, $y_2x_2=x_1y_1+x_2y_2$, and one checks directly that $\partial$ kills each of them: for instance $\partial(y_2x_2-x_1y_1-x_2y_2)=y_2y_2-y_2y_2=0$ and $\partial(x_2x_1+x_1x_2)=y_2x_1+x_1y_2=0$. The signed substitution $y_1\mapsto y_2$, $y_2\mapsto-y_1$ with $X$ fixed identifies the presentations at $h=1$ and $h=-1$.
\end{proof}

\begin{theorem}\label{thm:all}
\begin{enumerate}
\item For every member $B$ of the $26$ families other than $B_\ast(\pm1)$, every graded automorphism maps $V_x$ onto $V_x$ or onto $V_y$; that is, $\Autgr(B)=\Autbi(B)$.
\item For $B=B_\ast(\pm1)$, let $U=\{\exp(c\,\partial):c\in\kk\}$, the automorphisms $x_2\mapsto x_2+c\,\partial(x_2)$ fixing $x_1,y_1,y_2$. Then $U$ is normal in $\Autgr(B)$ and $\Autgr(B)=U\rtimes\Autbi(B)$. Every finite subgroup of $\Autgr(B)$ is conjugate, by an element of $U$, to a subgroup of $\Autbi(B)$.
\end{enumerate}
\end{theorem}

\begin{proof}
(i) Let $g\in\Autgr(B)$. By Lemma~\ref{lem:dweights} and Proposition~\ref{prop:dpm}, $e'=ge_xg^{-1}$ lies in $\mathfrak d=\mathfrak d_0$, and it is an idempotent of rank two. So $e'=P_x\oplus P_y$ with idempotents of ranks adding up to two. By Proposition~\ref{prop:noidem} the ranks are not $(1,1)$; so $e'\in\{e_x,e_y\}$ and $g(V_x)=\operatorname{im}e'$ and $g(V_y)=\ker e'$ are the two original planes.

(ii) Here $\mathfrak d=\mathfrak d_0\oplus\kk\partial$, and $\mathfrak d_0$ has no idempotent of type $(1,1)$ by Proposition~\ref{prop:noidem}. Write an idempotent of rank two in $\mathfrak d$ as $X_0+c\partial$, with $X_0\in\mathfrak d_0$. Since $\partial$ maps $V_x$ to $V_y$ and kills $V_y$, $\partial^2=0$, $e_x\partial=\partial e_y=0$ and $\partial e_x=e_y\partial=\partial$. Comparing block-diagonal parts, $X_0^2=X_0$, and $\operatorname{rank}X_0=\operatorname{tr}X_0=\operatorname{tr}(X_0+c\partial)=2$; so $X_0\in\{e_x,e_y\}$, and every $e_x+c\partial$, $e_y+c\partial$ is indeed idempotent. Their images are $\exp(c\partial)(V_x)$ and $V_y$. Applying this to $ge_xg^{-1}$ and $ge_yg^{-1}$, and using $g(V_x)\oplus g(V_y)=V$ and $\exp(c\partial)(V_x)\cap\exp(c'\partial)(V_x)\ni x_1$, we get that either $g(V_x)=\exp(c\partial)(V_x)$ and $g(V_y)=V_y$, or $g(V_x)=V_y$ and $g(V_y)=\exp(c\partial)(V_x)$. In both cases $\exp(-c\partial)g\in\Autbi(B)$. The nilpotent elements of $\mathfrak d$ are exactly $\kk\partial$, since a nilpotent $X_0+c\partial$ has $X_0$ nilpotent in $\mathfrak d_0$, and $\mathfrak d_0=\kk e_x\oplus\kk e_y$ here. Indeed, both planes are $\kk_{-1}$, so an element of $\mathfrak d_0$ is diagonal, $x_s\mapsto a_sx_s$, $y_i\mapsto b_iy_i$, and the terms $x_1y_2$ of $y_1x_2$ and $x_1y_1$ of $y_2x_2$ give $a_2+b_1=a_1+b_2$ and $a_2+b_2=a_1+b_1$, so $a_1=a_2$ and $b_1=b_2$. So $g(\kk\partial)g^{-1}=\kk\partial$ and $U$ is normal; $U\cap\Autbi(B)=1$ because $\exp(c\partial)(V_x)\notin\{V_x,V_y\}$ for $c\ne0$. Finally, every $h\in\Autbi(B)$ acts on $U\cong(\kk,+)$ by a character, and for a finite subgroup $G$ the map $G\to U$ given by the $U$-component is a $1$-cocycle; since $|G|$ is invertible in $\kk$ it is a coboundary, which is the conjugacy statement.
\end{proof}

\begin{corollary}\label{cor:final}
Corollary~\ref{cor:ZZb} holds with $\Autbi(B)$ replaced by $\Autgr(B)$, for every member of the list. In particular the members of $\mathbb A,\mathbb B,\mathbb C,\mathbb D,\mathbb E,\mathbb F,\mathbb G,\mathbb I,\mathbb J,\mathbb M,\mathbb O,\mathbb Q,\mathbb R,\mathbb V$, and of $\mathbb P$ with $f=0$, have no nontrivial finite group of graded automorphisms with AS-regular invariant ring.
\end{corollary}

\begin{proof}
For $B\ne B_\ast(\pm1)$ this is Theorem~\ref{thm:all}(i). For $B_\ast(\pm1)$, a finite $G\subseteq\Autgr(B)$ is conjugate to some $G'\subseteq\Autbi(B)$ and $B^G\cong B^{G'}$; $B_\ast$ lies in $\mathbb D$, which has no quasi-reflection in $\Autbi$.
\end{proof}

\begin{remark}
Theorem~\ref{thm:all}(ii) shows that the restriction to $\Autbi(B)$ in the earlier sections was not empty: $B_\ast(1)$ has the automorphisms $x_2\mapsto x_2+cy_2$, which move $V_x$ through the planes $\operatorname{span}\{x_1,x_2+cy_2\}$, $c\in\kk$. Theorem~\ref{thm:all}(ii) conjugates every finite subgroup into $\Autbi(B)$, where Theorem~\ref{thm:refl} excludes quasi-reflections for these two members.
\end{remark}

\section{The groups \texorpdfstring{$\Autgr(B)$}{Autgr(B)}}\label{sec:groups}

Let $\mathrm{BD}(B)$ be the subgroup that preserves each plane, and let
$T=\{aI_{V_x}\oplus bI_{V_y}:a,b\in\kk^\times\}$.
We describe the groups as explicit subgroups of $GL(B_1)$. A tuple
$(u_1,u_2\mid v_1,v_2)$ gives the images of $x_1,x_2,y_1,y_2$ in that order.

\begin{lemma}\label{lem:diagaut}
If $\alpha=\operatorname{diag}(a_1,a_2)$ and $\beta=\operatorname{diag}(b_1,b_2)$,
then \eqref{eq:blockcond} holds exactly when $b_i a_s=a_t b_j$ for every nonzero
$a_{ijst}$ in \eqref{eq:mix}.
\end{lemma}
\begin{proof}
The $(s,t)$ entry in the $(i,j)$ block is $(b_ia_s-a_tb_j)a_{ijst}=0$.
\end{proof}

For the other elements, put $\Pi(e_i\otimes e_s)=e_s\otimes e_i$ on $\kk^2\otimes\kk^2$.
Use the same index order $(1,1),(1,2),(2,1),(2,2)$ for the two columns
$L=(y_i x_s)_{(i,s)}$ and $R=(x_s y_i)_{(i,s)}$. Thus $L=\Sigma R$.

\begin{lemma}\label{lem:tensor-aut}
A pair of plane automorphisms $(\alpha,\beta)$ induces a block-diagonal
automorphism of $B$ exactly when
\begin{equation}\label{eq:tensor-bd}
 (\beta\otimes\alpha)\Sigma=\Sigma(\beta\otimes\alpha).
\end{equation}
Suppose $X\mapsto CY$, $Y\mapsto DX$ give graded isomorphisms of the
respective planes onto one another, and put $J_{C,D}=(D\otimes C)\Pi$.
They induce a graded automorphism of $B$ exactly when
\begin{equation}\label{eq:tensor-swap}
 J_{C,D}=\Sigma J_{C,D}\Sigma .
\end{equation}
\end{lemma}
\begin{proof}
In the first case both $L$ and $R$ transform by $\beta\otimes\alpha$.
In the second case $L$ transforms to $J_{C,D}R$ and $R$ to $J_{C,D}L$.
Comparison in the PBW basis gives the equations. The maps respect the
two remaining relations by assumption. Their matrices on $B_1$ are invertible,
so the induced graded endomorphisms are automorphisms by Lemma~\ref{lem:block}.
\end{proof}

\begin{theorem}\label{thm:groups}
Let $B$ be any member of the $26$ families over an algebraically closed
field of characteristic zero. The following data determine $\Autgr(B)$.
\begin{enumerate}
\item The identity component $\mathrm{BD}(B)^\circ$ is $T$, except in the
following cases. Here $E=\sm{0&0\\1&0}$, $a,a_1,a_2,b,b_1,b_2\in\kk^\times$,
and $c\in\kk$.
\[
\begin{array}{c|l}
 B&\text{pairs }(\alpha,\beta)\text{ in }\mathrm{BD}(B)^\circ\\ \hline
 \mathbb H,\mathbb X &(a(I+cE),bI)\\
 \mathbb K,\mathbb L\text{ except }\mathbb L(q=f=1)&(\operatorname{diag}(a_1,a_2),bI)\\
 \mathbb L(q=f=1)&(A,bI),\quad A\in GL_2(\kk)\\
 \mathbb N(f=0)&(aI,\operatorname{diag}(b_1,b_2)).
\end{array}
\]
\item The identity component and the matrices in Table~\ref{tab:groups},
with the specializations stated immediately below that table, generate
$\mathrm{BD}(B)$. The indicated orders are the orders of
$\Gamma=\mathrm{BD}(B)/\mathrm{BD}(B)^\circ$.
\item A plane interchange exists precisely on the parameter loci in
Table~\ref{tab:swaps}. On each such locus the displayed representative
$\tau$ gives
$\Autbi(B)=\mathrm{BD}(B)\sqcup\mathrm{BD}(B)\tau$.
For all other members $\Autbi(B)=\mathrm{BD}(B)$.
\item $\Autgr(B)=\Autbi(B)$ except at
$B_\ast(\pm1)=\mathbb D(-1,\pm1)=\mathbb O(0,\pm1)$.
There $\Autgr(B)=U\rtimes\mathrm{BD}(B)$, with $U$ the additive group
in Theorem~\ref{thm:all}.
\end{enumerate}
\end{theorem}

\begin{longtable}{c c p{9.6cm}}
\caption{Component orders and matrix generators modulo $\mathrm{BD}(B)^\circ$. The parameter specializations are given below the table.}\label{tab:groups}\\
\toprule
Family & $|\Gamma|$ & generators\\
\midrule
\endfirsthead
\toprule
Family & $|\Gamma|$ & generators\\
\midrule
\endhead
\bottomrule
\endfoot
$\mathbb A,\mathbb C,\mathbb F,\mathbb I$ & $1$ & ---\\
$\mathbb B,\mathbb D$ & $2$ & $(x_1,-x_2\mid y_1,-y_2)$\\
$\mathbb E$ & $2$ & $(x_2,-x_1\mid y_1,-y_2)$\\
$\mathbb G$ & $2$ & $(x_1,\,-\tfrac{2}{p-1}x_1-x_2\mid y_1,-y_2)$\\
$\mathbb H,\mathbb L,\mathbb U,\mathbb X$ & $2$ & $(x_1,x_2\mid y_2,y_1)$\\
$\mathbb J,\mathbb Q$ & $2$ & $(x_1,-x_2\mid y_2,-y_1)$\\
$\mathbb K$ & $2$ & $(x_1,x_2\mid y_2,fy_1)$\\
$\mathbb R$ & $2$ & $(x_2,-x_1\mid y_2,-y_1)$\\
$\mathbb T$ & $2$ & $(x_2,x_1\mid y_1,y_2)$\\
$\mathbb V$ & $2$ & $(x_1-x_2,\,-x_2\mid y_2,-y_1)$\\
$\mathbb M$ & $4$ & $(x_1,-x_2\mid y_2,y_1)$, $(x_2,fx_1\mid y_1,-y_2)$\\
$\mathbb N$ & $4$ & $(x_1,x_2\mid y_2,y_1)$, $(x_2,-x_1\mid y_1,-y_2)$\\
$\mathbb O$ & $4$ & $(x_1,-x_2\mid y_1,-y_2)$, $(x_2,f^{-1}x_1\mid y_2,y_1)$\\
$\mathbb P$ & $4$ & $(x_1,-x_2\mid y_2,y_1)$, $(x_2,f^{-1}x_1\mid y_1,y_2)$\\
$\mathbb S$ & $4$ & $(x_2,x_1\mid y_1,y_2)$, $(x_1,x_2\mid y_2,y_1)$\\
$\mathbb W$ & $4$ & $(x_1,x_2\mid y_2,y_1)$, $(x_2,f^{-1}x_1\mid y_1,-y_2)$\\
$\mathbb Y$ & $4$ & $(x_1,x_2\mid y_2,y_1)$, $(x_1,\,fx_1-x_2\mid y_1,-y_2)$\\
$\mathbb Z$ & $4$ & $(x_1,-x_2\mid y_1,-y_2)$, $(x_2,x_1\mid y_1,y_2)$\\
\end{longtable}

\noindent\emph{Specializations in Table~\ref{tab:groups}.}
When $f=0$ in $\mathbb M,\mathbb O,\mathbb P,\mathbb W$, retain the first
generator only and take $|\Gamma|=2$. In $\mathbb N(f=0)$ the two
representatives in the table give $|\Gamma|=4$ with the enlarged identity
component of Theorem~\ref{thm:groups}(i). In $\mathbb N(g=0)$ add
$(x_1,-x_2\mid y_1,-y_2)$, giving $|\Gamma|=8$.

In $\mathbb L(f=1,q=-1)$ add $(x_2,x_1\mid y_1,y_2)$.
In $\mathbb L(f=-1,q\in\{1,-1\})$ add $(x_2,x_1\mid y_1,-y_2)$.
The component group has order four in these cases.
In $\mathbb L(f=q=1)$ it has order two and
$\mathrm{BD}(B)=GL(V_x)\times\kk^\times\times\langle(x_1,x_2\mid y_2,y_1)\rangle$.
The other parameters use the entries as displayed. In the table of
interchanges choose $i\in\kk$ with $i^2=-1$. A choice of square root
of $f$ in $\mathbb O$ gives a representative of the indicated coset.

\begin{table}[htbp]
\centering
\caption{Members with an automorphism $\tau$ exchanging $V_x$ and $V_y$, written as the images of $(x_1,x_2\mid y_1,y_2)$.}\label{tab:swaps}
\begin{tabular}{c c l}
\toprule
Family & Condition & Representative $\tau$\\
\midrule
$\mathbb B$ & $h=\pm1$ & $(y_1,y_2\mid x_1,x_2)$\\
 & $h=\pm i$ & $(y_1,-y_2\mid x_1,x_2)$\\
$\mathbb M$ & $f=-1$, $4h^4=-1$ & $(y_1,-2h^2y_2\mid x_1,2h^2x_2)$\\
$\mathbb N$ & $g=0$, $f^4=1$ & $(y_1,y_2\mid x_1,f^2 x_2)$\\
$\mathbb O$ & $f\ne0$, $(f-1)h^2=-1$ & $(y_1,-f^{-1/2}y_2\mid x_1,f^{1/2}x_2)$\\
 & $f\ne0$, $(f-1)h^2=1$ & $(y_1,-f^{-1/2}y_2\mid x_2,-f^{-1/2}x_1)$\\
$\mathbb R$ & $h=\pm1$ & $(y_1,-y_2\mid x_1,-x_2)$\\
$\mathbb S$ & $h=\pm\tfrac12$ & $(y_1,y_2\mid x_1,x_2)$\\
\bottomrule
\end{tabular}
\end{table}

\begin{proof}[Proof of Theorem~\ref{thm:groups}]
Equations \eqref{eq:tensor-bd} and \eqref{eq:tensor-swap} verify membership of
the displayed matrices. We give the exhaustion arguments in two parts.
Theorem~\ref{thm:kl-full-group} treats $\mathbb K$ and $\mathbb L$.
Proposition~\ref{prop:further-full-groups} treats $\mathbb A,\mathbb B,\mathbb C,\mathbb D$, $\mathbb F,\mathbb G,\mathbb H,\mathbb I$ and $\mathbb X$. Both proofs use
Theorem~\ref{thm:all} and the defining relations. For the other fifteen
families the complete solutions of \eqref{eq:tensor-bd}, modulo $T$, are
determined in Appendix~\ref{app:charts} (Tables~\ref{tab:charts-bd}
and~\ref{tab:charts-gl}). Each normalized solution is obtained
by multiplying the representatives in Table~\ref{tab:groups}, allowing the
additional diagonal scalings on the $f=0$ locus of $\mathbb N$. For example,
in $\mathbb M$ the two generators have shapes $DA$ and $AD$; their product
has shape $AA$ with the normalized ratios $(-f,-1)$. At $f=0$ the second
generator disappears. In $\mathbb N(g=0)$ there are two distinct ratios for
each of the four shapes. Counting the solutions modulo the displayed connected
groups gives the component orders. These tori, additive groups and general
linear groups are connected.

Propositions~\ref{prop:planeiso} and~\ref{prop:swap} exclude interchanges
between nonisomorphic planes and in $\mathbb T,\mathbb U$. For $\mathbb B,\mathbb C,\mathbb D$ use Proposition~\ref{prop:further-full-groups}, and for $\mathbb K,\mathbb L$ use Lemma~\ref{lem:kl-intrinsic}. In $\mathbb O(f=0)$ use the identical presentation
$\mathbb D(-1,h)$. If $f\ne0$ in $\mathbb O$, Proposition~\ref{prop:swap}
requires $(f-1)^2 h^4=1$. Substitution of the two representatives in
\eqref{eq:tensor-swap} gives a solution on each branch. For
$\mathbb M,\mathbb N,\mathbb P,\mathbb Q,\mathbb R,\mathbb S$ the four possible
shapes are solved in Table~\ref{tab:charts-swap}. If an interchange
exists, the action on the two planes has kernel $\mathrm{BD}(B)$, so all
interchanges form a single coset. Theorem~\ref{thm:all} now gives (iv).
\end{proof}

\begin{remark}\label{rem:complete}
The similarity condition of Proposition~\ref{prop:swap} is sufficient in
$\mathbb O$ when $f\ne0$. The families $\mathbb C,\mathbb D,\mathbb K,\mathbb L,\mathbb P,\mathbb Q$ have no plane interchange even when the two Nakayama blocks are similar. In $\mathbb M,\mathbb N$ the mixed relations restrict interchanges to the parameter values in Table~\ref{tab:swaps}.
For example, on $h^2=-1$ in $\mathbb B$ the representative squares to
$(x_1,-x_2\mid y_1,-y_2)$. The matrix description records this square
as well as the component orders.
\end{remark}

\subsection{The full groups for the families \texorpdfstring{$\mathbb K$ and $\mathbb L$}{K and L}}
\label{ss:kl-full-aut}

Let $B$ be either $\mathbb K(q,f,h)$ or $\mathbb L(q,f,h)$, where
$q,f,h\in\kk^\times$. Both presentations have $x_2x_1=qx_1x_2$ and
$y_2y_1=-y_1y_2$. With $Y=(y_1,y_2)^T$ the four remaining relations are
\begin{equation}\label{eq:kl-group-presentation}
 Yx_s=h x_s R_sY,\qquad
 (R_1,R_2)=
 \begin{cases}
 (I,F),&B=\mathbb K,\quad F=\sm{0&1\\ f&0},\\
 (fS,S),&B=\mathbb L,\quad S=\sm{0&1\\1&0}.
 \end{cases}
\end{equation}
These are the presentations in \cite[Subcase 4.3.2]{ZZ09}, including
$q=\pm1$. We use the row convention from Section~\ref{sec:setup}.
Write $D_0=\operatorname{diag}(1,-1)$.

\begin{lemma}\label{lem:kl-intrinsic}
Every graded automorphism of $B$ preserves $V_x$ and $V_y$ individually.
\end{lemma}

\begin{proof}
Both $x_s$ are normal. The quotient $B/(x_s)$ is a domain, since it is a
skew polynomial extension of $A_y$ by the remaining $x$-variable.
These assertions follow directly from \eqref{eq:kl-group-presentation}
and the PBW basis. Let $z\in B_1$ be nonzero and normal. If $z$ is not a
multiple of $x_2$, write $z x_2=wz$ with $w\in B_1$. Reduction modulo
$(x_2)$ gives $w\in\kk x_2$, so $z x_2=\lambda x_2z$ for some
$\lambda\in\kk^\times$. The image of $z$ in $B/(x_1,x_2)=A_y$ is
normal. The only normal degree-one lines in $A_y$ are $\kk y_1$ and
$\kk y_2$. Indeed, for $u=a y_1+b y_2$ with $ab\ne0$, the domain
$A_y/(y_1)$ would force $u y_1$ to be a scalar multiple of $y_1u$,
which is incompatible with the coefficients of $y_1^2$ and $y_1y_2$.
Equation \eqref{eq:kl-group-presentation} for $s=2$ interchanges the
two lines up to scalars. Comparing the mixed part of
$z x_2=\lambda x_2z$ therefore shows that the $V_y$ component of $z$
vanishes. Thus $V_x$ is the span of the normal elements in $B_1$, and
is preserved by every graded automorphism.

Let $\varphi$ be such an automorphism. Its restriction to $V_x$ and
its induced map on $B_1/V_x$ define a block-diagonal automorphism
$\varphi_0$. Indeed, the component of bidegree $(1,1)$ of each transformed
mixed relation gives precisely the required block relation, and the
two plane relations hold on the respective diagonal blocks. Removing
$\varphi_0$ reduces us to a map fixing $V_x$ and sending
$Y$ to $Y+u_1x_1+u_2x_2$, with column vectors $u_s\in\kk^2$.
The coefficient of $x_s^2$ in the transformed $s$th mixed relation
gives $u_s=hR_su_s$. The coefficients of $x_sy_1,x_sy_2$ in the
transformed anticommutator of $y_1,y_2$ give
$u_s^TS(I+hR_s)=0$. Each of the four matrices in
\eqref{eq:kl-group-presentation} satisfies $R_s^TS=SR_s$. Hence the
last equation is $2u_s^TS=0$. Thus $u_1=u_2=0$ since $S$ is invertible.
\end{proof}

The graded group for $\mathbb K$ is already given in \cite[Theorem~1.4]{GV-K}.
For torsion parameters Rubiano computes its center-fixing group
\cite[Theorem~3.4]{Ru-oz} and identifies the normal degree-one lines in
the proof of \cite[Corollary~3.7]{Ru-oz}. The intrinsic argument above also
applies to $\mathbb L$ and to arbitrary nonzero parameters.

\begin{corollary}\label{cor:L-iso}
Let $q,f,h,q',f',h'\in\kk^\times$. Then $\mathbb L(q,f,h)\cong\mathbb L(q',f',h')$ as graded
algebras if and only if
\[
(q',f',h')\in\bigl\{(q,f,\pm h),\ (q^{-1},f^{-1},\pm fh)\bigr\}.
\]
\end{corollary}

\begin{proof}
Write the mixed relations of $\mathbb L$ as $y_1\ell=h\,D(\ell)\,y_2$ and
$y_2\ell=h\,D(\ell)\,y_1$ for $\ell\in V_x$, where $D=\operatorname{diag}(f,1)$ in the basis
$x_1,x_2$. The map $y_2\mapsto-y_2$ gives $\mathbb L(q,f,h)\cong\mathbb L(q,f,-h)$, and
$x_1\mapsto x_2$, $x_2\mapsto x_1$, $y_j\mapsto y_j$ sends the relations of
$\mathbb L(q,f,h)$ to those of $\mathbb L(q^{-1},f^{-1},fh)$: for instance
$y_1x_1=hf\,x_1y_2$ becomes $y_1x_2=(fh)\,x_2y_2$, and $y_1x_2=h\,x_2y_2$ becomes
$y_1x_1=(fh)f^{-1}x_1y_2$.

Conversely, let $\varphi$ be a graded isomorphism. The first paragraph of the proof of
Lemma~\ref{lem:kl-intrinsic} applies to every member of $\mathbb L$ and shows that $V_x$ is the
span of the normal elements of degree one; so $\varphi(V_x)=V_x'$. As in the second paragraph
of that proof, the components of bidegrees $(1,1)$ and $(0,2)$ of the transformed relations
show that the restriction $\alpha$ of $\varphi$ to $V_x$ and the induced map
$\beta\colon V_y\to V_y'$ form a block-diagonal isomorphism. In $\kk_{-1}[y_1,y_2]$ the map
$\beta$ is diagonal or antidiagonal; say $\beta(y_1)=b_1y_{\pi(1)}$,
$\beta(y_2)=b_2y_{\pi(2)}$ for a permutation $\pi$.

If $f=q=1$, every element of $V_x$ is normal and $y_1\ell=h\ell y_2$, $y_2\ell=h\ell y_1$ for
all $\ell\in V_x$; applying $\varphi$ shows that every element of $V_x'$ satisfies the same
relations with $h$ replaced by $\pm h$, which forces $f'=1$, $h'=\pm h$, and $q'=1$ since
$A_x'\cong A_x$ is commutative. Otherwise the normal lines of $V_x$ are $\kk x_1$ and
$\kk x_2$, so $\alpha(x_s)=a_sx'_{\tau(s)}$ for a permutation $\tau$ and scalars $a_s$. Write
$c_1=f$, $c_2=1$, and $c'_1=f'$, $c'_2=1$. Applying $\varphi$ to $y_1x_s=hc_s\,x_sy_2$ gives
$b_1a_s\,y'_{\pi(1)}x'_{\tau(s)}=hc_sa_sb_2\,x'_{\tau(s)}y'_{\pi(2)}$, and the relation of the
target, $y'_{\pi(1)}x'_t=h'c'_t\,x'_ty'_{\pi(2)}$, turns this into
\[
h'c'_{\tau(s)}=\tfrac{b_2}{b_1}\,h\,c_s\qquad(s=1,2).
\]
The relation $y_2x_s=hc_sx_sy_1$ gives the same with $b_1/b_2$, so $(b_1/b_2)^2=1$ and
$h'c'_{\tau(s)}=\pm hc_s$ with one sign for both $s$. If $\tau=\mathrm{id}$, then $\alpha$ maps
$x_2x_1-qx_1x_2$ to a multiple of $x_2'x_1'-qx_1'x_2'$, so $q'=q$, and $h'=\pm h$, $h'f'=\pm hf$
give $f'=f$. If $\tau$ is the transposition, then $q'=q^{-1}$, and $h'=h'c'_2=\pm hc_1=\pm hf$,
$h'f'=\pm h$ give $f'=f^{-1}$, $h'=\pm fh$.
\end{proof}

\begin{theorem}\label{thm:kl-full-group}
For every $q,f,h\in\kk^\times$,
\[
 \Autgr(\mathbb K(q,f,h))\cong(\kk^\times)^3\times C_2.
\]
The torus scales $x_1,x_2$ independently and scales $Y$ by a common
factor. For $s^2=f$ the involution fixes $X$ and sends $Y$ to $s^{-1}FY$.

For $\mathbb L$, write $H_q=\Autgr(\kk_q[x_1,x_2])$ and let $H_0$
be the subgroup $(\kk^\times)^3\times C_2$ acting by
\[
 x_1\mapsto a_1x_1,\quad x_2\mapsto a_2x_2,\quad
 Y\mapsto bS^\epsilon Y,\qquad \epsilon\in\{0,1\}.
\]
Then the full graded group satisfies
\[
 \Autgr(\mathbb L(q,f,h))\ \cong\
 \begin{cases}
 H_q\times\kk^\times\times C_2, & f=1,\\
 H_0\rtimes\langle r\rangle, & f=-1,\ q\in\{1,-1\},\\
 H_0, & \text{otherwise}.
 \end{cases}
\]
Here $r$ sends $(X,Y)$ to $(SX,D_0Y)$, has order two, and its conjugation
action on $H_0$ is
\[
 (a_1,a_2,b,\epsilon)\longmapsto(a_2,a_1,(-1)^\epsilon b,\epsilon).
\]
In the first line $H_1=GL_2(\kk)$, $H_{-1}=(\kk^\times)^2\rtimes C_2$
with the two factors interchanged, and $H_q=(\kk^\times)^2$ for
$q^2\ne1$.
\end{theorem}

\begin{proof}
By Lemma~\ref{lem:kl-intrinsic} write the images as $(\alpha X,\beta Y)$.
The matrix $\beta$ is diagonal or antidiagonal. Comparing the coefficient
of $x_tY$ on either side of \eqref{eq:kl-group-presentation} gives
\[
 \alpha_{st}\ne0\quad\Longrightarrow\quad
 \beta R_t\beta^{-1}=R_s .
\]
In $\mathbb K$ the matrices $I$ and $F$ have different traces.
Thus $\alpha$ is diagonal, and the monomial matrices commuting with
$F$ are exactly $bI$ and $bF$. Since $F^2=fI$, the asserted direct
product follows.

In $\mathbb L$ we have $\beta S\beta^{-1}=\eta S$ for a scalar $\eta$ by any nonzero entry of $\alpha$, and $\eta=\pm1$
as follows by squaring. For $\eta=1$ one has $\beta=bI$ or $bS$.
The matrix $\alpha$ is diagonal if $f\ne1$, and can be any element
of $H_q$ if $f=1$. For $\eta=-1$ the diagonal entries of $\alpha$
vanish. Both off-diagonal entries then have to be nonzero, forcing
$f=-1$. Such an $\alpha$ preserves the quantum-plane relation
exactly when $q^2=1$. The possibilities for $\beta$ are $bD_0$ and
$bD_0S$. All these possibilities are realized by $H_0r$. Conjugation
by $D_0$ sends $S$ to $-S$, which gives the stated action.
\end{proof}

\begin{theorem}\label{thm:kl-ungraded}
Let $q$ and $h$ be multiplicatively independent, meaning
$q^m h^n=1$ implies $m=n=0$ for $m,n\in\mathbb Z$.
For either family and any $f\in\kk^\times$,
\[
 \operatorname{Aut}_{\kk}(B)=\Autgr(B)\cong(\kk^\times)^3\times C_2 .
\]
\end{theorem}

\begin{proof}
Let $c_s$ be defined by $Yx_s^2=c_s x_s^2Y$. The two pairs are
$(c_1,c_2)=(h^2,h^2 f)$ for $\mathbb K$ and
$(h^2f^2,h^2)$ for $\mathbb L$. A PBW monomial
$w=x_1^a x_2^b y_1^i y_2^j$, with $d=i+j$, satisfies
\[
 w x_1^2=q^{2b}c_1^d x_1^2 w,\qquad
 w x_2^2=q^{-2a}c_2^d x_2^2 w.
\]
The pair of multipliers determines $(a,b,d)$. For $\mathbb K$ the first
determines $(b,d)$ by independence; for $\mathbb L$ the second
determines $(a,d)$. The remaining exponent is determined because $q$
has infinite order. The PBW basis thus identifies every simultaneous
eigenspace for these commutations with one tridegree.

Here irreducible means a nonunit that cannot be written as a product of two nonunits. We claim that the only irreducible normal elements, up to scalars, are
$x_1,x_2$. In a connected graded domain degrees of leading terms add,
so the only units are scalars and each $x_s$ is irreducible. Let $z$ be
irreducible normal and assume it is not associated to either $x_s$.
Then $z\notin (x_s)$ for both $s$. Write $zx_s=w_sz$ by normality.
The top degree of $w_s$ is one; reduction modulo $(x_s)$ in a domain
forces $w_s\in (x_s)$, hence $w_s=\lambda_s x_s$. The preceding
eigenspace calculation puts $z$ in a single tridegree. Since $z\notin(x_1)\cup(x_2)$, the two $x$-exponents of this tridegree
are zero. Thus $z\in A_y$ is homogeneous of positive degree and normal
there by passage to the quotient $B/(x_1,x_2)$.

For completeness, if such a $z$ is divisible by $y_1$ or $y_2$ in
$A_y$, irreducibility makes it proportional to that variable. Otherwise
the same argument modulo the two completely prime ideals $(y_i)$
shows that $z$ commutes up to scalars with each $y_i$. Hence the two
exponents in its monomials have fixed parities. Thus $z$ is a monomial
$y_1^\epsilon y_2^\delta$, $\epsilon,\delta\in\{0,1\}$, times a
homogeneous polynomial in $y_1^2,y_2^2$. Any such nonconstant
polynomial splits into binary linear factors in the two squares. Each
factor $A y_1^2+B y_2^2$ equals
$(\sqrt A\,y_1+\sqrt B\,y_2)^2$. This leaves only the two variable
lines as candidates, and neither commutes up to scalars with $x_2$.
This proves the claim.

An arbitrary algebra automorphism permutes the two lines $\kk x_s$.
An interchange would force $q=q^{-1}$, so each is fixed. Now each
image of $y_i$ satisfies the two commutation equations above with
multipliers $(c_1,c_2)$. These are precisely the multipliers of tridegree $(0,0,1)$, so each image belongs to $V_y$. This proves gradedness, and Theorem~\ref{thm:kl-full-group}
gives the group.
\end{proof}

\begin{remark}\label{rem:kl-nongraded}
The proof works whenever the map
$(a,b,d)\mapsto(q^{2b}c_1^d,q^{-2a}c_2^d)$ on $\mathbb Z^3$ is
injective. For example, over $\mathbb C$ the pair $(q,h)=(2,3)$
gives the same unrestricted group for every $f\ne0$ in both families.
At $\mathbb K(1,1,1)$, both $x_1$ and $x_2^2$ are central.
Fixing $x_2,y_1,y_2$ and sending $x_1$ to $x_1+x_2^2$ defines an
algebra automorphism with inverse obtained by subtracting $x_2^2$.
Thus $\operatorname{Aut}_{\kk}(B)$ can strictly contain its graded
subgroup.
\end{remark}

\subsection{Further full graded groups}\label{ss:further-full-groups}

Write $T=(\kk^\times)^2$ for the bigrading torus and $\mathbb G_a=(\kk,+)$.
In a semidirect product $T\rtimes C_m$ below, a generator of $C_m$
interchanges the two torus coordinates.

\begin{proposition}\label{prop:further-full-groups}
Over the full parameter ranges of Section~\ref{sec:setup}, the following
are the graded automorphism groups.
\[
\begin{array}{c|l}
\text{Family and condition}&\Autgr(B)\\ \hline
\mathbb A,\mathbb C,\mathbb F,\mathbb I&T\\
\mathbb G&T\times C_2\\
\mathbb H,\mathbb X&T\times\mathbb G_a\times C_2\\
\mathbb B,\ h^4\ne1&T\times C_2\\
\mathbb B,\ h^2=1&(T\rtimes C_2)\times C_2\\
\mathbb B,\ h^2=-1&T\rtimes C_4\\
\mathbb D,\ (p,h)\notin\{(-1,1),(-1,-1)\}&T\times C_2\\
\mathbb D,\ p=-1,\ h=\pm1&\mathbb G_a\rtimes(T\times C_2).
\end{array}
\]
In $\mathbb D$ the $C_2$ is generated by
$d=(x_1,-x_2\mid y_1,-y_2)$. At the two exceptional parameters,
$(a,b)\in T$ acts on the shear parameter by $c\mapsto ba^{-1}c$.
Conjugation by $d$ fixes $c$ when $h=1$ and sends $c$ to $-c$ when
$h=-1$. The same exceptional groups apply to $\mathbb O(0,\pm1)$.
For the earlier treatment of $\mathbb D$ with $p^2\ne1$ see \cite{GV-D}.
\end{proposition}

\begin{proof}
We use Theorem~\ref{thm:all} for preservation of the unordered pair
and Proposition~\ref{prop:planeiso} to rule out interchanges in
$\mathbb A,\mathbb F,\mathbb G,\mathbb H,\mathbb I,\mathbb X$.
Put $E=\sm{0&0\\1&0}$ and suppress the common nonzero $h$ when solving
the block equations.

In $\mathbb A$, the Jordan-plane block is
$\beta=b(I+tE)$. The $(1,1)$ block equation, using
$\Sigma_{11}=I$ and $\Sigma_{12}=E$, gives $tE\alpha=0$, hence
$\beta=bI$. Two noncommuting $\Sigma$-blocks from Table~\ref{tab:noncomm}
then force $\alpha$ to be scalar. In $\mathbb F$, $\beta$ is diagonal,
so $\alpha$ commutes with $\Sigma_{11}$ and $\Sigma_{22}$; their
commutator is nonzero. Thus $\alpha$ is scalar, and $\Sigma_{12}\ne0$
forces $\beta$ to be scalar. For $\mathbb I$, $\alpha$ is diagonal
and the identical argument with $M_{11},M_{22},M_{12}$ forces both
blocks to be scalar.

In $\mathbb G$, $\beta$ is diagonal and $\alpha$ commutes with
$\Sigma_{22}=\sm{p&0\\-1&1}$. Hence
$\alpha=\sm{a&0\\(d-a)/(p-1)&d}$. The two off-diagonal block equations
use $\Sigma_{12}=E$, $\Sigma_{21}=fE$ and give
$d/a=\beta_{22}/\beta_{11}=\pm1$. Conversely both possibilities
satisfy the equations (the nontrivial representative is in
Table~\ref{tab:groups}), giving the asserted direct product.

In $\mathbb H$ and $\mathbb X$ the crossing is the product of
$A=I+tE$ on $V_x$ with $S$ on $V_y$, with $t=f$ and $t=1$,
respectively. Preservation gives conjugates of these two invertible
factors which are scalar multiples of the original factors with
reciprocal multipliers. Since $\operatorname{tr}A=2$ these multipliers
are one. Thus $\beta=bI$ or $bS$. In $\mathbb X$ the centralizer of
$A$ consists of the matrices $a(I+cE)$. In $\mathbb H$ the allowed
Jordan-plane automorphisms have this same form and commute with $A$,
also when $f=0$. The parameter $c$ is additive and commutes with the
remaining factors.

In $\mathbb C$ both planes have parameter $p$ with $p^2+p+1=0$.
The block-diagonal maps are diagonal on each plane. All four
coefficients in $y_1x_1$ are nonzero, which forces both blocks to be
scalar. An interchange must have diagonal blocks from one plane to the
other. After torus rescaling its images are
$(y_1,u y_2\mid x_1,v x_2)$ with $u,v\ne0$. Write $r_{is}$ for
the left side minus the right side in \eqref{eq:mix}.
The coefficient of $x_2y_2$ in the image of $r_{11}$ is
$-h^2(puv-pv+p-u)$. The coefficient of $x_1y_2$ in the image of
$r_{21}$ is $h^2(puv-pv+p+2u)$. Their sum is $3h^2u\ne0$.

In $\mathbb B$, both plane parameters equal $p$ with $p^2=-1$.
Both diagonal blocks are diagonal matrices. If $r,s$ are their
second-to-first entry ratios, the mixed relations give $rs=1$ and
$r=s$. Thus the block-diagonal part is $T\times\langle d\rangle$.
By Proposition~\ref{prop:swap} an interchange requires $h^4=1$.
For $h^2=1$ take $\tau=(y_1,y_2\mid x_1,x_2)$, and for $h^2=-1$
take $\tau=(y_1,-y_2\mid x_1,x_2)$ as in
Table~\ref{tab:swaps}. In both cases $\tau$ exchanges the torus
coordinates and commutes with $d$. In the first case $\tau^2=1$.
In the second case $\tau^2=d$, and $\langle\tau\rangle$ has order
four and intersects $T$ trivially. These facts determine the groups.

Finally, in $\mathbb D$ the element $x_1$ is normal, while $x_2$ is
not. Indeed, $y_1x_2$ contains the nonzero PBW term $hx_1y_2$, which is absent
from $x_2B_1$. Since $A_x$ is the negative quantum plane, the first
block of a block-diagonal map must be diagonal. The matrix on $Y$ then
commutes with $M_{11}=\operatorname{diag}(-p,p)$, hence is diagonal,
including when $p=1$. The two mixed correction terms give $r=s$ and
$rs=1$ for the two diagonal ratios; both signs occur. An interchange
could only occur at $p=-1$. There it would send the normal line
$\kk x_1$ to a coordinate line of the negative $y$-plane. But neither
$y_i$ is normal, since $y_1x_2$ contains $hx_1y_2$ outside $B_1y_1$, and
$y_2x_2$ contains $hx_1y_1$ outside $B_1y_2$. This proves the asserted
block classification. Theorem~\ref{thm:all} supplies the additive shear
in the two exceptional cases. Conjugating its action on $x_2$ by a
torus element and by $d$ gives the stated character and signs.
\end{proof}

\subsection{A full group with plane interchange}

\begin{corollary}\label{cor:full-s}
Set $H=\kk^\times\times C_2$. For every $h\in\kk^\times$,
\[
 \Autgr(\mathbb S(h))\cong
 \begin{cases}
 H\times H, & 4h^2\ne1,\\
 (H\times H)\rtimes C_2, & 4h^2=1.
 \end{cases}
\]
The last $C_2$ exchanges the two copies of $H$. In particular, the
component group at $h=\pm\tfrac12$ is the dihedral group of order eight.
\end{corollary}

\begin{proof}
By Theorem~\ref{thm:all} every graded automorphism permutes the two
negative quantum planes. Their graded isomorphisms are monomial.
Here $\Sigma=hS_0$ with $S_0=\mathbf1\mathbf1^T-2I_4$ and
$\mathbf1=(1,1,1,1)^T$. A monomial matrix commutes with
$\mathbf1\mathbf1^T$ exactly when all its nonzero entries are equal:
the equality says that every row sum equals every column sum.
Apply this to $\beta\otimes\alpha$ in \eqref{eq:tensor-bd}.
Each of $\alpha,\beta$ is a scalar times either $I$ or the transposition
matrix. They give the two independent factors $H$.

For an interchange, $J=J_{C,D}$ is monomial. As $S_0^2=4I_4$,
\eqref{eq:tensor-swap} gives $J^{-1}S_0J=4h^2 S_0$.
Monomial conjugation permutes the diagonal entries, all of which are $-1$,
so $4h^2=1$. Conversely, when $4h^2=1$ the map $X\leftrightarrow Y$
has $J=\Pi$, which commutes with $S_0$. It is an involution and
conjugates each copy of $H$ to the other. Modulo the connected torus
the group is $(C_2\times C_2)\rtimes C_2$ with the two factors
interchanged, hence dihedral of order eight.
\end{proof}

\subsection{The structure of the groups}\label{ss:structure}

Put $c_x=(-\mathrm{id}_{V_x})\oplus\mathrm{id}_{V_y}$ and
$c_y=\mathrm{id}_{V_x}\oplus(-\mathrm{id}_{V_y})$, so that $c_x$, $c_y$ and
$-1=c_xc_y$ are the elements of order two of $T$. We write $\mathcal D_8$ for
the dihedral group of order eight and $[g,g']=gg'g^{-1}g'^{-1}$.

\begin{corollary}\label{cor:structure}
Let $B$ be a member of the $26$ families.
\begin{enumerate}
\item If $\mathrm{BD}(B)^\circ=T$, then $T$ is central in $\mathrm{BD}(B)$,
$\Gamma$ is an elementary abelian $2$-group, and every class of $\Gamma$
contains an element of order at most two. In particular
$\mathrm{BD}(B)\cong T\times C_2$ whenever $|\Gamma|=2$.
\item Let $B$ belong to $\mathbb M,\mathbb N,\mathbb O,\mathbb P,\mathbb W,\mathbb Y,\mathbb Z$,
with $f\ne0$ in $\mathbb M,\mathbb O,\mathbb P,\mathbb W$ and $fg\ne0$ in $\mathbb N$.
Let $g_1,g_2$ be elements of order two in the classes of the two generators
listed in Table~\ref{tab:groups}. Then $[g_1,g_2]=c$, where
\[
c=-1\ \ (\mathbb M,\mathbb O),\qquad
c=c_y\ \ (\mathbb N,\mathbb W,\mathbb Y),\qquad
c=c_x\ \ (\mathbb P,\mathbb Z).
\]
Consequently $D=\langle g_1,g_2\rangle\cong\mathcal D_8$,
$D\cap T=\langle c\rangle=Z(D)$, and $\mathrm{BD}(B)=TD$ is the central
product of $T$ and $D$ amalgamating $\langle c\rangle$. In $\mathbb S$ the two
lifts commute, and $\mathrm{BD}(B)\cong T\times C_2^2$.
\item In $\mathbb N(g=0)$ let $g_1,g_2,g_3$ be elements of order two in the
classes of $(x_1,x_2\mid y_2,y_1)$, $(x_2,-x_1\mid y_1,-y_2)$ and
$(x_1,-x_2\mid y_1,-y_2)$. Then $[g_1,g_2]=[g_1,g_3]=c_y$ and
$[g_2,g_3]=c_x$. The group $F=\langle g_1,g_2,g_3\rangle$ has order $32$,
$F\cap T=\{1,c_x,c_y,-1\}$, and $\mathrm{BD}(B)=TF$.
\item In $\mathbb N(f=0)$ put $T_3=\mathrm{BD}(B)^\circ$,
$g_1=(x_1,x_2\mid y_2,y_1)$ and $g_2=(ix_2,-ix_1\mid y_1,-y_2)$. Then
$g_1^2=g_2^2=1$, $g_2$ centralizes $T_3$, conjugation by $g_1$ interchanges
the two diagonal entries on $V_y$, and $[g_1,g_2]=c_y$. Thus
$\mathrm{BD}(B)=T_3\langle g_1,g_2\rangle$, with
$\langle g_1,g_2\rangle\cong\mathcal D_8$ and
$T_3\cap\langle g_1,g_2\rangle=\langle c_y\rangle$.
\item At the members of Table~\ref{tab:swaps}, every plane interchange acts on
$T$ by $aI_{V_x}\oplus bI_{V_y}\mapsto bI_{V_x}\oplus aI_{V_y}$, and the finite
group $\Autgr(B)/T$ is the following:
\[
\begin{array}{l|l}
B & \Autgr(B)/T\\ \hline
\mathbb B,\ h=\pm1;\quad \mathbb R,\ h=\pm1 & C_2\times C_2\\
\mathbb B,\ h=\pm i & C_4\\
\mathbb M,\ f=-1,\ 4h^4=-1;\quad \mathbb S,\ h=\pm\tfrac12 & \mathcal D_8\\
\mathbb O,\ f\ne0,\ (f-1)h^2=\pm1 & C_4\times C_2\\
\mathbb N,\ g=0,\ f=\pm1 & C_2\times\mathcal D_8\\
\mathbb N,\ g=0,\ f=\pm i & (C_4\times C_2)\rtimes C_2
\end{array}
\]
The last entry is the nonabelian group of order $16$ with seven involutions,
centre $C_2\times C_2$ and abelianization $C_4\times C_2$.
\item In $\mathbb R(h=\pm1)$ put $g=(ix_2,-ix_1\mid iy_2,-iy_1)$ and let $\tau$
be as in Table~\ref{tab:swaps}. Then $g^2=\tau^2=1$ and $\tau g\tau^{-1}=-g$.
Hence $\Autgr(B)=T\langle g,\tau\rangle$, where
$\langle g,\tau\rangle\cong\mathcal D_8$ meets $T$ in $\{1,-1\}$, $g$
centralizes $T$, and $\tau$ interchanges its two factors.
\end{enumerate}
\end{corollary}

\begin{proof}
(i) Block-diagonal maps commute with $T$. For each matrix $g$ in
Table~\ref{tab:groups} one checks $g^2\in T$, and the commutators computed in
(ii)--(iv) lie in $T$; hence $\Gamma$ is an elementary abelian $2$-group. If
$g^2=t\in T$, choose $s\in T$ with $s^2=t^{-1}$, which is possible because
$\kk$ is algebraically closed; since $s$ is central, $(sg)^2=1$. When
$|\Gamma|=2$ this gives $\mathrm{BD}(B)=T\times\langle sg\rangle$.

(ii)--(iv) For block-diagonal maps the commutator is computed blockwise,
$[(\alpha_1,\beta_1),(\alpha_2,\beta_2)]=([\alpha_1,\alpha_2],[\beta_1,\beta_2])$.
In every pair occurring here, the two blocks on a given plane either commute,
because one of them is scalar or both are diagonal, or one of them is a multiple of
$\operatorname{diag}(1,-1)$ and the other is antidiagonal, and then their commutator
is $-I$. For example, in $\mathbb M$ the blocks of $g_1=(x_1,-x_2\mid y_2,y_1)$ are
$\operatorname{diag}(1,-1)$ and $A(1)$, those of $g_2=(x_2,fx_1\mid y_1,-y_2)$ are
$A(f)$ and $\operatorname{diag}(1,-1)$, so $[g_1,g_2]=(-I,-I)=-1$; in $\mathbb Y$ the
$x$-blocks $I$ and $\sm{1&0\\f&-1}$ commute and the $y$-blocks $A(1)$ and
$\operatorname{diag}(1,-1)$ do not, so $[g_1,g_2]=c_y$. Because $T$ is central in $\mathrm{BD}(B)$ when
$\mathrm{BD}(B)^\circ=T$, they do not depend on the choice of the lifts. For
involutions $g_1,g_2$ one has $[g_1,g_2]=(g_1g_2)^2$, so $g_1g_2$ has order four
and $\langle g_1,g_2\rangle$ is dihedral of order eight with centre
$\langle c\rangle$. Its elements outside $\langle c\rangle$ have nontrivial
images in $\Gamma$, which gives $D\cap T=\langle c\rangle$. In (iii) the three
commutators generate the central subgroup $\{1,c_x,c_y,-1\}$ of $F$, and the
quotient of $F$ by it is generated by three commuting involutions. This
quotient maps onto $\Gamma\cong C_2^3$, so it is isomorphic to $\Gamma$; hence
$F\cap T=\{1,c_x,c_y,-1\}$ and $|F|=32$. In (iv) the group $T_3$ consists of
the maps $aI_{V_x}\oplus\operatorname{diag}(b_1,b_2)$ by
Theorem~\ref{thm:groups}(i), and the assertions follow by direct
multiplication.

(v) An interchange exchanges $V_x$ and $V_y$, which gives its action on $T$.
Let $\gamma_1,\gamma_2$ (and $\gamma_3$ in $\mathbb N(g=0)$) denote the classes
modulo $T$ of the generators in Table~\ref{tab:groups} and of the additional
generator of $\mathbb N(g=0)$, in the order listed. Direct multiplication with
the representatives of Table~\ref{tab:swaps} gives the following relations
modulo $T$. In $\mathbb B$ and $\mathbb R$, $\tau$ commutes with $\gamma_1$, and
$\tau^2\equiv1$, except that $\tau^2\equiv\gamma_1$ in $\mathbb B(h=\pm i)$.
In $\mathbb M$ and $\mathbb S$, $\tau^2\equiv1$ and
$\tau\gamma_1\tau^{-1}\equiv\gamma_2$. In $\mathbb O$, $\tau$ is central modulo
$T$, with $\tau^2\equiv\gamma_1$ on $(f-1)h^2=-1$ and $\tau^2\equiv\gamma_2$ on
$(f-1)h^2=1$. In $\mathbb N(g=0)$,
\[
\tau\gamma_1\tau^{-1}\equiv\gamma_2\gamma_3,\qquad
\tau\gamma_2\tau^{-1}\equiv\gamma_1\gamma_3,\qquad
\tau\gamma_3\tau^{-1}\equiv\gamma_3,
\]
with $\tau^2\equiv1$ for $f=\pm1$ and $\tau^2\equiv\gamma_3$ for $f=\pm i$.
These relations determine the groups. For $\mathbb N(g=0)$ with $f=\pm1$,
$\gamma_3$ is central and not contained in $\langle\tau,\gamma_1\rangle$, which
is dihedral of order eight because $(\tau\gamma_1)^2\equiv\gamma_1\gamma_2\gamma_3$;
this gives $C_2\times\mathcal D_8$. For $f=\pm i$ the group has seven
involutions, its centre is $\{1,\gamma_3,\gamma_1\gamma_2,\gamma_1\gamma_2\gamma_3\}$,
the fixed subgroup of $\tau$ in $\Gamma$, and its commutator subgroup is
$\{1,\gamma_1\gamma_2\gamma_3\}$; since $\tau^2\equiv\gamma_3$ lies outside the
commutator subgroup, the abelianization has exponent four and is
$C_4\times C_2$. These invariants distinguish it from the other groups of
order $16$.

(vi) This is a direct computation; note $g^2=1$ because
$(x_2,-x_1\mid y_2,-y_1)$ squares to $-1$.
\end{proof}

\begin{corollary}\label{cor:not-skew}
No member of the $26$ families is isomorphic, as an algebra, to a skew polynomial ring
$\kk_{\mathbf q}[t_1,t_2,t_3,t_4]$. In particular, if $B$ is PI, then
$|\operatorname{Oz}(B)|<\operatorname{rk}_{Z(B)}B$.
\end{corollary}

\begin{proof}
Both algebras are connected graded and generated in degree one, so an isomorphism of
algebras gives an isomorphism of graded algebras \cite[Theorem~0.1]{BeZh}, and then an
isomorphism of the groups of graded automorphisms as closed subgroups of $GL(B_1)$ and
$GL_4(\kk)$. The diagonal maps $t_i\mapsto c_it_i$ give a torus of dimension four in
$\Autgr(\kk_{\mathbf q}[t_1,\dots,t_4])$. By Theorem~\ref{thm:groups}(i),(iv) and
Proposition~\ref{prop:further-full-groups}, the identity component of $\Autgr(B)$ is
$T$, $T\times\mathbb G_a$, $U\rtimes T$, a torus of dimension three, or
$GL_2(\kk)\times\kk^\times$ in $\mathbb L(q=f=1)$; its maximal tori have dimension at
most three. For the last assertion, $\operatorname{Oz}(B)$ is abelian \cite{LWZ}, and by
\cite[Theorem~F]{CGWZ25} the equality $|\operatorname{Oz}(B)|=\operatorname{rk}_{Z(B)}B$
would make $B$ a skew polynomial ring.
\end{proof}

For a PI member, the quotient $\operatorname{rk}_{Z(B)}B/|\operatorname{Oz}(B)|$ is the
degree computed in Proposition~\ref{prop:oz-fixed-degree}.

\subsection{Automorphisms of degree at most one}\label{ss:affine}

For $s\in B_1^*$ let $\varphi_s$ be the algebra endomorphism of the free algebra
with $\varphi_s(v)=v+s(v)$ for $v\in B_1$. We call $s$ a \emph{translation}
of $B$ if $\varphi_s$ induces an automorphism of $B$. We write
$\mathbf s_x=(s(x_1),s(x_2))^T$ and $\mathbf s_y=(s(y_1),s(y_2))^T$, and
$x_1^*,\dots,y_2^*$ for the dual basis of $B_1^*$.

\begin{lemma}\label{lem:transl}
A functional $s\in B_1^*$ is a translation of $B$ if and only if the following
three conditions hold.
\begin{enumerate}
\item $(1-q_{12})s(x_1)=0$ and $(1-q_{12})s(x_2)=2q_{11}s(x_1)$, and the same
equations hold with $(p_{12},p_{11})$ and $s(y_1),s(y_2)$.
\item $\Sigma_{11}\mathbf s_x=\Sigma_{22}\mathbf s_x=\mathbf s_x$,
$\Sigma_{12}\mathbf s_x=\Sigma_{21}\mathbf s_x=0$, and
$M_{11}\mathbf s_y=M_{22}\mathbf s_y=\mathbf s_y$,
$M_{12}\mathbf s_y=M_{21}\mathbf s_y=0$.
\item For each of the six defining relations $\sum c_{ab}v_av_b$ one has
$\sum c_{ab}s(v_a)s(v_b)=0$.
\end{enumerate}
\end{lemma}

\begin{proof}
For a relation $r=\sum c_{ab}v_av_b$, the element $\varphi_s(r)$ is $r$ plus a
component of degree one, $\sum c_{ab}\bigl(s(v_a)v_b+s(v_b)v_a\bigr)$, plus a
component of degree zero, $\sum c_{ab}s(v_a)s(v_b)$. Since $B_{\le1}=\kk\oplus V$
has no relations, $\varphi_s$ induces an endomorphism of $B$ exactly when both
components vanish for all six relations. For the plane relations the component
of degree one is (i). For the mixed relation of $y_ix_s$ in \eqref{eq:mix} it
is
\[
s(y_i)x_s+s(x_s)y_i-\sum_{j,t}a_{ijst}\bigl(s(x_t)y_j+s(y_j)x_t\bigr).
\]
Its coefficient of $y_j$ is the $s$th entry of
$\delta_{ij}\mathbf s_x-\Sigma_{ij}\mathbf s_x$, and its coefficient of $x_t$
is the $i$th entry of $\delta_{st}\mathbf s_y-M_{st}\mathbf s_y$. This is (ii).
All three conditions are invariant under $s\mapsto-s$, and
$\varphi_{-s}\varphi_s$ is the identity on $V$, so $\varphi_s$ is then an
automorphism.
\end{proof}

Condition (iii) follows from (i) and (ii), since applying $s$ to the component of degree one
gives twice the component of degree zero:
\[
s\Bigl(\sum c_{ab}\bigl(s(v_a)v_b+s(v_b)v_a\bigr)\Bigr)=2\sum c_{ab}s(v_a)s(v_b).
\]
We keep it in the statement because it is the form in which the conditions are checked below.

\begin{proposition}\label{prop:affine}
Let $\varphi$ be an automorphism of $B$ with $\varphi(B_1)\subseteq\kk\oplus B_1$.
Then $\varphi=\varphi_s\circ g$ for unique $g\in\Autgr(B)$ and a translation
$s$. Nonzero translations exist only in the following members:
\begin{enumerate}
\item $\mathbb K(q=1,h=1)$, for every $f$, where the translations are
$\kk x_1^*$;
\item $\mathbb Y(h=-1)$, for every $f$, where the translations are $\kk x_2^*$.
\end{enumerate}
In these two cases the automorphisms of degree at most one form the group
$(\kk,+)\rtimes\Autgr(B)$; in every other member they are graded.
\end{proposition}

\begin{proof}
Write $\varphi(v)=g(v)+t(v)$ with $g$ linear and $t\in B_1^*$. If $g(v)=0$ for
some $v\ne0$, then $\varphi(v-t(v))=0$, which is impossible. Applying
$\varphi$ to a relation, the component of degree two shows that $g$ respects
the relations, so $g$ extends to a graded endomorphism of $B$ that is bijective
on $B_1$, hence $g\in\Autgr(B)$ as in the proof of Lemma~\ref{lem:block}. Then
$\varphi g^{-1}=\varphi_s$ with $s=t\circ g^{-1}$, and the decomposition is
unique because $g$ is the linear part of $\varphi$. Moreover
$g\varphi_sg^{-1}=\varphi_{s\circ g^{-1}}$, so the translations form a normal
subgroup of the group of automorphisms of degree at most one.

We apply Lemma~\ref{lem:transl}. Condition (i) forces $\mathbf s_x=0$ when
$A_x$ is a quantum plane with $q\ne1$, and $s(x_1)=0$ for the Jordan plane;
similarly for $\mathbf s_y$. This leaves $\mathbf s_x$ in $\mathbb A,\mathbb G,\mathbb H,\mathbb V,\mathbb W,\mathbb X,\mathbb Y$ and in $\mathbb K,\mathbb L$ with $q=1$, and $\mathbf s_y$ in $\mathbb A$, $\mathbb Z$ and $\mathbb D(p=1)$. For these we use
condition (ii) and the blocks of \cite[Section~4]{ZZ09}, all of which carry
the factor $h\ne0$.
In $\mathbb H,\mathbb L,\mathbb X$ we have $\Sigma_{11}=0$, so $\mathbf s_x=0$. In
$\mathbb W$ the block $\Sigma_{12}=h\operatorname{diag}(1,-1)$ is invertible. In
$\mathbb A$, $\Sigma_{12}=hE$ and $\Sigma_{21}=-2h\sm{0&0\\0&1}$ kill $s(x_1)$ and
$s(x_2)$, and $M_{21}=h\sm{0&1\\0&-1}$ kills $s(y_2)$, while $s(y_1)=0$ by
(i). In $\mathbb V$, $\Sigma_{12}=h\sm{1&0\\0&0}$ gives $s(x_1)=0$, and then the
first row of $\Sigma_{11}=h\sm{0&1\\0&1}$ gives $s(x_2)=0$. In $\mathbb G$,
$\Sigma_{21}=hf E$ gives $s(x_1)=0$, and the second rows of
$\Sigma_{11}=h\sm{p&0\\p&p^2}$ and $\Sigma_{22}=h\sm{p&0\\-1&1}$ give
$(hp^2-1)s(x_2)=(h-1)s(x_2)=0$, so $s(x_2)=0$ since $p^2\ne1$. In
$\mathbb Z$, $M_{21}=h\sm{0&1\\f&0}$ is invertible. In $\mathbb D(p=1)$,
$M_{21}=hS$ is invertible. In $\mathbb K$, $\Sigma_{11}=h\sm{1&0\\0&0}$ and
$\Sigma_{12}=h\sm{0&0\\0&1}$ give $s(x_2)=0$ and $(h-1)s(x_1)=0$, and the
remaining equations of (ii) hold; with (i) this gives $q=h=1$. In
$\mathbb Y$, $\Sigma_{12}=hE$ gives $s(x_1)=0$, and the second row of
$\Sigma_{11}=h\sm{1&0\\f&-1}$ gives $(1+h)s(x_2)=0$; the remaining equations
hold when $s(x_1)=0$ and $h=-1$. Finally, condition (iii) holds in both
exceptional cases: only one of $s(x_1),s(x_2)$ is nonzero, $\mathbf s_y=0$, and
no defining relation contains $x_1^2$ or $x_2^2$.
\end{proof}

\begin{remark}\label{rem:unbounded}
Both exceptional translations belong to larger families of automorphisms. In
$\mathbb K(1,f,1)$ the generator $x_1$ is central. Hence $x_1\mapsto x_1+z$,
fixing $x_2,y_1,y_2$, is an automorphism, with inverse $x_1\mapsto x_1-z$,
for every $z$ in the center of the subalgebra $C$ generated by $x_2,y_1,y_2$. Since $y_1^2x_2=x_2y_2^2$ and
$y_2^2x_2=f^2x_2y_1^2$, the element $y_1^2+y_2^2$ is central in $C$ when
$f^2=1$; when $f=1$ so is $x_2^2$ (Remark~\ref{rem:kl-nongraded}). In
$\mathbb Y(f,-1)$ the relations containing $x_2$ are $x_2x_1=x_1x_2$,
$y_1x_2=x_2y_1-fx_1y_1-x_1y_2$ and $y_2x_2=x_2y_2-x_1y_1-fx_1y_2$. Hence
$x_2\mapsto x_2+z$, fixing $x_1,y_1,y_2$, is an automorphism, with inverse
$x_2\mapsto x_2-z$, for every $z$ in the center of the subalgebra generated
by $x_1,y_1,y_2$, for instance
$z=x_1^{2n}$, because $y_ix_1=-x_1y_i$. Thus in $\mathbb Y(f,-1)$ for every
$f$, and in $\mathbb K(1,f,1)$ for $f^2=1$, the group $\operatorname{Aut}_{\kk}(B)$
contains automorphisms of arbitrarily large degree.
\end{remark}

\section{Ozone groups on the PI locus}\label{ss:ozone}

\subsection{Reduction to the block-diagonal group}\label{ss:oz-red}

\begin{remark}\label{rem:ozone-bd}
Suppose that $B$ satisfies a polynomial identity. Then $B$ is a Noetherian
connected graded PI domain, so it is finite over its center $Z(B)$
\cite[Corollary~1.2]{SZ94}; we write $Q(B)$ for its division ring of fractions, which is
$B\,(Z(B)\setminus0)^{-1}$ \cite{Row80}. The algebra $B$ is $\mathbb Z^2$-graded, with $V_x$ and $V_y$
the components of bidegrees $(1,0)$ and $(0,1)$ \cite[Lemma~3.2(a)]{ZZ09}. By
\cite[Lemma~1.9(2),(3)]{CGWZ25}, every ozone automorphism of $B$ is graded and
is conjugation by a nonzero bihomogeneous normal element, so it preserves
every bihomogeneous component. Hence $\operatorname{Oz}(B)$ is the kernel of
the action of $\mathrm{BD}(B)$ on $Z(B)$, and its order is finite and divides
$\operatorname{rk}_{Z(B)}B$ \cite[Theorem~3.12]{CGWZ25}. In particular
$\operatorname{Oz}(B)$ contains no plane interchange, meets the unipotent
subgroups of Theorem~\ref{thm:groups} and Proposition~\ref{prop:further-full-groups}
trivially, and contains no automorphism with a nonzero translation part. By \cite{LWZ}, $\operatorname{Oz}(B)$ is moreover abelian; the
computations below give the groups explicitly.
\end{remark}

So the ozone group lives in the explicit group $\mathrm{BD}(B)$ of
Theorem~\ref{thm:groups}, and only its action on $Z(B)$ remains to be
understood. The torus part depends only on the bidegrees that occur in the
center.

\begin{lemma}\label{lem:oz-torus}
Let $B$ be PI, and let $\Lambda_Z\subseteq\mathbb Z^2$ be the subgroup
generated by the bidegrees $(m,n)$ with $Z(B)_{(m,n)}\ne0$. Then
$[\mathbb Z^2:\Lambda_Z]<\infty$ and
\[
\operatorname{Oz}(B)\cap T=\{aI_{V_x}\oplus bI_{V_y}:\ a^mb^n=1\text{ for all }(m,n)\in\Lambda_Z\}
\cong\operatorname{Hom}(\mathbb Z^2/\Lambda_Z,\kk^\times).
\]
Suppose moreover $\mathrm{BD}(B)^\circ=T$. A class $\gamma\in\Gamma$ contains
an element of $\operatorname{Oz}(B)$ if and only if one, hence every, lift of
$\gamma$ acts by a scalar on each $Z(B)_{(m,n)}$. Writing $\Gamma_Z$ for the set
of such classes,
\begin{equation}\label{eq:oz-order}
|\operatorname{Oz}(B)|=[\mathbb Z^2:\Lambda_Z]\cdot|\Gamma_Z| .
\end{equation}
\end{lemma}

\begin{proof}
Every automorphism preserves $Z(B)$, and $T$ acts on $B$ diagonalizably,
by $a^mb^n$ on $B_{(m,n)}$; hence $Z(B)=\bigoplus Z(B)_{(m,n)}$. Since $B$ is
finite over $Z(B)$ \cite[Corollary~1.2]{SZ94}, $x_1$ satisfies an equation
$x_1^k+c_{k-1}x_1^{k-1}+\cdots+c_0=0$ with $c_i\in Z(B)$. Its component of
bidegree $(k,0)$ is $x_1^k+\sum_i(c_i)_{(k-i,0)}x_1^i=0$, and $x_1^k\ne0$, so
some $Z(B)_{(k-i,0)}$ with $i<k$ is nonzero. In the same way $Z(B)$ has a
nonzero component of bidegree $(0,n)$ with $n>0$, and $\Lambda_Z$ has finite
index. The description of $\operatorname{Oz}(B)\cap T$ is now clear; as
$\mathbb Z^2/\Lambda_Z$ is finite and $\kk$ is algebraically closed of
characteristic zero, the characters of $\mathbb Z^2$ trivial on $\Lambda_Z$
are exactly the pairs $(a,b)$ in the display.

Let $g$ be a lift of $\gamma$. By Corollary~\ref{cor:structure}(i), $g$
commutes with $T$, so it preserves every $Z(B)_{(m,n)}$. If $tg$ fixes $Z(B)$
for some $t=(a,b)\in T$, then $g$ acts on $Z(B)_{(m,n)}$ by $(a^mb^n)^{-1}$.
Conversely, suppose $g$ acts on $Z(B)_{(m,n)}$ by a scalar $c(m,n)$. Since $B$
is a domain, $Z(B)_{\lambda}Z(B)_{\mu}\ne0$ whenever both factors are nonzero,
so $c$ is multiplicative and extends to a character of $\Lambda_Z$, and then,
$\kk^\times$ being divisible, to a character $(m,n)\mapsto a^mb^n$ of
$\mathbb Z^2$. The element $(a,b)^{-1}g$ fixes $Z(B)$. Two lifts differ by an
element of $T$, which acts by scalars on each component. The map
$\operatorname{Oz}(B)\to\Gamma$ has kernel $\operatorname{Oz}(B)\cap T$ and image
$\Gamma_Z$, which gives \eqref{eq:oz-order}.
\end{proof}

\begin{corollary}\label{cor:oz-trivialGamma}
Let $B$ be a PI member of $\mathbb C$, $\mathbb F$ or $\mathbb I$. Then
$\operatorname{Oz}(B)=\operatorname{Oz}(B)\cap T\cong\mathbb Z^2/\Lambda_Z$; in
particular it is a product of at most two cyclic groups and its order is
$[\mathbb Z^2:\Lambda_Z]$.
\end{corollary}

\begin{proof}
Here $\mathrm{BD}(B)=T$ by Theorem~\ref{thm:groups}, and $\operatorname{Oz}(B)$
contains no plane interchange.
\end{proof}

By \cite[Theorem~6.5]{GV-PI}, $\mathbb C(p,h)$ is PI exactly when $3h^2$ is a root of unity.
We determine $\Lambda_Z$ for $\mathbb F$, $\mathbb I$ and $\mathbb C$ below
(Propositions~\ref{prop:oz-FI} and~\ref{prop:oz-C}).

In practice one bounds $\operatorname{Oz}(B)$ from both sides. Suppose $B$ is
graded by an abelian group $G$ and $B_1$ has a basis $b_1,\dots,b_4$ of
homogeneous elements whose degrees generate $G$. Every character $\chi$ of $G$
gives the diagonal automorphism $\varphi_\chi(b_i)=\chi(\deg b_i)b_i$.
\begin{enumerate}
\item If $f\in B$ is nonzero, homogeneous and normal with $fb_i=c_ib_if$ for
all $i$, then conjugation by $f$ is the diagonal map $b_i\mapsto c_ib_i$, and it lies in
$\operatorname{Oz}(B)$. It equals $\varphi_\chi$ for a character $\chi$ with
$\chi(\deg b_i)=c_i$ if and only if $\prod_ic_i^{m_i}=1$ for every $(m_1,\dots,m_4)$ in the
kernel of $\mathbb Z^4\to G$, $e_i\mapsto\deg b_i$. This holds automatically when
$\operatorname{Oz}(B)$ is already known to consist of maps $\varphi_\chi$, but not in
general: in $\mathbb Q(1)$, with the bigrading and the basis $x_1,x_2,y_1\pm iy_2$, conjugation
by $f=x_1$ multiplies $x_1$ by $1$ and $x_2$ by $-1$, although both have degree $(1,0)$; it
represents the class of $\Gamma$ outside $T$ (Proposition~\ref{prop:oz-Q}). If all $c_i=1$,
then $f$ is central.
\item If $z\in Z(B)$ is nonzero and homogeneous, then $\chi(\deg z)=1$ for every
$\varphi_\chi\in\operatorname{Oz}(B)$.
\end{enumerate}
Normal elements give subgroups of $\operatorname{Oz}(B)$, and central elements
give overgroups. When $\operatorname{Oz}(B)$ is known to consist of maps
$\varphi_\chi$, the two bounds meet as soon as enough normal elements are
found. Both statements remain true for homogeneous $f\in Q(B)$ with $fB_1f^{-1}=B_1$ and for
homogeneous $z\in Z(Q(B))$, since $Z(Q(B))$ is the field of fractions of $Z(B)$ \cite{Row80}.

\subsection{General structure}\label{ss:oz-general}
Three facts hold uniformly on the PI locus. The first computes the torus part from the
degree-zero part of the graded ring of fractions, the second places the Nakayama automorphism
in the ozone group, and the third measures the fixed ring of the ozone group.

Let $B$ be PI and suppose that $T_r=\mathrm{BD}(B)^\circ$ is a torus acting diagonally on a
basis of $B_1$, so that $B$ is graded by $\mathbb Z^r$ and the degrees of $B_1$ generate
$\mathbb Z^r$. By Theorem~\ref{thm:groups}(i) and Proposition~\ref{prop:further-full-groups} this
holds for every PI member except $\mathbb L(1,1,h)$, where $\mathrm{BD}(B)^\circ=GL(V_x)\times\kk^\times$;
that case is treated in Remark~\ref{rem:oz-special}(iv). Put $\Gamma=\mathrm{BD}(B)/T_r$, and let
$\Gamma_Z$ be the image of $\operatorname{Oz}(B)$ in $\Gamma$. Let $S$ be the
set of nonzero homogeneous elements of $Z(B)$ and $Q^h=BS^{-1}$, a $\mathbb Z^r$-graded ring;
write $Q_0$ and $Z_0$ for the components of degree zero of $Q^h$ and of its center.

\begin{theorem}\label{thm:oz-lattice}
Every nonzero homogeneous element of $Q^h$ is a unit, $Z(Q^h)=Z(B)S^{-1}$, $Z_0$ is a field,
$Q_0$ is a division ring finite-dimensional over $Z_0$, and
\[
|\operatorname{Oz}(B)\cap T_r|=[\mathbb Z^r:\Lambda_Z]=\frac{(\operatorname{PIdeg}B)^2}{[Q_0:Z_0]},
\qquad
|\operatorname{Oz}(B)|=\frac{(\operatorname{PIdeg}B)^2\,|\Gamma_Z|}{[Q_0:Z_0]} .
\]
\end{theorem}

\begin{proof}
Let $b\in B$ be homogeneous and nonzero. As in the proof of Lemma~\ref{lem:oz-torus}, $b$ is
integral over $Z(B)$, and taking homogeneous components we get a relation
$b^n+z_{n-1}b^{n-1}+\dots+z_0=0$ with $z_i\in Z(B)$ homogeneous; for $n$ minimal, $z_0\ne0$
because $B$ is a domain. Then $b(b^{n-1}+\dots+z_1)=-z_0\in S$, so $b$ is a unit of $Q^h$. If
$bs^{-1}$ is central, so is $b$; hence $Z(Q^h)=Z(B)S^{-1}$, whose homogeneous elements are
units and whose degrees form $\Lambda_Z$. In particular $Z_0$ is a field, $Q_0$ is a division
ring, and for every $d\in\mathbb Z^r$ the component $Q^h_d$ equals $Q_0u_d$ for any homogeneous
unit $u_d$ of degree $d$, which exists since the degrees of $B_1$ generate $\mathbb Z^r$.

Fix homogeneous central units $z_\lambda$ of degree $\lambda\in\Lambda_Z$ and representatives
$d_1,\dots,d_N$ of $\mathbb Z^r/\Lambda_Z$. Then $Z(Q^h)=\bigoplus_\lambda Z_0z_\lambda$ and
\[
Q^h=\bigoplus_{i=1}^N\ \bigoplus_{\lambda\in\Lambda_Z}Q_0z_\lambda u_{d_i}
   =\bigoplus_{i=1}^N\bigl(Z(Q^h)\,Q_0\bigr)u_{d_i},
\]
the sums being direct by degrees. Since $Z(Q^h)Q_0=\bigoplus_\lambda z_\lambda Q_0$, a basis of
$Q_0$ over $Z_0$ is a basis of $Z(Q^h)Q_0$ over $Z(Q^h)$, and $Q^h$ is free over $Z(Q^h)$ of rank
$N\,[Q_0:Z_0]$. Finally $Q^h\otimes_{Z(Q^h)}\operatorname{Frac}Z(Q^h)$ is a domain of finite
dimension over the field $\operatorname{Frac}Z(B)$, hence a division ring containing $B$; so it
is $Q(B)$, with center $\operatorname{Frac}Z(B)=Z(Q(B))$, and its dimension over the center is
$(\operatorname{PIdeg}B)^2=N[Q_0:Z_0]$. The first formula follows because the
argument of Lemma~\ref{lem:oz-torus}, which works for any $r$, identifies
$\operatorname{Oz}(B)\cap T_r$ with the characters of $\mathbb Z^r/\Lambda_Z$, a group of order $N$; the second from $|\operatorname{Oz}(B)|=
|\operatorname{Oz}(B)\cap T_r|\cdot|\Gamma_Z|$.
\end{proof}

The proof of the first formula uses only that $T_r$ acts diagonally on a basis of $B_1$ whose
degrees generate $\mathbb Z^r$, not that $T_r$ is the identity component. In $\mathbb L(1,1,h)$ it
applies to the torus $T$, with $Q_0$ and $Z_0$ taken for the bigrading, and
$|\operatorname{Oz}(B)|=|\operatorname{Oz}(B)\cap T|\cdot[\operatorname{Oz}(B):\operatorname{Oz}(B)\cap T]$,
the index being two by Remark~\ref{rem:oz-special}(iv); we do not use the second formula there.

This is the graded form of the fundamental equality for valued division algebras. It
explains the shape of the formulas below. For $\mathbb D$ and $\mathbb G$,
Proposition~\ref{prop:oz-DG} is the case $[Q_0:Z_0]=\operatorname{ord}(p^2)^2\,|\Gamma_Z|$. In the crossed
product models of Lemma~\ref{lem:crossed}, $(\operatorname{PIdeg}B)^2=|\Pi|^2(\operatorname{PIdeg}C)^2$,
and comparing with Lemma~\ref{lem:crossed}(ii) gives
$[Q_0:Z_0]=|\Pi|^2[L:L_0]/[\mathbb Z^r:\deg\mathcal A]$, where $L$ is the group of monomials of
degree zero in $\mathcal A$ modulo scalars and $L_0$ its subgroup of central ones. So
the torus part of $\operatorname{Oz}(B)$ is governed by an algebra of transcendence degree
$4-r$, and the case distinctions modulo $4$ in $\mathbb M$, $\mathbb N$, $\mathbb P$ come from
the commutation scalar of the two degree-zero monomials $\theta_x,\theta_y$.

\begin{proposition}\label{prop:oz-GammaZ}
Suppose $\mathrm{BD}(B)^\circ=T_r$, and let $\Gamma^{\mathrm{triv}}\subseteq\Gamma$ be the subgroup of
classes whose lifts commute with $T_r$, equivalently, that act trivially on the character
lattice $\mathbb Z^r$ of $T_r$. Then $\Gamma_Z\subseteq\Gamma^{\mathrm{triv}}$, and a class
$\gamma\in\Gamma^{\mathrm{triv}}$ with lift $g$ lies in $\Gamma_Z$ if and only if $g$ fixes $Z_0$
pointwise.
\end{proposition}

\begin{proof}
Two lifts of a class differ by an element of the abelian group $T_r$, so whether they commute with
$T_r$ depends only on the class; and conjugation by $g$ is the identity on the torus $T_r$ exactly
when it acts trivially on its characters. An element $g\in\mathrm{BD}(B)$ normalizes $T_r$, so it
acts on $\mathbb Z^r$ and maps $B_\lambda$ onto $B_{g\cdot\lambda}$. If $tg\in\operatorname{Oz}(B)$
with $t\in T_r$, then $tg$ fixes every nonzero element of $Z(B)_\lambda$, so $g\cdot\lambda=\lambda$
for $\lambda\in\Lambda_Z$. As $\Lambda_Z$ has finite index in $\mathbb Z^r$ (proof of
Theorem~\ref{thm:oz-lattice}), an automorphism of $\mathbb Z^r$ that fixes $\Lambda_Z$ is the
identity. Hence $\Gamma_Z\subseteq\Gamma^{\mathrm{triv}}$.

Now let $\gamma\in\Gamma^{\mathrm{triv}}$. If $tg\in\operatorname{Oz}(B)$ with $t\in T_r$, then $tg$
fixes $Z(Q^h)\supseteq Z_0$, and $t$ is trivial on $Z_0$. Conversely, suppose $g$ fixes $Z_0$. For $\lambda\in\Lambda_Z$ the space
$Z(Q^h)_\lambda=Z_0z_\lambda$ is preserved by $g$, so $g(z_\lambda)=\varphi_\lambda z_\lambda$ with
$\varphi_\lambda\in Z_0^\times$. Since $\Gamma$ is finite, $g^k\in T_r$ for some $k\ge1$, and
then $\varphi_\lambda^k=\prod_{i<k}g^i(\varphi_\lambda)$ is a scalar. So $\varphi_\lambda$ is
algebraic over $\kk$; as $Z_0$ is a field finitely generated over the algebraically closed
field $\kk$, $\varphi_\lambda\in\kk^\times$. The map $\lambda\mapsto\varphi_\lambda$ is a
character of $\Lambda_Z$; extend it to $t\in T_r$. Then $t^{-1}g$ fixes $Z(Q^h)$, hence $Z(B)$.
\end{proof}

So $\Gamma_Z$ is the kernel of the action of $\Gamma^{\mathrm{triv}}$ on the field $Z_0$. In the
crossed product models this recovers Lemma~\ref{lem:crossed}(iii), since $Z_0=F_0^\Pi$ there.
The restriction to $\Gamma^{\mathrm{triv}}$ is needed. In $\mathbb L(-1,1,1)$ the relations are
$x_2x_1=-x_1x_2$, $y_2y_1=-y_1y_2$, $y_1x_s=x_sy_2$, $y_2x_s=x_sy_1$, and the interchange $\tau$ of
$x_1$ and $x_2$ fixing $y_1,y_2$ is a graded automorphism, which does not commute with $T_3$. By the
PBW basis, the elements of $B$ of degree $(a,b,c)$ for $T_3$ form $x_1^ax_2^b(A_y)_c$, so every
element of $Q_0$ is $x_1^ax_2^b\,PR^{-1}(x_1^ax_2^b)^{-1}$ with $P,R\in(A_y)_c$. Since $PR^{-1}$ lies in
$\kk(u)$, $u=y_1^{-1}y_2$, and conjugation by $y_1$, $x_1$, $x_2$ maps $u$ to $-u$, $u^{-1}$, $u^{-1}$, we get
$Q_0\subseteq\kk(u)$, and $\tau$ fixes $Q_0\supseteq Z_0$. But $x_1^2$ is central and $\tau(x_1^2)=x_2^2$
is not a multiple of $x_1^2$, so no element of $\tau T_3$ fixes $Z(B)$; compare
Remark~\ref{rem:oz-special}(iv).

The parameter $h$ enters all families except $\mathbb N$ only as a common factor of the mixed
relations: $\Sigma=h\Sigma_0$ with $\Sigma_0$ and the plane relations independent of $h$.

\begin{proposition}\label{prop:oz-twist}
Let $B(h)$ and $B(h')$ be members of the same family, other than $\mathbb N$, with the same
remaining parameters, and put $\lambda=h'/h$. Then $B(h')$ is the twist of $B(h)$ by the
bicharacter $\bigl((m,n),(m',n')\bigr)\mapsto\lambda^{nm'}$. Consequently, if both are PI,
\begin{enumerate}
\item $\mathrm{BD}(B(h))=\mathrm{BD}(B(h'))$, and $Q_0$ and $Z_0$, with the action of
$\mathrm{BD}$ on them, are the same for $B(h)$ and $B(h')$; in particular
$\Gamma^{\mathrm{triv}}$ and $\Gamma_Z$ do not depend on $h$;
\item $(\operatorname{PIdeg}B(h))^2/|\operatorname{Oz}(B(h))\cap T_r|=[Q_0:Z_0]$ does not depend
on $h$.
\end{enumerate}
\end{proposition}

\begin{proof}
On bihomogeneous elements put $a*b=\lambda^{n(a)m(b)}ab$, where $a$ has bidegree
$(m(a),n(a))$. This product is associative because the exponent is bilinear. Since
$y_i*x_s=\lambda y_ix_s$, $x_t*y_j=x_ty_j$ and the products inside each plane are unchanged,
the twisted algebra satisfies the relations of $B(h')$; it has the same Hilbert series, so it is
$B(h')$. Twisting commutes with the localization at homogeneous elements, and on $Q_0$ the
factor is $\lambda^{0}=1$; an element $z$ of degree zero is central for $*$ exactly when it is
central for the original product, because $z*q=zq$ and $q*z=qz$. Graded automorphisms in
$\mathrm{BD}$ preserve bidegrees and so are automorphisms of both algebras, acting on $Q_0$ in
the same way; by symmetry $\mathrm{BD}(B(h))=\mathrm{BD}(B(h'))$, so $\mathrm{BD}^\circ$, $\Gamma$
and $\Gamma^{\mathrm{triv}}$ are the same for both algebras. Now (i) follows with
Proposition~\ref{prop:oz-GammaZ}, and (ii) from
Theorem~\ref{thm:oz-lattice}.
\end{proof}

The formulas of this section are compatible with this: the component classes in $\mathbb M$,
$\mathbb O$, $\mathbb P$, $\mathbb W$, $\mathbb Z$ depend only on $(1+r)/(1-r)$ or
$(1+ir)/(1-ir)$, and for instance $(\operatorname{PIdeg}\mathbb S)^2/|\operatorname{Oz}\cap T|=16$
and $(\operatorname{PIdeg}\mathbb M)^2/|\operatorname{Oz}\cap T|=4\operatorname{ord}\bigl((\rho_1/\rho_2)^2\bigr)^2$.
For $\mathbb C$, Proposition~\ref{prop:oz-twist} determines the PI degree
(Corollary~\ref{cor:C-pideg}).

\begin{proposition}\label{prop:oz-nak}
For every PI member $B$ the Nakayama automorphism $\nu$ of Table~\ref{tab:nak} lies in
$\operatorname{Oz}(B)$. In $\mathbb E$, $\mathbb J$, $\mathbb K$, $\mathbb Q$, $\mathbb R$,
$\mathbb T$, $\mathbb U$, $\mathbb V$ its class generates $\Gamma\cong C_2$, so $\Gamma_Z=\Gamma$.
\end{proposition}

\begin{proof}
The first statement is \cite[Proposition~4.4]{BZ08}; see also \cite{CGWZ25}. In the eight
families listed, $N_x$ or $N_y$ in Table~\ref{tab:nak} is a scalar multiple of $J$, $S$ or
$\sm{0&1\\f&0}$, or (in $\mathbb V$) of $\sm{-1&1\\0&1}$, and comparing with
Table~\ref{tab:groups} shows that $\nu$ lies in the class of the generator of $\Gamma$; for
instance in $\mathbb T$, $N_x=-\frac1{4h^2}S$ and $N_y=-4h^2$, so $\nu$ is
$(x_2,x_1\mid y_1,y_2)$ up to $T$.
\end{proof}

\begin{remark}\label{rem:oz-nak-check}
Proposition~\ref{prop:oz-nak} is independent of the computations of this section, since $\nu$
comes from the formula of \cite{ZVZ}, and it is a check on them. In each family below $\nu$
lies in the group found. When $\nu=(\alpha,\beta)$ is in $T$: in $\mathbb B$,
$(-h^{-2},-h^2)\in\mu_m^2$; in $\mathbb M$, $(-\kappa^{-1},\kappa)$; in $\mathbb N$ and
$\mathbb P$, $(-\kappa^{-1},-\kappa)$; in $\mathbb O$, $\mathbb W$, $\mathbb Z$,
$(\kappa^{-1},\kappa)$, which satisfies $a^{2n}=(ab)^n=1$, $a^n=b^{2n}=1$ and $a^{2n}=b^n=1$
respectively; in $\mathbb S$, $(-\zeta^{-1},-\zeta)$; in $\mathbb F$,
$(\sigma^{-1},\sigma)$, and in $\mathbb I$, $(\sigma,\sigma^{-1})$, with $\sigma$ as in
Proposition~\ref{prop:oz-FI}; in
$\mathbb C$, $(p\lambda^{-2},p^2\lambda^2)$, with $ab=1$ and $a^{3k}=1$. When $\nu\notin T$:
in $\mathbb T$, $\nu=(\zeta^{-2},-\zeta)\,c$, and in $\mathbb E$, $\nu=(s^{-2},-s)\,c$, with
$c$ as in Propositions~\ref{prop:oz-TU} and~\ref{prop:oz-EJ}. In the families where $\nu$ is a
scalar on each plane and the torus part is a square group
($\mathbb B,\mathbb F,\mathbb I,\mathbb M,\mathbb N,\mathbb P,\mathbb S$, and $\mathbb O$,
$\mathbb W$, $\mathbb Z$ with $o$ even), one observes $\operatorname{Oz}(B)\cap T=\mu_m^2$ with
$m=\operatorname{lcm}(2,\operatorname{ord}\beta)$, where $\beta$ is the scalar of $\nu$ on $V_y$.
We do not know a direct reason for this.
\end{remark}

\begin{proposition}\label{prop:oz-fixed-degree}
Let $B$ be PI and $G=\operatorname{Oz}(B)$. Then
$Q(B)^G=B^GZ(B)^{-1}$ and
\[
[Q(B)^G:Z(Q(B))]=\frac{(\operatorname{PIdeg}B)^2}{|G|}=\frac{[Q_0:Z_0]}{|\Gamma_Z|},
\]
the second equality when $\mathrm{BD}(B)^\circ$ is a torus. In particular $Z(B)\ne B^G$ unless $|G|=(\operatorname{PIdeg}B)^2$. For $\mathbb D$ and
$\mathbb G$ the degree is $\operatorname{ord}(p^2)^2$, for $\mathbb S$ it is $4$, and
for $\mathbb M$ it is $2\operatorname{ord}\bigl((\rho_1/\rho_2)^2\bigr)^2$.
\end{proposition}

\begin{proof}
$G$ is finite abelian \cite{LWZ} and acts faithfully on $Q(B)$, so the character argument in
the proof of Corollary~\ref{cor:S-fixed}(iii) gives $[Q(B):Q(B)^G]=|G|$, and
$Q(B)^G=B^GZ(B)^{-1}$ as there. Theorem~\ref{thm:oz-lattice} gives the second expression. For
$\mathbb D,\mathbb G$ use Proposition~\ref{prop:oz-DG}; for $\mathbb S$ see
Corollary~\ref{cor:S-fixed}. For $\mathbb M$, Lemma~\ref{lem:M-model} gives
$\operatorname{PIdeg}B=|\Pi|\operatorname{PIdeg}C=4n_2n_3$, and
$|\operatorname{Oz}(B)|=2m^2=8n_2^2$ by Proposition~\ref{prop:oz-M}.
\end{proof}

\begin{remark}\label{rem:oz-gorenstein}
If $B$ is PI and Calabi--Yau, the ozone group acts with trivial homological determinant
\cite{LWZ}. It is a finite group of graded automorphisms (Remark~\ref{rem:ozone-bd}), so
$B^{\operatorname{Oz}(B)}$ is AS-Gorenstein by \cite[Theorem~3.3]{JZ00}. This applies to the
PI members of Table~\ref{tab:cy}. For instance, in $\mathbb S$ with $4h^2=-1$ we have $m=2$,
and the commutative ring $B^{\operatorname{Oz}(B)}=R_xR_y$ of Corollary~\ref{cor:S-fixed} is a
tensor product of two copies of the invariants of $\mu_4$ acting on $\kk[s,t]$ with weights
$(1,-1)$, singularities of type $A_3$.
\end{remark}

\subsection{Families treated with normal elements}\label{ss:oz-normal}
In these families $\operatorname{Oz}(B)$ is bounded below by conjugations by normal elements and above by central elements, as explained in Section~\ref{ss:oz-red}.

\subsubsection*{The family $\mathbb S$}\label{ss:oz-S}
For $\mathbb S$ the two bounds meet with elements of degree two.

\begin{proposition}\label{prop:oz-S}
Let $\varepsilon=2h$ be a root of unity, so that $\mathbb S(h)$ is PI
\cite{GV-PI}, put $\zeta=\varepsilon^2=4h^2$, and let
\[
m=\operatorname{lcm}\bigl(2,\operatorname{ord}\zeta\bigr)=2\operatorname{ord}(16h^4).
\]
In the basis $u_\pm=x_1\pm x_2$, $v_\pm=y_1\pm y_2$ of $B_1$,
\[
\operatorname{Oz}(\mathbb S(h))=\bigl\{u_+\mapsto au_+,\ u_-\mapsto\alpha au_-,\
v_+\mapsto bv_+,\ v_-\mapsto\beta bv_-:\ a^m=b^m=1,\ \alpha,\beta=\pm1\bigr\},
\]
so $\operatorname{Oz}(\mathbb S(h))\cong(\mathbb Z/m)^2\times(\mathbb Z/2)^2$
has order $4m^2$. In particular
$\operatorname{Oz}(\mathbb S(\tfrac12))\cong C_2^4$, and the involution
$X\leftrightarrow Y$ of Corollary~\ref{cor:full-s} lies outside it.
\end{proposition}

\begin{proof}
Since $\Sigma=hS_0$ with $S_0=\mathbf 1\mathbf 1^T-2I_4$, the mixed relations
read $y_ix_s=h\,(u_+v_+-2x_sy_i)$. For $u=\sum_sc_sx_s$ and $v=\sum_id_iy_i$
this gives $vu=h\bigl((\sum_sc_s)(\sum_id_i)\,u_+v_+-2uv\bigr)$, and the plane
relation $x_2x_1+x_1x_2=0$ is $u_+^2-u_-^2=0$. Hence $\mathbb S(h)$ is
presented by
\begin{equation}\label{eq:S-uv}
\begin{aligned}
u_+^2&=u_-^2, & v_+^2&=v_-^2, & v_+u_+&=\varepsilon u_+v_+,\\
v_+u_-&=-\varepsilon u_-v_+, & v_-u_+&=-\varepsilon u_+v_-, & v_-u_-&=-\varepsilon u_-v_- .
\end{aligned}
\end{equation}
These relations are homogeneous for $G=\mathbb Z^2\times(\mathbb Z/2)^2$ with
$\deg u_+=(1,0,0,0)$, $\deg u_-=(1,0,1,0)$, $\deg v_+=(0,1,0,0)$,
$\deg v_-=(0,1,0,1)$, and the character $(a,\alpha,b,\beta)$ of $G$ gives the
map in the statement. By Theorem~\ref{thm:groups} and
Corollary~\ref{cor:structure}(ii), $\mathrm{BD}(\mathbb S(h))$ is generated by
$T$, $(x_2,x_1\mid y_1,y_2)$ and $(x_1,x_2\mid y_2,y_1)$, which are the
characters $(a,1,b,1)$, $(1,-1,1,1)$ and $(1,1,1,-1)$. So
$\mathrm{BD}(\mathbb S(h))$ is the character group of $G$, and by
Remark~\ref{rem:ozone-bd} every ozone automorphism is some $\varphi_\chi$.

Let $f\in A_x$ be homogeneous of degree $(d,0,s,0)$ and $g\in A_y$ of degree
$(0,e,0,t)$. Applying \eqref{eq:S-uv} letter by letter,
\begin{equation}\label{eq:S-comm}
\begin{aligned}
v_+f&=\varepsilon^d(-1)^sfv_+, & v_-f&=(-\varepsilon)^dfv_-,\\
gu_+&=\varepsilon^e(-1)^tu_+g, & gu_-&=(-\varepsilon)^eu_-g .
\end{aligned}
\end{equation}
In $A_x=\kk_{-1}[x_1,x_2]$ the squares $x_1^2,x_2^2$ are central and $x_1x_2$
anticommutes with $x_1,x_2$. The elements
\[
w_x=x_1^2+x_2^2=u_+^2,\qquad M_x=x_1^2-x_2^2=\tfrac12(u_+u_-+u_-u_+),\qquad
N_x=x_1x_2=\tfrac14(u_-u_+-u_+u_-)
\]
have degrees $(2,0,0,0)$, $(2,0,1,0)$, $(2,0,1,0)$, and $w_y,M_y,N_y$ are
defined in the same way. By \eqref{eq:S-comm} all six are normal in $B$. Their conjugations lie in
$\operatorname{Oz}(\mathbb S(h))$, which consists of maps $\varphi_\chi$, so by (i) above they are the characters $(a,\alpha,b,\beta)$
\[
\begin{array}{lll}
w_x:\ (1,1,\zeta^{-1},1), & M_x:\ (1,1,-\zeta^{-1},-1), & N_x:\ (-1,1,-\zeta^{-1},-1),\\
w_y:\ (\zeta,1,1,1), & M_y:\ (-\zeta,-1,1,1), & N_y:\ (-\zeta,-1,-1,1).
\end{array}
\]
The quotients $N_xM_x^{-1}$, $N_yM_y^{-1}$, $M_xw_x^{-1}$, $M_yw_y^{-1}$ give
$(-1,1,1,1)$, $(1,1,-1,1)$, $(1,1,-1,-1)$, $(-1,-1,1,1)$, which generate all
four sign coordinates, and $w_y$, $w_x$ give $a=\zeta$ and $b=\zeta^{-1}$.
Since $\langle-1,\zeta\rangle=\mu_m$, $\operatorname{Oz}(\mathbb S(h))$
contains the group in the statement.

For the other inclusion let $n=\operatorname{ord}\zeta$. The elements
$w_x^n$ and $w_y^n$ have trivial character, so they are central, of degrees
$(2n,0,0,0)$ and $(0,2n,0,0)$; by (ii), $a^{2n}=b^{2n}=1$. If $n$ is odd,
$m=2n$ and we are done. If $n$ is even, $m=n$ and $\zeta^{n/2}=-1$. Then
\[
z=w_x^{n/2}\,N_yM_y\,w_y^{\,n-2}
\]
has character
$(1,1,-1,1)\cdot(\zeta^2,1,-1,1)\cdot(\zeta^{n-2},1,1,1)=(1,1,1,1)$, so it is
central, and its degree is $(n,2n,0,0)$. With $b^{2n}=1$, (ii) gives $a^n=1$.
The symmetric element $w_y^{n/2}N_xM_xw_x^{\,n-2}$ gives $b^n=1$.
\end{proof}

By \cite[Theorem~3.12]{CGWZ25}, $4m^2$ divides $(\operatorname{PIdeg}\mathbb S(h))^2$,
which can be compared with the PI degree computed in \cite{GV-PI}.

\subsubsection*{The families $\mathbb Q$, $\mathbb R$, $\mathbb V$}\label{ss:oz-QRV}
In $\mathbb S$ all of $\mathrm{BD}(B)$ is diagonal in a suitable basis. In
$\mathbb Q$ it is not, and the nontrivial class of $\Gamma$ is realized by a
normal generator; the torus part needs a normal element of bidegree $(1,2)$.
The family $\mathbb Q(h)$ is given by
\begin{equation}\label{eq:Q-rel}
\begin{aligned}
x_2x_1&=-x_1x_2, & y_1x_1&=h\,x_1y_2, & y_1x_2&=h\,(x_1y_1+x_2y_1+x_1y_2),\\
y_2y_1&=-y_1y_2, & y_2x_1&=-h\,x_1y_1, & y_2x_2&=h\,(x_1y_1-x_1y_2+x_2y_2),
\end{aligned}
\end{equation}
and it is PI exactly when $h$ is a root of unity \cite{GV-PI}.

\begin{proposition}\label{prop:oz-Q}
Let $h$ be a root of unity of order $\ell$, put $n=\operatorname{ord}(h^2)$ and
$L=\operatorname{lcm}(2,\ell)$, and let $c$ be conjugation by $x_1$:
\[
c=(x_1,\,-x_2\mid -h^{-1}y_2,\,h^{-1}y_1).
\]
Then
\[
\operatorname{Oz}(\mathbb Q(h))=\bigl\{aI_{V_x}\oplus bI_{V_y}:\ a\in\mu_n,\ b\in\mu_L\bigr\}\sqcup
\bigl\{aI_{V_x}\oplus bI_{V_y}:\ a\in\mu_n,\ b\in\mu_L\bigr\}\,c ,
\]
an abelian group of order $L^2$, with $c^2=I_{V_x}\oplus(-h^{-2})I_{V_y}$.
\end{proposition}

\begin{proof}
By \eqref{eq:Q-rel}, $x_1$ is normal and conjugation by it is $c$, which lies
in the nontrivial class $(x_1,-x_2\mid y_2,-y_1)$ of $\Gamma$
(Table~\ref{tab:groups}). So $\Gamma_Z=\Gamma$, and by \eqref{eq:oz-order} it
remains to show $\operatorname{Oz}(B)\cap T=\mu_n\times\mu_L$.

Put $w=y_1^2+y_2^2$, $M=y_1^2-y_2^2$ and $N=y_1y_2$. In $A_y$, $w$ and $M$ are
central and $N$ anticommutes with $y_1,y_2$. Write \eqref{eq:Q-rel} as
$y_ix_1=h\,x_1v_i$ and $y_ix_2=h\,x_2y_i+h\,x_1u_i$, with $v_1=y_2$, $v_2=-y_1$,
$u_1=y_1+y_2$, $u_2=y_1-y_2$. Then $y_1^2x_1=h^2x_1y_2^2$, $y_2^2x_1=h^2x_1y_1^2$,
$Nx_1=h^2x_1N$, and
\begin{align*}
y_i^2x_2&=h^2x_2y_i^2+h^2x_1(u_iy_i+v_iu_i), & u_1y_1+v_1u_1&=w-2N,\quad u_2y_2+v_2u_2=2N-w,\\
y_1y_2x_2&=h^2x_2N+h^2x_1(u_1y_2+v_1u_2), & u_1y_2+v_1u_2&=0 .
\end{align*}
Hence
\begin{equation}\label{eq:Q-wMN}
\begin{aligned}
wx_s&=h^2x_sw, & Nx_s&=h^2x_sN, & Mx_1&=-h^2x_1M, & Mx_2&=h^2x_2M+h^2x_1(2w-4N).
\end{aligned}
\end{equation}
So $w$ and $N$ are normal, with conjugations $(h^2,1)$ and $(h^2,-1)$ in $T$.
Let
\[
\Omega=x_1(w-2N)+x_2M .
\]
By \eqref{eq:Q-wMN} and $x_2x_1=-x_1x_2$,
\begin{align*}
\Omega x_1&=h^2x_1^2(w-2N)-h^2x_2x_1M=h^2x_1\Omega,\\
\Omega x_2&=h^2x_1x_2(w-2N)+h^2x_2^2M+h^2x_2x_1(2w-4N)=h^2x_2\Omega .
\end{align*}
For the $y_i$, using that $w,M$ are central in $A_y$ and $N$ anticommutes with $y_i$,
\begin{align*}
y_i\Omega-h\,\Omega y_i=h\,x_1\bigl((w+2N)v_i+Mu_i-(w-2N)y_i\bigr),
\end{align*}
and the bracket is $2y_1^2y_2-2y_1y_2^2+2y_1y_2y_1+2y_1y_2^2=0$ for $i=1$ and
$-2y_1y_2^2-2y_1^2y_2+2y_1^2y_2+2y_1y_2^2=0$ for $i=2$. So $\Omega$ is normal,
with conjugation $(h^2,h^{-1})\in T$.

The conjugations by $w$, $Nw^{-1}$ and $\Omega w^{-1}$ are $(h^2,1)$, $(1,-1)$ and
$(1,h^{-1})$, which generate $\mu_n\times\mu_L$, since $\langle-1,h\rangle=\mu_L$.
For the other inclusion, $w^n$ has trivial conjugation, so it is central of
bidegree $(0,2n)$, and $b^{2n}=1$. If $\ell$ is odd, then $n=\ell$, $L=2\ell$,
and $\Omega^\ell$ is central of bidegree $(\ell,2\ell)$, which gives $a^\ell=1$.
If $\ell$ is even, then $n=\ell/2$, $L=\ell=2n$ and $h^{n}=-1$; the element
$\Omega^nw^{n-1}N$ has conjugation $(1,-1)(h^{2n-2},1)(h^2,-1)=(1,1)$, so it is
central, of bidegree $(n,4n)$, and $a^n=1$. In both cases
$\operatorname{Oz}(B)\cap T\subseteq\mu_n\times\mu_L$.

Finally $T$ is central in $\mathrm{BD}(B)$, so the group is abelian, and
$2nL=L^2$ in both cases.
\end{proof}

The families $\mathbb R$ and $\mathbb V$ behave in the same way; again the
nontrivial class of $\Gamma$ is realized by a normal element, now of bidegree
$(1,1)$ in $\mathbb R$ and $(1,2)$ in $\mathbb V$. Their relations are
\begin{equation}\label{eq:R-rel}
\mathbb R:\quad
\begin{aligned}
x_2x_1&=-x_1x_2, & y_1x_1&=h\,(x_1y_1+x_2y_1+x_1y_2), & y_1x_2&=h\,x_1y_2,\\
y_2y_1&=-y_1y_2, & y_2x_1&=h\,x_2y_1, & y_2x_2&=h\,(-x_2y_1-x_1y_2+x_2y_2),
\end{aligned}
\end{equation}
\begin{equation}\label{eq:V-rel}
\mathbb V:\quad
\begin{aligned}
x_2x_1&=x_1x_2, & y_1x_1&=h\,(x_2y_1+x_1y_2), & y_1x_2&=h\,x_2y_1,\\
y_2y_1&=-y_1y_2, & y_2x_1&=h\,(-x_1y_1+x_2y_1), & y_2x_2&=h\,x_2y_2,
\end{aligned}
\end{equation}
and both are PI exactly when $h$ is a root of unity \cite{GV-PI}.

\begin{proposition}\label{prop:oz-RV}
Let $h$ be a root of unity, with $\ell$, $n$ and $L$ as in
Proposition~\ref{prop:oz-Q}.
\begin{enumerate}
\item $\operatorname{Oz}(\mathbb R(h))=H_R\sqcup H_R\,c_R$, where
$H_R=\{aI_{V_x}\oplus bI_{V_y}: a\in\mu_L,\ ab\in\mu_n\}$ and
$c_R=(h\,x_2,\,-h\,x_1\mid -h^{-1}y_2,\,h^{-1}y_1)$ is conjugation by
$\Theta_R=x_2y_1+x_1y_2$.
\item $\operatorname{Oz}(\mathbb V(h))=H_V\sqcup H_V\,c_V$, where
$H_V=\{aI_{V_x}\oplus bI_{V_y}: a\in\mu_n,\ b\in\mu_L\}$ and
$c_V=(-h^2(x_1-x_2),\,h^2x_2\mid -h^{-1}y_2,\,h^{-1}y_1)$ is conjugation by
$\Theta_V=x_1(y_1^2-y_2^2)-x_2(y_1^2+y_1y_2)$.
\end{enumerate}
In both cases $\operatorname{Oz}$ is abelian of order $L^2$.
\end{proposition}

\begin{proof}
(i) Put $\ell_1=y_1+y_2$, $\ell_2=y_1-y_2$ and $\Omega=x_1\ell_1+x_2\ell_2$. From
\eqref{eq:R-rel},
\begin{align*}
\ell_1x_1&=h\,(x_1\ell_1+2x_2y_1), & \ell_2x_1&=h\,x_1\ell_1, &
\ell_1x_2&=-h\,x_2\ell_2, & \ell_2x_2&=h\,(2x_1y_2+x_2\ell_2),
\end{align*}
so, using $x_2x_1=-x_1x_2$, $2y_1-\ell_1=\ell_2$ and $\ell_2+2y_2=\ell_1$,
\begin{align*}
\Omega x_1&=h\,x_1^2\ell_1+h\,x_1x_2(2y_1-\ell_1)=h\,x_1\Omega,\\
\Omega x_2&=-h\,x_1x_2\ell_2-2h\,x_1x_2y_2+h\,x_2^2\ell_2=h\,x_2\Omega .
\end{align*}
Also $y_1\Omega=h\bigl(x_1(\ell_1^2+y_2\ell_2)+x_2y_1\ell_1\bigr)$ and
$y_2\Omega=h\bigl(-x_1y_2\ell_2+x_2(y_1\ell_1-\ell_2^2)\bigr)$; in $A_y$ one has
$\ell_1^2+y_2\ell_2=y_1^2-y_1y_2=\ell_1y_1$, $y_1\ell_1=y_1^2+y_1y_2=\ell_2y_1$,
$-y_2\ell_2=y_1y_2+y_2^2=\ell_1y_2$ and $y_1\ell_1-\ell_2^2=y_1y_2-y_2^2=\ell_2y_2$.
Hence $y_i\Omega=h\,\Omega y_i$, and $\Omega$ is normal with conjugation
$(h,h^{-1})\in T$. For $\Theta_R$,
\begin{align*}
\Theta_Rx_1&=h\,(x_2x_1y_1+x_2^2y_1+x_2x_1y_2+x_1x_2y_1)=h\,x_2\Theta_R,\\
\Theta_Rx_2&=h\,(x_2x_1y_2-x_1x_2y_1-x_1^2y_2+x_1x_2y_2)=-h\,x_1\Theta_R,\\
-h^{-1}y_2\Theta_R&=x_2y_1^2+x_1y_2y_1=\Theta_Ry_1,\qquad
h^{-1}y_1\Theta_R=x_2y_1y_2+x_1y_2^2=\Theta_Ry_2 ,
\end{align*}
so conjugation by $\Theta_R$ is $c_R$, which lies in the class
$(x_2,-x_1\mid y_2,-y_1)$; and $c_R^2=(-h^2)I_{V_x}\oplus(-h^{-2})I_{V_y}$.
Finally $w_x=x_1^2+x_2^2$ commutes with $x_1,x_2$. Writing \eqref{eq:blocks} as
$Yx_s=h\sum_tE_{st}x_tY$ with $E_{11}=\sm{1&1\\0&0}$, $E_{12}=\sm{1&0\\1&0}$,
$E_{21}=\sm{0&1\\0&-1}$, $E_{22}=\sm{0&0\\-1&1}$,
\[
Yw_x=h^2\sum_{t,u}x_tx_u\,(E_{1t}E_{1u}+E_{2t}E_{2u})\,Y ,
\]
and $E_{11}^2+E_{21}^2=E_{12}^2+E_{22}^2=I$,
$E_{11}E_{12}+E_{21}E_{22}=E_{12}E_{11}+E_{22}E_{21}=\sm{1&1\\1&-1}$. So
$Yw_x=h^2w_xY$, and $w_x$ is normal with conjugation $(1,h^{-2})$.

In coordinates $(a,ab)$ the conjugations by $\Omega$, $\Theta_R^2$ and $w_x$ are
$(h,1)$, $(-h^2,1)$ and $(1,h^{-2})$, which generate $\mu_L\times\mu_n$; so
$H_R\subseteq\operatorname{Oz}$. Conversely, $w_x^n$ is central of bidegree
$(2n,0)$ and $2n=L$, so $a^L=1$. If $\ell$ is odd, $\Omega^\ell$ is central of
bidegree $(\ell,\ell)$ and $(ab)^n=1$. If $\ell$ is even, $h^n=-1$, so $\Omega^n$
has conjugation $(-1,-1)$, and
$\Omega^n\Theta_R^2\Omega^{2n-2}$ has conjugation
$(-1,-1)(-h^2,-h^{-2})(h^{-2},h^2)=(1,1)$; it is central of bidegree $(3n,3n)$,
and with $(ab)^{2n}=1$ (from $\Omega^{2n}$) this gives $(ab)^n=1$. So
$\operatorname{Oz}\cap T=H_R$, of order $nL$, and $\Gamma_Z=\Gamma$.

(ii) Here $Yx_2=h\,x_2Y$ and $x_2$ is central in $A_x$, so $x_2$ is normal with
conjugation $(1,h^{-1})$. From \eqref{eq:V-rel},
\begin{align*}
y_1^2x_1&=h^2(x_1y_2^2+x_2y_1y_2+x_2y_1^2), & y_2^2x_1&=h^2(x_1y_1^2-x_2y_1^2-x_2y_1y_2),\\
y_1y_2x_1&=h^2x_1y_1y_2, &&
\end{align*}
so $w=y_1^2+y_2^2$ and $N=y_1y_2$ are normal with conjugations $(h^2,1)$ and
$(h^2,-1)$. Put $M=y_1^2-y_2^2$ and $P=y_1^2+y_1y_2$, so that
$\Theta_V=x_1M-x_2P$. The displayed products give
$Mx_1=h^2\bigl(-x_1M+2x_2P\bigr)$ and
$Px_1=h^2\bigl(x_1(y_2^2+y_1y_2)+x_2P\bigr)$, and $M,P$ commute with $x_2$ up to
$h^2$. Since $A_x$ is commutative,
\begin{align*}
\Theta_Vx_1&=h^2\bigl(-x_1^2M+x_1x_2(2y_1^2+y_1y_2-y_2^2)-x_2^2P\bigr)
=-h^2(x_1-x_2)\Theta_V,\\
\Theta_Vx_2&=h^2x_2\Theta_V,
\end{align*}
because $P+M=2y_1^2+y_1y_2-y_2^2$. In $A_y$, $M$ is central,
$Py_1=y_1^3-y_1^2y_2=y_1M-y_2P$ and $Py_2=y_1^2y_2+y_1y_2^2=y_1P-y_1M$; with
$y_2x_1$, $y_2x_2$, $y_1x_1$, $y_1x_2$ from \eqref{eq:V-rel} this gives
$-h^{-1}y_2\Theta_V=\Theta_Vy_1$ and $h^{-1}y_1\Theta_V=\Theta_Vy_2$. So
conjugation by $\Theta_V$ is $c_V$, in the class $(x_1-x_2,-x_2\mid y_2,-y_1)$,
and $c_V^2=h^4I_{V_x}\oplus(-h^{-2})I_{V_y}$.

The conjugations by $x_2$, $w$ and $Nw^{-1}$ are $(1,h^{-1})$, $(h^2,1)$,
$(1,-1)$, which generate $H_V$. Conversely, $w^n$ is central of bidegree
$(0,2n)$, and $2n=L$, so $b^L=1$. If $\ell$ is odd, $x_2^\ell$ is central and
$a^n=a^\ell=1$. If $\ell$ is even, $x_2^nNw^{n-1}$ has conjugation
$(1,-1)(h^2,-1)(h^{2n-2},1)=(1,1)$, so it is central of bidegree $(n,2n)$, and
$a^n=1$. So $\operatorname{Oz}\cap T=H_V$ and $\Gamma_Z=\Gamma$.

In both cases $T$ is central in $\mathrm{BD}(B)$ and $|\operatorname{Oz}|=2nL=L^2$.
\end{proof}

\subsubsection*{The families $\mathbb E$ and $\mathbb J$}\label{ss:oz-EJ}
In $\mathbb E$, with $p^2=-1$, the relations are
\begin{equation}\label{eq:E-rel}
\begin{aligned}
x_2x_1&=-x_1x_2, & y_1x_1&=h\,(x_1+x_2)y_2, & y_1x_2&=h\,(x_1-x_2)y_2,\\
y_2y_1&=p\,y_1y_2, & y_2x_1&=h\,(-x_1+x_2)y_1, & y_2x_2&=h\,(x_1+x_2)y_1 .
\end{aligned}
\end{equation}
So $y_1\ell=h\,\ell^Ay_2$ and $y_2\ell=h\,\ell^By_1$ for $\ell\in V_x$, where
$\ell\mapsto\ell^A$ and $\ell\mapsto\ell^B$ are the linear maps with
$x_1^A=x_1+x_2$, $x_2^A=x_1-x_2$, $x_1^B=-x_1+x_2$, $x_2^B=x_1+x_2$. Both maps square
to $2\,\mathrm{id}$. The algebra $\mathbb J$ is the other one with a plane of
parameter $\pm i$: the linear map $x_s\mapsto y_s$, $y_i\mapsto x_i$ is an isomorphism
from $\mathbb E(p)^{\mathrm{op}}$ onto $\mathbb J(q)$ with $q=-p$, as one sees by
writing the relations of \eqref{eq:E-rel} in the opposite algebra.

\begin{proposition}\label{prop:oz-EJ}
Let $s=2h^2$ be a root of unity of order $k$, so that $\mathbb E$ and $\mathbb J$ are
PI \cite{GV-PI}, and put $m=\operatorname{lcm}(2,k)$.
\begin{enumerate}
\item $\operatorname{Oz}(\mathbb E)=H\sqcup Hc$, where
$H=\{aI_{V_x}\oplus bI_{V_y}: a,b\in\mu_m\}$ and $c$ is conjugation by $y_1y_2$,
\[
c=(-sp\,x_2,\ sp\,x_1\mid p\,y_1,\ p^{-1}y_2),\qquad c^2=s^2I_{V_x}\oplus(-1)I_{V_y}.
\]
\item $\operatorname{Oz}(\mathbb J(q))\cong\operatorname{Oz}(\mathbb E(-q))$, with the roles of $V_x$
and $V_y$ exchanged.
\end{enumerate}
In both families $\operatorname{Oz}$ is abelian of order $2m^2$.
\end{proposition}

\begin{proof}
(i) Put $W=x_1^2+x_2^2$, $F=x_1^2-x_2^2$, $N=x_1x_2$ and $P_\pm=W\pm2N$. In $A_x$ the
squares are central and $N$ anticommutes with $x_1,x_2$; so $P_\pm x_s=x_sP_\mp$, and
\begin{align*}
(x_1+x_2)(-x_1+x_2)&=2N-F, & (x_1-x_2)(x_1+x_2)&=F+2N,\\
(-x_1+x_2)(x_1+x_2)&=-F-2N, & (x_1+x_2)(x_1-x_2)&=F-2N,
\end{align*}
while $(x_1\pm x_2)^2=W$. Moving $y_1$ and then $y_2$ across a quadratic element with
\eqref{eq:E-rel} gives
\begin{equation}\label{eq:E-quad}
y_1F=-sFy_1,\quad y_2F=-sFy_2,\quad y_1P_\pm=\pm sP_\pm y_1,\quad y_2P_\pm=\mp sP_\pm y_2 ,
\end{equation}
and in the same way $y_1^2\ell=s\,\ell y_2^2$, $y_2^2\ell=s\,\ell y_1^2$ and
$y_1y_2\,\ell=h^2p\,\ell^{BA}y_1y_2$ for $\ell\in V_x$, where
$\ell^{BA}=(\ell^B)^A$, so that $x_1^{BA}=-2x_2$ and $x_2^{BA}=2x_1$. In $A_y$, $y_1^4,y_2^4$ are central and $y_1y_2$ commutes with $y_1$,
$y_2$ up to $p$, $p^{-1}$.

These facts give the following normal elements and conjugations $(a,b)$:
\begin{align*}
F&:\ (1,-s^{-1}), & y_1^4+y_2^4&:\ (s^2,1), & y_1^4-y_2^4&:\ (-s^2,1),\\
(y_1y_2)^2&:\ (s^2,-1), & \Omega=P_+y_2^2+P_-y_1^2&:\ (s,-s^{-1}), & y_1y_2&:\ c .
\end{align*}
For $\Omega$: by \eqref{eq:E-quad} and $y_2^2y_1=-y_1y_2^2$,
$y_1\Omega=sP_+y_1y_2^2-sP_-y_1^3=-s\Omega y_1$ and
$y_2\Omega=-sP_+y_2^3-sP_-y_1^2y_2=-s\Omega y_2$; and
$\Omega x_s=sP_+x_sy_1^2+sP_-x_sy_2^2=s\,x_s(P_-y_1^2+P_+y_2^2)=s\,x_s\Omega$. The element
$c$ lies in the class $(x_2,-x_1\mid y_1,-y_2)$ of $\Gamma$, so $\Gamma_Z=\Gamma$.

The quotients $(y_1^4-y_2^4)/(y_1^4+y_2^4)$ and $(y_1y_2)^2/(y_1^4+y_2^4)$ give
$(-1,1)$ and $(1,-1)$, and with $F$ and $\Omega$ they generate $H$, because
$\langle-1,s\rangle=\mu_m$. For the other inclusion, write $f_1=F$, $f_2=y_1^4+y_2^4$,
$f_3=y_1^4-y_2^4$, $f_4=(y_1y_2)^2$, $f_6=\Omega$. A product of these with trivial
conjugation is central, and its bidegree $(d_1,d_2)$ gives $a^{d_1}b^{d_2}=1$ on
$\operatorname{Oz}\cap T$.
\begin{itemize}
\item If $k$ is odd, $m=2k$. The central elements $f_1^{2k}$, $f_2^k$, $f_1^kf_6^k$
and $f_1^kf_4f_2^{k-1}$ have bidegrees $(4k,0)$, $(0,4k)$, $(4k,2k)$, $(2k,4k)$, so
$a^{2k}=b^{2k}=1$.
\item If $k$ is even, $m=k$ and $s^{k/2}=-1$. The central elements $f_1^k$ and
$f_2^{k/2}$ give $a^{2k}=b^{2k}=1$. If $k/2$ is odd, $f_1^{k/2}$ and
$f_6^{k/2}f_3f_2^{k/2-1}$ are central, of bidegrees $(k,0)$ and $(k,3k)$; if $k/2$ is
even, $f_1^{k/2}f_4f_2^{k/2-1}$ and $f_6^{k/2}f_3f_4f_2^{k-2}$ are central, of
bidegrees $(k,2k)$ and $(k,5k)$. In both cases $a^k=b^k=1$.
\end{itemize}
So $\operatorname{Oz}(\mathbb E)\cap T=H$, of order $m^2$. The value of $c^2$ is the
conjugation by $(y_1y_2)^2$.

(ii) An automorphism of $\mathbb J(q)$ fixes its center if and only if the transported
automorphism of $\mathbb E(-q)^{\mathrm{op}}$ does, and
$\operatorname{Aut}(A^{\mathrm{op}})=\operatorname{Aut}(A)$,
$Z(A^{\mathrm{op}})=Z(A)$. The formula depends only on $s$.
\end{proof}

\subsubsection*{The families $\mathbb T$ and $\mathbb U$}\label{ss:oz-TU}
In $\mathbb T$ both planes are $\kk_{-1}$ and the mixed relations read
$y_ix_s=h\,(u_+v_+-2x_{\pi_i(s)}y_i)$, with $u_\pm=x_1\pm x_2$, $v_\pm=y_1\pm y_2$,
$\pi_1=\mathrm{id}$ and $\pi_2$ the transposition. For $v=d_1y_1+d_2y_2$ and
$u=c_1x_1+c_2x_2$ this gives
$vu=h\bigl((c_1+c_2)(d_1+d_2)u_+v_+-2\sum_{i,s}d_ic_s\,x_{\pi_i(s)}y_i\bigr)$, so, with
$\varepsilon=2h$,
\begin{equation}\label{eq:T-uv}
v_+u_+=\varepsilon u_+v_+,\qquad v_-u_+=-\varepsilon u_+v_-,\qquad v_+u_-=-\varepsilon u_-v_-,\qquad v_-u_-=-\varepsilon u_-v_+ .
\end{equation}
Passing $u_-$ exchanges $v_+$ and $v_-$. As for $\mathbb J$ and $\mathbb E$, the map
$x_s\mapsto y_s$, $y_i\mapsto x_i$ is an isomorphism from $\mathbb T(h)^{\mathrm{op}}$
onto $\mathbb U(h)$.

\begin{proposition}\label{prop:oz-TU}
Let $\zeta=4h^2$ be a root of unity of order $k$, so that $\mathbb T$ and $\mathbb U$ are PI
\cite{GV-PI}, and put $m=\operatorname{lcm}(2,k)$. Then
$\operatorname{Oz}(\mathbb T)=H\sqcup Hc$, where $H=\{aI_{V_x}\oplus bI_{V_y}:a,b\in\mu_m\}$
and $c$ is conjugation by $y_1^2-y_2^2$,
\[
c:\ u_+\mapsto-\zeta u_+,\quad u_-\mapsto\zeta u_-,\quad v_\pm\mapsto v_\pm ,
\]
which lies in the class $(x_2,x_1\mid y_1,y_2)$. The same holds for $\mathbb U$ with
$V_x$ and $V_y$ exchanged. In both families $\operatorname{Oz}$ is abelian of order $2m^2$.
\end{proposition}

\begin{proof}
In $A_x$ put $W=u_+^2=u_-^2=x_1^2+x_2^2$, $M=\tfrac12(u_+u_-+u_-u_+)=x_1^2-x_2^2$ and
$N=\tfrac14(u_-u_+-u_+u_-)=x_1x_2$; then $W,M$ are central in $A_x$, $N$ anticommutes
with $x_1,x_2$, and $N^2=\tfrac14(M^2-W^2)$. From \eqref{eq:T-uv},
\begin{align*}
v_\pm W&=\zeta Wv_\pm, & v_+M&=2\zeta Nv_-, & v_-M&=-2\zeta Nv_+,\\
v_+N&=\tfrac{\zeta}2Mv_-, & v_-N&=-\tfrac{\zeta}2Mv_+ ,
\end{align*}
so $v_\pm M^2=-4\zeta^2N^2v_\pm=\zeta^2(W^2-M^2)v_\pm$. Hence
$G=2M^2-W^2=x_1^4-6x_1^2x_2^2+x_2^4$ satisfies $v_\pm G=-\zeta^2Gv_\pm$. On the other side,
with $w=v_+^2=y_1^2+y_2^2$, $M_y=\tfrac12(v_+v_-+v_-v_+)=y_1^2-y_2^2$ and
$N_y=\tfrac14(v_-v_+-v_+v_-)=y_1y_2$, the same relations give
\[
wu_\pm=\zeta u_\pm w,\qquad N_yu_\pm=-\zeta u_\pm N_y,\qquad M_yu_+=-\zeta u_+M_y,\qquad M_yu_-=\zeta u_-M_y .
\]
So the normal elements $W$, $G$, $w$, $N_y$ have conjugations $(1,\zeta^{-1})$,
$(1,-\zeta^{-2})$, $(\zeta,1)$, $(-\zeta,-1)$, and conjugation by $M_y$ is $c$. Hence
$\Gamma_Z=\Gamma$, and $GW^{-2}$, $N_yw^{-1}$, $W$, $w$ give $(1,-1)$, $(-1,-1)$,
$(1,\zeta^{-1})$, $(\zeta,1)$, which generate $H$.

Conversely, if $k$ is odd, $m=2k$ and the central elements $W^k$, $w^k$ have bidegrees
$(2k,0)$, $(0,2k)$. If $k$ is even, $m=k$ and $\zeta^{k/2}=-1$; the element
$W^{k/2-2}G$ (for $k\ge4$) is central and gives $a^k=1$; for $k=2$ the central elements
$WG$ and $W^2$, of bidegrees $(6,0)$ and $(4,0)$, give $a^6=a^4=1$, hence $a^2=1$; and $W^{k/2}N_yw^{k/2-1}$, with conjugation
$(1,-1)(-\zeta^{k/2},-1)=(1,1)$, is central of bidegree $(k,k)$ and gives $b^k=1$. So
$\operatorname{Oz}(\mathbb T)\cap T=H$. The statement for $\mathbb U$ follows from the
isomorphism with $\mathbb T^{\mathrm{op}}$, as in Proposition~\ref{prop:oz-EJ}(ii).
\end{proof}

\subsubsection*{The families $\mathbb F$ and $\mathbb I$}\label{ss:oz-FI}
These have $\Gamma=1$, and we use normal elements as for $\mathbb E$. In $\mathbb F$ put
$s=2h^2$ and $\sigma=ps$. Substitution in the relations of \cite{ZZ09} gives
\begin{equation}\label{eq:F-quad}
\begin{aligned}
y_1^2x_1&=-s\,x_2y_2^2, & y_1^2x_2&=s\,x_1y_2^2, & y_2^2x_1&=s\,x_2y_1^2, & y_2^2x_2&=-s\,x_1y_1^2,\\
y_jx_1x_2&=-\sigma\,x_1x_2y_j, & y_j(x_1^2+x_2^2)&=-\sigma\,(x_1^2+x_2^2)y_j , &&&&
\end{aligned}
\end{equation}
and the products $y_1y_2x_s$ and $y_jx_s^2$ are the explicit combinations
\begin{align*}
y_1y_2x_1&=\tfrac s2\bigl((p+1)x_1y_1^2+(p-1)x_2y_1^2-2p\,x_1y_1y_2+(p+1)x_1y_2^2-(p-1)x_2y_2^2\bigr),\\
y_1y_2x_2&=\tfrac s2\bigl((p-1)x_1y_1^2-(p+1)x_2y_1^2-2p\,x_2y_1y_2-(p-1)x_1y_2^2-(p+1)x_2y_2^2\bigr),\\
y_1x_1^2&=\tfrac s2\bigl(-(p-1)x_1^2y_1-(p+1)x_2^2y_1+(p-1)x_1^2y_2+2(p+1)x_1x_2y_2+(p-1)x_2^2y_2\bigr),\\
y_2x_1^2&=\tfrac s2\bigl((p+1)x_1^2y_1+(p+1)x_2^2y_1+2(p-1)x_1x_2y_1-(p+1)x_1^2y_2-(p-1)x_2^2y_2\bigr),
\end{align*}
and $y_jx_2^2=-\sigma(x_1^2+x_2^2)y_j-y_jx_1^2$ by the second line of
\eqref{eq:F-quad}. In $\mathbb I$ the same identities hold with the roles of $x$ and $y$
exchanged and read from right to left: $y_1x_1^2=-s\,x_2^2y_2$, $y_1x_2^2=s\,x_1^2y_2$,
$y_2x_1^2=s\,x_2^2y_1$, $y_2x_2^2=-s\,x_1^2y_1$, $y_1y_2x_s=-qs\,x_sy_1y_2$ and
$(y_1^2+y_2^2)x_s=-qs\,x_s(y_1^2+y_2^2)$, together with
\begin{align*}
y_1^2x_1&=-\tfrac s2\bigl((q+1)x_1y_1^2+(q+1)x_2y_1^2+2(q-1)x_2y_1y_2+(q-1)x_1y_2^2+(q+1)x_2y_2^2\bigr),\\
y_1^2x_2&=-\tfrac s2\bigl((q-1)x_1y_1^2+(q-1)x_2y_1^2+2(q+1)x_1y_1y_2+(q-1)x_1y_2^2+(q+1)x_2y_2^2\bigr),\\
y_1x_1x_2&=\tfrac s2\bigl(-(q+1)x_1^2y_1-(q+1)x_2^2y_1-2q\,x_1x_2y_1-(q-1)x_1^2y_2+(q-1)x_2^2y_2\bigr),\\
y_2x_1x_2&=\tfrac s2\bigl(-(q-1)x_1^2y_1+(q-1)x_2^2y_1+(q+1)x_1^2y_2-2q\,x_1x_2y_2+(q+1)x_2^2y_2\bigr),
\end{align*}
and $y_2^2x_s=-qs\,x_s(y_1^2+y_2^2)-y_1^2x_s$.

\begin{proposition}\label{prop:oz-FI}
Let $B$ be a PI member of $\mathbb F$ or $\mathbb I$, put $s=2h^2$, $\sigma=ps$ in
$\mathbb F$ and $\sigma=(qs)^{-1}$ in $\mathbb I$, and $m=\operatorname{lcm}(2,\operatorname{ord}\sigma)$.
Then $\operatorname{Oz}(B)=\{(a,b):a,b\in\mu_m\}$, of order $m^2$.
\end{proposition}

\begin{proof}
For $\mathbb F$, \eqref{eq:F-quad} and the relations of the planes give the normal elements
and conjugations
\begin{align*}
f_1&=x_1x_2:\ (-1,-\sigma^{-1}), & f_2&=x_1^2+x_2^2:\ (1,-\sigma^{-1}), & f_3&=(y_1y_2)^2:\ (-\sigma^2,-1),\\
f_4&=y_1^4-y_2^4:\ (-\sigma^2,1), & f_5&=y_1^4+y_2^4:\ (\sigma^2,1), &
f_6&=\Omega:\ (-\sigma,-\sigma^{-1}),
\end{align*}
where
$\Omega=x_1^2\bigl(y_1^2+y_2^2-(1+p)y_1y_2\bigr)+x_2^2\bigl(y_1^2+y_2^2+(1+p)y_1y_2\bigr)+2p\,x_1x_2(y_1^2-y_2^2)$.
For $f_3,f_4,f_5$, the first line of \eqref{eq:F-quad} applied twice gives
$y_1^4x_s=-s^2x_sy_2^4$ and $y_2^4x_s=-s^2x_sy_1^4$, and, as $(y_1y_2)^2=py_1^2y_2^2$ and
$y_1^2y_2^2=y_2^2y_1^2$, also $(y_1y_2)^2x_s=s^2x_s(y_1y_2)^2$; recall $s^2=-\sigma^2$. In
$A_y$, $(y_1y_2)^2$ anticommutes with $y_1,y_2$ and $y_1^4,y_2^4$ are central. For $f_1,f_2$
use the second line of \eqref{eq:F-quad} and the relation of $A_x$. For $\Omega$, move $x_s$
to the left with the products $y_1^2x_s$, $y_2^2x_s$, $y_1y_2x_s$ displayed above, and move
$y_j$ to the left with $y_jx_1^2$, $y_jx_2^2$, $y_jx_1x_2$. The quotients $f_1/f_2$ and $f_3/f_4$ give $(-1,1)$ and $(1,-1)$, and
together with $f_2$, $f_5$ and $f_6$ they generate $\mu_m\times\mu_m$, because
$\langle-1,\sigma\rangle=\mu_m$. For the other inclusion let $k=\operatorname{ord}\sigma$;
products of the $f_i$ with trivial conjugation are central:
\begin{itemize}
\item $k$ odd: $f_2^{2k}$, $f_5^k$, $f_1^kf_6^k$, $f_6^kf_3f_5^{k-1}$, of bidegrees $(4k,0)$,
$(0,4k)$, $(4k,2k)$, $(2k,6k)$;
\item $k\equiv2\pmod4$: $f_2^{k/2}$ and $f_6^{k/2}$, of bidegrees $(k,0)$ and $(k,k)$;
\item $k\equiv0\pmod4$: $f_1^{k/2}f_3f_5^{k/4-1}$ and $f_6^{k/2}f_1f_2^{k/2-1}$, of bidegrees
$(k,k)$ and $(2k,k)$.
\end{itemize}
In each case they give $a^m=b^m=1$ on $\operatorname{Oz}(B)\cap T$, and
$\operatorname{Oz}(B)=\operatorname{Oz}(B)\cap T$ since $\Gamma=1$. For $\mathbb I$ the normal
elements $y_1y_2$, $y_1^2+y_2^2$, $(x_1x_2)^2$, $x_1^4-x_2^4$, $x_1^4+x_2^4$ and
\[
\Omega'=x_1^2\bigl(y_1^2+y_2^2-2q\,y_1y_2\bigr)+x_2^2\bigl(y_1^2+y_2^2+2q\,y_1y_2\bigr)
+(1+q)\,x_1x_2(y_1^2-y_2^2)
\]
have the conjugations of $f_1,\dots,f_6$ with $a$ and $b$ exchanged, now with
$\sigma=(qs)^{-1}$; they are checked in the same way with the identities for $\mathbb I$ listed
above. The same products, with bidegrees reversed, give the upper bound.
\end{proof}

\subsubsection*{The family $\mathbb C$}\label{ss:oz-C}
Let $p^2+p+1=0$, put $h_0=(2p+1)/3$ and $\lambda=h/h_0$. Since $(2p+1)^2=-3$, we have
$\lambda^2=-3h^2$, so $\mathbb C(p,h)$ is PI exactly when $\lambda$ is a root of unity
\cite[Theorem~6.5]{GV-PI}. Put $k=\operatorname{ord}(\lambda^3)$, and in $B=\mathbb C(p,h)$ let
\begin{align*}
b_x&=x_1^3-x_2^3,\qquad b_y=y_1^3-y_2^3,\qquad n=y_1^2y_2,\\
z&=x_1^2\bigl(pU+pV+W\bigr)+x_1x_2\bigl(U-2V-2p^2W\bigr)+x_2^2\bigl(pU-2pV+W\bigr),
\end{align*}
where $U=y_1^2y_2^3$, $V=y_1^3y_2^2$, $W=y_1^4y_2$.

\begin{proposition}\label{prop:oz-C}
Let $B=\mathbb C(p,h)$ be PI. Then
\[
\operatorname{Oz}(B)=\{(a,b)\in(\kk^\times)^2:\ a^{3k}=1,\ (ab)^k=1\}\cong C_{3k}\times C_k ,
\]
of order $3k^2$.
\end{proposition}

\begin{proof}
Writing $fg=c\,gf$ as "$f$ conjugates $g$ by $c$", reduction in the PBW basis with the
relations of $\mathbb C$ gives
\begin{equation}\label{eq:C-normal}
\begin{array}{c|cc}
 & x_s & y_j\\ \hline
b_y & \lambda^3 & 1\\
b_x & 1 & \lambda^{-3}\\
n & p^2\lambda^3 & p\\
z & \lambda^5 & \lambda^{-2}
\end{array}
\end{equation}
For $b_y$ and $n$ the second column uses only $y_2y_1=py_1y_2$ and $p^3=1$; for $b_x$ the
first column uses $x_2x_1=px_1x_2$. Each crossing of a $y$-generator over an $x$-generator
contributes a factor $h$, so it suffices to verify the table at $h=h_0$, where $b_x$, $b_y$ and
$z$ are central and $n$ conjugates by $(p^2,p)$; changing $h_0$ to $h$ multiplies the conjugation
by $f$ of bidegree $(d,e)$ by $(\lambda^e,\lambda^{-d})$. By Theorem~\ref{thm:groups},
$\mathrm{BD}(B)=T$, so $\operatorname{Oz}(B)\subseteq T$, and conjugation by any element of
$Q(B)$ that acts on $B_1$ as an element of $T$ fixes $Z(Q(B))\supseteq Z(B)$.

Lower bound. Conjugation by $b_y$, $b_x$, $u=nb_y^{-1}$ and $z$ gives
$(\lambda^3,1)$, $(1,\lambda^{-3})$, $(p^2,p)$ and $(\lambda^5,\lambda^{-2})$. The first two
generate $\mu_k\times\mu_k$. If $3\nmid k$, then $(p^2,p)\notin\mu_k^2$ and it has order three.
If $3\mid k$, then $\operatorname{ord}\lambda=3k$, so $\lambda^5\notin\mu_k$, while
$(\lambda^5,\lambda^{-2})^3\in\mu_k^2$. In both cases we get a subgroup of order $3k^2$, and
all these pairs satisfy $a^{3k}=1$ and $(ab)^k=1$.

Upper bound. $b_x^k$ and $b_y^k$ are central, of bidegrees $(3k,0)$ and $(0,3k)$. Choose
integers $r,s,t$ with $2r+3s=5r+3t=k$, possible since $3r\equiv0$ and $2r\equiv k$ can be
solved modulo $3$. Then $z^rb_x^sb_y^t$ has bidegree $(k,k)$ and conjugation
$(\lambda^k,\lambda^{-k})$. Since $\lambda^{3k}=1$, there is $j$ with $p^j=\lambda^k$, and
$z^rb_x^sb_y^tu^j\in Z(Q(B))$ has bidegree $(k,k)$. An element of $\operatorname{Oz}(B)$ fixes
$Z(Q(B))$, so it satisfies $a^{3k}=b^{3k}=(ab)^k=1$; this group has order
$[\mathbb Z^2:\langle(3k,0),(k,k)\rangle]=3k^2$.
\end{proof}

\begin{corollary}\label{cor:C-pideg}
On the PI locus, $\operatorname{PIdeg}\mathbb C(p,h)=9k$ with $k=\operatorname{ord}(\lambda^3)$.
Moreover $Q_0$ has PI degree $3$ and its center has degree $3$ over $Z_0$, and
$Q(B)^{\operatorname{Oz}(B)}$ is a division ring of PI degree $3$ whose center has degree $3$
over $Z(Q(B))$.
\end{corollary}

\begin{proof}
By Propositions~\ref{prop:oz-C} and~\ref{prop:oz-twist}, $c:=(\operatorname{PIdeg}B)^2/(3k^2)
=[Q_0:Z_0]$ does not depend on $h$. Write $[Q_0:Z_0]=e^2f$ with $e=\operatorname{PIdeg}Q_0$ and
$f=[Z(Q_0):Z_0]$.

$Q_0$ is not commutative. Take $h=h_0$, so $k=1$; there $b_x,b_y,z$ are central and, choosing
$r=2$, $s=-1$, $t=-3$ in the proof of Proposition~\ref{prop:oz-C}, the element
$w=z^2b_x^{-1}b_y^{-3}$ is central of bidegree $(1,1)$. The elements $x_1y_1w^{-1}$ and
$x_1y_2w^{-1}$ of $Q_0$ commute if and only if $x_1y_1$ and $x_1y_2$ do. With the relations of
$\mathbb C$,
\begin{align*}
x_1y_1\cdot x_1y_2&=h\bigl(-x_1^2y_1y_2+p^2x_1x_2y_1y_2+x_1^2y_2^2-p\,x_1x_2y_2^2\bigr),\\
x_1y_2\cdot x_1y_1&=h\bigl(-p\,x_1^2y_1^2-2p^2x_1x_2y_1^2+p^2x_1^2y_1y_2-p^2x_1x_2y_1y_2\bigr),
\end{align*}
which differ in the PBW basis. So $e\ge2$.

Since $(\operatorname{PIdeg}B)^2=3k^2e^2f$ is a square, $3f$ is a square, so
$f\in\{3,12,27,\dots\}$ and $c\ge12$. By \cite[Proposition~9.1]{GV-PI},
$\operatorname{PIdeg}B\in\{n,3n,9n\}$ with $n=\operatorname{lcm}(3,k)$. Members with $k=3$
exist ($\lambda$ of order $9$), and for them $c=(\operatorname{PIdeg}B)^2/27\in\{\tfrac13,3,27\}$;
with $c\ge12$ this gives $c=27$. Hence
$\operatorname{PIdeg}B=9k$, and $e^2f=27$ with $e\ge2$ forces $e=3$, $f=3$.

For the last statement, $\Gamma=1$ and $\operatorname{Oz}(B)=\operatorname{Oz}(B)\cap T$, so
$B^{\operatorname{Oz}(B)}=\bigoplus_{d\in\Lambda_Z}B_d$, and
$Q(B)^{\operatorname{Oz}(B)}=B^{\operatorname{Oz}(B)}Z(B)^{-1}$ is generated over $Q_0$ by
central elements $z_1,z_2$ whose bidegrees form a basis of $\Lambda_Z$; these are algebraically
independent over $Q_0$ and $Z(Q(B))=Z_0(z_1,z_2)$, so its
PI degree is $e=3$, and its center has degree $f=3$ over $Z(Q(B))$, in agreement with
$[Q(B)^{\operatorname{Oz}(B)}:Z(Q(B))]=81k^2/3k^2=27$ (Proposition~\ref{prop:oz-fixed-degree}).
\end{proof}

\subsection{Ore extensions: \texorpdfstring{$\mathbb D$ and $\mathbb G$}{D and G}}\label{ss:oz-DG}
In $\mathbb D$ and $\mathbb G$ the algebra is an Ore extension of a quantum
affine space, and the center can be read off a quantum torus. Put $X_2=x_2$ in
$\mathbb D$ and $X_2=x_2+(p-1)^{-1}x_1$ in $\mathbb G$. Then $B=S[X_2;\sigma,\delta]$,
where $S$ is the quantum affine space on $x_1,y_1,y_2$ with
\begin{equation}\label{eq:DG-ore}
\begin{aligned}
\mathbb D:&\quad y_1x_1=-hp\,x_1y_1,\quad y_2x_1=hp\,x_1y_2,\quad y_2y_1=p\,y_1y_2,\\
&\quad \sigma=(-1,\,-h^{-1}p^{-2},\,h^{-1}),\quad \delta(y_1)=p^{-2}x_1y_2,\quad \delta(y_2)=-x_1y_1,\\
\mathbb G:&\quad y_ix_1=hp\,x_1y_i,\quad y_2y_1=p\,y_1y_2,\\
&\quad \sigma=(1,\,h^{-1}p^{-2},\,h^{-1}),\quad \delta(y_1)=-p^{-2}x_1y_2,\quad \delta(y_2)=-f\,x_1y_1,
\end{aligned}
\end{equation}
$\sigma$ written on $(x_1,y_1,y_2)$ and $\delta(x_1)=0$; that is,
$X_2r=\sigma(r)X_2+\delta(r)$ for $r\in S$. In $\mathbb G$ the substitution removes
the term $p\,x_1y_1$ from $y_1x_2$ and the term $-x_1y_2$ from $y_2x_2$, and the
nontrivial class of $\Gamma$ becomes $d=(x_1,-X_2\mid y_1,-y_2)$; in $\mathbb D$,
$d=(x_1,-x_2\mid y_1,-y_2)$.

Let $S_M$ be the localization of $S$ at its monomials, a quantum torus, and put
$m_1=x_1y_1^{-1}y_2$, $m_2=x_1y_1y_2^{-1}$ and
\begin{equation}\label{eq:DG-a}
u=\begin{cases}
\dfrac{m_1}{p(p^2-1)}+\dfrac{m_2}{p^2-1}, & \mathbb D,\\[2mm]
-\dfrac{m_1}{p(p^2-1)}+\dfrac{f\,m_2}{p^2-1}, & \mathbb G.
\end{cases}
\end{equation}

\begin{lemma}\label{lem:DG-model}
Let $B$ be a member of $\mathbb D$ or $\mathbb G$ with $p^2\ne1$, and put
$X_2'=X_2-u$. Then $X_2'r=\sigma(r)X_2'$ for $r\in S_M$, and the subring
$\widehat B$ of $Q(B)$ generated by $S_M$ and $X_2'^{\pm1}$ is the quantum torus on
$x_1,y_1,y_2,X_2'$, with
\begin{equation}\label{eq:DG-torus}
X_2'x_1=\sigma(x_1)\,x_1X_2',\qquad X_2'y_1=\sigma(y_1)\,y_1X_2',\qquad X_2'y_2=\sigma(y_2)\,y_2X_2',
\end{equation}
where $\sigma(\cdot)$ also denotes the scalar. Moreover $Q(\widehat B)=Q(B)$.
\end{lemma}

\begin{proof}
We treat $\mathbb D$ and indicate the changes for $\mathbb G$. Write
$\operatorname{ad}(c)(r)=cr-\sigma(r)c$. From \eqref{eq:DG-ore},
$y_1^{-1}x_1=-(hp)^{-1}x_1y_1^{-1}$, $y_1^{-1}y_2=p\,y_2y_1^{-1}$ and
$y_2^{-1}y_1=p^{-1}y_1y_2^{-1}$, and a short computation gives
\begin{align*}
m_1y_1&=p\,x_1y_2, & y_1m_1&=-hp\,x_1y_2, & m_1y_2&=h^{-1}y_2m_1, & m_1x_1&=-x_1m_1,\\
m_2y_2&=x_1y_1, & y_2m_2&=hp^2\,x_1y_1, & m_2y_1&=-h^{-1}p^{-2}y_1m_2, & m_2x_1&=-x_1m_2 .
\end{align*}
In $\mathbb G$, from $y_ix_1=hp\,x_1y_i$, the same computation gives
\begin{align*}
m_1y_1&=p\,x_1y_2, & y_1m_1&=hp\,x_1y_2, & m_1y_2&=h^{-1}y_2m_1, & m_1x_1&=x_1m_1,\\
m_2y_2&=x_1y_1, & y_2m_2&=hp^2\,x_1y_1, & m_2y_1&=h^{-1}p^{-2}y_1m_2, & m_2x_1&=x_1m_2 ,
\end{align*}
and since $\sigma$ changes by the same signs, the values of $\operatorname{ad}(m_i)$ below are
the same in both families.
Hence $\operatorname{ad}(m_1)(y_1)=(p-p^{-1})x_1y_2$,
$\operatorname{ad}(m_2)(y_2)=(1-p^2)x_1y_1$, and $\operatorname{ad}(m_i)$ vanishes on
the other two generators. With \eqref{eq:DG-a} this says $\operatorname{ad}(u)=\delta$
on $x_1,y_1,y_2$. Both sides are $\sigma$-derivations of $S_M$, extending those of
$S$ \cite[Proposition~1.6]{LM}, so they agree on $S_M$. Since $X_2r=\sigma(r)X_2+\delta(r)$,
$X_2'r=\sigma(r)X_2+\delta(r)-ur=\sigma(r)X_2'$. The monomials of $S$ form an Ore
set in $S$, so every element of $S_M[X_2;\sigma,\delta]$ has the form $m^{-1}b$ with
$m$ a monomial of $S$ and $b\in B$; therefore
$B\subseteq S_M[X_2;\sigma,\delta]=S_M[X_2';\sigma]\subseteq Q(B)$. The powers of
$X_2'$ are left independent over $S_M$, so inverting $X_2'$ gives the quantum torus
$\widehat B$, and $Q(\widehat B)=Q(B)$.
\end{proof}

\begin{proposition}\label{prop:oz-DG}
Let $B$ be a PI member of $\mathbb D$ $(p\ne\pm1)$ or of $\mathbb G$, and let
$\Lambda\subseteq\mathbb Z^4$ be the lattice of exponents of the central monomials
$x_1^{w_1}y_1^{w_2}y_2^{w_3}X_2'^{w_4}$ of $\widehat B$. Then
\[
\operatorname{Oz}(B)=\bigl\{(aI_{V_x}\oplus bI_{V_y})\,d^{\,e}:\ a^{w_1+w_4}b^{w_2+w_3}(-1)^{e(w_3+w_4)}=1\ \text{for all }w\in\Lambda\bigr\},
\]
and
\[
|\operatorname{Oz}(B)|=\frac{[\mathbb Z^4:\Lambda]}{\operatorname{ord}(p^2)^2}=\frac{(\operatorname{PIdeg}B)^2}{\operatorname{ord}(p^2)^2}.
\]
\end{proposition}

\begin{proof}
By Remark~\ref{rem:ozone-bd} and Theorem~\ref{thm:groups},
$\operatorname{Oz}(B)\subseteq\mathrm{BD}(B)=T\times\langle d\rangle$. Every
$g=(a,b)d^{\,e}$ extends to $Q(B)=Q(\widehat B)$. Since $m_1,m_2$ have bidegree $(1,0)$
and $d(m_i)=-m_i$, we get $g(u)=(-1)^ea\,u$, so
$g(X_2')=a(-1)^eX_2'$; thus $g$ multiplies the monomial with exponent $w$ by
\[
a^{w_1+w_4}b^{w_2+w_3}(-1)^{e(w_3+w_4)}.
\] The torus $\widehat B$ is free over its center,
which is spanned by the central monomials, and by Posner's theorem
\[
\operatorname{Frac}Z(B)=Z(Q(B))=Z(Q(\widehat B))=\kk(x^w:w\in\Lambda).
\]
So $g$
fixes $Z(B)$ exactly when it fixes every central monomial, which is the stated
description.

For the order, the description identifies $\operatorname{Oz}(B)$ with the character
group of $G/\pi(\Lambda)$, where $G=\mathbb Z^2\times\mathbb Z/2$ and
$\pi(w)=(w_1+w_4,\,w_2+w_3,\,w_3+w_4)$. The kernel of $\pi$ is
$K=\mathbb Zk_1+\mathbb Zk_2$ with $k_1=(1,-1,1,-1)$ and $k_2=(1,1,-1,-1)$, the
exponents of $m_1X_2'^{-1}$ and $m_2X_2'^{-1}$. So
$|\operatorname{Oz}(B)|=[\mathbb Z^4:\Lambda+K]=[\mathbb Z^4:\Lambda]/[\Lambda+K:\Lambda]$.
From the products above and \eqref{eq:DG-torus}, $m_1X_2'^{-1}$ commutes with
$x_1,y_2$ and satisfies $(m_1X_2'^{-1})y_1=p^2y_1(m_1X_2'^{-1})$,
$(m_1X_2'^{-1})X_2'=p^{-2}X_2'(m_1X_2'^{-1})$, while $m_2X_2'^{-1}$ commutes with
$x_1,y_1$ and multiplies $y_2$ and $X_2'$ by $p^{-2}$ and $p^2$ in the same sense.
So $k\mapsto(\text{commutation scalars of }x^k)$ maps $K$ onto
$\{(1,p^{2s},p^{-2t},p^{2t-2s})\}\cong\mu_r\times\mu_r$, $r=\operatorname{ord}(p^2)$,
with kernel $K\cap\Lambda$. Hence $[\Lambda+K:\Lambda]=r^2$. Finally
$[\mathbb Z^4:\Lambda]$ is the dimension of $Q(\widehat B)=Q(B)$ over its center,
which is $(\operatorname{PIdeg}B)^2$.
\end{proof}

For example, when $p$ has order $3$ and $h=1$ in $\mathbb G$, the commutation
exponents of $\widehat B$ give $[\mathbb Z^4:\Lambda]=81$, so
$\operatorname{PIdeg}\mathbb G=9$ and $|\operatorname{Oz}|=9$, in agreement with
\cite{GV-PI}. For $h=p^{-1}$ with $p$ of odd order $\ell\ge3$, Rubiano shows that
$\operatorname{Oz}(\mathbb G)$ is trivial \cite[Proposition~6.1]{Ru-oz}. The proposition
recovers this: then $y_ix_1=x_1y_i$, so $x_1$ is central in $\widehat B$, the remaining three
commutation parameters are powers of $p$ with a unimodular symplectic block and a radical
direction, $[\mathbb Z^4:\Lambda]=\ell^2$, and $\operatorname{ord}(p^2)=\ell$, so
$|\operatorname{Oz}|=1$.

\begin{remark}\label{rem:oz-DG-compare}
With the PI degrees of \cite{GV-G}, Proposition~\ref{prop:oz-DG} gives, for $p$ of order
$n\ge3$, $|\operatorname{Oz}(\mathbb G)|=1$ or $4$ for $h=p^{-1}$ and $n$ odd or even,
$n^2$ for $h=1$, $n^2$ or $n^2/4$ for $h=p$ and $4\nmid n$ or $4\mid n$, and $4$ for
$h=-p^{-1}$. These are the orders of the groups found in \cite{GV-G} by a lattice of the
same kind. For $\mathbb D(p,1)$ the PI degree $2\operatorname{ord}(p^2)^2$ of \cite{GV-D}
gives $4n^2$ for $n$ odd and $n^2$ for $n$ even, as there. For the Calabi--Yau twist
$\mathbb D(p,p^{-1})$, whose ozone group is not computed in \cite{GV-D}, the PI degree
$\operatorname{lcm}(2,n)$ gives $|\operatorname{Oz}(\mathbb D(p,p^{-1}))|=4$.
\end{remark}

\subsection{Crossed product models}\label{ss:oz-crossed}
For the families whose mixed relations interchange basis lines, $Q(B)$ is a crossed product
of a quantum torus by a finite group, and the computation of $\operatorname{Oz}(B)$ reduces to
Galois descent. We state the argument once. Let $B$ be PI and let $T_r=\mathrm{BD}(B)^\circ$
be the identity component, a torus of dimension $r\in\{2,3\}$ acting diagonally on a basis
of $B_1$; then $B$ is graded by the character group $\mathbb Z^r$ of $T_r$, and $T_r$ acts
on $Q(B)$. A nonzero element of $Q(B)$ on which $T_r$ acts by a character is
\emph{homogeneous}, and $Z(Q(B))_d$ denotes the homogeneous central elements of degree $d$
together with $0$.

\begin{lemma}\label{lem:crossed}
Let $\mathcal N\subseteq Q(B)^\times$ be a group of homogeneous elements containing
$\kk^\times$ (we write $\bar w$ for the class of $w\in\mathcal N$ in $\mathcal N/\mathcal A$), and $\mathcal A\subseteq\mathcal N$ a normal subgroup containing $\kk^\times$,
such that:
\begin{enumerate}
\item[(a)] $\mathcal A/\kk^\times\cong\mathbb Z^4$ and any two elements of $\mathcal A$
commute up to a scalar;
\item[(b)] $\Pi=\mathcal N/\mathcal A$ is finite and $B\subseteq\sum_{w\in R}Cw$, where $C$
is the span of $\mathcal A$ and $R$ is a set of representatives of $\Pi$;
\item[(c)] $\Pi$ acts faithfully, by conjugation, on $F_0=Z(Q(C))_0$.
\end{enumerate}
Let $\mathcal A_Z\subseteq\mathcal A$ be the central elements of $C$, $\Lambda_C$ their
degrees and $L_0=\mathcal A_Z\cap\deg^{-1}(0)$. Then:
\begin{enumerate}
\item $C$ is a quantum torus, $Q(B)=\bigoplus_{w\in R}Q(C)w$ and
$Z(Q(B))=Z(Q(C))^\Pi$;
\item $\operatorname{Oz}(B)\cap T_r=\{t\in T_r: t(d)=1\text{ for all }d\in\Lambda_C\}$;
\item let $g\in\mathrm{BD}(B)$ commute with $T_r$ and map $\mathcal A$ into itself. If
$gT_r$ meets $\operatorname{Oz}(B)$, then $g|_{F_0}=\operatorname{Ad}_w|_{F_0}$ for some
$w\in\mathcal N$. Conversely, if for some $w\in\mathcal N$ the map
$\operatorname{Ad}_w^{-1}\circ g$ multiplies every element of $\mathcal A$ by a scalar,
and these scalars are $1$ on $L_0$, then $gT_r$ meets $\operatorname{Oz}(B)$.
\end{enumerate}
\end{lemma}

\begin{proof}
(i) By (a), $C$ is a quotient of a quantum torus $\mathcal T$ of rank four, whose
commutation scalars are those of a basis of $\mathcal A$. They are roots of unity: if $u,v$
are units of the PI division ring $Q(B)$ with $uv=\lambda vu$, $\lambda\in\kk^\times$, then
taking reduced norms over $Z(Q(B))$ gives $\lambda^n=1$, where $n$ is the PI degree. So
$\mathcal T$ is PI. Every nonzero ideal of $\mathcal T$ meets its center \cite{MP88}, so a
proper quotient of the PI algebra $\mathcal T$, which is finite over its center, has GK dimension at most
three. Since $wCw^{-1}=C$ and $ww'\in\mathcal Aw''$ for $w,w'\in R$, the sum
$E=\sum_{w\in R}Cw$ is a ring, finitely generated as a left $C$-module, and it contains $B$ by
(b). So $4=\operatorname{GKdim}B\le\operatorname{GKdim}E=\operatorname{GKdim}C$, and
$C\cong\mathcal T$. The left
$Q(C)$-space $D=\sum_{w\in R}Q(C)w$ is a ring, because $w\,Q(C)\,w^{-1}=Q(C)$ and products
of representatives lie in $\mathcal Aw''$; it is a domain of finite dimension over a
division ring, hence a division ring containing $B$, so $D=Q(B)$. The elements of $Z(Q(C))$
commute with $Q(C)$, and $wzw^{-1}$ depends only on the class of $w$. If
$\sum_wc_ww=0$ with minimal nonzero support, $w_0$ in the support and $z\in Z(Q(C))$, then
$\sum_wc_w(wzw^{-1}-w_0zw_0^{-1})w=0$ has smaller support, so
$c_w(wzw^{-1}-w_0zw_0^{-1})=0$ for all $w$; by (c) this forces the support to be
$\{w_0\}$, a contradiction. Thus the sum is direct. If $y=\sum c_ww$ is central, then
$zy=yz$ gives $c_w(z-wzw^{-1})=0$, so $c_w=0$ for $w\notin\mathcal A$ by (c); then $y$ is
central in $Q(C)$ and fixed by $\Pi$. The converse is clear.

(ii) The center of $C$ is spanned by $\mathcal A_Z$, and $Z(Q(C))$ is its field of
fractions. Every homogeneous element of $Z(Q(B))\subseteq Z(Q(C))$ has degree in $\Lambda_C$,
and, as in the proof of Lemma~\ref{lem:oz-torus}, each generator of $B$ is integral over
$Z(B)$, so the degrees of $Z(B)$ span a subgroup of finite index in $\mathbb Z^r$; hence
$\Lambda_C$ has rank $r$. Choose $z_1,\dots,z_r\in\mathcal A_Z$ whose degrees form a basis of
$\Lambda_C$; then $Z(Q(C))=F_0(z_1,\dots,z_r)$, the $z_i$ are algebraically independent
over $F_0$, and $T_r$ acts on them by independent characters. Hence for $d\in\Lambda_C$ the
space $Z(Q(C))_d$ is the line $F_0z_d$, where $z_d$ is any element of $\mathcal A_Z$ of
degree $d$. Conjugation by $\mathcal N$ preserves degrees, so $\Pi$ acts semilinearly on
$F_0z_d$, and since it acts faithfully on $F_0$, Speiser's lemma
\cite[Chapter~X, Proposition~3]{Se79} gives a nonzero $\Pi$-invariant element of
$F_0z_d$, which is central in $Q(B)$ by (i). Now $t\in T_r$ fixes $Z(B)$ if and only if it
fixes its field of fractions $Z(Q(B))$ \cite{Row80}. If $t(d)=1$ on
$\Lambda_C$, then $t$ fixes $F_0$ and the $z_i$, hence $Z(Q(C))\supseteq Z(Q(B))$.
Conversely, if $t$ fixes $Z(Q(B))$ and $d\in\Lambda_C$, then $t(d)=1$ because
$Z(Q(B))_d\ne0$.

(iii) Suppose $tg$ fixes $Z(Q(B))$ for some $t\in T_r$. Since $g$ commutes with $T_r$ and
maps $\mathcal A_Z$ to itself, it preserves $F_0$; and $t$ is trivial in degree $0$, so
$g$ fixes $Z(Q(B))_0=F_0^\Pi$. By Artin's theorem $F_0/F_0^\Pi$ is Galois with group
$\Pi$. The map $g|_{F_0}$ is a field embedding of $F_0$ into itself over $F_0^\Pi$, hence
surjective because $[F_0:F_0^\Pi]$ is finite, so it is the restriction of some
$\operatorname{Ad}_w$. Conversely, let
$h=\operatorname{Ad}_w^{-1}\circ g$ multiply each $a\in\mathcal A$ by $\chi(a)$, with
$\chi=1$ on $L_0$. Then $\chi$ is multiplicative on $\mathcal A_Z$ and trivial on its
elements of degree $0$, so on $\mathcal A_Z$ it factors through $\Lambda_C$ and extends to
some $t\in T_r$, $\kk^\times$ being divisible. So $t^{-1}h$ is the identity on
$Z(Q(C))$. As $t(w)\in\kk^\times w$, $t$ commutes with $\operatorname{Ad}_w$, and
$\operatorname{Ad}_w$ fixes $Z(Q(B))$; hence $t^{-1}g$ fixes $Z(Q(B))\supseteq Z(B)$.
\end{proof}

\begin{remark}\label{rem:lift}
When Lemma~\ref{lem:crossed}(iii) applies, $\operatorname{Oz}(B)$ is generated by
$\operatorname{Oz}(B)\cap T_r$ and one element of each class in $\Gamma_Z$, and
$|\operatorname{Oz}(B)|=|\operatorname{Oz}(B)\cap T_r|\cdot|\Gamma_Z|$ as in
Lemma~\ref{lem:oz-torus}. The proof of Lemma~\ref{lem:crossed}(iii) also produces the element of the class: if
$\operatorname{Ad}_w^{-1}\circ g$ multiplies $z_1,\dots,z_r$ by $\chi_1,\dots,\chi_r$, solve
$t(\deg z_i)=\chi_i$ for $t\in T_r$; then $t^{-1}g\in\operatorname{Oz}(B)$. The lift
listed in the tables below may therefore differ from the ozone automorphism by such a
scale. In each case $\mathcal N$ is generated by $\kk^\times$ and a monomial basis of $B_1$,
and we check directly, on the generators of $\mathcal A$, that the lifts used map
$\mathcal A$ into itself.
\end{remark}

\subsubsection*{A torus model for $\mathbb M$}\label{ss:oz-M}
In $\mathbb M$ the minimal normal elements have degrees that depend on the parameters, and
we apply Lemma~\ref{lem:crossed} instead. Let $B=\mathbb M(f,h)$ with $f\ne0,1$, fix
$r$ with $r^2=f$ and put
\[
\rho_1=h(1+r),\qquad \rho_2=h(1-r),\qquad \kappa=\rho_1\rho_2=h^2(1-f),
\]
so that $B$ is PI exactly when $\rho_1,\rho_2$ are roots of unity \cite{GV-PI}. In the
basis $u_\pm=x_1\pm\tfrac ir x_2$, $v_\pm=y_1\pm iy_2$, substitution in the relations of
$\mathbb M$ gives $u_+^2=u_-^2$, $v_+^2=v_-^2$ and
\begin{equation}\label{eq:M-uv}
v_+u_+=i\rho_1\,u_-v_-,\qquad v_+u_-=i\rho_2\,u_+v_-,\qquad v_-u_+=-i\rho_2\,u_-v_+,\qquad v_-u_-=-i\rho_1\,u_+v_+ .
\end{equation}
Put $U=u_+^2$, $V=v_+^2$, $\pi_x=u_+u_-$, $\pi_x'=u_-u_+$, $\pi_y=v_+v_-$,
$\pi_y'=v_-v_+$, and in $Q(B)$, $\theta_x=U^{-1}\pi_x$, $\theta_y=V^{-1}\pi_y$. In $A_x$,
$U$ is central and $\pi_x\pi_x'=U^2$, so $u_-=u_+\theta_x$ and
$u_+\theta_xu_+^{-1}=\theta_x^{-1}$; similarly $v_-=v_+\theta_y$ and
$v_+\theta_yv_+^{-1}=\theta_y^{-1}$. Applying \eqref{eq:M-uv} twice,
\begin{equation}\label{eq:M-quad}
\begin{aligned}
v_\pm U&=\kappa\,Uv_\pm, & Vu_\pm&=-\kappa\,u_\pm V, & v_+\pi_x&=\rho_1^2\,\pi_x'v_+,\\
\pi_yu_+&=\rho_2^2\,u_+\pi_y', & \pi_y'u_+&=\rho_1^2\,u_+\pi_y, & \pi_y'u_-&=\rho_2^2\,u_-\pi_y .
\end{aligned}
\end{equation}
Consequently $VU=\kappa^2UV$, $\theta_x$ commutes with $U$ and $V$, $\theta_y$ commutes with
$U$ and $V$, $\theta_y\theta_x=(\rho_2/\rho_1)^2\theta_x\theta_y$, and
\begin{equation}\label{eq:M-action}
\begin{aligned}
u_+\theta_xu_+^{-1}&=\theta_x^{-1}, & u_+\theta_yu_+^{-1}&=-\tfrac{\rho_2}{\rho_1}\theta_y^{-1}, &
u_+Vu_+^{-1}&=-\kappa^{-1}V,\\
v_+\theta_xv_+^{-1}&=\tfrac{\rho_1}{\rho_2}\theta_x^{-1}, & v_+\theta_yv_+^{-1}&=\theta_y^{-1}, &
v_+Uv_+^{-1}&=\kappa\,U .
\end{aligned}
\end{equation}
For instance
\[
v_+\theta_x=\kappa^{-1}U^{-1}v_+\pi_x=\kappa^{-1}\rho_1^2U\pi_x^{-1}v_+,\qquad
\theta_yu_+=\rho_2^2(-\kappa)^{-1}u_+V^{-1}\pi_y'=-(\rho_2/\rho_1)\,u_+\theta_y^{-1}.
\]

\begin{lemma}\label{lem:M-model}
Let $C$ be the subring of $Q(B)$ generated by $U^{\pm1},V^{\pm1},\theta_x^{\pm1},\theta_y^{\pm1}$.
Then $C$ is a quantum torus, $Q(B)=Q(C)\oplus Q(C)u_+\oplus Q(C)v_+\oplus Q(C)u_+v_+$,
conjugation by $u_+$ and $v_+$ induces a faithful action of $\Pi=C_2\times C_2$ on
$Z(Q(C))$, and $Z(Q(B))=Z(Q(C))^\Pi$. Moreover, with $n_2=\operatorname{ord}(\kappa^2)$
and $n_3=\operatorname{ord}((\rho_1/\rho_2)^2)$,
\[
Z(Q(C))=F_0(U^{n_2},V^{n_2}),\qquad F_0=\kk(X,Y),\quad X=\theta_x^{n_3},\ Y=\theta_y^{n_3},
\]
and $\Pi$ acts on $F_0$ by $u_+:(X,Y)\mapsto(X^{-1},\varepsilon_1Y^{-1})$ and
$v_+:(X,Y)\mapsto(\varepsilon_2X^{-1},Y^{-1})$, where $\varepsilon_2=(\rho_1/\rho_2)^{n_3}$ and
$\varepsilon_1=(-1)^{n_3}\varepsilon_2$.
\end{lemma}

\begin{proof}
By the relations above, any two of $U,V,\theta_x,\theta_y$ commute up to a scalar. Since $u_-=u_+\theta_x$, $v_-=v_+\theta_y$, $u_+^2=U$, $v_+^2=V$ and $u_+$,
$v_+$ normalize $C$ by \eqref{eq:M-action}, the ring generated by $C$, $u_+$, $v_+$ is
$C+Cu_+ +Cv_+ +Cu_+v_+$ and contains $B$; it lies in $Q(B)$, so the sum of the
corresponding spaces over $Q(C)$ is $Q(B)$. The central monomials of $C$ are those with
exponents of $U,V$ in $n_2\mathbb Z$ and of $\theta_x,\theta_y$ in $n_3\mathbb Z$, which gives
$Z(Q(C))$, and \eqref{eq:M-action} gives the action on $F_0$. If $\varepsilon_2=1$ then the
order of $\rho_1/\rho_2$ is odd, so $n_3$ is odd and $\varepsilon_1=-1$; hence
$u_+v_+$, which acts by $(X,Y)\mapsto(\varepsilon_2X,\varepsilon_1Y)$, is never trivial on $F_0$,
and the action is faithful. So Lemma~\ref{lem:crossed} applies, with $\mathcal A$ generated by
$\kk^\times,U,V,\theta_x,\theta_y$ and $\Pi=\langle\bar u_+,\bar v_+\rangle$, and part (i) of it
gives the remaining assertions.
\end{proof}

\begin{proposition}\label{prop:oz-M}
Let $B=\mathbb M(f,h)$ be PI with $f\ne0$, and put $m=\operatorname{lcm}(2,\operatorname{ord}\kappa)$
and $e=\operatorname{ord}(\rho_1/\rho_2)$. Then $\operatorname{Oz}(B)\cap T=\{(a,b):a,b\in\mu_m\}$,
and $\Gamma_Z$ has order two: it is generated by the class of
\[
g_1=(x_1,-x_2\mid y_2,y_1),\quad g_2=(x_2,fx_1\mid y_1,-y_2)\quad\text{or}\quad g_1g_2
\]
according as $e$ is odd, $e\equiv2\pmod 4$ or $e\equiv0\pmod4$. In particular
$|\operatorname{Oz}(B)|=2m^2$.
\end{proposition}

\begin{proof}
By Lemma~\ref{lem:M-model}, $t=(a,b)\in T$ fixes $Z(B)$ if and only if it fixes
$Z(Q(B))=F_0(U^{n_2},V^{n_2})^\Pi$. Since $\Pi$ acts faithfully on $F_0$, every character of
$\Pi$ occurs on a nonzero element of $F_0$ (normal basis theorem), so $Z(Q(B))$ contains
elements $U^{n_2}\varphi$ and $V^{n_2}\psi$ with $\varphi,\psi\in F_0^\times$. Thus
$t\in\operatorname{Oz}$ forces $a^{2n_2}=b^{2n_2}=1$, and conversely such $t$ fixes all of
$Z(Q(C))$. Finally $2n_2=2\operatorname{ord}(\kappa^2)=m$.

The automorphisms $g_1,g_2$ preserve $C$: from $u_\pm\mapsto u_\mp$,
$v_\pm\mapsto\pm iv_\mp$ and $u_+\mapsto ir\,u_-$, $u_-\mapsto-ir\,u_+$, $v_\pm\mapsto v_\mp$,
\[
g_1:(\theta_x,\theta_y)\mapsto(\theta_x^{-1},-\theta_y^{-1}),\qquad
g_2:(\theta_x,\theta_y)\mapsto(-\theta_x^{-1},\theta_y^{-1}),
\]
and $g_1,g_2$ multiply $U$ and $V$ by scalars. A lift of a class meets
$\operatorname{Oz}(B)$ if and only if it acts on $Z(Q(B))$ like an element of $T$. Since
$T$ is trivial on $F_0$ and $Z(Q(B))\cap F_0=F_0^\Pi$, this forces the restriction to $F_0$
to lie in $\operatorname{Gal}(F_0/F_0^\Pi)=\Pi$; conversely, if $g|_{F_0}=\sigma|_{F_0}$ with
$\sigma\in \Pi$, then $g\sigma^{-1}$ fixes $F_0$ and rescales $U^{n_2},V^{n_2}$, so it agrees
on $Z(Q(C))$ with an element of $T$, and $\sigma$ is trivial on $Z(Q(B))$. On $F_0$,
\[
\begin{gathered}
g_1:(X,Y)\mapsto(X^{-1},(-1)^{n_3}Y^{-1}),\qquad g_2:(X,Y)\mapsto((-1)^{n_3}X^{-1},Y^{-1}),\\
g_1g_2:(X,Y)\mapsto((-1)^{n_3}X,(-1)^{n_3}Y).
\end{gathered}
\]
Comparing with Lemma~\ref{lem:M-model}: if $e$ is odd, $n_3=e$ is odd and
$\varepsilon_2=1$, so $g_1$ acts as $u_+$; if $e\equiv2\pmod4$, $n_3$ is odd and
$\varepsilon_2=-1$, so $g_2$ acts as $v_+$; if $e\equiv0\pmod4$, $n_3$ is even and
$\varepsilon_2=-1$, so $g_1g_2$ acts trivially. In each case the other two nontrivial
classes do not match an element of $\Pi$.
\end{proof}

\subsubsection*{One interchanged plane: $\mathbb N$, $\mathbb P$, $\mathbb W$, $\mathbb Z$}\label{ss:oz-NPWZ}
In these families one plane has a basis $a_\pm$ with $a_+^2=a_-^2$, and conjugation by
$a_\pm$ exchanges the lines of a basis $b_\pm$ of the other plane, where
$b_-b_+=\epsilon\, b_+b_-$ with $\epsilon=\pm1$. Substitution in the relations of
\cite{ZZ09} gives the following bases and mixed relations. The bases are
$a_\pm=x_1\pm rx_2$, $b_\pm=y_1,y_2$ in $\mathbb P$; $a_\pm=x_1\pm x_2$,
$b_\pm=y_1\pm\tfrac iry_2$ in $\mathbb Z$; $a_\pm=y_1\pm y_2$, $b_\pm=x_1,x_2$ in
$\mathbb N$; and $a_\pm=y_1\pm y_2$, $b_\pm=x_1\pm irx_2$ in $\mathbb W$. Put
$\rho_{1,2}=h(1\pm r)$ with $r^2=f$, $\sigma_{1,2}=h(1\pm ir)$ and
$\alpha=f-g$, $\beta=f+g$.
\begin{equation}\label{eq:NPWZ}
\begin{array}{c|c|l}
B & \epsilon & \text{relations}\\ \hline
\mathbb P & -1 &
b_+a_+=\rho_1a_+b_-,\ \ b_+a_-=\rho_2a_-b_-,\ \ b_-a_+=\rho_2a_+b_+,\ \ b_-a_-=\rho_1a_-b_+\\
\mathbb Z & 1 &
b_+a_+=\sigma_1a_+b_-,\ \ b_+a_-=\sigma_2a_-b_-,\ \ b_-a_+=\sigma_2a_+b_+,\ \ b_-a_-=\sigma_1a_-b_+\\
\mathbb N & -1 &
a_+b_+=\alpha b_-a_+,\ \ a_+b_-=\beta b_+a_+,\ \ a_-b_+=-\beta b_-a_-,\ \ a_-b_-=-\alpha b_+a_-\\
\mathbb W & 1 &
a_+b_+=\sigma_1b_-a_+,\ \ a_+b_-=\sigma_2b_+a_+,\ \ a_-b_+=-\sigma_2b_-a_-,\ \ a_-b_-=-\sigma_1b_+a_-
\end{array}
\end{equation}
In $\mathbb N$ and
$\mathbb P$ the plane with basis $b_\pm$ is the $(-1)$-plane in its standard basis, and in
$\mathbb Z$, $\mathbb W$ it is the commutative plane. The planes with basis $a_\pm$ are
$(-1)$-planes, where $a_+^2=a_-^2$ because the cross terms cancel. In $\mathbb N$ and
$\mathbb W$ the relations have the shape of those of $\mathbb P$ and $\mathbb Z$ in the
opposite algebra; since $B$ and $B^{\mathrm{op}}$ have the same graded automorphisms and the
same center, we compute in $B^{\mathrm{op}}$ for these two families. In all four cases write
the relations as
\[
b_+a_+=c_1a_+b_-,\quad b_+a_-=c_2a_-b_-,\quad b_-a_+=c_3a_+b_+,\quad b_-a_-=c_4a_-b_+
\]
(products in $B^{\mathrm{op}}$ for $\mathbb N,\mathbb W$), so that
$(c_1,c_2,c_3,c_4)$ is $(\rho_1,\rho_2,\rho_2,\rho_1)$, $(\sigma_1,\sigma_2,\sigma_2,\sigma_1)$,
$(\alpha,-\beta,\beta,-\alpha)$, $(\sigma_1,-\sigma_2,\sigma_2,-\sigma_1)$. Put
\[
\kappa=c_1c_3=c_2c_4,\qquad \lambda=c_3/c_4,\qquad \nu=c_3/c_1,\qquad o=\operatorname{ord}\lambda,
\quad n=\operatorname{ord}\kappa,\quad m=\operatorname{lcm}(2,n).
\]
Thus $\kappa$ is $h^2(1-f)$, $h^2(1+f)$, $f^2-g^2$, $h^2(1+f)$, and $\lambda$ is
$\rho_2/\rho_1$, $\sigma_2/\sigma_1$, $-\beta/\alpha$, $-\sigma_2/\sigma_1$ in $\mathbb P$,
$\mathbb Z$, $\mathbb N$, $\mathbb W$; moreover $\nu=\lambda$ in $\mathbb P,\mathbb Z$ and
$\nu=-\lambda$ in $\mathbb N,\mathbb W$.

\begin{lemma}\label{lem:one-swap}
Let $B$ be one of these four families, PI, with $f\ne0$ in $\mathbb P$, $\mathbb W$ and
$fg\ne0$ in $\mathbb N$. Put $U=a_+^2$, $\theta=a_+^{-1}a_-$, $\varphi=b_+^{-1}b_-$ (in
$B^{\mathrm{op}}$ for $\mathbb N,\mathbb W$). Then Lemma~\ref{lem:crossed} applies with
$\mathcal A$ generated by $\kk^\times,U,\theta,b_+,b_-$ and $\Pi=\langle\bar a_+\rangle\cong C_2$,
and:
\begin{enumerate}
\item $b_\pm U=\kappa Ub_\pm$, $\theta b_\pm\theta^{-1}=\lambda^{\pm1}b_\pm$,
$U\theta=\theta U$, and $a_+$ acts by $\theta\mapsto\theta^{-1}$,
$\varphi\mapsto\nu\varphi^{-1}$, $U\mapsto U$;
\item $L_0=\{\theta^c\varphi^e:\lambda^c=\epsilon^e,\ \lambda^{2e}=1\}$ up to scalars;
\item writing degrees as $(\deg_a,\deg_b)$, $\Lambda_C=m\mathbb Z\times m\mathbb Z$, except
when $\epsilon=1$ and $o$ is odd, where $\Lambda_C=2n\mathbb Z\times n\mathbb Z$.
\end{enumerate}
\end{lemma}

\begin{proof}
From the relations, $a_+^{-1}b_+a_+=c_1b_-$, $a_+^{-1}b_-a_+=c_3b_+$,
$a_-^{-1}b_+a_-=c_2b_-$ and $a_-^{-1}b_-a_-=c_4b_+$. Hence
$b_+U=c_1c_3Ub_+$, $b_-U=c_3c_1Ub_-$, and
$\theta b_+\theta^{-1}=a_+^{-1}(c_4^{-1}b_-)a_+=(c_3/c_4)b_+$,
$\theta b_-\theta^{-1}=(c_1/c_2)b_-=\lambda^{-1}b_-$; here $c_1c_3=c_2c_4$ follows by
computing $b_+a_+^2=b_+a_-^2$ in two ways. In the $(-1)$-plane spanned by $a_\pm$,
$U=a_+^2=a_-^2$ is central, so $U\theta=\theta U$ and
$a_+\theta a_+^{-1}=a_-a_+^{-1}=a_-^{-1}a_-^2a_+^{-1}=a_-^{-1}a_+=\theta^{-1}$. Finally
$a_+b_+a_+^{-1}=c_3^{-1}b_-$ and $a_+b_-a_+^{-1}=c_1^{-1}b_+$, so
$a_+\varphi a_+^{-1}=(c_3/c_1)b_-^{-1}b_+=\nu\varphi^{-1}$. This proves (i), and shows that
$a_+$ normalizes $C$, with $a_+^2=U\in C$ and $a_-=a_+\theta$; so (b) holds with
$R=\{1,a_+\}$, and (a) holds because $b_-b_+=\epsilon b_+b_-$.

A monomial $U^a\theta^cb_+^eb_-^d$ is central exactly when conjugation by $b_+$, $b_-$,
$U$, $\theta$ fixes it:
\[
\kappa^a\lambda^{-c}\epsilon^d=1,\qquad \kappa^a\lambda^c\epsilon^e=1,\qquad
\kappa^{e+d}=1,\qquad \lambda^{e-d}=1.
\]
Its degree is $(2a,e+d)$. For $a=0$, $d=-e$ this gives (ii). As $\theta^{o}\in F_0$ and
$a_+$ inverts it, $\Pi$ acts faithfully on $F_0$. For (iii) put $N=e+d$. The first two conditions say
$\lambda^c=\kappa^a\epsilon^d=\kappa^{-a}\epsilon^e$; in particular $\kappa^{2a}=\epsilon^N$.

If $\epsilon=-1$, then $N$ is even: when $o$ is even because $\lambda^{e-d}=1$ forces $e-d$
even, and when $o$ is odd because $\lambda^{2c}=(-1)^{e-d}$ has no solution for $e-d$ odd.
Hence $\kappa^{2a}=1$ and $\kappa^N=1$, that is $2a,N\in m\mathbb Z$. Conversely, given
such $a$ and $N$, we have $\kappa^a=\pm1$. If $o$ is even take $e=d=N/2$ and $c$ with
$\lambda^c=\kappa^a(-1)^d$, possible because $-1=\lambda^{o/2}$. If $o$ is odd take
$e=N/2+oj$, $d=N/2-oj$ with $j$ chosen so that $\kappa^a(-1)^d=1$, and $c=0$.

If $\epsilon=1$, the conditions are $\kappa^N=1$, $\lambda^{e-d}=1$ and
$\lambda^c=\kappa^a=\kappa^{-a}$. If $o$ is odd this means $\kappa^a=1$, and $N-2d\equiv0$
modulo $o$ is solvable for every $N$, so $\Lambda_C=2n\mathbb Z\times n\mathbb Z$. If $o$ is
even it means $\kappa^a=\pm1$ and $N$ even, so $\Lambda_C=(m\mathbb Z)^2$.
\end{proof}

\begin{proposition}\label{prop:oz-NPWZ}
Let $B$ be a PI member of $\mathbb N$, $\mathbb P$, $\mathbb W$ or $\mathbb Z$, with
$f\ne0$ in $\mathbb P$ and $\mathbb W$ and $fg\ne0$ in $\mathbb N$, and keep the notation
above.
\begin{enumerate}
\item In $\mathbb N$ and $\mathbb P$, $\operatorname{Oz}(B)\cap T=\{(a,b):a,b\in\mu_m\}$.
In $\mathbb Z$ (resp.\ $\mathbb W$), $\operatorname{Oz}(B)\cap T$ is the same group if $o$
is even, and $\{(a,b):a^{2n}=b^n=1\}$ (resp.\ $\{(a,b):a^n=b^{2n}=1\}$) if $o$ is odd.
\item $\Gamma_Z$ has order two, generated by the class of:
\[
\begin{array}{c|c|c|c}
B & o\ \text{odd} & o\equiv2\pmod4 & o\equiv0\pmod4\\ \hline
\mathbb P & (x_1,-x_2\mid y_2,y_1) & (-x_2,f^{-1}x_1\mid y_2,y_1) & (x_2,f^{-1}x_1\mid y_1,y_2)\\
\mathbb N & (x_2,-x_1\mid y_1,-y_2) & (x_2,-x_1\mid y_2,-y_1) & (x_1,x_2\mid y_2,y_1)\\
\mathbb Z & (x_1,-x_2\mid y_1,-y_2) & (x_2,x_1\mid y_1,y_2) & (x_2,x_1\mid y_1,y_2)\\
\mathbb W & (x_2,f^{-1}x_1\mid y_1,-y_2) & (x_1,x_2\mid y_2,y_1) & (x_1,x_2\mid y_2,y_1)
\end{array}
\]
\end{enumerate}
In particular $|\operatorname{Oz}(B)|=2m^2$, except in $\mathbb Z$ and $\mathbb W$ with $o$
odd, where $|\operatorname{Oz}(B)|=4n^2$.
\end{proposition}

\begin{proof}
(i) is Lemma~\ref{lem:crossed}(ii) with Lemma~\ref{lem:one-swap}(iii); in $\mathbb N$ and
$\mathbb W$ the plane with basis $a_\pm$ is $V_y$, so the two coordinates are exchanged.

(ii) The two generators of $\Gamma$ in Table~\ref{tab:groups} act on the bases of
\eqref{eq:NPWZ} as follows: one exchanges $a_+$ and $a_-$ (and, in $\mathbb N$ and
$\mathbb P$, also changes $b_\pm$), the other is diagonal. Explicitly, on
$(\theta,\varphi)$ (computed in $B^{\mathrm{op}}$ for $\mathbb N$, $\mathbb W$):
\[
\begin{array}{c|c|c}
B&\text{first generator}&\text{second generator}\\ \hline
\mathbb P & (x_1,-x_2\mid y_2,y_1):\ (\theta^{-1},\varphi^{-1}) & (x_2,f^{-1}x_1\mid y_1,y_2):\ (-\theta,\varphi)\\
\mathbb Z & (x_1,-x_2\mid y_1,-y_2):\ (\theta^{-1},\varphi^{-1}) & (x_2,x_1\mid y_1,y_2):\ (-\theta,\varphi)\\
\mathbb N & (x_2,-x_1\mid y_1,-y_2):\ (\theta^{-1},-\varphi^{-1}) & (x_1,x_2\mid y_2,y_1):\ (-\theta,\varphi)\\
\mathbb W & (x_2,f^{-1}x_1\mid y_1,-y_2):\ (\theta^{-1},-\varphi^{-1}) & (x_1,x_2\mid y_2,y_1):\ (-\theta,\varphi)
\end{array}
\]
For instance in $\mathbb P$ the second generator sends $x_1\pm rx_2$ to
$\pm r^{-1}(x_1\pm rx_2)$, and in $\mathbb N$ the first sends $x_1,x_2$ to $x_2,-x_1$, so
$\varphi=x_2x_1^{-1}$ (in $B$) goes to $-x_1x_2^{-1}=-\varphi^{-1}$. On a monomial
$\theta^c\varphi^e\in L_0$ the element $a_+$ acts by $\nu^e\theta^{-c}\varphi^{-e}$, the
first generator by $\eta^e\theta^{-c}\varphi^{-e}$ with $\eta=1$ in $\mathbb P,\mathbb Z$
and $\eta=-1$ in $\mathbb N,\mathbb W$, the second by $(-1)^c\theta^c\varphi^e$, and their
product by $(-1)^c\eta^e\theta^{-c}\varphi^{-e}$. Since $\nu=\eta\lambda$, by
Lemma~\ref{lem:crossed}(iii) the first generator can lie in $\Gamma_Z$ only if $\lambda^e=1$
on $L_0$, the second only if $(-1)^c=1$ on $L_0$, and their product only if
$(-1)^c=\lambda^e$ on $L_0$.

By Lemma~\ref{lem:one-swap}(ii), $L_0$ is generated by $\theta^{o}$ and
$\varphi^{2o}$ when $o$ is odd and $\epsilon=-1$; by $\theta^o$ and $\varphi^o$ when $o$
is odd and $\epsilon=1$; by $\theta^o$ and $\theta^{(o/2)^2}\varphi^{o/2}$ when $o$ is even
and $\epsilon=-1$ (note $\lambda^{o/2}=-1$); and by $\theta^o$ and $\varphi^{o/2}$ when
$o$ is even and $\epsilon=1$. Checking the three conditions on these generators leaves
exactly the class in the table: for $o$ odd only the first generator; for $\epsilon=1$ and
$o$ even only the second; for $\epsilon=-1$ and $o$ even the second if $4\mid o$ and the
product if $o\equiv2\pmod4$.

It remains to see that these classes lie in $\Gamma_Z$. The second generator is
diagonal and multiplies $\theta^c\varphi^e$ by $(-1)^c$, which is $1$ on $L_0$ whenever it
passes the test. For the first generator $g$ take $w=a_+$. In all four families $g$ inverts
$\theta$, multiplies $U$ by a scalar and sends $b_+\mapsto\xi b_-$, $b_-\mapsto\eta\xi b_+$
for some $\xi\in\kk^\times$. Since $\operatorname{Ad}_{a_+}^{-1}$ sends $\theta^{-1}\mapsto\theta$,
$b_-\mapsto c_3b_+$ and $b_+\mapsto c_1b_-$, the map $\operatorname{Ad}_{a_+}^{-1}\circ g$
fixes $\theta$, multiplies $U$ by a scalar, and multiplies $b_+$, $b_-$ by $\xi c_3$,
$\eta\xi c_1$; so it multiplies $\varphi$ by $\eta c_1/c_3=\eta\nu^{-1}=\lambda^{-1}$, and
$\theta^c\varphi^e$ by $\lambda^{-e}$. For the product of the generators the scalar is
$(-1)^c\lambda^{-e}$. In each case these are exactly the conditions already verified, so
Lemma~\ref{lem:crossed}(iii) applies.
\end{proof}

\subsubsection*{Both planes interchanged: $\mathbb O$ and $\mathbb B$}\label{ss:oz-OB}
In $\mathbb O$ with $f\ne0$, put $u_\pm=x_1\pm irx_2$, $v_\pm=y_1\pm iy_2$ with $r^2=f$,
and $\rho_{1,2}=h(1\pm r)$. Then $u_+^2=u_-^2$, $v_+^2=v_-^2$ and
\begin{equation}\label{eq:O-uv}
v_+u_+=\rho_2u_-v_-,\qquad v_+u_-=\rho_1u_+v_-,\qquad v_-u_+=\rho_1u_-v_+,\qquad
v_-u_-=\rho_2u_+v_+ .
\end{equation}
Put $\kappa=\rho_1\rho_2=h^2(1-f)$, $\lambda=\rho_1/\rho_2$, $n=\operatorname{ord}\kappa$,
$o=\operatorname{ord}\lambda$, $m=\operatorname{lcm}(2,n)$, and define $U,V,\theta_x,\theta_y$
as for $\mathbb M$. The computation leading to \eqref{eq:M-action}, with the scalars of
\eqref{eq:O-uv}, gives $v_\pm U=\kappa Uv_\pm$, $Vu_\pm=\kappa u_\pm V$,
$\theta_y\theta_x=\lambda^2\theta_x\theta_y$, the other pairs commuting, and
\[
u_+:\ (\theta_x,\theta_y)\mapsto(\theta_x^{-1},\lambda\theta_y^{-1}),\qquad
v_+:\ (\theta_x,\theta_y)\mapsto(\lambda^{-1}\theta_x^{-1},\theta_y^{-1}).
\]
Unlike in $\mathbb M$, the element $w=u_+v_+$ acts diagonally:
$w\theta_xw^{-1}=\lambda^{-1}\theta_x$, $w\theta_yw^{-1}=\lambda^{-1}\theta_y$, $wUw^{-1}=\kappa U$,
and $w^2=\rho_2\,U\theta_xV\theta_y^{-1}$.

For $\mathbb O$, the case in which both crossing parameters have odd order is
\cite[Theorem~4.4]{Ru-oz}; Proposition~\ref{prop:oz-O} also covers the remaining orders.

\begin{proposition}\label{prop:oz-O}
Let $B=\mathbb O(f,h)$ be PI with $f\ne0$.
\begin{enumerate}
\item If $o$ is odd, $\operatorname{Oz}(B)\cap T=\{(a,b):a^{2n}=1,\ (ab)^n=1\}$, of order
$2n^2$, and $\Gamma_Z$ is generated by $(x_1,-x_2\mid y_1,-y_2)$.
\item If $o$ is even, $\operatorname{Oz}(B)\cap T=\{(a,b):a,b\in\mu_m\}$ and $\Gamma_Z$ is
generated by $(-x_2,f^{-1}x_1\mid -y_2,y_1)$.
\end{enumerate}
So $|\operatorname{Oz}(B)|$ is $4n^2$ or $2m^2$.
\end{proposition}

\begin{proof}
Apply Lemma~\ref{lem:crossed} with $\mathcal A$ generated by $\kk^\times,U,w,\theta_x,\theta_y$
and $\Pi=\langle\bar u_+\rangle$. Since $w^2\in\kk^\times U\theta_xV\theta_y^{-1}$, $V$ lies in
$\mathcal A$; $u_+$ normalizes $C$, because $u_+wu_+^{-1}=Uv_+u_+U^{-1}=\kappa^{-1}v_+u_+$
and $v_+u_+=\rho_2u_-v_-=\rho_2\lambda^{-1}w\,\theta_x^{-1}\theta_y$; and
$u_-=\theta_x^{-1}u_+$, $v_+=U^{-1}u_+w$, $v_-=v_+\theta_y$, so $B\subseteq C+Cu_+$. A
monomial $U^aw^b\theta_x^c\theta_y^e$ has degree $(2a+b,b)$ and is central exactly when
\[
\kappa^b=1,\qquad \kappa^a=\lambda^{c+e},\qquad \lambda^{2e}=\lambda^b,\qquad
\lambda^{2c}=\lambda^{-b}.
\]
So $L_0=\{\theta_x^c\theta_y^e:\lambda^{c+e}=\lambda^{2c}=\lambda^{2e}=1\}$, and $u_+$, which
inverts $\theta_x^o\in F_0$, acts faithfully. If $o$ is odd, $c\equiv-b/2$ and $e\equiv b/2$
modulo $o$, so $\kappa^a=1$ and $\Lambda_C$ is spanned by $(2n,0)$ and $(n,n)$. If $o$ is
even, $b$ must be even and $\lambda^{c+e}=\pm1$ can be chosen freely, so $\kappa^{2a}=1$,
$b\in m\mathbb Z$ and $\Lambda_C=(m\mathbb Z)^2$. This gives the torus parts.

The generators $(x_1,-x_2\mid y_1,-y_2)$ and $(x_2,f^{-1}x_1\mid y_2,y_1)$ of $\Gamma$ send
$u_\pm\mapsto u_\mp$, $v_\pm\mapsto v_\mp$, and $u_\pm\mapsto\pm\tfrac ir u_\mp$,
$v_\pm\mapsto\pm iv_\mp$; their product, displayed in (ii), is diagonal:
$u_\pm\mapsto\pm\tfrac iru_\pm$, $v_\pm\mapsto\pm iv_\pm$. On $\theta_x^c\theta_y^e\in L_0$,
$u_+$ acts by $\lambda^e\theta_x^{-c}\theta_y^{-e}$, the two generators by
$\theta_x^{-c}\theta_y^{-e}$ and $(-1)^{c+e}\theta_x^{-c}\theta_y^{-e}$, and the product by
$(-1)^{c+e}\theta_x^c\theta_y^e$. If $o$ is odd, $L_0$ consists of the
$\theta_x^c\theta_y^e$ with $c,e\in o\mathbb Z$, and only the first generator passes the test
of Lemma~\ref{lem:crossed}(iii); for it, $\operatorname{Ad}_{u_+}^{-1}\circ g$ fixes
$U,\theta_x$, sends $\theta_y\mapsto\lambda^{-1}\theta_y$ and
$w\mapsto(\kappa/\rho_2)w$, since $g(w)=u_-v_-=\rho_2^{-1}v_+u_+$; these scalars are
trivial on $L_0$. If $o$ is even, $L_0$ is spanned by $\theta_x^o$ and
$(\theta_x\theta_y)^{o/2}$, and only the product passes; it is diagonal with scalar
$(-1)^{c+e}=1$ on $L_0$.
\end{proof}

In $\mathbb B$ both planes are $\kk_p[\,\cdot\,]$ with $p^2=-1$ and the relations are
already monomial: $y_1x_1=hx_2y_2$, $y_1x_2=hx_1y_2$, $y_2x_1=-hx_2y_1$, $y_2x_2=hx_1y_1$.
Put $X=x_1^2$, $\theta=x_1^{-1}x_2$, $Y=y_1^2$, $\varphi=y_1^{-1}y_2$.

\begin{proposition}\label{prop:oz-B}
Let $B=\mathbb B(p,h)$ be PI and $m=\operatorname{lcm}(2,\operatorname{ord}h^2)$. Then
$\operatorname{Oz}(B)\cap T=\{(a,b):a,b\in\mu_m\}$, $\Gamma_Z=\Gamma$, and
$|\operatorname{Oz}(B)|=2m^2$.
\end{proposition}

\begin{proof}
From the relations, $x_s^{-1}Y x_s=h^2y_2^2$ and $x_s^{-1}y_2^2x_s=-h^2Y$, and symmetrically $y_jXy_j^{-1}=-h^2x_2^2$ and $y_jx_2^2y_j^{-1}=h^2X$. Moreover
\[
x_1\theta x_1^{-1}=p^{-1}\theta,\qquad y_1\varphi y_1^{-1}=p^{-1}\varphi,\qquad
x_1\varphi x_1^{-1}=-\varphi^{-1},\qquad y_1\theta y_1^{-1}=-\theta^{-1},
\]
the last two from $x_1^{-1}y_1x_1=h\theta y_2$, $x_1^{-1}y_2x_1=-h\theta y_1$ and their
analogues. It follows that $\theta X=-X\theta$, $\varphi Y=-Y\varphi$, $\theta\varphi=-\varphi\theta$,
$YX=-h^4XY$, and that $\theta$ commutes with $Y$ and $\varphi$ with $X$. Take $\mathcal A$
generated by $\kk^\times,X,\theta,Y,\varphi$ and $\Pi=\langle\bar x_1,\bar y_1\rangle\cong C_2^2$. A
monomial $X^a\theta^bY^c\varphi^d$, of degree $(2a,2c)$, is central exactly when
$h^{4a}=h^{4c}=1$, $b\equiv c$ and $d\equiv a\pmod2$. Thus $F_0=\kk(\theta^2,\varphi^2)$, on
which $x_1$ acts by $(-\theta^2,\varphi^{-2})$ and $y_1$ by $(\theta^{-2},-\varphi^2)$,
faithfully, and $\Lambda_C=(2\operatorname{ord}(h^4)\mathbb Z)^2=(m\mathbb Z)^2$. The generator
$g=(x_1,-x_2\mid y_1,-y_2)$ of $\Gamma$ is diagonal and multiplies $\theta,\varphi$ by $-1$,
which is trivial on $L_0=\{\theta^{2b}\varphi^{2d}\}$.

For the explicit element, let $n=\operatorname{ord}h^4$, so $m=2n$. The central monomials
$X^n\varphi^n$ and $Y^n\theta^n$ have degrees $(m,0)$ and $(0,m)$, and $g$ multiplies them by
$(-1)^n$. By Remark~\ref{rem:lift}, $(a,b)g\in\operatorname{Oz}(B)$ when
$a^m=b^m=(-1)^n$; since $\operatorname{Oz}(B)\cap T=\mu_m^2$, these are exactly the elements of
$\operatorname{Oz}(B)$ outside $T$. If $n$ is even take $a=b=1$: then $g\in\operatorname{Oz}(B)$ and
$\operatorname{Oz}(B)\cong C_m^2\times C_2$. If $n$ is odd, take for $a=b$ a primitive $2m$-th
root of unity, so that $a^m=-1$; then $g'=(ax_1,-ax_2\mid ay_1,-ay_2)$ satisfies
$g'^2=(a^2,a^2)$, has order $2m$, and
$\operatorname{Oz}(B)=\langle g'\rangle\times\langle(1,\omega)\rangle\cong C_{2m}\times C_m$
with $\omega$ a primitive $m$-th root of unity. For $h=1$ this is $C_4\times C_2$, generated by
$(ix_1,-ix_2\mid iy_1,-iy_2)$, whose square is $(-1,-1)$, and $(1,-1)$.
\end{proof}

\subsubsection*{The families $\mathbb K$ and $\mathbb L$}\label{ss:oz-KL}
Here $T_3=\{(a_1,a_2,b)\}$ acts by $x_s\mapsto a_sx_s$, $y_j\mapsto by_j$, and
$\Gamma$ has order two outside the loci $\mathbb L(f=1,q=-1)$, $\mathbb L(f=-1,q=\pm1)$,
$\mathbb L(q=f=1)$ (Theorem~\ref{thm:groups}). The relations are
\begin{align*}
\mathbb K:&\quad y_1x_1=hx_1y_1,\ \ y_2x_1=hx_1y_2,\ \ y_1x_2=hx_2y_2,\ \ y_2x_2=hfx_2y_1,\\
\mathbb L:&\quad y_1x_1=hfx_1y_2,\ \ y_2x_1=hfx_1y_1,\ \ y_1x_2=hx_2y_2,\ \ y_2x_2=hx_2y_1,
\end{align*}
with $x_2x_1=qx_1x_2$ and $y_2y_1=-y_1y_2$.

For $\mathbb K$ the group was computed on the PI locus by Rubiano
\cite[Theorem~3.4]{Ru-oz}, in the parameters $a=h$ and $h_{\mathrm{Rub}}=h^2f$; part (i)
below recovers it by the uniform method.

\begin{proposition}\label{prop:oz-KL}
Let $B$ be PI.
\begin{enumerate}
\item In $\mathbb K$, $\operatorname{Oz}(B)\cap T_3$ consists of the triples
\[
\bigl(q^{2j}h^{2k},\ \pm q^i(h^2f)^k,\ \pm h^i(h^2f)^{-j}\bigr),\qquad i,j,k\in\mathbb Z,
\]
with independent signs; it is generated by the conjugations by the normal elements $x_1$,
$x_2^2$, $y_1^2\pm f^{-1}y_2^2$ and $y_1y_2$. Moreover $\Gamma_Z=\Gamma$.
\item In $\mathbb L$, outside the three loci above, $\operatorname{Oz}(B)\cap T_3$ consists of
the triples
\[
\bigl(\pm q^j(hf)^{2k},\ \pm q^{j+2i}h^{2k},\ \pm'(hf)^{2i}f^j\bigr),\qquad i,j,k\in\mathbb Z,
\]
where the first two signs agree; it is generated by the conjugations by $x_1^2$, $x_1x_2$,
$x_2^2$, $y_1^2\pm y_2^2$ and $y_1y_2$. Moreover $\Gamma_Z=\Gamma$.
\end{enumerate}
\end{proposition}

\begin{proof}
(i) Take $\mathcal A$ generated by $\kk^\times,x_1,X_2=x_2^2,y_1,y_2$ and
$\Pi=\langle\bar x_2\rangle$. The relations give $y_jx_1=hx_1y_j$, $y_jX_2=h^2fX_2y_j$,
$X_2x_1=q^2x_1X_2$, and $x_2$ acts by $x_1\mapsto qx_1$, $y_1\mapsto(hf)^{-1}y_2$,
$y_2\mapsto h^{-1}y_1$. A monomial $x_1^aX_2^by_1^cy_2^d$ has degree $(a,2b,c+d)$ and is
central exactly when
\[
q^{2b}h^{c+d}=1,\qquad q^{2a}=(h^2f)^{c+d},\qquad h^a(h^2f)^b=(-1)^d=(-1)^c .
\]
So $c+d=2l$ is even, $F_0=\kk(\varphi^2)$ with $\varphi=y_1^{-1}y_2$, on which $x_2$ acts by
$\varphi^2\mapsto f^2\varphi^{-2}$, and $\Lambda_C=\ker\Phi$, where $\Phi$ is defined on
$\mathbb Z\times2\mathbb Z\times2\mathbb Z$ by
$\Phi(a,2b,2l)=(q^{2b}h^{2l},\,q^{2a}(h^2f)^{-2l},\,h^{2a}(h^2f)^{2b})$. A character $t$ of
$\mathbb Z^3$ is trivial on $\ker\Phi$ if and only if its restriction to
$\mathbb Z\times2\mathbb Z\times2\mathbb Z$ factors through the finite group
$\operatorname{im}\Phi\subseteq\mu_N^3$, that is, has the form
$(z_1,z_2,z_3)\mapsto z_1^iz_2^jz_3^k$ composed with $\Phi$; comparing exponents gives
$a_1=q^{2j}h^{2k}$, $a_2^2=q^{2i}(h^2f)^{2k}$, $b^2=h^{2i}(h^2f)^{-2j}$, which is the
displayed group. The conjugations by $x_1$, $x_2^2$, $y_1^2\pm f^{-1}y_2^2$ and $y_1y_2$ are
$(1,q^{-1},h^{-1})$, $(q^2,1,(h^2f)^{-1})$, $(h^2,\pm h^2f,1)$ and $(h^2,-h^2f,-1)$, which
generate it. The generator $g=(x_1,x_2\mid y_2,fy_1)$ of $\Gamma$ acts on $\varphi$ by
$\varphi\mapsto f\varphi^{-1}$, like $x_2$, and
$\operatorname{Ad}_{x_2}^{-1}\circ g$ multiplies $x_1,X_2,y_1,y_2$ by
$q^{-1},1,hf,hf$; it fixes $\varphi^2$, so Lemma~\ref{lem:crossed}(iii) applies.

(ii) Take $\mathcal A$ generated by $\kk^\times,X_1=x_1^2,\theta=x_1^{-1}x_2,y_1,y_2$ and
$\Pi=\langle\bar x_1\rangle$. Now $\theta y_j=fy_j\theta$, $X_1y_j=(hf)^{-2}y_jX_1$,
$\theta X_1=q^2X_1\theta$, and $x_1$ acts by $\theta\mapsto q^{-1}\theta$,
$y_j\mapsto(hf)^{-1}y_{3-j}$. A monomial $X_1^a\theta^by_1^cy_2^d$ has degree
$(2a-b,b,c+d)$ and is central exactly when $c+d=2l$ is even and
\[
q^{2b}(hf)^{4l}=1,\qquad q^{2a}f^{2l}=1,\qquad (hf)^{2a}f^{-b}=(-1)^c .
\]
Since $\varphi=y_1^{-1}y_2$ has degree zero and changes the sign $(-1)^c$, the degrees of the central monomials are the $(2a-b,b,2l)$ with $q^{2b}(hf)^{4l}=q^{2a}f^{2l}=(hf)^{4a}f^{-2b}=1$.
The same duality argument gives $a_1^2=q^{2j}(hf)^{4k}$, $a_2/a_1=q^{2i}f^{-2k}$,
$b^2=(hf)^{4i}f^{2j}$, the displayed group, and the listed normal elements give
$(1,q^{-2},(hf)^{-2})$, $(q,q^{-1},(h^2f)^{-1})$, $(q^2,1,h^{-2})$,
$(\pm(hf)^2,\pm h^2,1)$ and $(-(hf)^2,-h^2,-1)$. Again $F_0=\kk(\varphi^2)$, with $x_1$
acting by inversion, and the generator $(x_1,x_2\mid y_2,y_1)$ of $\Gamma$ inverts $\varphi$;
$\operatorname{Ad}_{x_1}^{-1}$ composed with it multiplies $X_1,\theta,y_1,y_2$ by
$1,q,hf,hf$, which fixes $\varphi^2$.
\end{proof}

For $q=h=1$ part (i) gives $\operatorname{Oz}(\mathbb K)\cap T_3=1\times\langle-1,f\rangle^2$,
so $|\operatorname{Oz}(\mathbb K(1,f,1))|$ is $8\ell^2$ for $\ell=\operatorname{ord}f$ odd and
$2\ell^2$ for $\ell$ even, as in \cite{GV-K}, where the case $q\ne1$ is left open.

\subsection{Special parameters and summary}\label{ss:oz-special}
\begin{remark}\label{rem:oz-special}
(i) For $f=0$ the members of $\mathbb M$, $\mathbb O$, $\mathbb P$, $\mathbb W$ are not PI,
and neither are $\mathbb D(\pm1,h)$. Indeed $\mathbb D(-1,h)$ has the same relations as
$\mathbb O(0,h)$; in $\mathbb D(1,h)$, with $z=x_1^{-1}x_2$, the relations give
$y_1z=zy_1-y_2$ and $y_2z=zy_2+y_1$, so $(y_1+iy_2)z(y_1+iy_2)^{-1}=z+i$.
In $\mathbb P(0,h)$ the element $x_1$ is normal, and with $z=x_1^{-1}x_2$ the relations give
$y_1z=(z-1)y_1$. In $\mathbb O(0,h)$, $x_1$ is normal and, with $z=x_1^{-1}x_2$ and
$v_\pm=y_1\pm iy_2$, $v_+zv_+^{-1}=-z-i$ and $v_-zv_-^{-1}=-z+i$, so conjugation by
$v_+v_-$ is $z\mapsto z+2i$; the same happens in $\mathbb W(0,h)$ with $v_\pm=y_1\pm y_2$
($z\mapsto z-2$), and in $\mathbb M(0,h)$ with $x_2$ normal, $z=x_2^{-1}x_1$ and
$v_\pm=y_1\pm iy_2$ ($z\mapsto z+2i$). If $B$ were PI, $Q(B)$ would be finite-dimensional
over its center $K$, and $z$ and $z+c$, $c\ne0$, would have the same minimal polynomial
$\mu$ over $K$; then $\mu(t+c)=\mu(t)$, which is impossible in characteristic zero.

(ii) In $\mathbb N$ with $g=0$ and $f\ne0$, Lemma~\ref{lem:one-swap} applies unchanged, with
$\lambda=-1$, and $\Gamma$ has the extra generator $(x_1,-x_2\mid y_1,-y_2)$. It acts on
$(\theta,\varphi)$ by $(\theta^{-1},-\varphi)$, so it and its products with the classes of
Proposition~\ref{prop:oz-NPWZ} invert exactly one of $\theta,\varphi$; since $L_0$ contains
$\theta^2$ and $\theta\varphi$, none of them passes the test of
Lemma~\ref{lem:crossed}(iii). Hence $\operatorname{Oz}(B)$ is as in
Proposition~\ref{prop:oz-NPWZ} with $o=2$: $\operatorname{Oz}(B)\cap T=\mu_m\times\mu_m$,
$m=\operatorname{lcm}(2,\operatorname{ord}f^2)$, $\Gamma_Z$ generated by
$(x_2,-x_1\mid y_2,-y_1)$, and $|\operatorname{Oz}(B)|=2m^2$.

(iii) In $\mathbb N$ with $f=0$, $g\ne0$, the relations are monomial in $x_1,x_2,y_1,y_2$:
$y_jx_1=-gx_2y_j$, $y_jx_2=gx_1y_j$, and $\mathrm{BD}(B)^\circ=T_3=\{(a\mid b_1,b_2)\}$.
Accordingly $B$ is graded by $\mathbb Z^3$, with $x_s$, $y_1$, $y_2$ of degrees
$(1\mid0,0)$, $(0\mid1,0)$, $(0\mid0,1)$.
Take $\mathcal A$ generated by $\kk^\times,x_1,x_2,Y=y_1^2,\varphi=y_1^{-1}y_2$ and
$\Pi=\langle\bar y_1\rangle$. Then $\varphi$ commutes with $x_1,x_2,Y$, $Yx_s=-g^2x_sY$, and
$y_1$ acts by $x_1\mapsto-gx_2$, $x_2\mapsto gx_1$, $\varphi\mapsto-\varphi$. The central
monomials $x_1^ax_2^bY^c\varphi^d$ are those with $(-1)^a=(-1)^b=(-g^2)^c$ and
$(-g^2)^{a+b}=1$, so $F_0=\kk(\theta^2)$ with $\theta=x_1^{-1}x_2$, and $\varphi$, of
degree $(0\mid-1,1)$, is central in $C$. Lemma~\ref{lem:crossed}(ii) gives
$\operatorname{Oz}(B)\cap T_3=\{(a\mid b,b):a,b\in\mu_m\}$ with
$m=\operatorname{lcm}(2,\operatorname{ord}g^2)$. The classes $(x_1,x_2\mid y_2,y_1)$ and
$(x_2,-x_1\mid y_2,-y_1)$ send the central element $\varphi^2$ of degree $(0\mid-2,2)$ to
$\varphi^{-2}$, of degree $(0\mid2,-2)$, so no element of these cosets fixes $Z(B)$; the
class $(x_2,-x_1\mid y_1,-y_2)$ lies in $\Gamma_Z$, because
$\operatorname{Ad}_{y_1}^{-1}$ composed with it multiplies $x_1,x_2,Y,\varphi$ by
$-g^{-1},-g^{-1},1,1$. So $|\operatorname{Oz}(B)|=2m^2$, as for $fg\ne0$.

(iv) In $\mathbb L(f=1,q=-1)$ and $\mathbb L(f=-1,q=\pm1)$ the extra generators of
$\Gamma$ exchange the lines of $x_1$ and $x_2$. By the proof of Proposition~\ref{prop:oz-KL}(ii), $x_1^{2a}$ is central
for some $a>0$ (take $b=l=0$ there), and these generators send it to a multiple of
$x_2^{2a}$, so no element of their cosets fixes $Z(B)$; hence $\Gamma_Z$ and $\operatorname{Oz}(B)$ are as in
Proposition~\ref{prop:oz-KL}(ii). In $\mathbb L(q=f=1)$ the plane $A_x$ is commutative and
$y_jP=h^dPy_{3-j}$ for $P\in(A_x)_d$, $d$ odd, and $y_jP=h^dPy_j$ for $d$ even. So every
homogeneous polynomial in $x_1,x_2$ of degree $d\in\operatorname{lcm}(2,\operatorname{ord}h)\mathbb Z$
is central, and an element $(A,b)$ of $\mathrm{BD}(B)^\circ=GL(V_x)\times\kk^\times$ fixing them
has $A$ scalar. Thus $\operatorname{Oz}(B)\subseteq T\langle S_y\rangle$, where
$S_y=(x_1,x_2\mid y_2,y_1)$, and the proof of
Proposition~\ref{prop:oz-KL}(ii), with $\theta$ now of degree zero and central, gives
$\operatorname{Oz}(B)\cap T=\mu_m\times\mu_m$ with $m=\operatorname{lcm}(2,\operatorname{ord}h^2)$
and $\Gamma_Z=\Gamma$, the specialization $q=f=1$ of the formula there.
\end{remark}

\subsubsection*{Summary}\label{ss:oz-summary}
Table~\ref{tab:oz} collects the ozone groups in the order of the cases of
\cite[Section~4]{ZZ09}, which group the families by the parameters of the two planes. The
subsections above follow instead the method of proof, since the joint statements for
$\mathbb E,\mathbb J$, for $\mathbb F,\mathbb I$, for $\mathbb D,\mathbb G$, for $\mathbb B,\mathbb O$,
for $\mathbb Q,\mathbb R,\mathbb V$ and for $\mathbb N,\mathbb P,\mathbb W,\mathbb Z$ cross those
cases. The families $\mathbb A,\mathbb H,\mathbb X,\mathbb Y$ have no PI member \cite{GV-PI}. When $\Gamma_Z\ne1$, an element of each class of $\Gamma_Z$ is
$tg$, with $g$ the listed lift and $t\in T_r$ solving $t(\deg z_i)=\chi_i$ on a basis
$z_1,\dots,z_r$ of central monomials (Remark~\ref{rem:lift}); for $\mathbb B$
this is made explicit in Proposition~\ref{prop:oz-B}, and for $\mathbb S$, $\mathbb E$,
$\mathbb J$, $\mathbb T$, $\mathbb U$ the element is the conjugation by a normal element
given there.

\begin{table}[htbp]
\centering
\small
\caption{Ozone groups on the PI locus, in the order of \cite[Section~4]{ZZ09}. Notation as in
the cited statements; ``not PI'' refers to the whole family or to the indicated parameters.}\label{tab:oz}
\begin{tabular}{c c l l}
\toprule
\cite{ZZ09} & Family & $|\operatorname{Oz}(B)|$ & Reference\\
\midrule
4.1.4 & $\mathbb A$ & not PI & \cite{GV-PI}\\
4.2.2 & $\mathbb B$ & $2m^2$, $m=\operatorname{lcm}(2,\operatorname{ord}h^2)$ & Prop.~\ref{prop:oz-B}\\
      & $\mathbb C$ & $3k^2$, $k=\operatorname{ord}(\lambda^3)$ & Prop.~\ref{prop:oz-C}\\
4.2.3 & $\mathbb D$ & $(\operatorname{PIdeg}B)^2/\operatorname{ord}(p^2)^2$; not PI if $p=\pm1$ & Prop.~\ref{prop:oz-DG}, Rem.~\ref{rem:oz-special}\\
      & $\mathbb E$ & $2m^2$, $m=\operatorname{lcm}(2,\operatorname{ord}2h^2)$ & Prop.~\ref{prop:oz-EJ}\\
      & $\mathbb F$ & $m^2$, $m=\operatorname{lcm}(2,\operatorname{ord}2ph^2)$ & Prop.~\ref{prop:oz-FI}\\
4.2.4 & $\mathbb G$ & $(\operatorname{PIdeg}B)^2/\operatorname{ord}(p^2)^2$ & Prop.~\ref{prop:oz-DG}\\
4.3.1 & $\mathbb H$ & not PI & \cite{GV-PI}\\
4.3.2 & $\mathbb I$ & $m^2$, $m=\operatorname{lcm}(2,\operatorname{ord}2qh^2)$ & Prop.~\ref{prop:oz-FI}\\
      & $\mathbb J$ & $2m^2$, $m=\operatorname{lcm}(2,\operatorname{ord}2h^2)$ & Prop.~\ref{prop:oz-EJ}\\
      & $\mathbb K$, $\mathbb L$ & $2\,|\operatorname{Oz}(B)\cap T_3|$, explicit & Prop.~\ref{prop:oz-KL}, Rem.~\ref{rem:oz-special}\\
4.3.3 & $\mathbb M$ & $2m^2$, $m=\operatorname{lcm}(2,\operatorname{ord}h^2(1-f))$; not PI if $f=0$ & Prop.~\ref{prop:oz-M}\\
      & $\mathbb N$ & $2m^2$, $m=\operatorname{lcm}(2,\operatorname{ord}(f^2-g^2))$ & Prop.~\ref{prop:oz-NPWZ}, Rem.~\ref{rem:oz-special}\\
      & $\mathbb O$ & $4n^2$ ($o$ odd), $2m^2$ ($o$ even); not PI if $f=0$ & Prop.~\ref{prop:oz-O}\\
      & $\mathbb P$ & $2m^2$, $m=\operatorname{lcm}(2,\operatorname{ord}h^2(1-f))$; not PI if $f=0$ & Prop.~\ref{prop:oz-NPWZ}\\
      & $\mathbb Q$, $\mathbb R$ & $\operatorname{lcm}(2,\operatorname{ord}h)^2$ & Props.~\ref{prop:oz-Q}, \ref{prop:oz-RV}\\
      & $\mathbb S$ & $4m^2$, $m=\operatorname{lcm}(2,\operatorname{ord}4h^2)$ & Prop.~\ref{prop:oz-S}\\
      & $\mathbb T$, $\mathbb U$ & $2m^2$, $m=\operatorname{lcm}(2,\operatorname{ord}4h^2)$ & Prop.~\ref{prop:oz-TU}\\
4.3.4 & $\mathbb V$ & $\operatorname{lcm}(2,\operatorname{ord}h)^2$ & Prop.~\ref{prop:oz-RV}\\
      & $\mathbb W$ & $4n^2$ ($o$ odd), $2m^2$ ($o$ even); not PI if $f=0$ & Prop.~\ref{prop:oz-NPWZ}\\
      & $\mathbb X$, $\mathbb Y$ & not PI & \cite{GV-PI}\\
4.4.4 & $\mathbb Z$ & $4n^2$ ($o$ odd), $2m^2$ ($o$ even) & Prop.~\ref{prop:oz-NPWZ}\\
\bottomrule
\end{tabular}
\end{table}

\subsection{Isomorphism types}\label{ss:oz-types}
The order does not determine $\operatorname{Oz}(B)$. In $\mathbb S$, $\mathbb B$, $\mathbb F$,
$\mathbb I$ and $\mathbb C$ the propositions above already give it as a product of cyclic
groups, and for $\mathbb K$ the invariant factors are in \cite[Corollary~3.5]{Ru-oz}. In the
other families, except $\mathbb D$ and $\mathbb G$, $A=\operatorname{Oz}(B)\cap T_r$ has
index two in $\operatorname{Oz}(B)$, and what is left to compute is the square of one element
outside $A$. All groups here are written multiplicatively, and $A^2$ is the group of squares.

\begin{lemma}\label{lem:index-two}
Let $\mathcal G$ be a finite abelian group and $A\le\mathcal G$ a subgroup of index two.
\begin{enumerate}
\item Suppose $A\cong\mu_k^2$ with $k$ even, and let $\sigma\in\mathcal G\setminus A$. If
$\sigma^2\in A^2$, then $\mathcal G\cong\mu_2\times\mu_k^2$. Otherwise
$\mathcal G\cong\mu_k\times\mu_{2k}$, and no element of $\mathcal G\setminus A$ has order two.
\item Suppose $A=\mu_{2n}\times\mu_n$, and let $\sigma\in\mathcal G\setminus A$ with
$\sigma^2=(a_0,b_0)$, $a_0\in\mu_n$. If $n$ is odd, or if $n$ is even and
$b_0^{n/2}\ne1$, then $\mathcal G\cong\mu_{2n}\times\mu_{2n}$.
\end{enumerate}
\end{lemma}

\begin{proof}
(i) Replacing $\sigma$ by $\sigma a$ with $a\in A$ multiplies $\sigma^2$ by $a^2$, so the class
of $\sigma^2$ in $A/A^2\cong\mu_2^2$ depends only on $A$. If $\sigma^2=a^2$, then $\sigma a^{-1}$
has order two and $\mathcal G=A\times\langle\sigma a^{-1}\rangle$. Suppose $\sigma^2\notin A^2$.
The group $\operatorname{Aut}(A)=GL_2(\mathbb Z/k)$ maps onto $GL_2(\mathbb F_2)$, which acts
transitively on the nonzero vectors of $A/A^2$. So $A=A_1\times A_2$ with $A_i\cong\mu_k$ and
$\sigma^2\in gA^2$ for a generator $g$ of $A_2$, and after changing $\sigma$ we have
$\sigma^2=g$. Then $\langle\sigma\rangle\cong\mu_{2k}$, $\langle\sigma\rangle\cap A=A_2$, and
$A_1\langle\sigma\rangle$ is a direct product of order $2k^2=|\mathcal G|$. An element
$\tau\in\mathcal G\setminus A$ of order two would give $\tau^2=1\in A^2$.

(ii) Since $a_0$ is a square in $\mu_{2n}$, after replacing $\sigma$ by $(s,1)\sigma$ we may
assume $\sigma^2=(1,b_0)$. If $n$ is odd, $b_0=r^2$ with $r\in\mu_n$, the element
$(1,r^{-1})\sigma$ has order two, and
$\mathcal G\cong\mu_2\times\mu_{2n}\times\mu_n\cong\mu_{2n}\times\mu_{2n}$. If $n$ is even,
$b_0\notin\mu_{n/2}=\mu_n^2$, so $b_0=r^2\zeta$ with $r\in\mu_n$ and $\zeta$ a generator of
$\mu_n$. Then $\sigma'=(1,r^{-1})\sigma$ has $\sigma'^2=(1,\zeta)$, it has order $2n$,
$\langle\sigma'\rangle\cap A=1\times\mu_n$, and $\mathcal G=(\mu_{2n}\times1)\times
\langle\sigma'\rangle$ because both sides have order $4n^2$.
\end{proof}

\begin{proposition}\label{prop:oz-types-one}
Let $B$ be PI.
\begin{enumerate}
\item In $\mathbb E$ and $\mathbb J$, with $k=\operatorname{ord}(2h^2)$ and
$m=\operatorname{lcm}(2,k)$, $\operatorname{Oz}(B)\cong\mu_2\times\mu_m^2$ if $4\mid k$, and
$\operatorname{Oz}(B)\cong\mu_m\times\mu_{2m}$ otherwise.
\item In $\mathbb T$ and $\mathbb U$, with $m=\operatorname{lcm}(2,\operatorname{ord}4h^2)$,
$\operatorname{Oz}(B)\cong\mu_2\times\mu_m^2$.
\item In $\mathbb Q$, $\mathbb R$ and $\mathbb V$, with $\ell=\operatorname{ord}h$,
\[
\operatorname{Oz}(B)\cong
\begin{cases}
\mu_\ell\times\mu_{4\ell}, & \ell\ \text{odd},\\
\mu_{\ell/2}\times\mu_{2\ell}, & \ell\equiv2\pmod4,\\
\mu_2\times\mu_{\ell/2}\times\mu_\ell, & 4\mid\ell.
\end{cases}
\]
\end{enumerate}
\end{proposition}

\begin{proof}
(i) By Proposition~\ref{prop:oz-EJ}, $\operatorname{Oz}(\mathbb E)=H\sqcup Hc$ with
$H=\mu_m^2$ and $c^2=(s^2,-1)$, $s=2h^2$. The order of $s^2$ is $m/2$, so $s^2\in\mu_{m/2}$,
the group of squares of $\mu_m$. And $-1\in\mu_{m/2}$ exactly when $4\mid m$, that is,
$4\mid k$. Lemma~\ref{lem:index-two}(i) gives the result for $\mathbb E$, and
Proposition~\ref{prop:oz-EJ}(ii) transfers it to $\mathbb J$.

(ii) By Proposition~\ref{prop:oz-TU}, $c$ multiplies $u_\pm$ by $\mp\zeta$ and fixes $v_\pm$,
so $c^2=(\zeta^2,1)$, and $\zeta^2$ has order $m/2$. So $c^2\in H^2$. The same holds for
$\mathbb U$.

(iii) In $\mathbb Q$ put $n=\operatorname{ord}(h^2)$ and $L=\operatorname{lcm}(2,\ell)$. By
Proposition~\ref{prop:oz-Q}, $\operatorname{Oz}=H\sqcup Hc$ with $H=\mu_n\times\mu_L$ and
$c^2=(1,\omega)$, $\omega=-h^{-2}$. In $\mathbb R$ the map $(a,b)\mapsto(ab,a)$ identifies
$H_R$ with $\mu_n\times\mu_L$ and sends $c_R^2$ to $(1,-h^2)$; we put $\omega=-h^2$. In
$\mathbb V$, replacing $c_V$ by $(h^{-2},1)c_V$ gives an element of $H_Vc_V$ with square
$(1,-h^{-2})$. So in all three cases $\operatorname{Oz}=H\sqcup Hc$ with
$H=\mu_n\times\mu_L$ and $c^2=(1,\omega)$, $\omega=-h^{\mp2}$.

If $\ell$ is odd, then $n=\ell$, $L=2\ell$ and $\omega$ generates $\mu_{2\ell}$. So $c$ has
order $4\ell$, $\langle c\rangle\cap H=1\times\mu_{2\ell}$, and
$\operatorname{Oz}=(\mu_\ell\times1)\times\langle c\rangle$. If $\ell=2u$ with $u$ odd, then
$n=u$, $L=\ell$ and $\omega=h^{u\mp2}$, where $u\mp2$ is odd and prime to $u$; so $\omega$
generates $\mu_\ell$, and as before $\operatorname{Oz}=(\mu_u\times1)\times\langle c\rangle\cong
\mu_{\ell/2}\times\mu_{2\ell}$. If $4\mid\ell$, then $\omega=h^{\ell/2\mp2}=r^2$ with
$r=h^{\ell/4\mp1}\in\mu_L$, the element $(1,r^{-1})c$ has order two, and
$\operatorname{Oz}\cong H\times\mu_2$.
\end{proof}

For the families of Section~\ref{ss:oz-crossed} the element outside $A$ is the ozone
automorphism $t^{-1}g$ of Remark~\ref{rem:lift}, and its square can be read off from two
central monomials.

\begin{lemma}\label{lem:lift-square}
Let $B$ be PI with $\mathrm{BD}(B)^\circ=T$, let $\mathcal N,\mathcal A$ be as in
Lemma~\ref{lem:crossed}, and suppose
$\operatorname{Oz}(B)\cap T=\{aI_{V_x}\oplus bI_{V_y}:a,b\in\mu_m\}$ with $m$ even and
$|\Gamma_Z|=2$. Let $g\in\mathrm{BD}(B)$ be a lift of the nontrivial class of $\Gamma_Z$
with $g(\mathcal A)\subseteq\mathcal A$ and $g^2=\gamma_xI_{V_x}\oplus\gamma_yI_{V_y}$, and
let $w\in\mathcal N$ be such that $\operatorname{Ad}_w^{-1}\circ g$ multiplies each
$z\in\mathcal A$ by a scalar $\chi(z)$, with $\chi=1$ on $L_0$. Let $z_x,z_y\in\mathcal A_Z$
have bidegrees $(m,0)$ and $(0,m)$, and put
\[
\vartheta_x=\gamma_x^{m/2}\chi(z_x)^{-1},\qquad \vartheta_y=\gamma_y^{m/2}\chi(z_y)^{-1}.
\]
Then $\vartheta_x,\vartheta_y=\pm1$, and $\operatorname{Oz}(B)\cong\mu_2\times\mu_m^2$ if
$\vartheta_x=\vartheta_y=1$, and $\operatorname{Oz}(B)\cong\mu_m\times\mu_{2m}$ otherwise.
\end{lemma}

\begin{proof}
By the proof of Lemma~\ref{lem:crossed}(iii), $\sigma=t^{-1}g$ lies in
$\operatorname{Oz}(B)$ for the element $t=aI_{V_x}\oplus bI_{V_y}$ of $T$ with
$t(\deg z)=\chi(z)$ for $z\in\mathcal A_Z$; in particular $a^m=\chi(z_x)$ and
$b^m=\chi(z_y)$. By Corollary~\ref{cor:structure}(i), $g$ commutes with $T$, so
$\sigma^2=a^{-2}\gamma_xI_{V_x}\oplus b^{-2}\gamma_yI_{V_y}$, an element of
$\operatorname{Oz}(B)\cap T$. An element of $\mu_m$ is a square in $\mu_m$ exactly when its
$(m/2)$th power is $1$, and $(a^{-2}\gamma_x)^{m/2}=\vartheta_x$,
$(b^{-2}\gamma_y)^{m/2}=\vartheta_y$. Now apply Lemma~\ref{lem:index-two}(i).
\end{proof}

\begin{proposition}\label{prop:oz-types-two}
Let $B$ be a PI member of $\mathbb M$, $\mathbb N$, $\mathbb O$, $\mathbb P$, $\mathbb W$ or
$\mathbb Z$, with $f\ne0$ in $\mathbb M$, $\mathbb O$, $\mathbb P$, $\mathbb W$, and $fg\ne0$ in $\mathbb N$. Let $\kappa$ and $o$ be as in
Propositions~\ref{prop:oz-M}, \ref{prop:oz-NPWZ} and~\ref{prop:oz-O}, where in $\mathbb M$ we
put $o=e=\operatorname{ord}(\rho_1/\rho_2)$, and let $N=\operatorname{ord}\kappa$ and
$m=\operatorname{lcm}(2,N)$.
\begin{enumerate}
\item In $\mathbb M$, $\mathbb N$ and $\mathbb P$,
$\operatorname{Oz}(B)\cong\mu_2\times\mu_m^2$ if $4\mid o$, or if $o$ and $N$ are odd, or if
$o\equiv N\equiv2\pmod4$. Otherwise $\operatorname{Oz}(B)\cong\mu_m\times\mu_{2m}$.
\item In $\mathbb O$, $\mathbb W$ and $\mathbb Z$, if $o$ is odd then
$\operatorname{Oz}(B)\cong\mu_{2N}\times\mu_{2N}$. If $o$ is even,
$\operatorname{Oz}(B)\cong\mu_2\times\mu_m^2$ when $4\mid o$ or $N$ is odd, and
$\operatorname{Oz}(B)\cong\mu_m\times\mu_{2m}$ otherwise.
\end{enumerate}
The same holds in $\mathbb N(g=0)$ with $o=2$.
\end{proposition}

\begin{proof}
Note that $\kappa^{m/2}=-1$ exactly when $N$ is even, and $(-\kappa)^{m/2}=1$ exactly when
$N\equiv2\pmod4$. In the even cases of (ii) and in (i),
Propositions~\ref{prop:oz-M}, \ref{prop:oz-NPWZ} and~\ref{prop:oz-O} give
$\operatorname{Oz}(B)\cap T=\mu_m^2$, and we apply Lemma~\ref{lem:lift-square} with the lift
$g$ listed there. In the table below, $g$ is that lift, $w$ is the element used in the proofs
of those propositions, and the last column gives $(\vartheta_x,\vartheta_y)$.
\[
\renewcommand{\arraystretch}{1.1}\setlength{\arraycolsep}{4pt}
\begin{array}{c|c|c|c|c}
B & o & g & w & (\vartheta_x,\vartheta_y)\\ \hline
\mathbb P & \text{odd} & (x_1,-x_2\mid y_2,y_1) & a_+ & (1,\kappa^{m/2})\\
\mathbb P & \equiv2 & (-x_2,f^{-1}x_1\mid y_2,y_1) & a_+ & ((-\kappa)^{m/2},(-\kappa)^{m/2})\\
\mathbb P & \equiv0 & (x_2,f^{-1}x_1\mid y_1,y_2) & 1 & (1,1)\\
\mathbb N & \text{odd} & (x_2,-x_1\mid y_1,-y_2) & a_+ & (\kappa^{m/2},1)\\
\mathbb N & \equiv2 & (x_2,-x_1\mid y_2,-y_1) & a_+ & ((-\kappa)^{m/2},(-\kappa)^{m/2})\\
\mathbb N & \equiv0 & (x_1,x_2\mid y_2,y_1) & 1 & (1,1)\\
\mathbb M & \text{odd} & g_1 & u_+ & (1,\kappa^{m/2})\\
\mathbb M & \equiv2 & g_2 & v_+ & ((-\kappa)^{m/2},1)\\
\mathbb M & \equiv0 & g_1g_2 & 1 & (1,1)\\
\mathbb O & \text{even} & (-x_2,f^{-1}x_1\mid -y_2,y_1) & 1 & (\pm1,\pm1)^{*}\\
\mathbb Z & \text{even} & (x_2,x_1\mid y_1,y_2) & 1 & ((-1)^{\delta o/2},1)\\
\mathbb W & \text{even} & (x_1,x_2\mid y_2,y_1) & 1 & (1,(-1)^{\delta o/2})
\end{array}
\]
Here $\delta\in\{0,1\}$ is defined by $(-1)^\delta=\kappa^{m/2}$, and in the row marked
${}^*$ both entries equal $(-1)^{\delta o/2}$. These values give (i) and the
even case of (ii). We verify the rows.

\emph{$\mathbb N$, $\mathbb P$, $\mathbb W$, $\mathbb Z$.} We use the notation of
Lemma~\ref{lem:one-swap}, with $a$-plane and $b$-plane as there; in $\mathbb N$ and
$\mathbb W$ the $a$-plane is $V_y$, and we compute in $B^{\mathrm{op}}$. A monomial
$U^a\theta^cb_+^eb_-^d$ has bidegree $(2a,e+d)$ in the $a$- and $b$-plane, and it is central
in $C$ exactly when the four conditions in the proof of Lemma~\ref{lem:one-swap} hold. When
$w=a_+$, the proof of Proposition~\ref{prop:oz-NPWZ} shows that
$\operatorname{Ad}_{a_+}^{-1}\circ g$ multiplies $U$ by the scalar by which $g$ multiplies
$U$, $\theta$ by $1$ for the first generator and by $-1$ for the product of the two
generators, and $b_+,b_-$ by $\xi c_3,\eta\xi c_1$, where $g(b_+)=\xi b_-$. When $w=1$, the
map $g$ is diagonal in $a_\pm,b_\pm$, fixes or rescales $U$, sends $\theta$ to $-\theta$ and
fixes $b_\pm$. We use the central monomials
\[
\begin{array}{l|l|l}
 & \text{bidegree }(m,0) & \text{bidegree }(0,m)\\ \hline
o\text{ odd, }\epsilon=-1 & U^{m/2}\varphi^{d},\ \ d\in\{0,o\},\ (-1)^d=\kappa^{m/2} &
b_+^{m/2}b_-^{m/2}\varphi^{-io},\ \ i\in\{0,1\},\ m/2-io\ \text{even}\\
o\text{ even} & U^{m/2}\theta^{c},\ \ c\in\{0,o/2\},\ \lambda^c=\kappa^{m/2} &
\theta^{c'}b_+^{m/2}b_-^{m/2},\ \ c'\in\{0,o/2\},\ \lambda^{c'}=\epsilon^{m/2}
\end{array}
\]
with bidegrees taken in the $a$- and $b$-plane; recall $\lambda^{o/2}=-1$ for
$o$ even. In $\mathbb P$ the lifts multiply $U$ by $1$, $f^{-1}$, $f^{-1}$, and
$g^2=1$, $(-f^{-1})I_{V_x}\oplus I$, $f^{-1}I_{V_x}\oplus I$ in the three rows; also
$\xi=\eta=1$, $c_1=\rho_1$, $c_3=\rho_2$, so $\chi(\varphi)=\lambda^{-1}$ and
$\chi(b_+b_-)=\kappa$. For $o$ odd this gives $\chi(z_x)=1$ and
$\chi(z_y)=\kappa^{m/2}\lambda^{io}=\kappa^{m/2}$. For $o\equiv2$ it gives
$\chi(z_x)=f^{-m/2}(-1)^c=f^{-m/2}\kappa^{m/2}$, because $o/2$ is odd, and
$\chi(z_y)=(-1)^{c'}\kappa^{m/2}=(-\kappa)^{m/2}$. For $4\mid o$ it gives
$\chi(z_x)=f^{-m/2}$ and $\chi(z_y)=1$, because now $(-1)^c=(-1)^{c'}=1$. In $\mathbb N$ the
lifts fix $U$, $\xi=1$, $\eta=-1$, $c_1=\alpha$, $c_3=\beta$, $\kappa=\alpha\beta$, and
$g^2=-I_{V_x}\oplus I_{V_y}$, $-I_{V_x}\oplus-I_{V_y}$, $1$. So $\chi(\varphi)=-\alpha/\beta=
\lambda^{-1}$ and $\chi(b_+b_-)=-\kappa$, and the same computation gives
$\chi=(1,(-\kappa)^{m/2})$, $(\kappa^{m/2},\kappa^{m/2})$ and $(1,1)$ on the monomials of
bidegree $(m,0)$ and $(0,m)$ in the $a$- and $b$-plane; with the $a$-plane equal to $V_y$
this is the table. In $\mathbb Z$ and $\mathbb W$, $\epsilon=1$, $g^2=1$, $g$ fixes $U$ and
$b_\pm$, and $\chi(z)=(-1)^c$ on the first monomial and $1$ on the second, since
$\lambda^{c'}=1$ forces $(-1)^{c'}=1$; and $(-1)^c=(-1)^{\delta o/2}$.

\emph{$\mathbb M$.} Here $z_x=U^{m/2}$ and $z_y=V^{m/2}$, since $m/2=\operatorname{ord}(\kappa^2)$
is the exponent $n_2$ of Lemma~\ref{lem:M-model}. From $u_+\mapsto u_-$,
$v_+\mapsto iv_-$ for $g_1$, $u_+\mapsto iru_-$, $v_+\mapsto v_-$ for $g_2$, and
\eqref{eq:M-action}: $g_1$ fixes $U$, sends $V$ to $-V$, and
$\operatorname{Ad}_{u_+}^{-1}(V)=-\kappa V$, so $\chi(U)=1$, $\chi(V)=\kappa$ and $g_1^2=1$;
$g_2$ sends $U$ to $-fU$, fixes $V$, and $\operatorname{Ad}_{v_+}^{-1}(U)=\kappa^{-1}U$, so
$\chi(U)=-f\kappa^{-1}$, $\chi(V)=1$ and $g_2^2=fI_{V_x}\oplus I$; finally $g_1g_2$ multiplies
$u_\pm$ by $\pm ir$ and $v_\pm$ by $\mp i$, so it multiplies $U,V$ by $-f,-1$ and
$(g_1g_2)^2=-fI_{V_x}\oplus-I_{V_y}$.

\emph{$\mathbb O$, $o$ even.} The lift multiplies $u_\pm$ by $\pm\frac ir$ and $v_\pm$ by
$\pm i$, so it sends $U,w,\theta_x,\theta_y$ to $-f^{-1}U$, $-r^{-1}w$, $-\theta_x$,
$-\theta_y$, and its square is $-f^{-1}I_{V_x}\oplus-I_{V_y}$. By the conditions in the proof
of Proposition~\ref{prop:oz-O}, the monomials
\[
z_x=U^{m/2}\theta_y^{\delta o/2},\qquad z_y=U^{-m/2}w^m\theta_x^{-m/2}\theta_y^{m/2+\delta o/2}
\]
are central, of bidegrees $(m,0)$ and $(0,m)$, and
\[
\chi(z_x)=(-f^{-1})^{m/2}(-1)^{\delta o/2},\qquad
\chi(z_y)=(-f)^{m/2}f^{-m/2}(-1)^{\delta o/2}=(-1)^{m/2}(-1)^{\delta o/2}.
\]

\emph{The odd case of (ii).} Let $n=N$. In $\mathbb Z$, $A=\{(a,b):a^{2n}=b^n=1\}$, the lift
$g=(x_1,-x_2\mid y_1,-y_2)$ has $g^2=1$, $w=a_+$, $\xi=\eta=1$, and $g$ fixes $U$. The
monomial $U^n$ is central of bidegree $(2n,0)$ with $\chi(U^n)=1$, so the element $t$ of
Lemma~\ref{lem:lift-square} has $a^{2n}=1$ and the first coordinate $a^{-2}$ of $\sigma^2$
lies in $\mu_n$. If $n$ is even, $b_+^{n/2}b_-^{n/2}$ is central of bidegree $(0,n)$, and
$\chi(b_+^{n/2}b_-^{n/2})=(\sigma_1\sigma_2)^{n/2}=\kappa^{n/2}=-1$, so
$(b^{-2})^{n/2}=-1$. In $\mathbb W$ the same holds with the planes exchanged:
$g=(x_2,f^{-1}x_1\mid y_1,-y_2)$ has $g^2=f^{-1}I_{V_x}\oplus I_{V_y}$, $\xi=i/r$,
$\eta=-1$, and $\chi(b_+^{n/2}b_-^{n/2})=(-\xi^2\sigma_1\sigma_2)^{n/2}=(\kappa/f)^{n/2}$,
so the $V_x$-coordinate $b^{-2}f^{-1}$ of $\sigma^2$ has $(n/2)$th power $\kappa^{-n/2}=-1$.
In $\mathbb O$, $A=\{(a,b):a^{2n}=(ab)^n=1\}\cong\mu_{2n}\times\mu_n$ by $(a,b)\mapsto(a,ab)$,
$g=(x_1,-x_2\mid y_1,-y_2)$, $g^2=1$, $w=u_+$, and by the proof of
Proposition~\ref{prop:oz-O}, $\chi$ fixes $U$ and $\theta_x$ and multiplies $\theta_y$ and
$w$ by $\lambda^{-1}$ and $\rho_1$. The monomial $U^n$ gives $a^{2n}=1$; for $n$ even,
$w^n\theta_x^{-n/2}\theta_y^{n/2}$ is central of bidegree $(n,n)$ with
$\chi=\rho_1^n\lambda^{-n/2}=(\rho_1\rho_2)^{n/2}=-1$, so $(ab)^n=-1$ and the second coordinate
$(ab)^{-2}$ of $\sigma^2$ has $(n/2)$th power $-1$. In all three families
Lemma~\ref{lem:index-two}(ii) gives $\mu_{2n}\times\mu_{2n}$.

For $\mathbb N(g=0)$, Remark~\ref{rem:oz-special}(ii) gives $\operatorname{Oz}(B)\cap T=\mu_m^2$
and the lift $(x_2,-x_1\mid y_2,-y_1)$, and the row $o\equiv2$ of $\mathbb N$ applies with
$\lambda=-1$.
\end{proof}

So in $\mathbb M$, $\mathbb N$, $\mathbb P$ with $4\nmid o$, and in $\mathbb O$, $\mathbb W$,
$\mathbb Z$ with $o\equiv2\pmod4$, the order $2m^2$ is the same for both types, and the type is
decided by the $2$-adic valuations of $o$ and of $\operatorname{ord}\kappa$.

In $\mathbb L$ the torus $T_3$ has dimension three, and the element outside $A$ can be taken
to be a conjugation. Write elements of $T_3$ as $(a_1,c,b)$, acting by $x_1\mapsto a_1x_1$,
$x_2\mapsto a_1cx_2$, $y_j\mapsto by_j$, and put
\[
w=(hf)^2,\qquad n_0=|\langle q^2,f^2,h^4\rangle|,\qquad \nu_q=\nu_2(\operatorname{ord}q),\quad
\nu_f=\nu_2(\operatorname{ord}f),\quad \nu_h=\nu_2(\operatorname{ord}h).
\]

\begin{proposition}\label{prop:oz-types-L}
Let $B=\mathbb L(q,f,h)$ be PI.
\begin{enumerate}
\item If $\nu_h\ge2$ and $\nu_h>\max(\nu_q,\nu_f)$, then $\operatorname{Oz}(B)\cong\mu_{2n_0}\times\mu_{4n_0}$.
\item If {\rm(i)} does not apply and $\nu_q\ge\max(\nu_f,2)$, then $\operatorname{Oz}(B)\cong\mu_2\times\mu_{2n_0}^2$.
\item In the remaining cases $\operatorname{Oz}(B)\cong\mu_2^2\times\mu_{n_0}\times\mu_{2n_0}$.
\end{enumerate}
No element of $\operatorname{Oz}(B)\setminus T_3$ has order two in cases {\rm(i)} and {\rm(ii)}.
\end{proposition}

\begin{proof}
By Proposition~\ref{prop:oz-KL}(ii) and Remark~\ref{rem:oz-special}(iv),
$A=\operatorname{Oz}(B)\cap T_3$ is generated by $\varepsilon_1=(-1,1,1)$,
$\varepsilon_2=(1,1,-1)$, $\gamma=(q,1,f)$, $\ell=(w,f^{-2},1)$ and $s=(1,q^2,w)$; these are
the parameters $j$, $k$, $i$ of the triple there. The element $x_1$ is normal, and
$\sigma=\operatorname{Ad}_{x_1}$ fixes $x_1$, sends $x_2$ to $q^{-1}x_2$ and $y_j$ to
$(hf)^{-1}y_{3-j}$. So $\sigma=P(1,q^{-1},(hf)^{-1})$ with $P=(x_1,x_2\mid y_2,y_1)$, and
$\sigma\notin A$. Since $\Gamma_Z$ has order two, $\operatorname{Oz}(B)=A\sqcup A\sigma$. The
swap $P$ commutes with $T_3$ and $P^2=1$, so $\chi\mapsto(1;\chi)$, $P\chi\mapsto(-1;\chi)$
is an injective homomorphism $\operatorname{Oz}(B)\to\mu_2\times(\kk^\times)^3$. Its image
$H$ is generated by $\varepsilon_1,\varepsilon_2,\gamma,\ell$ in $1\times(\kk^\times)^3$ and
by $\sigma=(-1;1,q^{-1},(hf)^{-1})$, since $\sigma^2=(1;s^{-1})$.

\emph{Odd part.} Every coordinate of every generator is a monomial in $-1,q,f,h$. Projecting
the group of roots of unity onto its odd part is a homomorphism, so the odd part of $H$ is
generated by the odd parts $\gamma',\ell',s'$ of $\gamma,\ell,s$; the odd part of $\sigma$
is a power of the odd part of $\sigma^2$. Let $q',f',h'$ be the odd parts of $q,f,h$, let
$\zeta$ generate $\langle q',f',h'\rangle$, of odd order $n_0'$, and write $q'=\zeta^\alpha$,
$f'=\zeta^\beta$, $h'=\zeta^{\eta}$. The exponent vectors of $\gamma',\ell',s'$ are the rows
of
\[
\begin{pmatrix}\alpha&0&\beta\\2(\beta+\eta)&-2\beta&0\\0&2\alpha&2(\beta+\eta)\end{pmatrix},
\]
whose determinant is $0$ and whose $2\times2$ minors include $2\beta^2$, $2\alpha^2$ and
$4(\beta+\eta)^2$. An odd prime dividing $n_0'$ and all minors would divide
$\alpha,\beta,\eta$. So the second determinantal divisor is prime to $n_0'$, and the rows
span a subgroup of $(\mathbb Z/n_0')^3$ isomorphic to $(\mathbb Z/n_0')^2$. Since
squaring is bijective on groups of odd order, $n_0'$ is the odd part of $n_0$, and the odd
part of $H$ is $\mu_{n_0'}^2$.

\emph{$2$-part.} In the same way the $2$-part of $H$ is the group built from the $2$-parts
of $q,f,h$, so we may assume that $q,f,h$ have orders $2^{\nu_q},2^{\nu_f},2^{\nu_h}$; the
$2$-part of $n_0$ is $2^d$ with $d=\max(\nu_q-1,\nu_f-1,\nu_h-2,0)$. In a cyclic $2$-group of
roots of unity an element lies in the subgroup generated by any element of larger or equal
order, and we use this freely.

Case (i). Here $hf$ has order $2^{\nu_h}$, $\sigma$ has order $2^{\nu_h}$ and $\ell$ has order
$2^{\nu_h-1}$. We have $\varepsilon_2=\sigma^{2^{\nu_h-1}}$ and
$\varepsilon_1=\ell^{2^{\nu_h-2}}$, since $q^{2^{\nu_h-1}}=f^{2^{\nu_h-1}}=1$. Write
$q=(hf)^{2j}$ and $f=(hf)^{-2i}$; then $\gamma=\ell^j\sigma^{2i}$, because
$f^{-2j}q^{-2i}=(hf)^{4ij-4ij}=1$. So $H=\langle\sigma,\ell\rangle$. If $\sigma^a=\ell^b$,
the first coordinate gives $a$ even and the last gives $(hf)^{-a}=1$, so $\sigma^a=1$. Hence
$H=\langle\sigma\rangle\times\langle\ell\rangle\cong\mu_{2^{d+2}}\times\mu_{2^{d+1}}$ with
$d=\nu_h-2$. An element of $H$ with first coordinate $-1$ is $\sigma^a\ell^b$ with $a$ odd,
and its square $\sigma^{2a}\ell^{2b}$ is not $1$ because $\sigma$ has order at least $4$.

Case (ii). Since (i) fails, $\nu_h\le\nu_q$ or $\nu_h\le1$, so $hf$ and $f$ have order at
most $2^{\nu_q}$, and $d=\nu_q-1$. The element $\gamma^{2^{\nu_q-1}}$ is $\varepsilon_1$ or
$\varepsilon_1\varepsilon_2$. Write $hf=q^{\alpha'}$ and $f=q^{\beta'}$; then
$\ell=\gamma^{2\alpha'}\sigma^{2\beta'}$. So $H=\langle\varepsilon_2,\gamma,\sigma\rangle$. If
$\varepsilon_2^a\gamma^b\sigma^c=1$, then $c$ is even, $q^{-c}=1$ forces $\sigma^c=1$, then
$q^b=1$ forces $\gamma^b=1$, and $\varepsilon_2^a=1$. Here $\gamma$ and $\sigma$ have order
$2^{\nu_q}$, so $H\cong\mu_2\times\mu_{2^{d+1}}^2$, and as in case (i) no element with first
coordinate $-1$ has order two.

Case (iii) with $\nu_f>\nu_q$. Since (i) fails, $hf$ has order at most $2^{\nu_f}$, and
$d=\nu_f-1$. Write $q=f^{-2j}$ and $hf=f^i$. Then
$\iota=\sigma\ell^j\gamma^i=(-1;w^jq^i,q^{-1}f^{-2j},(hf)^{-1}f^i)=(-1;1,1,1)$, since
$w^jq^i=f^{2ij-2ij}=1$. Moreover $\varepsilon_2=\gamma^{2^{\nu_f-1}}$, and
$\sigma^2=\ell^{-2j}\gamma^{-2i}$, so $H=\langle\iota\rangle\times
\langle\varepsilon_1,\ell,\gamma\rangle$. If $\varepsilon_1^a\ell^b\gamma^c=1$, the middle
coordinate gives $f^{-2b}=1$, hence $\ell^b=1$; then $f^c=1$ gives $\gamma^c=1$. So
$H\cong\mu_2\times\mu_2\times\mu_{2^{\nu_f-1}}\times\mu_{2^{\nu_f}}$.

Case (iii) with $\nu_f\le\nu_q\le1$. Then $\nu_h\le1$, all of $q,f,h,hf$ are $\pm1$, $w=1$,
$\ell=1$, $\gamma\in\langle\varepsilon_1,\varepsilon_2\rangle$ and $\sigma^2=1$; so
$H=\langle\varepsilon_1,\varepsilon_2,\sigma\rangle\cong\mu_2^3$ and $d=0$.

Combining the $2$-part with the odd part $\mu_{n_0'}^2$ gives the three types.
\end{proof}

For $(q,f,h)=(1,-1,1)$ this gives $\operatorname{Oz}(B)\cong\mu_2^3$, generated by the
conjugations by $x_1$, $x_2$ and $y_1^2-y_2^2$. With $f$ of order four and $q,h=\pm1$ it gives
$\mu_2^3\times\mu_4$, and with $h$ of order four and $q,f=\pm1$ it gives $\mu_2\times\mu_4$;
the twist $h$ alone changes the type.

\subsection{Ozone groups and fixed rings in \texorpdfstring{$\mathbb S$}{S}}\label{ss:oz-fixed}
For $\mathbb S$ the two classifications of this paper meet. Recall from
Proposition~\ref{prop:oz-S} that, in the basis $u_\pm=x_1\pm x_2$, $v_\pm=y_1\pm y_2$,
$\operatorname{Oz}(\mathbb S(h))$ consists of the maps
$(u_+,u_-\mid v_+,v_-)\mapsto(au_+,\alpha au_-\mid bv_+,\beta bv_-)$ with $a,b\in\mu_m$,
$\alpha,\beta=\pm1$.

\begin{lemma}[{\cite[Theorem~5.3]{KKZ-STC}}]\label{lem:abelian-refl}
Let $B$ be a member of the $26$ families and $G\subseteq\Autgr(B)$ a finite abelian subgroup.
Then $B^G$ is AS-regular if and only if $G$ is generated by quasi-reflections.
\end{lemma}

Each $B$ is a quantum polynomial ring of dimension four, so this is the cited theorem; the
sufficiency is also Corollary~\ref{cor:mixed}.

\begin{corollary}\label{cor:S-fixed}
Let $B=\mathbb S(h)$ be PI and $m=\operatorname{lcm}(2,\operatorname{ord}4h^2)$.
\begin{enumerate}
\item $\operatorname{Oz}(B)$ contains a quasi-reflection if and only if $4\mid m$. In that case
its quasi-reflections are $cS\oplus\mathrm{id}_{V_y}$ and $\mathrm{id}_{V_x}\oplus cS$ with
$c=\pm i$, and they generate a subgroup $R\cong C_4\times C_4$.
\item For a subgroup $G\subseteq\operatorname{Oz}(B)$, the ring $B^G$ is AS-regular if and only
if $G$ is generated by quasi-reflections. Hence a nontrivial such $G$ exists exactly when
$4\mid m$, and then $R$ is the largest one.
\item $B^{\operatorname{Oz}(B)}$ is commutative and not AS-regular. Moreover
$\operatorname{PIdeg}B=4m$, and
$Q(B)^{\operatorname{Oz}(B)}=B^{\operatorname{Oz}(B)}Z(B)^{-1}$ is a field of degree $4$ over
$Z(Q(B))$.
\end{enumerate}
\end{corollary}

\begin{proof}
(i) By Theorem~\ref{thm:refl} the quasi-reflections of finite order in
$\Autbi(B)\supseteq\operatorname{Oz}(B)$ are $cS\oplus\mathrm{id}$ and $\mathrm{id}\oplus cS$
with $c^2=-1$. The map $cS$ sends $u_\pm\mapsto\pm cu_\pm$, so it is the case $a=c$,
$\alpha=-1$ above, and it lies in $\operatorname{Oz}(B)$ exactly when $c\in\mu_m$, that is,
when $4\mid m$. These maps have order four, commute, and generate $C_4\times C_4$.

(ii) $\operatorname{Oz}(B)$ is abelian, so this is Lemma~\ref{lem:abelian-refl}. The
subgroups of $\operatorname{Oz}(B)$ generated by quasi-reflections are $1$, the two cyclic
groups generated by $iS\oplus\mathrm{id}$ and $\mathrm{id}\oplus iS$, and $R$.

(iii) The relations \eqref{eq:S-uv} are monomial, and $\operatorname{Oz}(B)$ acts by a
character on each word in $u_\pm,v_\pm$. A word $fg$ with $f$ a word in $u_\pm$ of length $d$
with $s$ letters $u_-$, and $g$ a word in $v_\pm$ of length $e$ with $t$ letters $v_-$, is
invariant exactly when $d,e\in m\mathbb Z$ and $s,t$ are even. So
$B^{\operatorname{Oz}(B)}=R_xR_y$, with $R_x\subseteq A_x$ and $R_y\subseteq A_y$ spanned by
such words. Both lie in the even parts of the $(-1)$-planes, which are commutative. Moving the
letters of $g$ across those of $f$ with \eqref{eq:S-uv} gives
$gf=\varepsilon^{de}(-1)^{de-(d-s)(e-t)}fg$, which equals $fg$ here because $m$ is even and
$\varepsilon^{m^2}=\zeta^{m^2/2}=1$. So $B^{\operatorname{Oz}(B)}$ is commutative.

The even part of $A_x$ is $\kk[U,\pi,\pi']/(\pi\pi'-U^2)$ with $U=u_+^2$, $\pi=u_+u_-$,
$\pi'=u_-u_+$, that is $\kk[s^2,st,t^2]$ with $U=st$, $\pi=s^2$, $\pi'=t^2$; the letter $u_-$
occurs an even number of times in $U^i\pi^j\pi'^k$ exactly when $j+k$ is even. Hence $R_x$ is
the semigroup ring of $\{(p,q)\in\mathbb N^2:p+q\in m\mathbb Z,\ p\equiv q\pmod 4\}$. This
semigroup spans the cone $\mathbb R_{\ge0}^2$, and its first points on the two rays are
$(\operatorname{lcm}(m,4),0)$ and $(0,\operatorname{lcm}(m,4))$. A free monoid of rank two
with this cone would be generated by these two points, which do not generate $(m/2,m/2)$;
so it is not free, and the normal toric ring $R_x$ is singular at the origin; the same holds
for $R_y$. A commutative connected graded AS-regular algebra is a polynomial ring, while
$R_xR_y\cong R_x\otimes R_y$ is singular, since a tensor product of affine $\kk$-algebras is
regular only if both factors are. So $B^{\operatorname{Oz}(B)}$ is not AS-regular.

For the PI degree use Lemma~\ref{lem:crossed}(i) with $\mathcal A$ generated by
$\kk^\times,U,\theta_x=u_+^{-1}u_-,V=v_+^2,\theta_y=v_+^{-1}v_-$ and
$\Pi=\langle\bar u_+,\bar v_+\rangle\cong C_2^2$. From \eqref{eq:S-uv}, $VU=\zeta^2UV$,
$\theta_x\theta_y=-\theta_y\theta_x$, the other pairs commute, $u_+$ acts by
$(\theta_x,\theta_y)\mapsto(\theta_x^{-1},-\theta_y)$ and $v_+$ by
$(\theta_x,\theta_y)\mapsto(-\theta_x,\theta_y^{-1})$; so $\Pi$ acts faithfully on
$\kk(\theta_x^2,\theta_y^2)\subseteq F_0$. Then $Q(B)=\bigoplus_{w}Q(C)w$ and
$Z(Q(B))=Z(Q(C))^\Pi$, so
$[Q(B):Z(Q(B))]=|\Pi|^2[Q(C):Z(Q(C))]=16\,(2\operatorname{ord}\zeta^2)^2=16m^2$.

Finally, put $G=\operatorname{Oz}(B)$, a finite abelian group acting faithfully on $Q(B)$,
and for each character $\chi$ of $G$ let $Q_\chi=\{x:g(x)=\chi(g)x\}$. Since $\kk$ has
characteristic zero, $Q(B)=\bigoplus_\chi Q_\chi$. If $Q_\chi\ne0$, any nonzero
$u_\chi\in Q_\chi$ is a unit and $Q_\chi=Q(B)^Gu_\chi$. The characters with $Q_\chi\ne0$ form
a subgroup, since $u_\chi u_\psi\in Q_{\chi\psi}\setminus0$, and this subgroup separates the
elements of $G$ because the action is faithful; so it is the whole dual group. Hence
$Q(B)$ has dimension $|G|=4m^2$ as a left vector space over the division ring $Q(B)^G$, which
contains $Z(Q(B))$, and
$[Q(B)^G:Z(Q(B))]=[Q(B):Z(Q(B))]/|G|=16m^2/4m^2=4$. Every $x\in Q(B)^{\operatorname{Oz}(B)}$ is $bc^{-1}$
with $c\in Z(B)$ and $b=xc\in B^{\operatorname{Oz}(B)}$, so
$Q(B)^{\operatorname{Oz}(B)}=B^{\operatorname{Oz}(B)}Z(B)^{-1}$, which is commutative.
\end{proof}

\begin{remark}\label{rem:TU-refl}
The same reasoning applies to $\mathbb T$ and $\mathbb U$. By Theorem~\ref{thm:refl} the
quasi-reflections of $\mathbb T$ are $cS\oplus\mathrm{id}_{V_y}$ with $c^2=-1$, which act on
$u_\pm=x_1\pm x_2$ by $u_\pm\mapsto\pm cu_\pm$. By Proposition~\ref{prop:oz-TU} the elements of
$\operatorname{Oz}(\mathbb T)$ acting as the identity on $V_y$ and nonscalarly on $V_x$ are the
maps $u_+\mapsto-a\zeta u_+$, $u_-\mapsto a\zeta u_-$ with $a\in\mu_m$; so $cS\oplus\mathrm{id}$
lies in $\operatorname{Oz}(\mathbb T)$ exactly when $c\in\mu_m$, that is, when $4\mid m$. By
Lemma~\ref{lem:abelian-refl}, a nontrivial subgroup of $\operatorname{Oz}(\mathbb T)$ with
AS-regular fixed ring exists exactly when $4\mid m$, and then it is the cyclic group of order
four generated by $iS\oplus\mathrm{id}$. For $\mathbb U$ the same holds with
$\mathrm{id}_{V_x}\oplus iS$.
\end{remark}

\subsection{The center and the PI degree of the fixed ring}\label{ss:oz-fixed-center}
Let $B$ be PI, $G=\operatorname{Oz}(B)$, $D=Q(B)$ and $F=Z(D)=\operatorname{Frac}Z(B)$. By
Proposition~\ref{prop:oz-fixed-degree}, $Q(B^G)=D^G=B^GZ(B)^{-1}$ has degree
$(\operatorname{PIdeg}B)^2/|G|$ over $F$. An element $bz^{-1}$ with $b\in B^G$ and
$z\in Z(B)\setminus0$ is central in $D^G$ exactly when $b\in Z(B^G)$, so
$Z(D^G)=\operatorname{Frac}Z(B^G)$, and $\operatorname{PIdeg}D^G=\operatorname{PIdeg}B^G$.
Hence the degree splits as
\begin{equation}\label{eq:dc}
\frac{(\operatorname{PIdeg}B)^2}{|G|}=d^2c,\qquad d=\operatorname{PIdeg}B^G,\qquad
c=[\operatorname{Frac}Z(B^G):F].
\end{equation}
If $c=1$ then $Z(B^G)\subseteq B\cap F=Z(B)$, and $Z(B)\subseteq Z(B^G)$ always; so
$Z(B^G)=Z(B)$ exactly when $c=1$. We use two descriptions of $c$. The first
works with the normal elements found above, the second with the models of
Lemma~\ref{lem:crossed}. For a subgroup $H\le G$ the character argument in the proof of
Corollary~\ref{cor:S-fixed}(iii) gives $[D:D^H]=|H|$; we use it for $H=G$ and $H=G\cap T_r$.

\begin{proposition}\label{prop:oz-pairing}
For $g\in G$ let $a_g\in B$ be a nonzero bihomogeneous normal element whose conjugation is $g$
(Remark~\ref{rem:ozone-bd}).
\begin{enumerate}
\item For $g,k\in G$ there is a unique $\beta(k,g)\in\kk^\times$ with
$k(a_g)=\beta(k,g)\,a_g$. The map $\beta\colon G\times G\to\kk^\times$ is an alternating
bicharacter and does not depend on the choice of the $a_g$.
\item $Z(D^G)=\bigoplus_{g\in\operatorname{rad}\beta}F\,a_g$. Hence
$c=|\operatorname{rad}\beta|$ and $d^2=(\operatorname{PIdeg}B)^2/(|G|\,|\operatorname{rad}\beta|)$;
in particular $Z(B^G)=Z(B)$ if and only if $\beta$ is nondegenerate.
\item Let $t\in G\cap T_r$, and write $a_g=\sum_\alpha a_{g,\alpha}$ as a sum of weight vectors
for $T_r$. Then $\beta(t,g)=t(\alpha)$ for every $\alpha$ with $a_{g,\alpha}\ne0$. In particular,
if $r=2$, then $\beta(t,g)=t(\deg a_g)$.
\end{enumerate}
\end{proposition}

\begin{proof}
(i) Since $G$ is abelian \cite{LWZ}, $k(a_g)$ is a bihomogeneous normal element with the same
conjugation $kgk^{-1}=g$ and the same bidegree as $a_g$, so $u=k(a_g)a_g^{-1}$ is central in
$D$. As $k$ fixes $F$ and $k^n=1$ for $n=|G|$, we get $a_g=k^n(a_g)=u^na_g$, so $u^n=1$.
Every root of unity of the field $F$, which is finitely generated over the algebraically
closed field $\kk$, lies in $\kk$; so $u\in\kk^\times$. Two elements of $D^\times$ with the same
conjugation differ by a factor in $F^\times$, which $k$ fixes; so $\beta(k,g)$ does not depend
on the choice of $a_g$, and, since $a_ga_{g'}$ implements $gg'$, it is multiplicative in $g$.
It is multiplicative in $k$ by definition, and $\beta(g,g)=1$ because
$g(a_g)=a_ga_ga_g^{-1}$.

(ii) Let $\mathcal B=\sum_{g\in G}F\,a_g$. Since $a_ga_{g'}\in F^\times a_{gg'}$, this is a
finite-dimensional $F$-subalgebra of the division ring $D$, hence a division algebra, and an
element of $D$ is fixed by $G$ exactly when it commutes with every $a_g$; so
$D^G=C_D(\mathcal B)$. By the double centralizer theorem \cite[Section~12.7]{Pierce},
$[\mathcal B:F]\,[D^G:F]=[D:F]$ and $Z(D^G)=\mathcal B\cap C_D(\mathcal B)=Z(\mathcal B)$. As
$[D:D^G]=|G|$, we get $[\mathcal B:F]=|G|$, so the $a_g$ form a basis of $\mathcal B$ over $F$.
Now $a_k\bigl(\sum_gc_ga_g\bigr)a_k^{-1}=\sum_gc_g\beta(k,g)a_g$ for $c_g\in F$, and
$\sum_gc_ga_g$ is central in $\mathcal B$ exactly when $c_g=0$ for every $g$ with
$\beta(k,g)\ne1$ for some $k$. This gives $Z(D^G)$, and the rest follows from \eqref{eq:dc}.

(iii) By (i), $t(a_g)=\beta(t,g)a_g$, while $t$ multiplies each $a_{g,\alpha}$ by $t(\alpha)$;
compare the components. If $r=2$, the weights of $T_r=T$ are the bidegrees, and $a_g$ is
bihomogeneous.
\end{proof}

The weight decomposition in (iii) is needed when $r=3$. In $\mathbb K(1,1,1)$, for instance,
$x_1$ is central, and $x_2^2$ is central in the subalgebra generated by $x_2,y_1,y_2$
(Remark~\ref{rem:unbounded}), hence in $B$; so $a_1=x_1^2+x_2^2$ implements the
identity and is bihomogeneous, but it is not a weight vector for $T_3$.

For the second description let $A=G\cap T_r$ and suppose $[G:A]=2$. Since $[D:D^A]=|A|$ and
$[D:D^G]=|G|$, an element $g\in G\setminus A$ acts on $D^A$ with order exactly two.

\begin{proposition}\label{prop:oz-index-two}
Suppose $[G:A]=2$ and $g\in G\setminus A$. Let $e_0=\operatorname{PIdeg}D^A$ and
$f_0=[Z(D^A):F]$.
\begin{enumerate}
\item If $g$ acts nontrivially on $Z(D^A)$, then $d=e_0$ and $c=f_0/2$.
\item If $g$ acts trivially on $Z(D^A)$, then $d=e_0/2$ and $c=2f_0$.
\end{enumerate}
\end{proposition}

\begin{proof}
Put $\Delta=D^A$, $L=Z(\Delta)$ and $\sigma=g|_\Delta$, so that $D^G=\Delta^\sigma$ and
$\sigma^2=1$. In (i), $L^\sigma$ has index two in $L$, and Speiser's lemma
\cite[Chapter~X, Proposition~3]{Se79}, applied to the $\sigma$-semilinear action on the
$L$-space $\Delta$, gives $\Delta=\Delta^\sigma\otimes_{L^\sigma}L$. An element central in
$\Delta^\sigma$ then commutes with $\Delta$, so $Z(\Delta^\sigma)=L\cap\Delta^\sigma=L^\sigma$,
and $[\Delta^\sigma:L^\sigma]=[\Delta:L]=e_0^2$. In (ii), $\sigma$ is an $L$-automorphism of
the central simple $L$-algebra $\Delta$, hence $\sigma=\operatorname{Ad}_a$ for some
$a\in\Delta^\times$ by the Skolem--Noether theorem \cite[Section~12.6]{Pierce}, with
$a\notin L$ and $a^2\in L$. So $L(a)$ is a quadratic field, $\Delta^\sigma=C_\Delta(L(a))$ has
center $L(a)$, and $[\Delta^\sigma:L(a)]=[\Delta:L]/[L(a):L]^2=e_0^2/4$ by the double
centralizer theorem.
\end{proof}

In the models of Lemma~\ref{lem:crossed}, $D^A$ can be read from the monomials of degree
zero. Write $\mathcal A_0\subseteq\mathcal A$ for the elements of degree zero, $C_0$ for their
span, a quantum torus, and $\mathcal Z_0\subseteq\mathcal A_0$ for those central in $C_0$; so
$\mathcal A_Z\cap\mathcal A_0=L_0$, with $L_0$ as in Lemma~\ref{lem:crossed}, and
$F_1=Z(Q(C_0))$ is the field of fractions of the span of $\mathcal Z_0$.

\begin{lemma}\label{lem:oz-degree-zero}
In the setting of Lemma~\ref{lem:crossed}, suppose that for every $w\in R\setminus\{1\}$ some
$t\in A$ satisfies $t(\deg a)=1$ for all $a\in\mathcal A$ and $t(\deg w)\ne1$. Then
$D^A=Q(C)^A$, $\operatorname{PIdeg}D^A=\operatorname{PIdeg}C_0$, $Z(D^A)$ is generated by
$Z(Q(C))$ and $F_1$, and
\[
[Z(D^A):F]=|\Pi|\cdot[\mathcal Z_0:L_0].
\]
\end{lemma}

\begin{proof}
Let $A_1\le A$ be the subgroup acting trivially on $C$. It acts on $Q(C)w$ by the character
$t\mapsto t(\deg w)$, which is nontrivial for $w\ne1$ by hypothesis; so
$D^{A_1}=Q(C)$ and $D^A=Q(C)^A$. Every element of $Q(C)$ is $xz^{-1}$ with $x\in C$ and $z$ a
nonzero central element of $C$; replacing $z$ by the product of its $A$-translates, which are
again central, we may take $z$ fixed by $A$, so $Q(C)^A$ is the localization of $C^A$ at its
nonzero central elements. By Lemma~\ref{lem:crossed}(ii), $C^A$ is spanned by the elements of
$\mathcal A$ whose degree lies in $\Lambda_C$, that is, by the products of an element of
$\mathcal A_Z$ and an element of $\mathcal A_0$. Elements of $\mathcal A_Z$ are central, so the
commutation scalars of $\mathcal A_Z\mathcal A_0$ are those of $\mathcal A_0$; its central
elements are $\mathcal A_Z\mathcal Z_0$, and
$[\mathcal A_Z\mathcal A_0:\mathcal A_Z\mathcal Z_0]=[\mathcal A_0:\mathcal Z_0]
=(\operatorname{PIdeg}C_0)^2$ \cite[Proposition~7.1]{DCP}, all indices being taken modulo
$\kk^\times$. So $Q(C^A)$ has PI degree
$\operatorname{PIdeg}C_0$ and center the field of fractions of the span of
$\mathcal A_Z\mathcal Z_0$, which has degree
$[\mathcal A_Z\mathcal Z_0:\mathcal A_Z]=[\mathcal Z_0:L_0]$ over
$Z(Q(C))=\operatorname{Frac}(\kk\mathcal A_Z)$. Finally $[Z(Q(C)):F]=|\Pi|$, because
$F=Z(Q(C))^\Pi$ with $\Pi$ acting faithfully (Lemma~\ref{lem:crossed}(i),(c)).
\end{proof}

When the lifts of Remark~\ref{rem:lift} preserve $C$, an element $g\in G\setminus A$ preserves
$Z(Q(C))$ and fixes $F=Z(Q(C))^\Pi$, so $g|_{Z(Q(C))}$ lies in $\operatorname{Gal}(Z(Q(C))/F)=\Pi$;
since $\Pi$ acts faithfully on $F_0\subseteq F_1$, $g$ is trivial on $Z(D^A)$ exactly when it is
trivial on $F_1$. Elements of $T_r$ act trivially on $F_1$, so this can be tested on the lift
listed in each proposition.

\begin{corollary}\label{cor:oz-residual}
Let $B$ be PI, $G=\operatorname{Oz}(B)$, $d=\operatorname{PIdeg}B^G$ and
$c=[\operatorname{Frac}Z(B^G):\operatorname{Frac}Z(B)]$. In the two-parameter families put
$o=\operatorname{ord}\lambda$ and $o_2=\operatorname{ord}\lambda^2$, with $\lambda$ as in
Lemma~\ref{lem:one-swap} for $\mathbb N,\mathbb P,\mathbb W,\mathbb Z$ and in
Proposition~\ref{prop:oz-O} for $\mathbb O$, and $\lambda=\rho_1/\rho_2$ for $\mathbb M$. Then:
\[
\begin{array}{l|c|c}
\text{family and condition}&d&c\\ \hline
\mathbb K,\ \mathbb L\ (\text{in }\mathbb L,\ (q,f)\ne(1,1))&1&2\\
\mathbb S&1&4\\
\mathbb B,\ \mathbb E,\ \mathbb J,\ \mathbb T,\ \mathbb U&1&8\\
\mathbb M,\ \mathbb N,\ \mathbb P,\quad o\not\equiv0\pmod4&o_2&2\\
\mathbb O,\ \mathbb W,\ \mathbb Z,\quad o\equiv2\pmod4&o_2&2\\
\mathbb O,\ \mathbb W,\ \mathbb Z,\quad o\ \text{odd}&o&1\\
\mathbb M,\ \mathbb N,\ \mathbb O,\ \mathbb P,\ \mathbb W,\ \mathbb Z,\quad o\equiv0\pmod4&o_2/2&8
\end{array}
\]
Here $f\ne0$ in $\mathbb M,\mathbb O,\mathbb P,\mathbb W$, and in $\mathbb N$ either $fg\ne0$ or
$g=0$. In particular, among the cases listed in the table, $Z(B^G)=Z(B)$ exactly in $\mathbb O$,
$\mathbb W$, $\mathbb Z$ with $o$ odd, and in the other listed cases $Z(B^G)$ is strictly
larger.
\end{corollary}

\begin{proof}
$\mathbb S$: by Corollary~\ref{cor:S-fixed}(iii), $D^G$ is a field of degree $4$ over $F$.

$\mathbb T$, $\mathbb U$: we use Proposition~\ref{prop:oz-pairing} with the normal elements of
Proposition~\ref{prop:oz-TU}, and write $\gamma$ for the conjugation by $M_y$, called $c$
there. Here $A=\mu_m^2$, so $\Lambda_Z=(m\mathbb Z)^2$, and $A$ is
generated by $(1,-1)$, $(-1,-1)$, $(1,\zeta^{-1})$, $(\zeta,1)$, implemented by $GW^{-2}$,
$N_yw^{-1}$, $W$, $w$, of bidegrees $(0,0)$, $(0,0)$, $(2,0)$, $(0,2)$, and $\gamma$ is implemented by $M_y$, of
bidegree $(0,2)$. By (iii), $x\in\operatorname{rad}\beta$ forces
$\deg a_x\in\Lambda_Z$. For $x=(1,-1)^i(-1,-1)^j(1,\zeta^{-1})^k(\zeta,1)^l$ the implementer has
bidegree $(2k,2l)$, and $m\mid2k$, $m\mid2l$ give $\zeta^k,\zeta^l\in\{\pm1\}$, so
$x\in\{(\pm1,\pm1)\}$; in the other coset the bidegree is $(2k,2l+2)$, which leaves four elements
$(\pm\zeta^{-1},\pm1)\gamma$. For all eight, $\beta(\gamma,x)=b^{-2}=1$, where $b=\pm1$ is the
$V_y$-scalar of the torus part of $x$, by (iii) and $\beta(\gamma,t)=\beta(t,\gamma)^{-1}$. So
$c=|\operatorname{rad}\beta|=8$. To see $d=1$,
note that $G$ acts diagonally on $u_\pm,v_\pm$, so $B^G$ is spanned by invariant products $fg$
with $f$ a word in $u_\pm$ and $g$ a word in $v_\pm$; invariance means $|f|,|g|\in m\mathbb Z$
and an even number $n_+$ of letters $u_+$ in $f$. Such $f$ lie in the even part of $A_x$, which
is commutative, and the same holds for $g$. By \eqref{eq:T-uv}, a letter $v_\pm$ passes $u_+$
with the factor $\pm\varepsilon$ and passes $u_-$ with the factor $-\varepsilon$, changing into
$v_\mp$. Since $f$ has an even number of letters $u_-$, each letter of $g$ comes out unchanged,
with the factor $\varepsilon^{|f|}(-1)^{\mu}$, where $\mu$ counts the letters $u_+$ met in the
state $v_-$; for the two starting states these counts add up to $n_+$, so the factor does not
depend on the letter. Hence $gf=\varepsilon^{|f||g|}fg=fg$, because $\varepsilon^2=\zeta$ and
$m^2/2\in m\mathbb Z$. So $B^G$ is commutative and $d=1$. For $\mathbb U$ use
$\mathbb U\cong\mathbb T^{\mathrm{op}}$.

$\mathbb E$, $\mathbb J$: by Proposition~\ref{prop:oz-EJ}, $A=\mu_m^2$ is generated by $(-1,1)$
and $(1,-1)$, implemented in bidegree $(0,0)$, and by $(1,-s^{-1})$ and $(s,-s^{-1})$,
implemented by $F$ and $\Omega$ in bidegrees $(2,0)$ and $(2,2)$, and the conjugation
$\gamma$ by $y_1y_2$ has bidegree $(0,2)$. The argument for $\mathbb T$ gives
$\operatorname{rad}\beta=\{(\pm1,\pm1)\}\sqcup\{(\pm s^{-1},\pm1)\gamma\}$ and $c=8$. Since
$\operatorname{PIdeg}\mathbb E=4m$ \cite[Theorem~5.5]{GV-PI}, \eqref{eq:dc} gives
$d^2c=16m^2/2m^2=8$, so $d=1$. For $\mathbb J$ use $\mathbb J\cong\mathbb E^{\mathrm{op}}$.

In the remaining families we apply Proposition~\ref{prop:oz-index-two} and
Lemma~\ref{lem:oz-degree-zero} to the models used for the ozone groups. In each case the
elements $t$ required by the lemma are sign changes in $A$: $(-1,1)$ and $(1,-1)$ in
$\mathbb B$ and $\mathbb M$, $(-1,-1)$ in $\mathbb O$, the sign change of the plane spanned by
$a_\pm$ in $\mathbb N,\mathbb P,\mathbb W,\mathbb Z$, $(1,-1,1)$ in $\mathbb K$ and
$(-1,-1,1)$ in $\mathbb L$; they lie in $A$ by the descriptions of $A$ in the corresponding
propositions. The data are:
\[
\begin{array}{c|c|c|c|c|c}
B&\mathcal A_0&\text{commutation}&e_0&\mathcal Z_0&[\mathcal Z_0:L_0]\\ \hline
\mathbb B&\theta,\varphi&\theta\varphi=-\varphi\theta&2&\theta^2,\varphi^2&1\\
\mathbb M&\theta_x,\theta_y&\theta_y\theta_x=\lambda^{-2}\theta_x\theta_y&o_2&\theta_x^{o_2},\theta_y^{o_2}&1\\
\mathbb O&\theta_x,\theta_y&\theta_y\theta_x=\lambda^{2}\theta_x\theta_y&o_2&\theta_x^{o_2},\theta_y^{o_2}&1\ (o\ \text{odd}),\ 2\ (o\ \text{even})\\
\mathbb N,\mathbb P,\mathbb W,\mathbb Z&\theta,\varphi&\theta\varphi\theta^{-1}=\lambda^{-2}\varphi&o_2&\theta^{o_2},\varphi^{o_2}&1\ (\epsilon=1,\ o\ \text{odd}),\ 2\ \text{otherwise}\\
\mathbb K,\mathbb L&\varphi=y_1^{-1}y_2&\text{commutative}&1&\varphi&2
\end{array}
\]
The commutations come from Proposition~\ref{prop:oz-B}, Lemma~\ref{lem:M-model},
Proposition~\ref{prop:oz-O}, Lemma~\ref{lem:one-swap} and Proposition~\ref{prop:oz-KL}. The
last column compares $\mathcal Z_0$ with the descriptions of $L_0$ there. In $\mathbb B$,
$L_0=\{\theta^{2b}\varphi^{2d}\}$. In $\mathbb M$, $L_0$ is spanned by $X,Y$. In $\mathbb O$,
$L_0=\{\theta_x^c\theta_y^e:\lambda^{c+e}=\lambda^{2c}=\lambda^{2e}=1\}$, and on $\mathcal Z_0$
the condition $\lambda^{c+e}=1$ is automatic for $o$ odd and cuts out a subgroup of index two
for $o$ even, where $\lambda^{o_2}=-1$. In $\mathbb N,\mathbb P,\mathbb W,\mathbb Z$,
$L_0=\{\theta^c\varphi^e:\lambda^c=\epsilon^e,\ \lambda^{2e}=1\}$, and on $\mathcal Z_0$ the
character $\theta^c\varphi^e\mapsto\lambda^c\epsilon^{-e}$ is trivial exactly when
$\lambda^{o_2}=\epsilon^{o_2}=1$, that is, when $o$ is odd and $\epsilon=1$. In $\mathbb K$ and
$\mathbb L$, $y_1\varphi y_1^{-1}=-\varphi$, so $\varphi\notin L_0$ and $\varphi^2\in L_0$. With
$|\Pi|=4$ in $\mathbb B,\mathbb M$ and $|\Pi|=2$ otherwise, Lemma~\ref{lem:oz-degree-zero} gives
$f_0=4$ in all cases except $\mathbb O$, $\mathbb W$, $\mathbb Z$ with $o$ odd, where $f_0=2$.

It remains to decide whether the class of $G\setminus A$ acts trivially on
$F_1=\kk(\mathcal Z_0)$. In $\mathbb B$ the lift $(x_1,-x_2\mid y_1,-y_2)$ multiplies
$\theta,\varphi$ by $-1$ and fixes $F_1=\kk(\theta^2,\varphi^2)$: so
$d=e_0/2=1$ and $c=2f_0=8$. In $\mathbb K$ and $\mathbb L$ the lift sends $\varphi$ to
$f\varphi^{-1}$, resp.\ $\varphi^{-1}$: so $d=e_0=1$ and $c=f_0/2=2$. In $\mathbb M$, by the
proof of Proposition~\ref{prop:oz-M}, the class acts on $F_0=F_1$ like $u_+$ or $v_+$ when
$o\not\equiv0\pmod 4$, and trivially when $4\mid o$. In $\mathbb N,\mathbb P,\mathbb W,\mathbb Z$
and $\mathbb O$, the lifts in Propositions~\ref{prop:oz-NPWZ} and~\ref{prop:oz-O} that invert
$\theta$ (resp.\ $\theta_x,\theta_y$) act nontrivially on $F_1$, and the diagonal lift, which
multiplies $\theta$ (resp.\ $\theta_x$ and $\theta_y$) by $-1$, acts on $\theta^{o_2}$ by
$(-1)^{o_2}$. By those propositions the class is an inverting one when $o$ is odd, and also in
$\mathbb N,\mathbb P$ when $o\equiv2\pmod4$; it is the diagonal one in the remaining cases. So
the class acts trivially on $F_1$ exactly when $4\mid o$, where $o_2$ is even. In that case
$d=o_2/2$ and $c=8$; otherwise $d=o_2$ and $c=f_0/2$, which is $1$ for $\mathbb O,\mathbb W,
\mathbb Z$ with $o$ odd, where $o_2=o$, and $2$ in the other cases. In $\mathbb N$ with
$g=0$ we have $\lambda=-1$, and the same computation applies by Remark~\ref{rem:oz-special}(ii).
\end{proof}

\begin{remark}\label{rem:oz-residual}
For $\mathbb T$ and $\mathbb U$ the corollary, together with \eqref{eq:dc}, gives
$(\operatorname{PIdeg}B)^2=8|G|=16m^2$, that is, $\operatorname{PIdeg}B=4m$, without using
\cite{GV-PI}. In $\mathbb O$, $\mathbb W$, $\mathbb Z$ with $o$ odd the commutation pairing
$\beta$ of Proposition~\ref{prop:oz-pairing} is nondegenerate, so $|G|=4n^2$ is a square, as it
must be. In the other cases listed in the corollary $\operatorname{rad}\beta$ has order $c\in\{2,4,8\}$, and
$\operatorname{Frac}Z(B^G)$ is generated over $\operatorname{Frac}Z(B)$ by the implementers of
the elements of $\operatorname{rad}\beta$; in $\mathbb T$ these include $GW^{-2}$ and
$N_yw^{-1}$. In $\mathbb K$ and $\mathbb L$ the quadratic extension is generated by
$\varphi+f\varphi^{-1}$, resp.\ $\varphi+\varphi^{-1}$. This element lies in $Z(D^A)$ by
Lemma~\ref{lem:oz-degree-zero}, it is fixed by $A$, which acts trivially in degree zero, and by
the lift, so it lies in $Z(D^A)^g=Z(D^G)$ (proof of Proposition~\ref{prop:oz-index-two}(i)); it
is not in $F$ because conjugation by $y_1$ changes its sign. The families $\mathbb C$, $\mathbb D$, $\mathbb F$,
$\mathbb G$, $\mathbb I$, $\mathbb Q$, $\mathbb R$, $\mathbb V$ are not covered by the
corollary, and there the value of $c$ can differ: in $\mathbb C$, $c=3$ by
Corollary~\ref{cor:C-pideg}, and in $\mathbb G$ with $p$ a primitive cube root of unity and
$h=p^{-1}$ the ozone group is trivial (Remark~\ref{rem:oz-DG-compare}), so $B^G=B$ and $c=1$; Proposition~\ref{prop:oz-pairing} gives $c$ there as soon as implementers of all of
$\operatorname{Oz}(B)$ are written down, and $d$ then follows from the PI degree.
\end{remark}

\appendix
\section{Equations for \texorpdfstring{$\mathfrak d_\pm$}{d+-}}\label{app:cert}

Notation as in the proof of Proposition~\ref{prop:dpm}: for $\mathfrak d_+$ the unknowns are given by $D(y_i)=\sum_ue_{iu}x_u$, for $\mathfrak d_-$ by $D(x_s)=\sum_jf_{sj}y_j$, and $[\rho:w]$ is the coefficient of the PBW word $w$ in $D(\rho)$. Each equation is written as the linear form that has to vanish. The forms come from \eqref{eq:mixdplus}--\eqref{eq:rxdminus} and the data of Table~\ref{tab:S0} by substitution; in $\mathbb B,\mathbb E,\mathbb F,\mathbb I,\mathbb J$ we used $p^2=-1$, resp.\ $q^2=-1$, and in $\mathbb C$ we used $p^3=1$. All blocks carry the factor $h$ except in $\mathbb N$. An entry with four equations and a determinant gives the determinant of these four forms, with the unknowns ordered $e_{11},e_{12},e_{21},e_{22}$ (resp.\ $f_{11},\dots,f_{22}$); when two such entries are given, the determinants have no common zero in the admissible range. A chain lists, for an unknown or a pair of unknowns, equations that involve only it once the previous unknowns vanish; where two equations are given their coefficients have no common zero ($h=\pm1$ cannot both hold, and in $\mathbb G$, $p\ne\pm1$).

\begin{center}
\begin{minipage}{\linewidth}
\centering
\captionoflocal{The data $P$, $Q$ and $S_0=\Sigma|_{h=1}$ of \cite[Section~4]{ZZ09} ($S_0=\Sigma$ in $\mathbb N$).}\label{tab:S0}
\footnotesize
\setlength{\arraycolsep}{2.5pt}\setlength{\tabcolsep}{3pt}
\renewcommand{\arraystretch}{1.05}
\begin{tabular}{cccccc}
\toprule
\shortstack{$\mathbb A$\\[2pt]$P=(1,1)$\\$Q=(1,0)$} & $\mfour{1&0&0&0\\0&1&1&0\\0&0&1&0\\0&-2&-1&1}$ &
\shortstack{$\mathbb B$\\[2pt]$P=(p,0)$\\$Q=(p,0)$} & $\mfour{0&0&0&1\\0&0&1&0\\0&-1&0&0\\1&0&0&0}$ &
\shortstack{$\mathbb C$\\[2pt]$P=(p,0)$\\$Q=(p,0)$} & $\mfour{-1&p^{2}&1&- p\\- p&1&1&- p\\- p&- 2 p^{2}&p&- p\\- p&p^{2}&1&-1}$\\[8pt]
\shortstack{$\mathbb D$\\[2pt]$P=(p,0)$\\$Q=(-1,0)$} & $\mfour{- p&0&0&0\\0&- p^{2}&1&0\\0&0&p&0\\1&0&0&1}$ &
\shortstack{$\mathbb E$\\[2pt]$P=(p,0)$\\$Q=(-1,0)$} & $\mfour{0&0&1&1\\0&0&1&-1\\-1&1&0&0\\1&1&0&0}$ &
\shortstack{$\mathbb F$\\[2pt]$P=(p,0)$\\$Q=(-1,0)$} & $\mfour{-1&- p&1&-1\\- p&1&1&1\\- p&p&p&1\\- p&- p&1&- p}$\\[8pt]
\shortstack{$\mathbb G$\\[2pt]$P=(p,0)$\\$Q=(1,0)$} & $\mfour{p&0&0&0\\p&p^{2}&1&0\\0&0&p&0\\f&0&-1&1}$ &
\shortstack{$\mathbb H$\\[2pt]$P=(-1,0)$\\$Q=(1,1)$} & $\mfour{0&0&1&0\\0&0&f&1\\1&0&0&0\\f&1&0&0}$ &
\shortstack{$\mathbb I$\\[2pt]$P=(-1,0)$\\$Q=(q,0)$} & $\mfour{- q&- q&1&- q\\1&1&1&- q\\1&q&q&- q\\-1&- q&1&-1}$\\[8pt]
\shortstack{$\mathbb J$\\[2pt]$P=(-1,0)$\\$Q=(q,0)$} & $\mfour{0&1&0&1\\-1&0&1&0\\0&1&0&-1\\1&0&1&0}$ &
\shortstack{$\mathbb K$\\[2pt]$P=(-1,0)$\\$Q=(q,0)$} & $\mfour{1&0&0&0\\0&0&0&1\\0&0&1&0\\0&f&0&0}$ &
\shortstack{$\mathbb L$\\[2pt]$P=(-1,0)$\\$Q=(q,0)$} & $\mfour{0&0&f&0\\0&0&0&1\\f&0&0&0\\0&1&0&0}$\\[8pt]
\shortstack{$\mathbb M$\\[2pt]$P=(-1,0)$\\$Q=(-1,0)$} & $\mfour{0&1&1&0\\f&0&0&-1\\1&0&0&-1\\0&-1&- f&0}$ &
\shortstack{$\mathbb N$\\[2pt]$P=(-1,0)$\\$Q=(-1,0)$} & $\mfour{0&- g&0&f\\g&0&f&0\\0&f&0&- g\\f&0&g&0}$ &
\shortstack{$\mathbb O$\\[2pt]$P=(-1,0)$\\$Q=(-1,0)$} & $\mfour{1&0&0&f\\0&-1&1&0\\0&f&-1&0\\1&0&0&1}$\\[8pt]
\shortstack{$\mathbb P$\\[2pt]$P=(-1,0)$\\$Q=(-1,0)$} & $\mfour{0&0&1&f\\0&0&1&1\\1&- f&0&0\\-1&1&0&0}$ &
\shortstack{$\mathbb Q$\\[2pt]$P=(-1,0)$\\$Q=(-1,0)$} & $\mfour{0&0&1&0\\1&1&1&0\\-1&0&0&0\\1&0&-1&1}$ &
\shortstack{$\mathbb R$\\[2pt]$P=(-1,0)$\\$Q=(-1,0)$} & $\mfour{1&1&1&0\\0&0&1&0\\0&1&0&0\\0&-1&-1&1}$\\[8pt]
\shortstack{$\mathbb S$\\[2pt]$P=(-1,0)$\\$Q=(-1,0)$} & $\mfour{-1&1&1&1\\1&-1&1&1\\1&1&-1&1\\1&1&1&-1}$ &
\shortstack{$\mathbb T$\\[2pt]$P=(-1,0)$\\$Q=(-1,0)$} & $\mfour{-1&1&1&1\\1&-1&1&1\\1&1&1&-1\\1&1&-1&1}$ &
\shortstack{$\mathbb U$\\[2pt]$P=(-1,0)$\\$Q=(-1,0)$} & $\mfour{-1&1&1&1\\1&1&1&-1\\1&1&-1&1\\1&-1&1&1}$\\[8pt]
\shortstack{$\mathbb V$\\[2pt]$P=(-1,0)$\\$Q=(1,0)$} & $\mfour{0&1&1&0\\0&1&0&0\\-1&1&0&0\\0&0&0&1}$ &
\shortstack{$\mathbb W$\\[2pt]$P=(-1,0)$\\$Q=(1,0)$} & $\mfour{0&f&1&0\\1&0&0&-1\\1&0&0&f\\0&-1&1&0}$ &
\shortstack{$\mathbb X$\\[2pt]$P=(-1,0)$\\$Q=(1,0)$} & $\mfour{0&0&1&0\\0&0&1&1\\1&0&0&0\\1&1&0&0}$\\[8pt]
\shortstack{$\mathbb Y$\\[2pt]$P=(-1,0)$\\$Q=(1,0)$} & $\mfour{1&0&0&0\\f&-1&1&0\\0&0&1&0\\1&0&f&-1}$ &
\shortstack{$\mathbb Z$\\[2pt]$P=(1,0)$\\$Q=(-1,0)$} & $\mfour{1&0&0&1\\0&1&1&0\\0&f&-1&0\\f&0&0&-1}$ &
&\\
\bottomrule
\end{tabular}
\end{minipage}
\end{center}

\begin{longtable}{c c >{\raggedright\arraybackslash}p{11.3cm}}
\caption{Coefficient equations for derivations between the two planes.}\label{tab:dercert}\\
\toprule
Family & & equations\\
\midrule
\endfirsthead
\toprule
Family & & equations\\
\midrule
\endhead
\bottomrule
\endfoot
$\mathbb A$ & $\mathfrak d_{+}$ & $e_{21}$: \mbox{$[y_2x_2:x_1^2]=h\,e_{21}$}; $e_{11}$: \mbox{$[y_1x_1:x_1^2]=(1- h)\,e_{11}$}, \mbox{$[r_y:x_1y_1]=-(1+h)\,e_{11}+(1- h)\,e_{21}$}; $e_{22}$: \mbox{$[y_2x_2:x_1x_2]=2 h\,e_{11}+(1- h)\,e_{21}+h\,e_{22}$}; $e_{12}$: \mbox{$[y_2x_2:x_2^2]=2 h\,e_{12}+(1- h)\,e_{22}$}\\
$\mathbb A$ & $\mathfrak d_{-}$ & \mbox{$[r_x:x_1y_2]=-h\,f_{11}+h\,f_{12}+(h-1)\,f_{22}$}, \mbox{$[y_1x_2:y_1^2]=(1- h)\,f_{21}-h\,f_{22}$}, \mbox{$[y_1x_2:y_1y_2]=-h\,f_{11}+(1- h)\,f_{22}$}, \mbox{$[y_2x_2:y_1^2]=(1+2 h)\,f_{21}+2 h\,f_{22}$}; $\det=-3h^3$\\
$\mathbb B$ & $\mathfrak d_{+}$ & \mbox{$[r_y:x_1y_1]=h\,e_{12}+e_{21}$}, \mbox{$[r_y:x_1y_2]=-p\,e_{11}-h p\,e_{22}$}, \mbox{$[y_1x_1:x_1^2]=e_{11}$}, \mbox{$[y_1x_2:x_1^2]=-h\,e_{21}$}; $\det=-h^3p$\\
$\mathbb B$ & $\mathfrak d_{-}$ & \mbox{$[r_x:x_1y_1]=-h p\,f_{12}-p\,f_{21}$}, \mbox{$[r_x:x_1y_2]=-h p\,f_{11}-p\,f_{22}$}, \mbox{$[y_1x_1:y_1^2]=f_{11}$}, \mbox{$[y_1x_2:y_1^2]=f_{21}$}; $\det=h$\\
$\mathbb C$ & $\mathfrak d_{+}$ & \mbox{$[r_y:x_1y_1]=-h p\,e_{11}-h p\,e_{12}+(1+h p)\,e_{21}+h p^{2}\,e_{22}$}, \mbox{$[y_1x_1:x_2^2]=-h p^{2}\,e_{12}+h p\,e_{22}$}, \mbox{$[y_2x_1:x_1^2]=h p\,e_{11}+(1- h p)\,e_{21}$}, \mbox{$[y_2x_1:x_2^2]=2 h p^{2}\,e_{12}+h p\,e_{22}$}; $\det=6h^3p$\\
$\mathbb C$ & $\mathfrak d_{-}$ & \mbox{$[r_x:x_1y_1]=h p^{2}\,f_{11}+h p^{2}\,f_{12}-(h+p)\,f_{21}-h p\,f_{22}$}, \mbox{$[r_x:x_2y_1]=(1- h p)\,f_{11}-h\,f_{12}+h p^{2}\,f_{21}-2 h p^{2}\,f_{22}$}, \mbox{$[y_1x_1:y_1^2]=(1+h)\,f_{11}-h p^{2}\,f_{21}$}, \mbox{$[y_1x_2:y_1^2]=h p\,f_{11}+(1- h)\,f_{21}$}; $\det=3h^2p$\\
$\mathbb D$ & $\mathfrak d_{+}$ & \mbox{$[r_y:x_1y_1]=h\,e_{12}+(1+h p^{2})\,e_{21}$}, \mbox{$[r_y:x_1y_2]=p (h - 1)\,e_{11}-h p\,e_{22}$}, \mbox{$[y_1x_2:x_1^2]=-h\,e_{21}$}, \mbox{$[y_2x_2:x_1^2]=-h\,e_{11}$}; $\det=-h^4p$\\
$\mathbb D$ & $\mathfrak d_{-}$ & see the proof of Proposition~\ref{prop:dpm}\\
$\mathbb E$ & $\mathfrak d_{+}$ & \mbox{$[r_y:x_1y_1]=-h\,e_{11}+h\,e_{12}+e_{21}$}, \mbox{$[r_y:x_1y_2]=-p\,e_{11}-h p\,e_{21}-h p\,e_{22}$}, \mbox{$[r_y:x_2y_1]=h\,e_{11}+h\,e_{12}+e_{22}$}, \mbox{$[y_1x_2:x_1x_2]=e_{11}-h\,e_{21}-h\,e_{22}$}; $\det=4h^2p$\\
$\mathbb E$ & $\mathfrak d_{-}$ & \mbox{$[r_x:x_1y_1]=h\,f_{12}+f_{21}-h\,f_{22}$}, \mbox{$[r_x:x_1y_2]=h\,f_{11}+h\,f_{21}+f_{22}$}, \mbox{$[r_x:x_2y_1]=f_{11}+h\,f_{12}+h\,f_{22}$}, \mbox{$[y_2x_1:y_1^2]=h\,f_{11}-h\,f_{21}$}; $\det=-4h^4$\\
$\mathbb F$ & $\mathfrak d_{+}$ & \mbox{$[r_y:x_1y_1]=-h p\,e_{11}-h p\,e_{12}+(1+h p)\,e_{21}-h\,e_{22}$}, \mbox{$[r_y:x_2y_2]=h\,e_{11}-p (h + 1)\,e_{12}+h p\,e_{21}-h p\,e_{22}$}, \mbox{$[y_1x_1:x_1x_2]=-h p\,e_{11}+(h-1)\,e_{12}-h\,e_{21}-h\,e_{22}$}, \mbox{$[y_1x_1:x_2^2]=h p\,e_{12}+h\,e_{22}$}; $\det=4h^3$\\
$\mathbb F$ & $\mathfrak d_{-}$ & \mbox{$[r_x:x_1y_1]=-h p\,f_{11}-h p\,f_{12}+(1- h)\,f_{21}-h p\,f_{22}$}, \mbox{$[r_x:x_2y_1]=(1+h)\,f_{11}-h p\,f_{12}-h p\,f_{21}+h p\,f_{22}$}, \mbox{$[y_1x_1:y_1^2]=(1+h)\,f_{11}+h p\,f_{21}$}, \mbox{$[y_1x_2:y_1^2]=h p\,f_{11}+(1- h)\,f_{21}$}; $\det=-2h^2$\\
$\mathbb G$ & $\mathfrak d_{+}$ & $e_{12}$: \mbox{$[r_y:x_2y_2]=(h- p)\,e_{12}$}, \mbox{$[y_1x_1:x_1x_2]=(1- h p)\,e_{12}$}; $e_{22}$: \mbox{$[y_2x_2:x_2^2]=(1- h)\,e_{22}$}, \mbox{$[y_2x_1:x_1x_2]=(1- h p)\,e_{22}$}; $e_{11}$: \mbox{$[r_y:x_1y_2]=p (h - 1)\,e_{11}-h\,e_{12}-h p\,e_{22}$}, \mbox{$[y_1x_1:x_1^2]=(1- h p)\,e_{11}$}; $e_{21}$: \mbox{$[y_2x_2:x_1^2]=-f h\,e_{11}+h\,e_{21}$}\\
$\mathbb G$ & $\mathfrak d_{-}$ & $f_{11}$: \mbox{$[y_2x_2:y_1^2]=-f h\,f_{11}$}; $f_{12}$: \mbox{$[y_1x_2:y_2^2]=-h\,f_{12}$}; $f_{21}$: \mbox{$[y_2x_2:y_1y_2]=h\,f_{11}-f h p\,f_{12}+(p- h)\,f_{21}$}, \mbox{$[r_x:x_1y_1]=-h p\,f_{11}-f h\,f_{12}+(h p-1)\,f_{21}$}; $f_{22}$: \mbox{$[y_2x_2:y_2^2]=h\,f_{12}+(1- h)\,f_{22}$}, \mbox{$[r_x:x_1y_2]=-h\,f_{11}+h\,f_{12}+(h p-1)\,f_{22}$}\\
$\mathbb H$ & $\mathfrak d_{+}$ & $(e_{12},e_{22})$: \mbox{$[r_y:x_2y_1]=h\,e_{12}+e_{22}$}, \mbox{$[y_2x_1:x_1x_2]=-h\,e_{12}+e_{22}$} $(\det=2h)$; $(e_{11},e_{21})$: \mbox{$[r_y:x_1y_1]=h\,e_{11}+f h\,e_{12}+e_{21}$}, \mbox{$[y_2x_1:x_1^2]=-h\,e_{11}+e_{21}+e_{22}$} $(\det=2h)$\\
$\mathbb H$ & $\mathfrak d_{-}$ & $f_{11}$: \mbox{$[y_1x_1:y_1^2]=f_{11}$}; $f_{12}$: \mbox{$[r_x:x_2y_2]=-h\,f_{11}+f_{12}$}; $f_{21}$: \mbox{$[y_1x_2:y_1^2]=f_{21}$}; $f_{22}$: \mbox{$[r_x:x_1y_1]=-f_{11}-h (f + 1)\,f_{12}-f_{21}+h\,f_{22}$}\\
$\mathbb I$ & $\mathfrak d_{+}$ & \mbox{$[r_y:x_1y_1]=h\,e_{11}-h\,e_{12}+(1- h q)\,e_{21}+h\,e_{22}$}, \mbox{$[r_y:x_1y_2]=(1+h q)\,e_{11}+h\,e_{12}+h\,e_{21}+h\,e_{22}$}, \mbox{$[y_1x_1:x_1^2]=(1+h q)\,e_{11}-h\,e_{21}$}, \mbox{$[y_1x_2:x_1x_2]=(1- h q)\,e_{11}-h\,e_{12}-h\,e_{21}-h\,e_{22}$}; $\det=4h^3$\\
$\mathbb I$ & $\mathfrak d_{-}$ & \mbox{$[r_x:x_1y_1]=-h q\,f_{11}+h q\,f_{12}-q (h + 1)\,f_{21}+h\,f_{22}$}, \mbox{$[r_x:x_2y_2]=-h\,f_{11}+(1+h q)\,f_{12}-h q\,f_{21}-h q\,f_{22}$}, \mbox{$[y_1x_1:y_1y_2]=-h\,f_{11}+(1- h q)\,f_{12}+h q\,f_{21}-h q\,f_{22}$}, \mbox{$[y_1x_1:y_2^2]=-h\,f_{12}+h q\,f_{22}$}; $\det=4h^3q$\\
$\mathbb J$ & $\mathfrak d_{+}$ & \mbox{$[r_y:x_1y_1]=h\,e_{12}+e_{21}-h\,e_{22}$}, \mbox{$[r_y:x_1y_2]=e_{11}+h\,e_{12}+h\,e_{22}$}, \mbox{$[r_y:x_2y_1]=h\,e_{11}+h\,e_{21}+e_{22}$}, \mbox{$[y_1x_2:x_1^2]=h\,e_{11}-h\,e_{21}$}; $\det=4h^4$\\
$\mathbb J$ & $\mathfrak d_{-}$ & \mbox{$[r_x:x_1y_1]=h q\,f_{11}-h q\,f_{12}-q\,f_{21}$}, \mbox{$[r_x:x_1y_2]=-h q\,f_{11}-h q\,f_{12}-q\,f_{22}$}, \mbox{$[r_x:x_2y_1]=f_{11}+h\,f_{21}+h\,f_{22}$}, \mbox{$[y_1x_2:y_2^2]=-h\,f_{12}$}; $\det=h$\\
$\mathbb K$ & $\mathfrak d_{+}$ & \mbox{$[r_y:x_1y_1]=(1+h)\,e_{21}$}, \mbox{$[r_y:x_2y_2]=e_{12}+h\,e_{22}$}, \mbox{$[y_1x_2:x_1x_2]=e_{11}-h q\,e_{21}$}, \mbox{$[y_1x_2:x_2^2]=e_{12}-h\,e_{22}$}; $\det=2h(h+1)$; \mbox{$[r_y:x_2y_2]=e_{12}+h\,e_{22}$}, \mbox{$[y_1x_1:x_1^2]=(1- h)\,e_{11}$}, \mbox{$[y_1x_2:x_2^2]=e_{12}-h\,e_{22}$}, \mbox{$[y_2x_2:x_1x_2]=-f h q\,e_{11}+e_{21}$}; $\det=2h(h-1)$\\
$\mathbb K$ & $\mathfrak d_{-}$ & \mbox{$[r_x:x_2y_1]=f_{11}-f h q\,f_{12}$}, \mbox{$[y_1x_1:y_1y_2]=(1+h)\,f_{12}$}, \mbox{$[y_1x_2:y_1^2]=f_{21}$}, \mbox{$[y_1x_2:y_1y_2]=-h\,f_{21}+f_{22}$}; $\det=h+1$; \mbox{$[r_x:x_2y_1]=f_{11}-f h q\,f_{12}$}, \mbox{$[y_1x_2:y_1^2]=f_{21}$}, \mbox{$[y_1x_2:y_1y_2]=-h\,f_{21}+f_{22}$}, \mbox{$[y_2x_1:y_2^2]=(1- h)\,f_{12}$}; $\det=1-h$\\
$\mathbb L$ & $\mathfrak d_{+}$ & \mbox{$[r_y:x_1y_1]=f h\,e_{11}+e_{21}$}, \mbox{$[r_y:x_2y_1]=h\,e_{12}+e_{22}$}, \mbox{$[y_2x_1:x_1^2]=-f h\,e_{11}+e_{21}$}, \mbox{$[y_2x_2:x_2^2]=-h\,e_{12}+e_{22}$}; $\det=4fh^2$\\
$\mathbb L$ & $\mathfrak d_{-}$ & \mbox{$[r_x:x_1y_1]=-q\,f_{21}+f h\,f_{22}$}, \mbox{$[r_x:x_2y_1]=f_{11}-h q\,f_{12}$}, \mbox{$[y_1x_1:y_1^2]=f_{11}$}, \mbox{$[y_1x_2:y_1^2]=f_{21}$}; $\det=-fh^2q$\\
$\mathbb M$ & $\mathfrak d_{+}$ & \mbox{$[r_y:x_1y_1]=h\,e_{11}+e_{21}+f h\,e_{22}$}, \mbox{$[r_y:x_2y_1]=-h\,e_{12}+h\,e_{21}+e_{22}$}, \mbox{$[r_y:x_2y_2]=-h\,e_{11}+e_{12}-h\,e_{22}$}, \mbox{$[y_1x_1:x_1x_2]=h\,e_{11}-e_{12}-h\,e_{22}$}; $\det=4h^3$\\
$\mathbb M$ & $\mathfrak d_{-}$ & \mbox{$[r_x:x_1y_1]=f h\,f_{11}+f_{21}+h\,f_{22}$}, \mbox{$[r_x:x_2y_1]=f_{11}-h\,f_{12}+h\,f_{21}$}, \mbox{$[r_x:x_2y_2]=-h\,f_{11}+f_{12}-h\,f_{22}$}, \mbox{$[y_2x_1:y_1^2]=-h\,f_{11}$}; $\det=-2h^3$\\
$\mathbb N$ & $\mathfrak d_{+}$ & \mbox{$[r_y:x_1y_1]=f\,e_{12}+e_{21}+g\,e_{22}$}, \mbox{$[r_y:x_1y_2]=e_{11}+g\,e_{12}+f\,e_{22}$}, \mbox{$[y_1x_2:x_2^2]=e_{12}$}, \mbox{$[y_2x_2:x_2^2]=e_{22}$}; $\det=1$\\
$\mathbb N$ & $\mathfrak d_{-}$ & \mbox{$[r_x:x_1y_1]=g\,f_{11}+f\,f_{12}+f_{21}$}, \mbox{$[r_x:x_1y_2]=f\,f_{11}+g\,f_{12}+f_{22}$}, \mbox{$[r_x:x_2y_1]=f_{11}-g\,f_{21}+f\,f_{22}$}, \mbox{$[r_x:x_2y_2]=f_{12}+f\,f_{21}-g\,f_{22}$} $(\det=(f^2-g^2-1)^2)$; on $f^2-g^2=1$ their solutions are $(f_{11},f_{12},f_{21},f_{22})=(gs-ft,\,gt-fs,\,s,\,t)$, and then \mbox{$[y_1x_1:y_1y_2]=f_{12}-f\,f_{21}-g\,f_{22}\,=-2fs$}, \mbox{$[y_2x_1:y_1y_2]=-f_{11}+g\,f_{21}+f\,f_{22}\,=2ft$}, \mbox{$[y_1x_1:y_1^2]=f_{11}+g\,f_{21}\,=2gs-ft$}, \mbox{$[y_2x_1:y_2^2]=f_{12}+g\,f_{22}\,=2gt-fs$} force $s=t=0$ (if $f=0$ then $g\ne0$)\\
$\mathbb O$ & $\mathfrak d_{+}$ & \mbox{$[r_y:x_1y_1]=h\,e_{12}+(1+h)\,e_{21}$}, \mbox{$[r_y:x_1y_2]=(1- h)\,e_{11}+h\,e_{22}$}, \mbox{$[y_1x_2:x_1^2]=-h\,e_{21}$}, \mbox{$[y_2x_2:x_1^2]=-h\,e_{11}$}; $\det=h^4$\\
$\mathbb O$ & $\mathfrak d_{-}$ & see the proof of Proposition~\ref{prop:dpm}\\
$\mathbb P$ & $\mathfrak d_{+}$ & \mbox{$[r_y:x_1y_1]=h\,e_{11}-h\,e_{12}+e_{21}$}, \mbox{$[r_y:x_1y_2]=e_{11}+h\,e_{21}+h\,e_{22}$}, \mbox{$[y_1x_1:x_1^2]=e_{11}-h\,e_{21}$}, \mbox{$[y_1x_2:x_1^2]=-h\,e_{21}$}; $\det=-h^3$\\
$\mathbb P$ & $\mathfrak d_{-}$ & \mbox{$[r_x:x_1y_1]=-h\,f_{12}+f_{21}+h\,f_{22}$}, \mbox{$[r_x:x_1y_2]=h\,f_{11}+h\,f_{21}+f_{22}$}, \mbox{$[y_1x_1:y_1^2]=f_{11}$}, \mbox{$[y_1x_2:y_1^2]=f_{21}$}; $\det=h$\\
$\mathbb Q$ & $\mathfrak d_{+}$ & \mbox{$[r_y:x_1y_1]=-h\,e_{11}+h\,e_{12}+e_{21}+h\,e_{22}$}, \mbox{$[r_y:x_1y_2]=e_{11}-h\,e_{12}+h\,e_{21}+h\,e_{22}$}, \mbox{$[y_1x_2:x_1^2]=-h\,e_{11}-h\,e_{21}$}, \mbox{$[y_2x_2:x_1^2]=-h\,e_{11}+h\,e_{21}$}; $\det=4h^4$\\
$\mathbb Q$ & $\mathfrak d_{-}$ & \mbox{$[r_x:x_1y_1]=h\,f_{11}+h\,f_{12}+f_{21}-h\,f_{22}$}, \mbox{$[r_x:x_1y_2]=h\,f_{11}-h\,f_{12}+h\,f_{21}+f_{22}$}, \mbox{$[y_1x_1:y_1^2]=f_{11}$}, \mbox{$[y_2x_2:y_1y_2]=h\,f_{11}+h\,f_{12}-(1+h)\,f_{21}$}; $\det=2h$\\
$\mathbb R$ & $\mathfrak d_{+}$ & \mbox{$[r_y:x_1y_2]=e_{11}-h\,e_{12}+h\,e_{21}+h\,e_{22}$}, \mbox{$[y_1x_1:x_1^2]=(1- h)\,e_{11}-h\,e_{21}$}, \mbox{$[y_1x_1:x_1x_2]=h\,e_{11}-(1+h)\,e_{12}-h\,e_{22}$}, \mbox{$[y_1x_1:x_2^2]=-h\,e_{12}$}; $\det=-2h^3$\\
$\mathbb R$ & $\mathfrak d_{-}$ & \mbox{$[r_x:x_1y_2]=h\,f_{11}-h\,f_{12}+h\,f_{21}+f_{22}$}, \mbox{$[y_1x_1:y_1^2]=(1- h)\,f_{11}-h\,f_{21}$}, \mbox{$[y_1x_1:y_1y_2]=-h\,f_{11}+(1+h)\,f_{12}+h\,f_{22}$}, \mbox{$[y_1x_1:y_2^2]=-h\,f_{12}$}; $\det=2h^3$\\
$\mathbb S$ & $\mathfrak d_{+}$ & \mbox{$[r_y:x_1y_1]=h\,e_{11}+h\,e_{12}+(1- h)\,e_{21}+h\,e_{22}$}, \mbox{$[r_y:x_2y_1]=h\,e_{11}+h\,e_{12}+h\,e_{21}+(1- h)\,e_{22}$}, \mbox{$[y_1x_1:x_1^2]=(1+h)\,e_{11}-h\,e_{21}$}, \mbox{$[y_1x_1:x_1x_2]=h\,e_{11}+(h-1)\,e_{12}+h\,e_{21}-h\,e_{22}$}; $\det=2h-1$; \mbox{$[r_y:x_1y_1]=h\,e_{11}+h\,e_{12}+(1- h)\,e_{21}+h\,e_{22}$}, \mbox{$[y_1x_1:x_1^2]=(1+h)\,e_{11}-h\,e_{21}$}, \mbox{$[y_1x_2:x_2^2]=(1+h)\,e_{12}-h\,e_{22}$}, \mbox{$[y_2x_2:x_2^2]=-h\,e_{12}+(1+h)\,e_{22}$}; $\det=2h+1$\\
$\mathbb S$ & $\mathfrak d_{-}$ & \mbox{$[r_x:x_1y_1]=h\,f_{11}+h\,f_{12}+(1- h)\,f_{21}+h\,f_{22}$}, \mbox{$[r_x:x_1y_2]=h\,f_{11}+h\,f_{12}+h\,f_{21}+(1- h)\,f_{22}$}, \mbox{$[y_1x_1:y_1^2]=(1+h)\,f_{11}-h\,f_{21}$}, \mbox{$[y_1x_1:y_1y_2]=-h\,f_{11}+(1- h)\,f_{12}-h\,f_{21}+h\,f_{22}$}; $\det=1-2h$; \mbox{$[r_x:x_1y_1]=h\,f_{11}+h\,f_{12}+(1- h)\,f_{21}+h\,f_{22}$}, \mbox{$[y_1x_1:y_1^2]=(1+h)\,f_{11}-h\,f_{21}$}, \mbox{$[y_2x_1:y_2^2]=(1+h)\,f_{12}-h\,f_{22}$}, \mbox{$[y_2x_2:y_2^2]=-h\,f_{12}+(1+h)\,f_{22}$}; $\det=2h+1$\\
$\mathbb T$ & $\mathfrak d_{+}$ & \mbox{$[r_y:x_1y_1]=h\,e_{11}+h\,e_{12}+(1- h)\,e_{21}+h\,e_{22}$}, \mbox{$[r_y:x_1y_2]=(1+h)\,e_{11}-h\,e_{12}+h\,e_{21}+h\,e_{22}$}, \mbox{$[y_1x_1:x_1^2]=(1+h)\,e_{11}-h\,e_{21}$}, \mbox{$[y_1x_1:x_2^2]=-h\,e_{12}-h\,e_{22}$}; $\det=-2h^2$\\
$\mathbb T$ & $\mathfrak d_{-}$ & \mbox{$[r_x:x_1y_1]=h\,f_{11}+h\,f_{12}+(1- h)\,f_{21}+h\,f_{22}$}, \mbox{$[r_x:x_1y_2]=h\,f_{11}-h\,f_{12}+h\,f_{21}+(1+h)\,f_{22}$}, \mbox{$[y_1x_2:y_1y_2]=-h\,f_{11}+h\,f_{12}-h\,f_{21}+(1- h)\,f_{22}$}, \mbox{$[y_2x_2:y_1y_2]=h\,f_{11}+h\,f_{12}-(1+h)\,f_{21}+h\,f_{22}$}; $\det=-8h^2$\\
$\mathbb U$ & $\mathfrak d_{+}$ & \mbox{$[r_y:x_1y_1]=h\,e_{11}+h\,e_{12}+(1- h)\,e_{21}+h\,e_{22}$}, \mbox{$[r_y:x_2y_1]=h\,e_{11}-h\,e_{12}+h\,e_{21}+(1+h)\,e_{22}$}, \mbox{$[y_2x_1:x_1x_2]=h\,e_{11}-h\,e_{12}+h\,e_{21}+(h-1)\,e_{22}$}, \mbox{$[y_2x_2:x_1x_2]=-h\,e_{11}-h\,e_{12}+(1+h)\,e_{21}-h\,e_{22}$}; $\det=-8h^2$\\
$\mathbb U$ & $\mathfrak d_{-}$ & \mbox{$[r_x:x_1y_1]=h\,f_{11}+h\,f_{12}+(1- h)\,f_{21}+h\,f_{22}$}, \mbox{$[r_x:x_2y_1]=(1+h)\,f_{11}-h\,f_{12}+h\,f_{21}+h\,f_{22}$}, \mbox{$[y_1x_1:y_1^2]=(1+h)\,f_{11}-h\,f_{21}$}, \mbox{$[y_1x_1:y_2^2]=-h\,f_{12}-h\,f_{22}$}; $\det=-2h^2$\\
$\mathbb V$ & $\mathfrak d_{+}$ & \mbox{$[r_y:x_1y_1]=-h\,e_{11}+e_{21}$}, \mbox{$[y_1x_1:x_1x_2]=-h\,e_{11}+e_{12}-h\,e_{22}$}, \mbox{$[y_1x_1:x_2^2]=-h\,e_{12}$}, \mbox{$[y_2x_1:x_1^2]=h\,e_{11}+e_{21}$}; $\det=-2h^3$\\
$\mathbb V$ & $\mathfrak d_{-}$ & \mbox{$[r_x:x_1y_1]=-f_{21}-h\,f_{22}$}, \mbox{$[y_1x_1:y_2^2]=-h\,f_{12}$}, \mbox{$[y_2x_1:y_1^2]=h\,f_{11}-h\,f_{21}$}, \mbox{$[y_2x_1:y_1y_2]=-f_{11}-h\,f_{12}+h\,f_{22}$}; $\det=-2h^3$\\
$\mathbb W$ & $\mathfrak d_{+}$ & \mbox{$[r_y:x_1y_1]=h\,e_{11}+e_{21}+h\,e_{22}$}, \mbox{$[r_y:x_1y_2]=e_{11}+h\,e_{12}+h\,e_{21}$}, \mbox{$[y_1x_1:x_1^2]=e_{11}-h\,e_{21}$}, \mbox{$[y_1x_2:x_1^2]=-h\,e_{11}$}; $\det=-h^4$\\
$\mathbb W$ & $\mathfrak d_{-}$ & \mbox{$[r_x:x_1y_1]=-h\,f_{11}-f_{21}+h\,f_{22}$}, \mbox{$[r_x:x_1y_2]=-h\,f_{12}+h\,f_{21}-f_{22}$}, \mbox{$[y_1x_1:y_1^2]=f_{11}-f h\,f_{21}$}, \mbox{$[y_1x_2:y_1y_2]=h\,f_{12}+h\,f_{21}+f_{22}$}; $\det=-2h^3$\\
$\mathbb X$ & $\mathfrak d_{+}$ & \mbox{$[r_y:x_1y_1]=h\,e_{11}+h\,e_{12}+e_{21}$}, \mbox{$[r_y:x_1y_2]=e_{11}+h\,e_{21}+h\,e_{22}$}, \mbox{$[r_y:x_2y_1]=h\,e_{12}+e_{22}$}, \mbox{$[y_1x_2:x_1x_2]=e_{11}-h\,e_{21}-h\,e_{22}$}; $\det=-4h^2$\\
$\mathbb X$ & $\mathfrak d_{-}$ & \mbox{$[r_x:x_1y_1]=-h\,f_{12}-f_{21}+h\,f_{22}$}, \mbox{$[r_x:x_1y_2]=-h\,f_{11}+h\,f_{21}-f_{22}$}, \mbox{$[r_x:x_2y_1]=f_{11}-h\,f_{12}$}, \mbox{$[y_2x_2:y_1^2]=-h\,f_{11}-h\,f_{21}$}; $\det=2h^4$\\
$\mathbb Y$ & $\mathfrak d_{+}$ & \mbox{$[r_y:x_1y_1]=h\,e_{12}+(1+h)\,e_{21}+f h\,e_{22}$}, \mbox{$[r_y:x_1y_2]=(1+h)\,e_{11}+f h\,e_{12}+h\,e_{22}$}, \mbox{$[y_1x_2:x_2^2]=(1+h)\,e_{12}$}, \mbox{$[y_2x_2:x_2^2]=(1+h)\,e_{22}$}; $\det=(h+1)^4$; \mbox{$[r_y:x_2y_1]=(1- h)\,e_{22}$}, \mbox{$[r_y:x_2y_2]=(1- h)\,e_{12}$}, \mbox{$[y_1x_1:x_1^2]=(1- h)\,e_{11}$}, \mbox{$[y_2x_1:x_1^2]=(1- h)\,e_{21}$}; $\det=(h-1)^4$\\
$\mathbb Y$ & $\mathfrak d_{-}$ & \mbox{$[r_x:x_1y_1]=-f h\,f_{11}-h\,f_{12}+(h-1)\,f_{21}$}, \mbox{$[r_x:x_1y_2]=-h\,f_{11}-f h\,f_{12}+(h-1)\,f_{22}$}, \mbox{$[y_1x_1:y_1^2]=(1- h)\,f_{11}$}, \mbox{$[y_2x_1:y_2^2]=(1- h)\,f_{12}$}; $\det=(h-1)^4$; \mbox{$[r_x:x_2y_1]=(1+h)\,f_{11}$}, \mbox{$[r_x:x_2y_2]=(1+h)\,f_{12}$}, \mbox{$[y_1x_2:y_1^2]=-f h\,f_{11}+(1+h)\,f_{21}$}, \mbox{$[y_2x_2:y_2^2]=-f h\,f_{12}+(1+h)\,f_{22}$}; $\det=(h+1)^4$\\
$\mathbb Z$ & $\mathfrak d_{+}$ & \mbox{$[r_y:x_1y_1]=f h\,e_{12}+(1- h)\,e_{21}$}, \mbox{$[r_y:x_1y_2]=-(1+h)\,e_{11}-h\,e_{22}$}, \mbox{$[y_1x_2:x_1^2]=-h\,e_{21}$}, \mbox{$[y_2x_2:x_1^2]=-f h\,e_{11}$}; $\det=-f^2h^4$\\
$\mathbb Z$ & $\mathfrak d_{-}$ & \mbox{$[r_x:x_1y_1]=f h\,f_{12}+(1+h)\,f_{21}$}, \mbox{$[r_x:x_1y_2]=h\,f_{11}+(1- h)\,f_{22}$}, \mbox{$[y_1x_1:y_2^2]=-h\,f_{22}$}, \mbox{$[y_2x_1:y_1^2]=-f h\,f_{21}$}; $\det=f^2h^4$\\
\end{longtable}

\section{Complete solutions of the block equations}\label{app:charts}

This appendix contains the exhaustion arguments behind Theorem~\ref{thm:groups}
for the fifteen families $\mathbb E,\mathbb J,\mathbb M,\mathbb N,\mathbb O,\mathbb P,
\mathbb Q,\mathbb R,\mathbb S,\mathbb T,\mathbb U,\mathbb V,\mathbb W,\mathbb Y,\mathbb Z$.
Every solution listed below is the product of an element of the identity component
with generators from Table~\ref{tab:groups}, or with a representative from
Table~\ref{tab:swaps}, and these were already checked by substitution in
\eqref{eq:tensor-bd} and \eqref{eq:tensor-swap}. So what has to be proved is only
that the equations force the listed values.

Put $S_0=\Sigma|_{h=1}$, and $S_0=\Sigma$ in $\mathbb N$. We number the index pairs
$(1,1),(1,2),(2,1),(2,2)$ as $1,2,3,4$. Then the row $r=(i,s)$ of $S_0$ gives the
coefficients of $y_ix_s$ in the basis $x_1y_1,x_2y_1,x_1y_2,x_2y_2$ of $V_xV_y$, and
the $2\times2$ block of $S_0$ in the rows of $i$ and the columns of $j$ is
$\Sigma_{ij}|_{h=1}$. These matrices are listed in Table~\ref{tab:S0}; for $\mathbb Z$
recall the remark in Section~\ref{sec:setup}.

Set $D(u)=\operatorname{diag}(1,u)$ and $A(u)=\sm{0&1\\u&0}$ for $u\in\kk^\times$.
Every graded automorphism of $\kk_{-1}[x_1,x_2]$ is a scalar multiple of some $D(u)$
or $A(u)$, and every graded automorphism of $\kk_{q}[x_1,x_2]$ with $q^2=-1$ is a
scalar multiple of some $D(u)$. Modulo $T$ we may therefore remove one scalar from
each block. We write $DA$, for instance, for the pair $(D(u),A(v))$, and we use the
same letters for the pair $(C,D)$ of an interchange in Lemma~\ref{lem:tensor-aut}.

\begin{lemma}\label{lem:monomial}
Let $P$ and $J$ be monomial $4\times4$ matrices with nonzero entries
$P_{r,\sigma(r)}=d_r$ and $J_{r,\tau(r)}=w_r$, and let $t\in\kk^\times$.
\begin{enumerate}
\item $PS_0=S_0P$ if and only if
$d_r\,(S_0)_{\sigma(r)\sigma(s)}=d_s\,(S_0)_{rs}$ for all $r,s$.
\item $J=tS_0JS_0$ if and only if
$w_s\,(S_0^{-1})_{rs}=t\,w_r\,(S_0)_{\tau(r)\tau(s)}$ for all $r,s$.
\end{enumerate}
\end{lemma}

\begin{proof}
The $(r,\sigma(s))$ entries of $PS_0$ and of $S_0P$ are $d_r(S_0)_{\sigma(r)\sigma(s)}$
and $(S_0)_{rs}d_s$. For (ii), $J=tS_0JS_0$ is the same as $S_0^{-1}=tJS_0J^{-1}$, and
the $(r,s)$ entry of $JS_0J^{-1}$ is $w_r(S_0)_{\tau(r)\tau(s)}w_s^{-1}$.
\end{proof}

If $\alpha\in\{D(u),A(u)\}$ and $\beta\in\{D(v),A(v)\}$, then $\beta\otimes\alpha$ is
monomial with
\begin{equation}\label{eq:shape-sigma}
d=(1,u,v,uv),\qquad
\sigma=\mathrm{id},\ (12)(34),\ (13)(24),\ (14)(23)\quad\text{for } DD,\ AD,\ DA,\ AA .
\end{equation}
Similarly, if $C\in\{D(u),A(u)\}$ and $D\in\{D(v),A(v)\}$, then
$J_{C,D}=(D\otimes C)\Pi$ has the entry $D_{i\delta(i)}C_{s\gamma(s)}$ in row $(i,s)$
and column $(\gamma(s),\delta(i))$, where $\gamma,\delta$ are the permutations of $C,D$.
Hence $J_{C,D}$ is monomial with
\begin{equation}\label{eq:shape-tau}
w=(1,u,v,uv),\qquad
\tau=(23),\ (1342),\ (1243),\ (14)\quad\text{for } DD,\ AD,\ DA,\ AA .
\end{equation}
Since $\Sigma=hS_0$, equation \eqref{eq:tensor-bd} is Lemma~\ref{lem:monomial}(i), and
\eqref{eq:tensor-swap} is Lemma~\ref{lem:monomial}(ii) with $t=h^2$, except in
$\mathbb N$, where $t=1$. Two special cases of (i) do most of the work:
\begin{align}
(S_0)_{\sigma(r)\sigma(r)}&=(S_0)_{rr}, \label{eq:diag-rule}\\
d_s\,(S_0)_{1s}&=(S_0)_{\sigma(1)\sigma(s)}. \label{eq:row-rule}
\end{align}
So $\sigma$ permutes the diagonal of $S_0$, and the first row of $S_0$ is carried to the
row $\sigma(1)$ with the weights $d_s$.

\subsection*{Block-diagonal maps between noncommutative planes}

\begin{center}
\begin{minipage}{\linewidth}
\centering
\captionoflocal{Normalized block-diagonal pairs $(u,v)$ in \eqref{eq:tensor-bd}.}\label{tab:charts-bd}
\small
\begin{tabular}{lcccc}
\toprule
Family & $DD$ & $DA$ & $AD$ & $AA$\\
\midrule
$\mathbb E$ & $(1,1)$ & --- & $(-1,-1)$ & ---\\
$\mathbb J,\mathbb Q$ & $(1,1)$ & $(-1,-1)$ & --- & ---\\
$\mathbb M$ & $(1,1)$ & $(-1,1)$ & $(f,-1)$ & $(-f,-1)$\\
$\mathbb N$, $fg\ne0$ & $(1,1)$ & $(1,1)$ & $(-1,-1)$ & $(-1,-1)$\\
$\mathbb N$, $f=0$ & $(1,v)$ & $(1,v)$ & $(-1,v)$ & $(-1,v)$\\
$\mathbb N$, $g=0$ & $(\epsilon,\epsilon)$ & $(\epsilon,\epsilon)$ & $(\epsilon,\epsilon)$ & $(\epsilon,\epsilon)$\\
$\mathbb O$ & $(\epsilon,\epsilon)$ & --- & --- & $(\epsilon/f,\epsilon)$\\
$\mathbb P$ & $(1,1)$ & $(-1,1)$ & $(1/f,1)$ & $(-1/f,1)$\\
$\mathbb R$ & $(1,1)$ & --- & --- & $(-1,-1)$\\
$\mathbb S$ & $(1,1)$ & $(1,1)$ & $(1,1)$ & $(1,1)$\\
$\mathbb T$ & $(1,1)$ & --- & $(1,1)$ & ---\\
$\mathbb U$ & $(1,1)$ & $(1,1)$ & --- & ---\\
\bottomrule
\end{tabular}
\end{minipage}
\end{center}
Here a dash is the empty set, $\epsilon=\pm1$, and a free $v$ ranges over $\kk^\times$.
In $\mathbb M,\mathbb P$ the entries $AD$, $AA$ need $f\ne0$; in $\mathbb O$ only $AA$
does. The row of $\mathbb S$ is Corollary~\ref{cor:full-s}.

\begin{proof}[Proof of Table~\ref{tab:charts-bd}]
\emph{The dashes.} In $\mathbb E$ the $y$-plane has parameter $p$ with $p^2=-1$, so $\beta$
is diagonal, and in $\mathbb J$ the same holds for $\alpha$. The diagonal of $S_0$ is
$(1,-1,-1,1)$ in $\mathbb O$, $(0,1,0,1)$ in $\mathbb Q$, $(1,0,0,1)$ in $\mathbb R$,
$(-1,-1,1,1)$ in $\mathbb T$ and $(-1,1,-1,1)$ in $\mathbb U$. By \eqref{eq:diag-rule}
and \eqref{eq:shape-sigma}, this leaves only $DD,AA$ in $\mathbb O$ and $\mathbb R$,
only $DD,DA$ in $\mathbb Q$ and $\mathbb U$, and only $DD,AD$ in $\mathbb T$.

\emph{The families $\mathbb M,\mathbb R,\mathbb T,\mathbb U$.} Here
$(S_0)_{12}=(S_0)_{13}=1$, so \eqref{eq:row-rule} gives
$u=(S_0)_{\sigma(1)\sigma(2)}$ and $v=(S_0)_{\sigma(1)\sigma(3)}$. For $DD$ this is
$(1,1)$. For the other shapes one reads
\begin{align*}
\mathbb M:&\quad AD\colon\ ((S_0)_{21},(S_0)_{24})=(f,-1),\qquad
DA\colon\ ((S_0)_{34},(S_0)_{31})=(-1,1),\\
&\quad AA\colon\ ((S_0)_{43},(S_0)_{42})=(-f,-1),\\
\mathbb R:&\quad AA\colon\ ((S_0)_{43},(S_0)_{42})=(-1,-1),\\
\mathbb T:&\quad AD\colon\ ((S_0)_{21},(S_0)_{24})=(1,1),\\
\mathbb U:&\quad DA\colon\ ((S_0)_{34},(S_0)_{31})=(1,1).
\end{align*}
In $\mathbb M$ the value $u=\pm f$ is a nonzero weight, which needs $f\ne0$.

\emph{The families $\mathbb E,\mathbb J$.} In $\mathbb E$, $(S_0)_{13}=(S_0)_{14}=1$, so
$v=(S_0)_{\sigma(1)\sigma(3)}$ and $uv=(S_0)_{\sigma(1)\sigma(4)}$. This gives $v=uv=1$ for
$DD$, and $v=(S_0)_{24}=-1$, $uv=(S_0)_{23}=1$ for $AD$. In $\mathbb J$,
$(S_0)_{12}=(S_0)_{14}=1$, so $u=uv=1$ for $DD$, and $u=(S_0)_{34}=-1$,
$uv=(S_0)_{32}=1$ for $DA$.

\emph{The family $\mathbb Q$.} The first row is $(0,0,1,0)$, so \eqref{eq:row-rule} only
gives $v=(S_0)_{\sigma(1)\sigma(3)}$, that is $v=1$ for $DD$ and $v=(S_0)_{31}=-1$ for
$DA$. Lemma~\ref{lem:monomial}(i) with $(r,s)=(2,1)$ reads
$u\,(S_0)_{\sigma(2)\sigma(1)}=(S_0)_{21}=1$, so $u=1$ for $DD$ and $u=1/(S_0)_{43}=-1$
for $DA$.

\emph{The family $\mathbb P$.} The first row is $(0,0,1,f)$, so $v=(S_0)_{\sigma(1)\sigma(3)}$,
and $(r,s)=(2,3)$ gives $u\,(S_0)_{\sigma(2)\sigma(3)}=v\,(S_0)_{23}=v$. Hence
\begin{align*}
DD&\colon\ v=1,\ u=v, & AD&\colon\ v=(S_0)_{24}=1,\ fu=1,\\
DA&\colon\ v=(S_0)_{31}=1,\ -u=1, & AA&\colon\ v=(S_0)_{42}=1,\ -fu=1 .
\end{align*}

\emph{The family $\mathbb O$.} Use $(r,s)=(2,3)$ and $(4,1)$:
$u\,(S_0)_{\sigma(2)\sigma(3)}=v$ and $uv\,(S_0)_{\sigma(4)\sigma(1)}=(S_0)_{41}=1$. For
$DD$ this is $u=v$ and $uv=1$, so $u=v=\epsilon$. For $AA$ it is $fu=v$ and $fuv=1$,
so $f\ne0$, $f^2u^2=1$ and $(u,v)=(\epsilon/f,\epsilon)$.

\emph{The family $\mathbb N$.} The pairs $(1,2)$, $(1,4)$ and $(2,3)$ give
\[
-g\,u=(S_0)_{\sigma(1)\sigma(2)},\qquad f\,uv=(S_0)_{\sigma(1)\sigma(4)},\qquad
u\,(S_0)_{\sigma(2)\sigma(3)}=f\,v .
\]
In all four shapes $(S_0)_{\sigma(2)\sigma(3)}=f$ and $(S_0)_{\sigma(1)\sigma(4)}=f$, while
$(S_0)_{\sigma(1)\sigma(2)}$ is $-g,\ g,\ -g,\ g$ for $DD,AD,DA,AA$. So $g\ne0$ forces
$u=1$ for $DD,DA$ and $u=-1$ for $AD,AA$, and $f\ne0$ forces $uv=1$ and $u=v$. This is
the row $fg\ne0$; for $f=0$ only $u$ is fixed, and for $g=0$ we get $u=v$ and $uv=1$.
\end{proof}

\subsection*{One commutative plane}

In $\mathbb V,\mathbb W,\mathbb Y$ the plane $A_x$ is commutative, so $\alpha\in GL_2(\kk)$
is arbitrary, while $\beta$ is $D(v)$ or $A(v)$, with permutation $\pi$ of $\{1,2\}$ and
weights $b=(1,v)$. Then $\beta_{ik}=b_i\delta_{k,\pi(i)}$, and \eqref{eq:blockcond}
becomes $b_i\,\alpha\,\Sigma_{\pi(i)j}=\Sigma_{i\pi(j)}\,\alpha\,b_{\pi(j)}$. Replacing $j$
by $\pi(j)$,
\begin{equation}\label{eq:gl-rule}
\alpha\,\Sigma_{\pi(i)\pi(j)}=\frac{b_j}{b_i}\,\Sigma_{ij}\,\alpha\qquad(i,j=1,2).
\end{equation}
In $\mathbb Z$ the plane $A_y$ is commutative. Conjugating \eqref{eq:tensor-bd} by $\Pi$
gives $(\alpha\otimes\beta)\Sigma'=\Sigma'(\alpha\otimes\beta)$, where $\Sigma'=\Pi\Sigma\Pi$
has the blocks $M_{st}$. So \eqref{eq:gl-rule} holds with $\beta$ in place of $\alpha$,
the blocks $M_{st}$ in place of $\Sigma_{ij}$, and $\alpha\in\{D(v),A(v)\}$. We take
$h=1$; the blocks are, with $E_{11}=\sm{1&0\\0&0}$, $E_{22}=\sm{0&0\\0&1}$,
$E=\sm{0&0\\1&0}$ and $H=\operatorname{diag}(1,-1)$,
\begin{align*}
\mathbb V&\colon\ \Sigma_{11}=\sm{0&1\\0&1},\ \Sigma_{12}=E_{11},\
\Sigma_{21}=\sm{-1&1\\0&0},\ \Sigma_{22}=E_{22},\\
\mathbb W&\colon\ \Sigma_{11}=\Sigma_{22}=\sm{0&f\\1&0},\ \Sigma_{12}=\Sigma_{21}=H,\\
\mathbb Y&\colon\ \Sigma_{11}=\Sigma_{22}=\sm{1&0\\f&-1},\ \Sigma_{12}=\Sigma_{21}=E,\\
\mathbb Z&\colon\ M_{11}=M_{22}=H,\ M_{12}=M_{21}=\sm{0&1\\f&0}.
\end{align*}

\begin{center}
\begin{minipage}{\linewidth}
\centering
\captionoflocal{The block $P$ on the commutative plane and the ratio $v$ of the other block, modulo scalars.}\label{tab:charts-gl}
\small
\begin{tabular}{lcl}
\toprule
Family & other block & solutions $(P,v)$\\
\midrule
$\mathbb V$ & $D(v)$ & $(I,1)$\\
 & $A(v)$ & $(\sm{1&-1\\0&-1},-1)$\\
$\mathbb W$ & $D(v)$ or $A(v)$ & $(I,1)$, and $(A(1/f),-1)$ if $f\ne0$\\
$\mathbb Y$ & $D(v)$ or $A(v)$ & $(\sm{1&0\\ f(1-\epsilon)/2&\epsilon},\epsilon)$\\
$\mathbb Z$ & $D(v)$ or $A(v)$ & $(D(\epsilon),\epsilon)$\\
\bottomrule
\end{tabular}
\end{minipage}
\end{center}

\begin{proof}[Proof of Table~\ref{tab:charts-gl}]
Write $\alpha=\sm{a&b\\c&d}$.

$\mathbb V$, shape $D$: by \eqref{eq:gl-rule}, $\alpha$ commutes with $E_{22}$, hence is
diagonal, and with $\Sigma_{11}$, which for $\alpha=\operatorname{diag}(a,d)$ means
$\sm{0&a\\0&d}=\sm{0&d\\0&d}$, so $\alpha$ is scalar. Then
$\alpha\Sigma_{12}=v\Sigma_{12}\alpha$ gives $v=1$. Shape $A$: the cases $i=j$ of
\eqref{eq:gl-rule} are $\alpha E_{22}=\Sigma_{11}\alpha$ and $\alpha\Sigma_{11}=E_{22}\alpha$,
that is
\[
\sm{0&b\\0&d}=\sm{c&d\\c&d},\qquad \sm{0&a+b\\0&c+d}=\sm{0&0\\c&d}.
\]
So $c=0$, $b=d$ and $a=-b$, and $\alpha$ is a multiple of $\sm{1&-1\\0&-1}$. With this
$\alpha$, $\alpha\Sigma_{21}=\sm{-1&1\\0&0}$ and $\Sigma_{12}\alpha=\sm{1&-1\\0&0}$, and
$\alpha\Sigma_{21}=v\Sigma_{12}\alpha$ gives $v=-1$.

$\mathbb W$, $\mathbb Y$, $\mathbb Z$: here $\Sigma_{11}=\Sigma_{22}$ and
$\Sigma_{12}=\Sigma_{21}$ (resp.\ for the $M_{st}$), so both shapes give the same three
conditions. Write $K=\Sigma_{11}$ and $L=\Sigma_{12}$ (resp.\ $K=M_{11}$, $L=M_{12}$) and
let $\gamma$ be the block on the commutative plane. Then $\gamma K=K\gamma$,
$\gamma L=vL\gamma$ and $\gamma L=v^{-1}L\gamma$. Since $L\ne0$ and $\gamma$ is invertible,
$L\gamma\ne0$ and $v^2=1$.

In $\mathbb W$, $L=H$. If $v=1$, $\gamma$ is diagonal, and $\gamma K=K\gamma$ reads
$\sm{0&af\\d&0}=\sm{0&fd\\a&0}$, so $\gamma$ is scalar. If $v=-1$, $\gamma$ anticommutes
with $H$, so $\gamma=\sm{0&b\\c&0}$, and $\gamma K=\sm{b&0\\0&fc}$, $K\gamma=\sm{fc&0\\0&b}$
give $b=fc$. As $\gamma$ is invertible, $f\ne0$ and $\gamma=fc\,A(1/f)$.

In $\mathbb Y$, $L=E$, and $\gamma E=\sm{b&0\\d&0}$, $E\gamma=\sm{0&0\\a&b}$; so
$\gamma E=vE\gamma$ gives $b=0$ and $d=va$. Then
\[
\gamma K=\sm{a&0\\c+fva&-va},\qquad K\gamma=\sm{a&0\\fa-c&-va},
\]
so $2c=fa(1-v)$. With $a=1$ and $v=\epsilon$ this is the entry of the table.

In $\mathbb Z$, $K=H$ forces $\gamma=\operatorname{diag}(a,d)$, and
$\gamma L=\sm{0&a\\fd&0}$, $L\gamma=\sm{0&d\\fa&0}$; so $\gamma L=vL\gamma$ gives $a=vd$
(and then $fd=v fa=v^2fd$ holds). Thus $\gamma$ is a multiple of
$\operatorname{diag}(v,1)$, which equals $D(v)$ up to a scalar because $v=\pm1$.
\end{proof}

\subsection*{Interchanges}

By Proposition~\ref{prop:planeiso} an interchange in $\mathbb M,\mathbb N,\mathbb P,
\mathbb Q,\mathbb R,\mathbb S$ is given by monomial $C,D$, so \eqref{eq:shape-tau}
applies. Put $t=h^2$, and $t=1$ for $\mathbb N$.

\begin{center}
\begin{minipage}{\linewidth}
\centering
\captionoflocal{Normalized interchanges $(u,v)$ for the six remaining pairs of negative quantum planes.}\label{tab:charts-swap}
\small
\begin{tabular}{lcccc}
\toprule
Family and condition & $DD$ & $DA$ & $AD$ & $AA$\\
\midrule
$\mathbb M$, $f=-1$, $4t^2=-1$ & $(-2t,2t)$ & $(2t,-2t)$ & $(-2t,-2t)$ & $(2t,2t)$\\
$\mathbb N$, $g=0$, $f^4=1$ & $n_\epsilon$ & $n_\epsilon$ & $n_\epsilon$ & $n_\epsilon$\\
$\mathbb P,\mathbb Q$ & --- & --- & --- & ---\\
$\mathbb R$, $t=1$ & $(-1,-1)$ & --- & --- & $(1,1)$\\
$\mathbb S$, $4t=1$ & $(1,1)$ & $(1,1)$ & $(1,1)$ & $(1,1)$\\
\bottomrule
\end{tabular}
\end{minipage}
\end{center}
Here $n_\epsilon=(\epsilon,f^2\epsilon)$, and parameter values not listed give the
empty set. The row of $\mathbb S$ is Corollary~\ref{cor:full-s}.

\begin{proof}[Proof of Table~\ref{tab:charts-swap}]
We use Lemma~\ref{lem:monomial}(ii) and \eqref{eq:shape-tau}.

$\mathbb P$: one has $S_0^2=(1-f)I_4$, so $S_0^{-1}=(1-f)^{-1}S_0$ and
$(S_0^{-1})_{13}\ne0$. The pair $(1,3)$ then requires $(S_0)_{\tau(1)\tau(3)}\ne0$, but
this entry is $(S_0)_{12}$, $(S_0)_{34}$, $(S_0)_{21}$, $(S_0)_{43}$ for $DD,AD,DA,AA$,
and all four vanish.

$\mathbb Q$: here
\[
S_0^{-1}=\mfour{0&0&-1&0\\-1&1&1&0\\1&0&0&0\\1&0&1&1},
\]
and both $S_0$ and $S_0^{-1}$ have diagonal $(0,1,0,1)$. The pairs $(r,r)$ give
$(S_0^{-1})_{rr}=t(S_0)_{\tau(r)\tau(r)}$, so $\tau$ maps $\{2,4\}$ into itself. This
fails in every shape: $\tau(2)=3$ for $DD$, $\tau(2)=1$ for $AD$, $\tau(4)=3$ for $DA$
and $\tau(4)=1$ for $AA$.

$\mathbb R$: here
\[
S_0^{-1}=\mfour{1&-1&-1&0\\0&0&1&0\\0&1&0&0\\0&1&1&1},
\]
and both diagonals are $(1,0,0,1)$, so $\tau$ maps $\{1,4\}$ into itself. This excludes
$AD$ and $DA$. For $DD$ and $AA$ the pairs $(1,1)$, $(1,2)$, $(1,3)$ give
\begin{align*}
DD&\colon\ 1=t\,(S_0)_{11},\ \ -u=t\,(S_0)_{13},\ \ -v=t\,(S_0)_{12},\\
AA&\colon\ 1=t\,(S_0)_{44},\ \ -u=t\,(S_0)_{42},\ \ -v=t\,(S_0)_{43},
\end{align*}
hence $t=1$ and $(u,v)=(-1,-1)$, resp.\ $(1,1)$.

$\mathbb M$: here
\[
S_0^{-1}=\frac1{f-1}\mfour{0&1&-1&0\\f&0&0&1\\-1&0&0&-1\\0&1&-f&0},
\]
and the pairs $(1,2)$, $(1,3)$, $(2,1)$, $(3,1)$ give
\begin{equation}\label{eq:M-swap}
\begin{aligned}
u&=t(f-1)\,(S_0)_{\tau(1)\tau(2)}, & v&=-t(f-1)\,(S_0)_{\tau(1)\tau(3)},\\
f&=t(f-1)\,u\,(S_0)_{\tau(2)\tau(1)}, & -1&=t(f-1)\,v\,(S_0)_{\tau(3)\tau(1)} .
\end{aligned}
\end{equation}
The four entries of $S_0$ that occur are
\[
DD\colon(1,1,1,f),\quad AD\colon(1,-1,1,-f),\quad DA\colon(-1,f,-1,1),\quad
AA\colon(-1,-f,-1,-1).
\]
In each shape, substituting the first line of \eqref{eq:M-swap} into the second gives
\[
f=t^2(f-1)^2,\qquad t^2f(f-1)^2=1 .
\]
Hence $f^2=1$, so $f=-1$ because $f\ne1$, and then $4t^2=-1$. The first line of
\eqref{eq:M-swap} now gives the entries of the table.

$\mathbb N$: one has $S_0^2=(f^2-g^2)I_4$, so $S_0^{-1}=(f^2-g^2)^{-1}S_0$. Since
$(S_0^{-1})_{13}=0$, the pair $(1,3)$ gives $(S_0)_{\tau(1)\tau(3)}=0$; this entry is
$-g$, $-g$, $g$, $g$ for $DD,AD,DA,AA$, so $g=0$. Then the nonzero entries of $S_0$ are
$(S_0)_{14}=(S_0)_{23}=(S_0)_{32}=(S_0)_{41}=f$, and $\tau$ maps the pairs
$(1,4),(2,3),(3,2)$ into this set in each shape. The corresponding equations are
\[
uv=f^2,\qquad v=f^2u,\qquad u=f^2v .
\]
So $f^4=1$, $u^2=1$, and $(u,v)=(\epsilon,f^2\epsilon)$.
\end{proof}

\subsection*{Acknowledgements}
The second author thanks the Universidad Militar Nueva Granada for its support.

\end{document}